\documentclass[11pt]{amsart}
\usepackage[letterpaper, total={15.5cm, 21.5cm}]{geometry}
\usepackage{amsmath}
\usepackage{amssymb}
\usepackage{amsfonts}
\usepackage{amscd}
\usepackage{mathrsfs}
\usepackage{amsthm}
\usepackage[numbers]{natbib}
\usepackage{xcolor}
\usepackage{array}
\usepackage{tikz}
\usepackage{placeins}
\usepackage[hidelinks]{hyperref}

\theoremstyle{plain}

\theoremstyle{plain}
\newtheorem{theorem}{Theorem}[section]
\newtheorem{lemma}[theorem]{Lemma}
\newtheorem{corollary}[theorem]{Corollary}
\newtheorem{proposition}[theorem]{Proposition}

\theoremstyle{remark}
\newtheorem{remark}[theorem]{Remark}
\newtheorem{definition}[theorem]{Definition}

\newcommand{\CC}{{\rm\bf C}}
\newcommand{\RR}{{\rm\bf R}}
\newcommand{\QQ}{{\rm\bf Q}}
\newcommand{\ZZ}{{\rm\bf Z}}
\newcommand{\NN}{{\rm\bf N}}

\newcommand{\PP}{{\rm\bf P}}

\newcommand{\OO}{\mathcal{O}}

\DeclareMathOperator{\Spec}{\mathrm{Spec}}

\DeclareMathOperator{\diag}{\mathrm{diag}}
\DeclareMathOperator{\Gm}{\mathrm{{\bf G}_m}}
\DeclareMathOperator{\GL}{\mathrm{GL}}
\DeclareMathOperator{\SL}{\mathrm{SL}}

\DeclareMathOperator{\Oo}{\mathrm{O}}
\DeclareMathOperator{\U}{\mathrm{U}}
\DeclareMathOperator{\SO}{\mathrm{SO}}

\DeclareMathOperator{\Int}{\mathrm{Int}}

\DeclareMathOperator{\End}{\mathrm{End}}
\DeclareMathOperator{\Hom}{\mathrm{Hom}}

\DeclareMathOperator{\Tor}{\mathrm{Tor}}

\DeclareMathOperator{\Image}{\mathrm{Im}}

\DeclareMathOperator{\tr}{\mathrm{tr}}

\DeclareMathOperator{\ind}{\mathrm{Ind}}

\DeclareMathOperator{\res}{\mathrm{Res}}
\DeclareMathOperator{\Ad}{\mathrm{Ad}}
\DeclareMathOperator{\ad}{\mathrm{ad}}

\DeclareMathOperator{\Lie}{\mathrm{Lie}}

\DeclareMathOperator{\sgn}{\mathrm{sgn}}

\DeclareMathOperator{\pr}{\mathrm{pr}}

\DeclareMathOperator{\D}{{\mathcal D}}
\DeclareMathOperator{\Pp}{{\mathcal P}}

\DeclareMathOperator{\Sym}{Sym}

\newcommand{\liea}{{\mathfrak {a}}}
\newcommand{\lieb}{{\mathfrak {b}}}
\newcommand{\liec}{{\mathfrak {c}}}
\newcommand{\lied}{{\mathfrak {d}}}

\newcommand{\lieg}{{\mathfrak {g}}}
\newcommand{\lieh}{{\mathfrak {h}}}

\newcommand{\liek}{{\mathfrak {k}}}
\newcommand{\liel}{{\mathfrak {l}}}

\newcommand{\lien}{{\mathfrak {n}}}

\newcommand{\liep}{{\mathfrak {p}}}
\newcommand{\lieq}{{\mathfrak {q}}}
\newcommand{\lier}{{\mathfrak {r}}}
\newcommand{\lies}{{\mathfrak {s}}}
\newcommand{\liet}{{\mathfrak {t}}}
\newcommand{\lieu}{{\mathfrak {u}}}
\newcommand{\liev}{{\mathfrak {v}}}

\newcommand{\liez}{{\mathfrak {z}}}
\newcommand{\liegl}{{\mathfrak {gl}}}
\newcommand{\liesl}{{\mathfrak {sl}}}

\newcommand{\Aa}{{\mathcal {A}}}
\newcommand{\Bb}{{\mathcal {B}}}

\newcommand{\Ff}{{\mathcal {F}}}

\newcommand{\Ll}{{\mathcal {L}}}
\newcommand{\Mm}{{\mathcal {M}}}
\newcommand{\Nn}{{\mathcal {N}}}
\newcommand{\Rr}{{\mathcal {R}}}

\newcommand{\mscfootnote}[1]{{%
  \let\thempfn\relax
  \footnotetext[0]{\emph{#1}}%
}}

\newcommand{\Hh}{{\mathcal {H}}}

\newcommand{\PaperOne}{\cite{januszewskilocallyalgebraic}}
\newcommand{\PaperOneAt}[1]{\cite[#1]{januszewskilocallyalgebraic}}

\newcommand{\PaperOneLocAlgGK}{\PaperOneAt{Def.~2.1.1}}
\newcommand{\PaperOneComplexModule}{\PaperOneAt{Def.~2.1.6}}

\newcommand{\xnum}[2]{#2}

\begin{document}

\title[Cohomologically induced functionals]{Continuity and non-vanishing of\\cohomologically induced functionals}
\author{Fabian Januszewski}
\address{Institut f\"ur Mathematik, Fakult\"at EIM, Paderborn University, Warburger Str.\ 100, 33098 Paderborn, Germany}
\email{fabian.januszewski@math.uni-paderborn.de}
\date{December 30, 2026}


\begin{abstract}
Cohomological induction attaches to a reductive pair and to a character of the subgroup an equivariant functional on a
Harish-Chandra module. We study the continuity of this functional for the topology of the Casselman--Wallach
globalization, and its restriction to the bottom layer. Under a transversality condition we give a criterion for the
restriction to be non-zero, for one-dimensional inducing data and for pairs for which the Levi subgroup need not meet
every connected component of the maximal compact subgroup. For the pair
$\GL_n\subset\GL_{n+1}\times\GL_n$ over $\RR$ and $\CC$ the restriction is non-zero if and only if the compact branching
condition on the bottom layer is satisfied. For the same pair, if the factors of the module are irreducible, essentially
tempered and cohomological, we show that the functional is a multiple of the normalized archimedean Rankin--Selberg
integral, for every quasi-character. In particular it is continuous. The factor is a non-zero polynomial in the complex
parameter of the quasi-character, and a constant if the branching condition is satisfied. The proof rests on a vanishing theorem for
the coinvariants of twisted $\mathcal D$-modules supported on the boundary of the open orbit on the flag variety. The
results apply to the archimedean hypotheses in the author's work on period relations for Rankin--Selberg
$L$-functions over totally real and CM fields.
\end{abstract}

\maketitle

{
\small
\tableofcontents
}

\begingroup\emergencystretch=3em
\section{Introduction}\label{ind:sec:introduction}

Let $G$ be a real reductive group with maximal compact subgroup $K$, $H\subseteq G$ a closed reductive
subgroup with maximal compact subgroup $L=H\cap K$, $\psi$ a continuous character of $H$, and $V$ a
Harish-Chandra module of finite length for $(\lieg,K)$. An element of $\Hom_{\lieh,L}(V,\psi)$ is a linear
form on the $K$-finite vectors only. We call it {\em continuous} if it extends to a continuous linear form on
the Casselman--Wallach globalization $V^\infty$; the extension is then $H$-equivariant (Lemma
\ref{ind:lem:equivariantextension}). The present paper is concerned with one such element, Sun's cohomologically induced functional \cite{sun2019} in
the functorial form of \cite{januszewskiperiodrelations},
$$
\eta_{\lieh,0}:\quad V\;\to\;\CC_\psi,
$$
for the Rankin--Selberg pair $(\GL_{n+1}\times\GL_n,\GL_n)$ at the archimedean places. Here $V=A_\lieq(\mu)$ is a
cohomologically induced module with bottom layer $B\subseteq V$, and we also study the restriction of
$\eta_{\lieh,0}$ to $B$.

The question arises in the arithmetic of critical values. In the author's approach to period relations for the Rankin--Selberg $L$-functions of $\GL_{n+1}\times\GL_n$
\cite{januszewskiperiodrelations}, one compares the archimedean zeta integral with $\eta_{\lieh,0}$. The zeta
integral is a continuous $H$-equivariant functional on $V^\infty$. By contrast, $\eta_{\lieh,0}$ is defined on
the Harish-Chandra module and respects the rational structures constructed there, but is not a priori continuous. The comparison requires two properties of
$\eta_{\lieh,0}$:
\begin{itemize}
\item[(C)] $\eta_{\lieh,0}$ is continuous for the topology induced from $V^\infty$;
\item[(N)] $\eta_{\lieh,0}$ does not vanish on the bottom layer $B$.
\end{itemize}
In \cite[Hypotheses 14.7 and 14.8]{januszewskiperiodrelations} both are carried as hypotheses. The conjectures on
the archimedean Rankin--Selberg functional to which (C) and (N) are directed were first formulated in
\cite[Conjectures 4.3 and 4.6]{januszewskiperiodrelationsI}, where their reduction to the continuity of a
cohomologically induced functional is announced \cite[p.~6549]{januszewskiperiodrelationsI}. For symmetric pairs, automatic continuity is known for all characters \cite[Theorem 1.1]{sun2019}, after van den
Ban and Delorme \cite{bandelorme1988} and Brylinski and Delorme \cite{brylinskidelorme1992}, whose written proofs
treat the trivial character. The Rankin--Selberg pair is not symmetric. We prove (C) for every quasi-character if
the two factors of $V$ are irreducible, essentially tempered and cohomological (Hypothesis (T) of
section~\ref{ind:sec:rslevi}), without any further condition on the coefficient system. We also determine when (N)
holds. We treat $\eta_{\lieh,0}$ as a function of the
quasi-character.

For continuity, let $\chi_s=\chi\otimes|\det|^s$, let $\eta_s$ be $\eta_{\lieh,0}$ at $\chi_s$, and let
$\Lambda_s$ be the archimedean Rankin--Selberg functional at $\chi_s$ (section~\ref{ind:sec:rsfunctional}). The
open orbit of $H_\CC$ on the flag variety has trivial stabilizer, and the stabilizer of every point of its
boundary contains a torus on which the determinant is non-trivial (Lemma \ref{ind:lem:mirabolic}). For a complex
of $\mathcal D$-modules supported on the boundary, the derived $\lieh$-coinvariants of its global sections for
$\psi_s=\chi_s^{-1}$ therefore vanish outside a discrete set of $s$ (Theorem \ref{ind:thm:genericvanishing}).
Multiplicity one consequently holds outside that set (Corollary \ref{ind:cor:multoneoffE}). Two holomorphic
families of equivariant functionals that are proportional off a set with empty interior are proportional
everywhere (Theorem \ref{ind:thm:rigidity}). For non-vanishing, we prove a criterion for a class of pairs in which
the Levi subgroup of the $\theta$-stable parabolic subalgebra need not meet every connected component of $K$
(Theorem \ref{ind:thm:N}). Here the theorem of Borel, Bott and Weil applies to the subgroup $CK^0$, and the
reduction to $CK^0$ passes through the compact data. Theorems N and R below are obtained by applying these two
arguments to the Rankin--Selberg data in sections~\ref{ind:sec:nonvanishing} and~\ref{ind:sec:genericvanishing},
together with the comparison of $\eta_s$ with the functional defined by the open orbit (Theorem
\ref{ind:thm:bc}). The abstract statements are described in section~\ref{ind:sec:introdatum}.

The method of the companion paper \cite{multone} is different. It bounds the dimension of $\Hom_{\lieh,L}(V,\psi)$
for all $(\lieh,L)$-equivariant functionals at once by localization of the graded module of the Hodge filtration
along the orbits of the complexification of $L$ on the closed $K_\CC$-orbit, and at the complex places of the
Rankin--Selberg pair also by an Euler characteristic. Continuity is then deduced from one continuous functional.
The present paper instead follows the one functional $\eta_{\lieh,0}$ from its seed. Among the ingredients of
loc.\ cit., it uses only the Hodge filtration and the realization, which are proved here
(section~\ref{ind:sec:realization}). What the two papers give together is recorded in
section~\ref{ind:sec:intromain}.

\subsection{Main results}\label{ind:sec:intromain}

{\em Non-vanishing.} For the Rankin--Selberg data the criterion reads as follows.

\medskip
\noindent{\bf Theorem N} (Theorems \ref{ind:thm:N} and \ref{ind:thm:NR}). {\em At every archimedean place, and for finitely many
archimedean places, for every $n\geq1$, every coefficient system $\mu$, every quasi-character $\chi$ and every
non-zero seed,
$$
\eta_{\lieh,0}|_B\;\neq\;0\quad\Longleftrightarrow\quad\Hom_L(B,\chi^{-1}|_L)\;\neq\;0,
$$
and $\dim\Hom_L(B,\chi^{-1}|_L)\leq1$.}
\medskip

The right hand side is a compact branching condition. It does not depend on $\chi$, and it holds for balanced
weights (Lemma \ref{ind:lem:balancedbranching}) and for the trivial coefficient system (Proposition
\ref{ind:prop:Nzero}). Corollary \ref{ind:cor:Ncases} makes this condition explicit. At a real place, it holds for
$n\geq3$ under an interlacing condition (Il) on the highest weights of the bottom layers (section
\ref{ind:sec:rsweights}), for $n=2$ under the hypotheses of Kasten and Schmidt, and for $n=1$ for every $\mu$. For
$n=2$, the hypotheses of Kasten and Schmidt include an identification of the bottom layer which is not proved here
(the paragraph following Proposition \ref{ind:prop:kastenschmidt}). For every $n\geq1$ at a real place, the
branching condition holds under an interlacing condition on the highest weights of an irreducible
$\SO(n+1)\times\SO(n)$-submodule of $B$, and this interlacing condition is also necessary. It contains the cases
$n\geq3$ under (Il) and $n=1$, and for $n=2$ it does not use the identification mentioned above. At a complex
place, the branching condition holds where a distance between the highest weights of the two factors of $B$
vanishes, and the vanishing of this distance is also necessary. Where the branching condition fails, (N) fails for
every seed, and $\eta_{\lieh,0}$ vanishes on the bottom layer for every $s$ (the paragraph following Corollary
\ref{ind:cor:Ncases}).

{\em Continuity.} For the family $(\eta_s)_s$ we obtain the following.

\medskip
\noindent{\bf Theorem R} (Corollaries \ref{ind:cor:C}, \ref{ind:cor:Cbottom}, \ref{ind:cor:bc}). {\em At every
archimedean place, and for finitely many archimedean places, for every $n\geq1$, every $\mu$ satisfying Hypothesis
\textup{(T)} of section~\textup{\ref{ind:sec:rslevi}} and every quasi-character $\chi$, there are a finite union $E$ of cosets of $\ZZ$ and a polynomial $a\neq0$ whose zeros lie
in $E$, such that $\dim\Hom_{\lieh,L}(V,\psi_s)=1$ for $s\notin E$ and
$$
\eta_s\;=\;a(s)\cdot\Lambda_s|_V\qquad(s\in\CC).
$$
In particular $\eta_{\lieh,0}$ extends to the continuous $H$-equivariant functional $a(0)\Lambda_0$ on $V^\infty$,
i.\,e.\ \textup{(C)} holds. If $\Hom_L(B,\chi^{-1}|_L)\neq0$, then $a$ is a non-zero constant, and
$\Lambda_s|_B\neq0$ for every $s$.}
\medskip

The proof of the identity $\eta_s=a(s)\Lambda_s|_V$ uses neither (N), nor the multiplicity one theorem of Sun and
Zhu, nor the localization along orbits of the companion paper \cite{multone}. It does not require balanced
weights. Besides the functionals $\Lambda_s$, its input from representation theory is the realization of the
modules $A_\lieq(\lambda)$ as the global sections of $\D$-modules on the closed $K_\CC$-orbits of the flag
varieties, together with their Hodge filtration. We prove this for general $G$ (Theorems \ref{ind:thm:hodge} and
\ref{ind:thm:realization}). The assertion $a\neq0$ is obtained by comparing $\eta_s$ with the functional defined
by the open orbit (Theorem \ref{ind:thm:bc}). The constant of this comparison is shown to be non-zero by reduction
to the trivial coefficient system (Proposition \ref{ind:prop:Nzero}). Where $a(0)=0$, (C) is the statement
$\eta_{\lieh,0}=0$. By the last assertion of Theorem R, this happens only if $\Hom_L(B,\chi^{-1}|_L)=0$. The
method requires a holomorphic family of characters $\psi_s$ and the boundary property of the open orbit stated
above, which fails for some symmetric pairs (Remark \ref{ind:rmk:scopeII}). Multiplicity one at $s\in E$ is not
claimed.

{\em Combined with \cite{multone}.} For a non-zero seed and the character $\psi=\chi^{-1}$ attached to a
quasi-character $\chi$, the functional $\eta_{\lieh,0}$ lies in $\Hom_{\lieh,L}(V,\psi)$. In \cite{multone},
multiplicity one for every continuous character of $H$, and with it the continuity of every element of
$\Hom_{\lieh,L}(V,\psi)$, is proved in two ways. By localization along orbits, it is proved at a real place for
$n\geq2$ under (Il), for $n=2$ where $\Hom_L(B,\psi|_L)\neq0$, and, as an example, for $n=1$, as well as at a
complex place for $n\geq1$ where the distance above vanishes. Where this distance is positive, it is proved by an
Euler characteristic for $n\geq2$ and in a range \cite[Theorems~\xnum{mult:thm:rsreal}{8.12}
and~\xnum{mult:thm:rscomplex}{8.19}, Propositions~\xnum{mult:prop:rsrealtwo}{8.15}
and~\xnum{mult:prop:rscomplexlocal}{8.27}\,(ii), section~\xnum{mult:sec:example}{1.3}]{multone}. Except where the
distance is positive, $V$ is also generated by $B$ modulo $\psi$ in these ranges. In all of these ranges, the
results of loc.\ cit.\ give the continuity of $\eta_{\lieh,0}$ independently of Corollary \ref{ind:cor:C}, and
multiplicity one also at the points of the set $E$ of Theorem R, where it is not claimed here. When
$\Hom_L(B,\psi|_L)\neq0$ in these ranges, combining those results with Theorem \ref{ind:thm:NR} gives
$\eta_{\lieh,0}=a\,\Lambda_\psi|_V$ with $a\neq0$. Corollary \ref{ind:cor:Cbottom} gives the same identity
wherever $\Hom_L(B,\psi|_L)\neq0$, whether inside these ranges or not. In the range of
\cite[Theorem~\xnum{mult:thm:rscomplex}{8.19}\,(b)]{multone}, both $\eta_{\lieh,0}$ and $\Lambda_\psi$ vanish on
$B$.

For balanced weights and the critical characters, the non-vanishing of the archimedean Rankin--Selberg
functional on the bottom layer is a theorem of Sun \cite[Proposition 4.1 and section 6.2]{sun2017}, from which he
deduces that the functional induces a non-zero map in relative Lie algebra cohomology, the non-vanishing
hypothesis at infinity \cite[Theorems A and C]{sun2017}. His proof proceeds by translation from a positive matrix
coefficient integral on the minimal $K$-type and uses the multiplicity one theorems of Aizenbud and Gourevitch and
of Sun and Zhu \cite[Lemma 4.7]{sun2017}. The last assertion of Theorem R gives non-vanishing on the bottom layer for every quasi-character, critical or
not, whenever $\Hom_L(B,\chi^{-1}|_L)\neq0$. For balanced weights, this branching condition holds for every
quasi-character (Lemma \ref{ind:lem:balancedbranching}), so at the critical characters Theorem R yields a second
proof of Sun's statement on the bottom layer. The passage to cohomology is not treated here. For all generic cohomological representations, not necessarily essentially tempered, and balanced coefficient systems,
the non-vanishing of the archimedean modular symbols is proved by Jin, Liu and Sun \cite[Theorem 1.6\,(b)]{jinliusun2025},
as a consequence of their archimedean period relations.

Another approach to (C) would construct $\eta_{\lieh,0}$ directly on $V^\infty$, by cohomological induction of
smooth representations. The Hausdorff property for the $\lieu$-cohomology of the canonical globalizations of a Harish-Chandra module is a
conjecture of Vogan. It is known for the minimal and maximal globalizations by Bratten and Corti, as recalled in
the introduction of \cite{januszewskisunying2025}. For smooth representations of a compact Lie group, the homology
and cohomology of the nilpotent radical of a parabolic subalgebra are Hausdorff
\cite[Theorem 1.1]{januszewskisunying2025}. We do not follow this approach: the functional $\eta_{\lieh,0}$ is
studied on the Harish-Chandra module only, and compared there with the restriction of the continuous
Rankin--Selberg functional. Neither Vogan's conjecture nor \cite{januszewskisunying2025} is used.

In the last section we record what the preceding ones give for the archimedean hypotheses of
\cite{januszewskiperiodrelations}, over a totally real or CM field $F$. Hypothesis (C) holds for every $n$, every
arithmetic weight $\mu$, balanced or not, and every quasi-character, algebraic or not (Corollary
\ref{ind:cor:paper2C}). By Corollary \ref{ind:cor:paper2N}, Hypothesis (N) holds for one quasi-character if and only if it holds for all,
and this holds if and only if the branching condition of Theorem N is satisfied at every archimedean place. In
particular, (N) holds for balanced $\mu$. For balanced $\mu$ and every $n$, Corollary \ref{ind:cor:paper2conj}
establishes the first of the two conjectures on the archimedean Rankin--Selberg functional in loc.\ cit., namely
its non-vanishing on the bottom layer (at the critical quasi-characters, a consequence of
\cite[Proposition 4.1 and section 6.2]{sun2017}). It also verifies, for every $n$, the hypotheses of
\cite[Theorem 14.9]{januszewskiperiodrelations}, which reduces to (C) and (N) the first conjecture, the rational
test vector of the second conjecture, and, for $F$ totally real, the second conjecture itself. The rationality
statement in the second conjecture concerns fields of definition, and this paper contains no statement on them. By
Corollary \ref{ind:cor:paper2conj}\,(ii), it is equivalent to the same statement for $\eta_{\lieh,0}$. For $F$
totally real, this is the content of an argument of loc.\ cit.\ that we do not repeat, whereas for $F$ a CM field
it is open there. No proof in sections~\ref{ind:sec:data}--\ref{ind:sec:genericvanishing} uses
\cite{januszewskiperiodrelations}. The material from loc.\ cit.\ that we need is reproduced in
section~\ref{ind:sec:data}, namely the construction of $\eta_{\lieh,0}$, its explicit description, and the
non-vanishing criterion.

{\em A word on the scope.} For the Rankin--Selberg pair at a real place with $n=2$ the identification of the bottom layer used in case (b)
of Corollary \ref{ind:cor:Ncases} is not proved here. The set $E$ of Theorem R and the constant of Theorem \ref{ind:thm:bc} are not computed. Section~\ref{ind:sec:zeros} expresses the order of vanishing at a point $s_0$ of the polynomial $a'$ of the
comparison in terms of a space of jets of functionals, and computes it by localization along the boundary when at
most one boundary orbit contributes at $s_0$. The data of the boundary orbits enter there as hypotheses, which are
not verified here. The integral structures, in
particular Hypothesis ($\Psi$) of \cite{januszewskiperiodrelations}, and the archimedean modular symbols are not treated (cf.\ \cite{jinliusun2025}). The
statements (PV), (S$_\CC$) and (S$_\CC^-$) of loc.\ cit.\ are not treated (Remark \ref{ind:rmk:paper2other}).

\subsection{The datum and the hypotheses}\label{ind:sec:introdatum}

We formulate the construction for reductive pairs $(\lieg,K)\supseteq(\lieh,L)$ attached to a closed reductive
subgroup $H\subseteq G$ (section~\ref{ind:sec:datum}), together with a $\theta$-stable parabolic subpair
$(\lieq,C)$ of $(\lieg,K)$, a one-dimensional $(\lieq,C)$-module $X$, and the character $Y=\psi$ of $(\lieh,L)$
with restriction $\varepsilon=\psi|_L$. The remaining datum is a {\em seed}, namely a
$(\lieq\cap\lieh,C\cap L)$-equivariant map $\eta_{\lieq\cap\lieh}:X\otimes D^*_{\lieq\cap\lieh}\to Y$, where
$D_{\lieq\cap\lieh}$ is a dualizing line (section~\ref{ind:sec:etaconstruction}, with $\liep=\lieh$, $D=L$ and
$q=0$). Base
change and Hard Duality (Theorem \ref{ind:thm:hardduality}) turn the seed into $\eta_{\lieh,0}$, whose restriction to the
bottom layer is the functional $\eta_{\liel,0}$ obtained in the same way from the compact data (Proposition
\ref{ind:prop:bottomlayer}). The hypotheses of section~\ref{ind:sec:cohhypotheses} are:
\begin{itemize}
\item[(Coh1)] $\lieq$ is $\theta$-stable, $C$ normalizes $\lieq$ with $\Lie(C)_\CC=\liec\cap\liek_\CC$, and
$X\otimes\bigwedge^{\dim\lieu}\overline\lieu$ has its infinitesimal character within the fair range;
\item[(Coh2)] $\lieg=\lieh+\lieq$;
\item[(Coh3)] $\lieq\cap\lieh=\overline\lieq\cap\lieh$, and $\liel\cap\lieq=\Lie(C\cap L)_\CC$;
\item[(Coh4)] the seed is non-zero;
\item[(Coh5)] $L\cdot CK^0=K$;
\item[(Coh6)] the dualizing line $D_{\lieq\cap\lieh}$ is trivial.
\end{itemize}
Under (Coh1)--(Coh6), $\dim\Hom_L(B,\varepsilon)\leq1$, and $\eta_{\liel,0}\neq0$ if and only if
$\Hom_L(B,\varepsilon)\neq0$ (Theorem \ref{ind:thm:N}). This extends the criterion of Theorem
\ref{ind:thm:nonvanishing} to pairs for which $C$ does not meet every component of $K$, and (Coh5) is what is needed to
pass from $CK^0$ to $K$ (Remark \ref{ind:rmk:nonvanishinggap}).

For continuity let $\mathcal X$ be the flag variety of $\lieg$, and assume that $H$ has a split centre: there is an
algebraic character $\nu$ of $H_\CC$, defined over $\RR$, with $|\nu|$ non-trivial on $H(\RR)$, and
$\psi_s=\psi_0\cdot|\nu|^{cs}$ (section~\ref{ind:sec:axiomsII}). The axioms of section~\ref{ind:sec:axiomsII} are:
\begin{itemize}
\item[(Orb)] $H_\CC$ has finitely many orbits on $\mathcal X$, and an open orbit $O_H$ with finite stabilizer;
\item[(Tr$_\nu$)] for every point of the boundary $S=\mathcal X\smallsetminus O_H$, $\nu$ is non-trivial on the identity
component of its stabilizer;
\item[(Re)] up to a character $\varepsilon_G$ of $G$ with $d\varepsilon_G|_\lieh=0$, $V$ is the space of global sections of
the direct image of a twisted line bundle on a closed $K_\CC$-orbit $Q$, without higher cohomology;
\item[(Op)] $Q\cap O_H$ is a single $L_\CC$-orbit with finite stabilizer;
\item[(An$''$)] there is a family $\Lambda_s\in\Hom_H(V^\infty,\psi_s)$ of continuous non-zero functionals with
$s\mapsto\Lambda_s(v)$ entire for every $v\in V$.
\end{itemize}
Under (Orb) and (Tr$_\nu$), the derived $(\lieh,\psi_s)$-coinvariants of the global sections of every bounded
complex of $\D_\lambda$-modules with cohomology supported on $S$ vanish for $s$ outside a discrete set $E$
(Theorem \ref{ind:thm:genericvanishing}). If in addition (Re) and (Op) hold and the open orbit has trivial
stabilizer, then restriction to $O_H$ gives $\dim\Hom_{\lieh,L}(V,\psi_s)=1$ for $s\notin E$ (Corollary
\ref{ind:cor:multoneoffE}). Suppose that (An$''$) holds and that $\dim\Hom_{\lieh,L}(V,\psi_s)\leq1$ off a closed
set with empty interior. Then any family $\eta_s\in\Hom_{\lieh,L}(V,\psi_s)$ with $s\mapsto\eta_s(v)$ entire is of
the form $a(s)\Lambda_s|_V$ for every $s$, with $a$ entire (Theorem \ref{ind:thm:rigidity}). For the
Rankin--Selberg pair, (Coh1)--(Coh6) and the axioms above hold at every archimedean place and for finitely many
places, for every $n$, $\mu$ and $\chi$, under (T) in the case of (Re) and (An$''$)
(section~\ref{ind:sec:introhypotheses}). The parameters enter only through the branching condition of Theorem N.

For the comparison with the open orbit, the restriction $\rho_{\rm geo}$ of sections to $O_H$, followed by the
augmentation of the module of sections over $O_H$, defines a second family $\eta^{\rm geo}_s=a'(s)\Lambda_s|_V$
(section~\ref{ind:sec:augnormalization}). There are three forms, (BC$_{\rm mod}$), (BC$_{\rm fun}$) and (BC$_{\rm weak}$), of the comparison between the map
$\rho$ underlying $\eta_{\lieh,0}$ (section~\ref{ind:sec:inducedimage}) and $\rho_{\rm geo}$. For the
Rankin--Selberg pair under (T), the strongest form holds and gives $a=\kappa\,a'$ with $\kappa\neq0$ (Theorem
\ref{ind:thm:bc}, Corollary \ref{ind:cor:bc}). The proof of Theorem \ref{ind:thm:bc} combines the localization
theory of Beilinson and Bernstein for the reductive Lie algebra $\lieg$ with the equivariant derived categories of
Pand\v{z}i\'c \cite{pandzic2007}. The centre of $\lieg$ is treated by a dictionary with $[\lieg,\lieg]$
(section~\ref{ind:sec:centre}). The order of the zeros of $a'$ is computed in section~\ref{ind:sec:zeros} under
the hypotheses (O1)--(O4) of Theorem \ref{ind:thm:simplezero} on the boundary orbits that contribute at a point.
These hypotheses are carried in that theorem and in Corollary \ref{ind:cor:degree}, and are not verified here.

From the literature we use the theorems recalled with locators in the text, among them (D) of
section~\ref{ind:sec:rsfunctional}, which gives (An$''$) through the Rankin--Selberg integrals of Jacquet, and the
branching laws (Br) of section~\ref{ind:sec:rsweights}.

\subsection{An example}\label{ind:sec:example}

We illustrate the construction of $\eta_{\lieh,0}$ and Theorems N and R in the smallest case, $n=1$ at a real
place, where all objects can be written down.

Let $G=\GL_2(\RR)\times\GL_1(\RR)$, $H=\GL_1(\RR)$ embedded by $h\mapsto(\diag(h,1),h)$, $K=\Oo(2)\times\Oo(1)$
and $L=\Oo(1)=\{1,\gamma\}$, $\gamma=(\diag(-1,1),-1)$. Put $E_{11}=\diag(1,0)$ and $Y_1=(E_{11},1)$, so that
$\lieh=\CC Y_1$ and $\Ad(\gamma)Y_1=Y_1$. Let $x_\pm=\CC(e_1\pm ie_2)$ be the two isotropic lines in $\CC^2$, and
$$
E_\pm\;=\;(e_1\pm ie_2)(e_1\pm ie_2)^t\;=\;\begin{pmatrix}1&\pm i\\ \pm i&-1\end{pmatrix}.
$$

{\em The Borel subalgebra.} We take $\lieq=\lieq_2\times\liegl_1$, $\lieq_2$ the stabilizer of $x_+$, which is
descending (section~\ref{ind:sec:transversalborel}). Then $\liec=\liec_2\times\liegl_1$, the nilpotent radical
is $\lieu=\CC E_+$, and $\overline\lieq_2$ is the stabilizer of $x_-$. As $E_+$ is symmetric, $\lieu\subseteq\lies$,
so that $\lieu\cap\liek=0$, $S_\lieq=0$, and $\liek\subseteq\liec$. As $E_{11}(e_1\pm ie_2)=e_1$, the element $Y_1$
lies neither in $\lieq$ nor in $\overline\lieq$, whence $\lieg=\lieh\oplus\lieq=\lieh\oplus\overline\lieq$, as
dimensions are $1+4=5$. By Remark \ref{ind:rmk:choiceofC}, $C=\SO(2)\times\Oo(1)=CK^0$; as $\gamma\notin C$,
$K=C\sqcup\gamma C$, $C\cap L=\{1\}$ (Lemma \ref{ind:lem:cl}), and the seed is a non-zero element of the line
$\Hom_\CC(X,\psi)$.

{\em The module.} As in section~\ref{ind:sec:rslevi}, let $X=\mu\otimes\bigwedge^1\lieu$ and $V=A_\lieq(\mu)$, where
$\mu$ is the highest weight of $M(\mu)$. Write $(\mu_1,\mu_2)$ for the highest weight of the factor $\GL_2$ and put
$k=\mu_1-\mu_2+2$. Up to twists, the two factors of $V$ are the Harish-Chandra modules of a discrete series
representation of $\GL_2(\RR)$ and of a character of $\GL_1(\RR)$, because $A^\circ_\lieq(\mu)$ is generated by a
vector of $\SO(2)$-weight $k\geq2$ annihilated by $\overline\lieu$ (see below). Hence (T) of
section~\ref{ind:sec:rslevi} holds, and (D) and Lemma \ref{ind:lem:rsfunctional} apply. Since $S_\lieq=0$ and
$C=CK^0$, cohomological induction takes place in degree $0$. The Bernstein functor from $(\overline\lieq,C)$ to
$(\lieg,C)$ is $U(\lieg)\otimes_{U(\overline\lieq)}-$, which is exact \cite[Chapter II]{book_knappvogan1995}, so
$A^\circ_\lieq(\mu)=U(\lieg)\otimes_{U(\overline\lieq)}X$. The twist $D_\liek^*$ of
section~\ref{ind:sec:inducedimagedata} is trivial. By the theorem of
Poincar\'e, Birkhoff and Witt and $\lieg=\lieh\oplus\overline\lieq$,
$$
A^\circ_\lieq(\mu)\;=\;U(\lieh)\otimes X\;=\;\CC[Y_1]\cdot b_0,\qquad b_0=1\otimes x,\ 0\neq x\in X,
$$
is a free $\CC[Y_1]$-module of rank one, and by \eqref{ind:eq:aqintermediateinduction} and
\eqref{ind:eq:bqintermediateinduction}
$$
V\;=\;A^\circ_\lieq(\mu)\oplus\gamma A^\circ_\lieq(\mu),\qquad B^\circ\;=\;\CC b_0\;=\;X|_C,\qquad B\;=\;\CC b_0\oplus\CC\gamma b_0.
$$
The line $B^\circ$ has $\SO(2)$-weight $\pm k$ (Proposition \ref{ind:prop:ktypeweight}: the weights of
$\liec\cap\liek$ on $H^0(\lieu;M(\mu))$ and on $\lieu$ are $\pm(\mu_1-\mu_2)$ and $\pm2$, with the same sign), so that
$B$ is the irreducible $\Oo(2)$-module of $\SO(2)$-weights $\pm k$, tensored with a character of $\Oo(1)$. As $\gamma$
commutes with $Y_1$, $V$ is a free module of rank one over the commutative algebra
$\CC[Y_1]\otimes\CC[L]=U(\lieh)\otimes\CC[L]$, generated by $b_0$. Hence, for every continuous character $\psi$ of
$H$, $V/W_\psi(V)$ is the line spanned by the image of $b_0$: $V=\CC b_0+W_\psi(V)$, $\dim\Hom_{\lieh,L}(V,\psi)=1$,
and every $\lambda\in\Hom_{\lieh,L}(V,\psi)$ is given by
$$
\lambda\big(p(Y_1)\gamma^jb_0\big)\;=\;\psi(\gamma)^j\,p\big(d\psi(Y_1)\big)\,\lambda(b_0),\qquad p\in\CC[Y_1],\ j\in\{0,1\}.
$$
The module $I$ of section~\ref{ind:sec:inducedimage}, induced from the trivial group, is $U(\lieh)\otimes\CC[L]\otimes X$,
free of rank one as well, and $\rho:V\to I$ is injective (Corollary \ref{ind:cor:bc}\,(i)).

{\em The functional.} Let $\chi$ be a quasi-character, $\psi_s=\chi_s^{-1}$, and $\varepsilon=\psi_s|_L$; then
$d\psi_s(Y_1)=d\psi_0(Y_1)-s$. By Lemma \ref{ind:lem:etapolynomial} the restriction of $\eta_s$ to $B$ is
$\eta_{\liel,0}$, independent of $s$. Here $CK^0=C$, $L\cap CK^0=\{1\}$, and $\Hom_L(B,\varepsilon)\cong\Hom_\CC(B^\circ,\CC)$
is a line (Lemma \ref{ind:lem:A}); so $\eta_{\liel,0}\neq0$ by Theorem \ref{ind:thm:NR} (Corollary
\ref{ind:cor:Ncases}\,(c)), and $\eta_{\liel,0}(b_0)\neq0$, as $\eta_{\liel,0}(\gamma b_0)=\varepsilon(\gamma)\eta_{\liel,0}(b_0)$.
By the formula above,
$$
\eta_s\big(p(Y_1)\gamma^jb_0\big)\;=\;\varepsilon(\gamma)^j\,p\big(d\psi_0(Y_1)-s\big)\,\eta_{\liel,0}(b_0),
$$
a polynomial in $s$, as in Lemma \ref{ind:lem:etapolynomial}; in the formula of Corollary \ref{ind:cor:expliciteta},
$S_\lieq=0$, and $s$ enters only through the action of $U(\lieh)$ on $\psi_s$. For the archimedean Rankin--Selberg
functional, $\Lambda_s|_V$ is a non-zero element of the same line, so that $\Lambda_s(b_0)\neq0$ for every $s$; as
$s\mapsto\Lambda_s(b_0)$ is a polynomial (Lemma \ref{ind:lem:rsfunctional}\,(c)) without zeros, it is a non-zero
constant $c_0$. Hence
$$
\eta_s\;=\;a\cdot\Lambda_s|_V\qquad(s\in\CC),\qquad a\;=\;c_0^{-1}\,\eta_{\liel,0}(b_0)\;\neq\;0,
$$
with multiplicity one for every $s$, i.\,e.\ the set $E$ of Theorem R may be taken empty. This is Theorem R in the
example, and (C) and (N) hold for every quasi-character.

{\em The geometry.} The flag variety of $\lieg$ is the projective line of lines in $\CC^2$, and $H_\CC=\CC^\times$ acts
through $z\mapsto\diag(z,1)$. Its orbits are the open orbit $O_H$, which has trivial stabilizer, and the two fixed points $\CC e_1$ and $\CC e_2$;
the stabilizer of each fixed point is $H_\CC$, on which $\nu=\det$ is the identity character (Lemma
\ref{ind:lem:mirabolic}). The closed $K_\CC$-orbit $Q=\{x_+,x_-\}$ lies in $O_H$, and $\gamma$ interchanges $x_+$ and
$x_-$, so that $Q=Q\cap O_H=L_\CC\cdot x_{\overline\lieq}$ (Lemma \ref{ind:lem:op}). Hence $Q$ does not meet the
boundary $S=\{\CC e_1,\CC e_2\}$, and the module $\Mm$ of (Re), which is supported on $Q$, satisfies $R\Gamma_S\Mm=0$.
The triangle in the proof of Corollary \ref{ind:cor:multoneoffE} therefore shows that the conclusions of that
corollary hold for every $s$. The generic vanishing of Theorem \ref{ind:thm:genericvanishing} is not needed, and
Theorem \ref{ind:thm:rigidity} applies with $E=\emptyset$. In the proof of Lemma \ref{ind:lem:openorbitmodule},
$H_0(\lieh;I_{\rm geo}\otimes\psi_s^{-1})\cong H^0(L;\CC)$ is $\operatorname{Ind}_{L^0}^L(\varepsilon|_{L^0})$;
in this example it is the regular representation of $L=\pi_0(L)$, in which $\varepsilon$ occurs once.

{\em Comparison with \cite{multone}.} In \cite[section~\xnum{mult:sec:example}{1.3}]{multone} the same example is
treated without reference to $\eta_{\lieh,0}$. There the realization variety is a point, the group $G_0$ is trivial, and the Koszul complex at the open orbit is
that of the isomorphism of the line $\lies_{H'}$ onto the normal line of the closed orbit. The graded module of the
Hodge filtration then gives $V=B+W_\psi(V)$ and $\dim\Hom_{\lieh,L}(V,\psi)\leq\dim\Hom_L(B,\psi|_L)=1$ for every
character $\psi$. The single continuous functional $\Lambda_\psi$ therefore gives the continuity of every element of
$\Hom_{\lieh,L}(V,\psi)$, including $\eta_s$. In this example the present treatment uses the transversality
$\lieg=\lieh\oplus\overline\lieq$ instead of the Hodge filtration, follows the single functional $\eta_{\lieh,0}$ from
its seed, and proves that it is non-zero. The method of \cite{multone} does not prove that $\eta_{\lieh,0}$ is
non-zero; there every non-zero functional is non-zero on $B$. For larger $n$ the two methods separate. Here the boundary
of $O_H$ is controlled by generic vanishing, which needs the family $\psi_s$, and multiplicity one is proved off a
discrete set $E$, for every coefficient system satisfying (T) and every quasi-character. In \cite{multone} the non-open orbits of $G_0$ enter, together with an Euler characteristic at the complex places, and
multiplicity one is proved for every character under the conditions on the bottom layers of
\cite[Theorems~\xnum{mult:thm:rsreal}{8.12} and~\xnum{mult:thm:rscomplex}{8.19},
Proposition~\xnum{mult:prop:rscomplexlocal}{8.27}]{multone}.

\subsection{The hypotheses in the cases}\label{ind:sec:introhypotheses}

For the Rankin--Selberg pair, the hypotheses (Coh1)--(Coh6) of Theorem \ref{ind:thm:N} and the axioms of
section~\ref{ind:sec:axiomsII} do not depend on the parameters. They hold at every archimedean place and for finitely
many archimedean places, for every $n\geq1$, every $\mu$, every quasi-character $\chi$ and every non-zero seed; for the axioms (Re) and (An$''$) we assume Hypothesis (T) of section~\ref{ind:sec:rslevi}. Under (T), we therefore have
(C), multiplicity one off $E$, and $a\neq0$ in all cases. The parameters enter only through the branching condition
$\Hom_L(B,\varepsilon)\neq0$, which decides (N). Where this condition holds, $a$ is a non-zero constant (Corollary
\ref{ind:cor:Cbottom}). Figure
\ref{ind:fig:hypotheses} shows the result by which each hypothesis is verified, and, for each case of the branching
condition, the results which verify it and its consequences. Table \ref{ind:tab:conditions} records, for each condition,
where it holds, where it fails or is open, and what replaces it there.

Outside the Rankin--Selberg pair we note the following. Theorem \ref{ind:thm:N} applies to other pairs, for
which $L\cap CK^0\neq L^0$ may occur (Remark \ref{ind:rmk:Nliterature}). For the linear period
$\GL_2\times\GL_2\subset\GL_4$ the axiom (Tr$_\nu$) fails. For the orthogonal and unitary Gan--Gross--Prasad pairs there
is no family $\psi_s$, and the method of \cite{multone} is the only route (Remark \ref{ind:rmk:scopeII}). The hypotheses
(O1)--(O4) of section~\ref{ind:sec:zeros} are not verified here.

\begin{figure}[!tp]
\centering
\begin{tikzpicture}[x=1cm,y=-1.0cm,every node/.style={font=\footnotesize,inner sep=1pt,align=center}]
\def\cx{{5.5,8.35,9.95,11.85,14.0}}
\node[anchor=west] at (0,0) {case};
\foreach \h [count=\i from 0] in {{branching condition\\verified by},{$\Hom_L(B,\varepsilon)$},(N),$a$,{$\Lambda_s|_B$}}{
  \pgfmathsetmacro{\x}{\cx[\i]}
  \node at (\x,0) {\h};
}
\draw (0,0.5) -- (14.9,0.5);
\draw (3.75,-0.4) -- (3.75,10.9);
\newcommand{\caserow}[3]{%
  \node[anchor=west,text width=3.65cm,align=left] at (0,#1) {#2};
  \foreach \c [count=\i from 0] in {#3}{%
    \pgfmathsetmacro{\x}{\cx[\i]}%
    \node at (\x,#1) {\c};}}
\node[anchor=west,text width=3.65cm,align=left] at (0,1.35) {all cases: every $n\geq1$, $\mu$, $\chi$, every place and finitely many places};
\node[text width=10.6cm,align=left] at (9.4,1.35) {(Coh1)--(Coh6): \ref{ind:thm:NR} (via \ref{ind:lem:rsfairrange}, \eqref{ind:eq:transversalityborel}, \ref{ind:lem:cl}, \ref{ind:lem:LCK});
(Orb), (Tr$_\nu$): \ref{ind:lem:mirabolic}; (Op): \ref{ind:lem:op}; polynomiality of $\eta_s$: \ref{ind:lem:etapolynomial};
under (T): (Re): \ref{ind:cor:R1R2}, \ref{ind:thm:realization}; (An$''$): \ref{ind:lem:rsfunctional}; hence (C) and multiplicity one off $E$: \ref{ind:cor:C}; (BC$_{\rm mod}$) and $a\neq0$: \ref{ind:cor:bc}};
\draw (0,2.3) -- (14.9,2.3);
\caserow{3}{$F_v=\RR$, $n\geq3$, (Il)}{{(Il), \ref{ind:lem:bottomgeo} $\Rightarrow$ (e)},{$\neq0$: \ref{ind:cor:Ncases}\,(a)},\ref{ind:thm:NR},{const.: \ref{ind:cor:Cbottom}},{$\neq0$: \ref{ind:cor:Cbottom}}}
\caserow{4}{$F_v=\RR$, $n=2$, hypotheses after \ref{ind:prop:kastenschmidt}}{{\ref{ind:prop:kastenschmidt}, \ref{ind:lem:rsfunctional}},{$\neq0$: \ref{ind:cor:Ncases}\,(b)},\ref{ind:thm:NR},{const.: \ref{ind:cor:Cbottom}},{$\neq0$: \ref{ind:cor:Cbottom}}}
\caserow{5}{$F_v=\RR$, $n=1$}{{\ref{ind:rmk:choiceofC}, \ref{ind:lem:LCK}, \ref{ind:lem:A}},{$\neq0$: \ref{ind:cor:Ncases}\,(c)},\ref{ind:thm:NR},{const.: \ref{ind:cor:Cbottom},\\ \S\ref{ind:sec:example}},{$\neq0$: \ref{ind:cor:Cbottom}}}
\caserow{6}{$F_v=\RR$, $n\geq1$, condition (e)}{{\ref{ind:lem:LCK}, \ref{ind:lem:A}, (Br)},{$\neq0$: \ref{ind:cor:Ncases}\,(e)},\ref{ind:thm:NR},{const.: \ref{ind:cor:Cbottom}},{$\neq0$: \ref{ind:cor:Cbottom}}}
\caserow{7}{$F_v=\CC$, $\mathrm{dist}=0$}{{(Br), \S\ref{ind:sec:rsfunctional}},{$\neq0$: \ref{ind:cor:Ncases}\,(d)},\ref{ind:thm:NR},{const.: \ref{ind:cor:Cbottom}},{$\neq0$: \ref{ind:cor:Cbottom}}}
\caserow{8}{$\mu=0$}{{\ref{ind:prop:ktypeweight}, \ref{ind:cor:R1R2} $\Rightarrow$ (d), (e)},{$\neq0$: \ref{ind:prop:Nzero}},\ref{ind:prop:Nzero},{const.: \ref{ind:cor:Cbottom}},{$\neq0$: \ref{ind:cor:Cbottom}}}
\caserow{9}{$\mu$ balanced, $F$ totally real or CM}{{(D4), \ref{ind:prop:ktypeweight}, \ref{ind:lem:rsrealinterlacing}\\ $\Rightarrow$ (d), (e)},{$\neq0$: \ref{ind:lem:balancedbranching}},\ref{ind:cor:paper2N},{const.:\\ \ref{ind:cor:paper2conj}\,(ii)},{$\neq0$: \ref{ind:cor:paper2conj}\,(i)}}
\draw (0,9.55) -- (14.9,9.55);
\caserow{10.25}{$F_v=\RR$, (e) violated; $F_v=\CC$, $\mathrm{dist}>0$}{{\ref{ind:lem:A}, (Br)},{$=0$:\\ after \ref{ind:cor:Ncases}},{fails:\\ \ref{ind:thm:NR}},{$\neq0$, zeros in $E$:\\ \ref{ind:cor:bc}\,(ii)},$=0$}
\end{tikzpicture}
\caption{The hypotheses of Theorem \ref{ind:thm:N} and of section~\ref{ind:sec:axiomsII} in the Rankin--Selberg case, and the cases of
the branching condition $\Hom_L(B,\varepsilon)\neq0$ of Theorem N. Each entry is the number of the result by which the hypothesis is
verified, or from which the entry follows; (e) is the condition of Corollary \ref{ind:cor:Ncases}\,(e), $\mathrm{dist}$ the distance of
section~\ref{ind:sec:rsweights}, (D4) the definition of balanced weights of section~\ref{ind:sec:dictionary}, (Br) the branching laws of
section~\ref{ind:sec:rsweights}. The last two columns assume (T) of section~\ref{ind:sec:rslevi}. In the last row $\Lambda_s|_B=0$ as $\Hom_L(B,\varepsilon)=0$. In the cases (a) and (d) of Corollary
\ref{ind:cor:Ncases}, and for $n=2$ at a real place, Corollary \ref{ind:cor:Cbottom} also follows from \cite[Theorems~\xnum{mult:thm:rsreal}{8.12}
and~\xnum{mult:thm:rscomplex}{8.19}\,(a), Propositions~\xnum{mult:prop:rsrealtwo}{8.15} and~\xnum{mult:prop:rscomplexlocal}{8.27}]{multone}.}
\label{ind:fig:hypotheses}
\end{figure}

\begin{table}[p]
\centering
\scriptsize
\begin{tabular}{@{}>{\raggedright\arraybackslash}p{2.2cm}>{\raggedright\arraybackslash}p{6.35cm}>{\raggedright\arraybackslash}p{6.1cm}@{}}
\hline
condition & holds & fails, open, replaced by\\
\hline
(Coh1)--(Coh4), (Coh6) & for the Rankin--Selberg pair at every archimedean place and for finitely many places, for every
non-zero seed (proof of Theorem \ref{ind:thm:NR}: Lemmas \ref{ind:lem:rsfairrange}, \ref{ind:lem:cl}
and \eqref{ind:eq:transversalityborel}) & ---\\[3pt]
(Coh5) & for the Rankin--Selberg pair (Lemma \ref{ind:lem:LCK}); trivially if $C$ meets every component of $K$, where Theorem
\ref{ind:thm:nonvanishing} applies directly & for $L\cdot CK^0\neq K$, or $Y$ of dimension greater than one, neither a proof
nor a counterexample (Remark \ref{ind:rmk:nonvanishinggap})\\[3pt]
family $\psi_s$ (split centre) & for the Rankin--Selberg pair, $\nu=\det$, resp.\ $\det_1\det_2$, $c=-1$ (section~\ref{ind:sec:RSverification}) & no
family for the orthogonal and unitary Gan--Gross--Prasad pairs (section~\ref{ind:sec:axiomsII}, Remark \ref{ind:rmk:scopeII});
replaced there by the method of \cite{multone}\\[3pt]
(Orb), (Tr$_\nu$) & for the Rankin--Selberg pair at every place and for finitely many places, with trivial stabilizer of the open
orbit and $m_y=1$ (Lemma \ref{ind:lem:mirabolic} and the paragraph following it) & (Tr$_\nu$) fails for the linear period
$\GL_2\times\GL_2\subset\GL_4$ (Remark \ref{ind:rmk:scopeII}); it is sufficient only, and fails at orbits with unipotent
stabilizer (section~\ref{ind:sec:axiomsII})\\[3pt]
(Op) & for the Rankin--Selberg pair (Lemma \ref{ind:lem:op}) & for finite non-trivial stabilizers the analogue of Lemma
\ref{ind:lem:openorbitmodule} is not proved (the paragraph following it); not needed for the Rankin--Selberg pairs, not proved here\\[3pt]
(Re) & for the Rankin--Selberg pair, under (T), by Corollary \ref{ind:cor:R1R2} and Theorem \ref{ind:thm:realization}\,(i)
(section~\ref{ind:sec:RSverification}) & ---\\[3pt]
(An$''$), polynomiality & (An$''$) for the Rankin--Selberg pair, under (T), by Lemma \ref{ind:lem:rsfunctional} and (D)
(section~\ref{ind:sec:RSverification}), a strengthening of (An$'$) of \cite[section~\xnum{mult:sec:hypothesesA}{5.6}]{multone};
$s\mapsto\eta_s(v)$ polynomial (Lemma \ref{ind:lem:etapolynomial}) & ---\\[3pt]
$\Hom_L(B,\varepsilon)\neq0$ & does not depend on $\chi$; in the cases of Corollary \ref{ind:cor:Ncases}, for $\mu=0$ (Proposition
\ref{ind:prop:Nzero}), for balanced $\mu$ (Lemma \ref{ind:lem:balancedbranching}); equivalent to (N) (Theorem \ref{ind:thm:NR}) &
fails at a real place where the condition of Corollary \ref{ind:cor:Ncases}\,(e) is violated, and at a complex place where
$\mathrm{dist}>0$ (the paragraph following Corollary \ref{ind:cor:Ncases}); then $\eta_s|_B=0$ for every $s$, and $a\neq0$ is
obtained from the comparison with the open orbit (Corollary \ref{ind:cor:bc}\,(ii))\\[3pt]
identification of $B$ for $n=2$ & --- & assumed in Corollary \ref{ind:cor:Ncases}\,(b), not proved here (the paragraph following Proposition
\ref{ind:prop:kastenschmidt}); not needed for (N), for which Corollary \ref{ind:cor:Ncases}\,(e) applies with
$n=2$\\[3pt]
(Il) & for balanced weights (Lemma \ref{ind:lem:rsrealinterlacing}); implies the condition of Corollary \ref{ind:cor:Ncases}\,(e)
(proof of (a) there) & not necessary: the condition of Corollary \ref{ind:cor:Ncases}\,(e) suffices\\[3pt]
(BC$_{\rm mod}$), (BC$_{\rm fun}$) & (BC$_{\rm mod}$) for the Rankin--Selberg pair, under (T) (Theorem \ref{ind:thm:bc}, Corollary
\ref{ind:cor:bc}\,(i)); (BC$_{\rm fun}$) also, where $\Hom_L(B,\varepsilon)\neq0$, from the geometric side (Corollary
\ref{ind:cor:geometricimage}\,(iii)) & ---\\[3pt]
(O1)--(O4) & --- & hypotheses of Theorem \ref{ind:thm:simplezero} and Corollary \ref{ind:cor:degree}, not verified here; open\\[3pt]
(C) & for every $n$ and $\chi$ and every $\mu$ satisfying (T) (Corollaries \ref{ind:cor:C}, \ref{ind:cor:paper2C}), with $a\neq0$ (Corollary
\ref{ind:cor:bc}\,(ii)) & where $a(0)=0$, (C) is the statement $\eta_{\lieh,0}=0$; this happens only if
$\Hom_L(B,\varepsilon)=0$ (Corollary \ref{ind:cor:Cbottom})\\[3pt]
(N) & if and only if $\Hom_L(B,\varepsilon)\neq0$ (Theorem \ref{ind:thm:NR}); for one quasi-character if and only if for all
(Corollary \ref{ind:cor:paper2N}) & fails for every seed and every $s$ where $\Hom_L(B,\varepsilon)=0$ (Theorem
\ref{ind:thm:NR}, Lemma \ref{ind:lem:etapolynomial})\\
\hline
\end{tabular}
\vspace{6pt}
\caption{The hypotheses of Theorem \ref{ind:thm:N} and of section~\ref{ind:sec:axiomsII}, and related conditions: where they hold, and
where they fail, are open, or are replaced; $\mathrm{dist}$ is the distance of section~\ref{ind:sec:rsweights}.}
\label{ind:tab:conditions}
\end{table}

\subsection{Organization of the paper}\label{ind:sec:introorganization}

Section~\ref{ind:sec:data} fixes the datum, recalls the Casselman--Wallach globalization, and constructs the
cohomologically induced functionals $\eta_{\lieh,q}$. It also gives their explicit description, their complex
realization for locally algebraic data, and the non-vanishing criterion (Theorem \ref{ind:thm:nonvanishing}), and ends
with the Rankin--Selberg datum and the archimedean Rankin--Selberg functional. Section~\ref{ind:sec:realization}
establishes the Hodge filtration and the geometric realization of the modules $A_\lieq(\lambda)$, and computes the
weights in the Rankin--Selberg case. Sections \ref{ind:sec:inducedimage}--\ref{ind:sec:genericvanishing} treat the
image of the induction map, the non-vanishing on the bottom layer, and the generic vanishing on the boundary together
with its consequences, including the comparison with the open orbit. Section~\ref{ind:sec:periodrelations} contains the consequences for
\cite{januszewskiperiodrelations}. Sections~\ref{ind:sec:data} and~\ref{ind:sec:realization} are also the
setting of \cite{multone}, which cites them. Figure \ref{ind:fig:map} shows the dependencies.

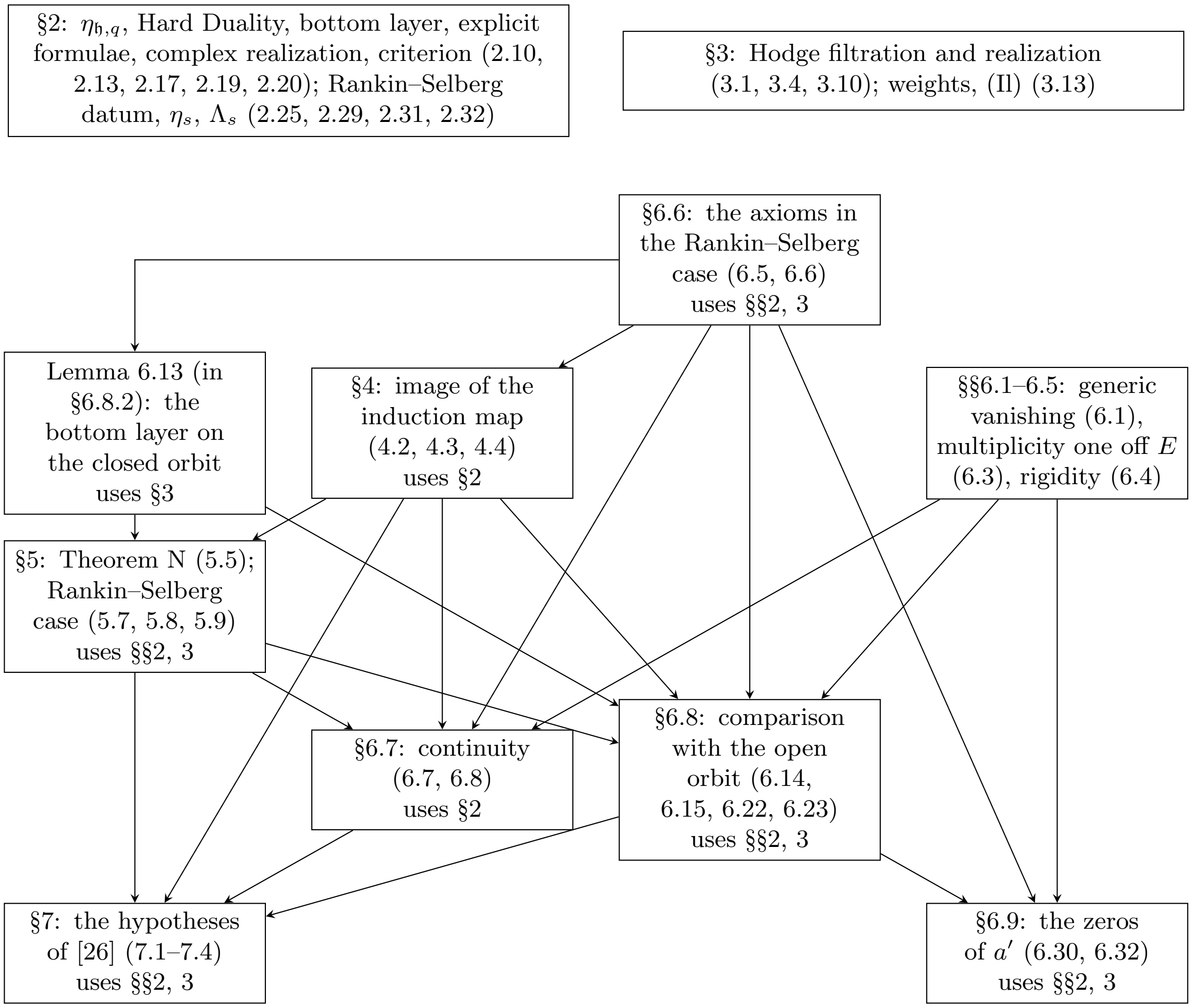
\begin{figure}[!tp]
\centering
\begin{tikzpicture}[x=1cm,y=1cm,
  box/.style={draw,font=\footnotesize,align=center,execute at begin node={\hyphenpenalty=10000 \exhyphenpenalty=10000 },text width=3.1cm,inner sep=3pt,minimum height=1.0cm},
  wbox/.style={draw,font=\footnotesize,align=center,execute at begin node={\hyphenpenalty=10000 \exhyphenpenalty=10000 },text width=6.9cm,inner sep=3pt,minimum height=1.0cm},
  >=stealth]
\node[wbox] (s2) at (3.65,0) {\S\ref{ind:sec:data}: $\eta_{\lieh,q}$, Hard Duality, bottom layer, explicit formulae, complex realization,
criterion (\ref{ind:thm:hardduality}, \ref{ind:prop:bottomlayer}, \ref{ind:cor:expliciteta}, \ref{ind:prop:complexrealization}, \ref{ind:thm:nonvanishing});
Rankin--Selberg datum, $\eta_s$, $\Lambda_s$ (\ref{ind:lem:LCK}, \ref{ind:lem:etapolynomial}, \ref{ind:lem:rsfunctional}, \ref{ind:prop:kastenschmidt})};
\node[wbox] (s3) at (11.45,0) {\S\ref{ind:sec:realization}: Hodge filtration and realization (\ref{ind:thm:hodge}, \ref{ind:thm:realization},
\ref{ind:cor:R1R2}); weights, (Il) (\ref{ind:lem:rsrealinterlacing})};
\node[box] (rsv) at (9.5,-2.4) {\S\ref{ind:sec:RSverification}: the axioms in the Rankin--Selberg case (\ref{ind:lem:mirabolic}, \ref{ind:lem:op})\\ uses \S\S\ref{ind:sec:data}, \ref{ind:sec:realization}};
\node[box] (bg) at (1.7,-4.6) {Lemma \ref{ind:lem:bottomgeo} (in \S\ref{ind:sec:geometricN}): the bottom layer on the closed orbit\\ uses \S\ref{ind:sec:realization}};
\node[box] (im) at (5.6,-4.6) {\S\ref{ind:sec:inducedimage}: image of the induction map (\ref{ind:lem:cl}, \ref{ind:cor:imind}, \ref{ind:prop:imsequence})\\ uses \S\ref{ind:sec:data}};
\node[box] (gv) at (13.4,-4.6) {\S\S\ref{ind:sec:axiomsII}--\ref{ind:sec:rigidity}: generic vanishing (\ref{ind:thm:genericvanishing}), multiplicity one off $E$ (\ref{ind:cor:multoneoffE}), rigidity (\ref{ind:thm:rigidity})};
\node[box] (nv) at (1.7,-6.8) {\S\ref{ind:sec:nonvanishing}: Theorem N (\ref{ind:thm:N}); Rankin--Selberg case (\ref{ind:thm:NR}, \ref{ind:cor:Ncases}, \ref{ind:prop:Nzero})\\ uses \S\S\ref{ind:sec:data}, \ref{ind:sec:realization}};
\node[box] (cont) at (5.6,-9.0) {\S\ref{ind:sec:continuityRS}: continuity (\ref{ind:cor:C}, \ref{ind:cor:Cbottom})\\ uses \S\ref{ind:sec:data}};
\node[box] (comp) at (9.5,-9.0) {\S\ref{ind:sec:geometriccomparison}: comparison with the open orbit (\ref{ind:thm:geometricN}, \ref{ind:cor:geometricimage}, \ref{ind:thm:bc}, \ref{ind:cor:bc})\\ uses \S\S\ref{ind:sec:data}, \ref{ind:sec:realization}};
\node[box] (pr) at (1.7,-11.2) {\S\ref{ind:sec:periodrelations}: the hypotheses of \cite{januszewskiperiodrelations} (\ref{ind:lem:balancedbranching}--\ref{ind:cor:paper2conj})\\ uses \S\S\ref{ind:sec:data}, \ref{ind:sec:realization}};
\node[box] (zeros) at (13.4,-11.2) {\S\ref{ind:sec:zeros}: the zeros of $a'$ (\ref{ind:thm:simplezero}, \ref{ind:cor:degree})\\ uses \S\S\ref{ind:sec:data}, \ref{ind:sec:realization}};
\draw[->] (rsv) -- (im);
\draw[->] (rsv.west) -| (bg.north);
\draw[->] (rsv) -- (cont);
\draw[->] (rsv) -- (comp);
\draw[->] (rsv) -- (zeros);
\draw[->] (gv) -- (cont);
\draw[->] (gv) -- (comp);
\draw[->] (gv) -- (zeros);
\draw[->] (bg) -- (nv);
\draw[->] (bg) -- (comp);
\draw[->] (im) -- (nv);
\draw[->] (im) -- (cont);
\draw[->] (im) -- (comp);
\draw[->] (im) -- (pr);
\draw[->] (nv) -- (cont);
\draw[->] (nv) -- (comp);
\draw[->] (nv) -- (pr);
\draw[->] (cont) -- (pr);
\draw[->] (comp) -- (zeros);
\draw[->] (comp) -- (pr);
\end{tikzpicture}
\caption{The logical structure of the paper. Numbers are those of the results; an arrow means that the target uses the
source. Sections~\ref{ind:sec:data} and~\ref{ind:sec:realization} use no other section; the last line of a box
names those of them which it uses. Lemma \ref{ind:lem:mirabolic} is elementary and is used in Lemma \ref{ind:lem:cl}, hence in Theorem \ref{ind:thm:NR};
Lemma \ref{ind:lem:bottomgeo} uses only section~\ref{ind:sec:realization} and (Re), and is used in Corollary \ref{ind:cor:Ncases}.
Otherwise the proofs of section~\ref{ind:sec:nonvanishing} use no result of section~\ref{ind:sec:genericvanishing}. Section~\ref{ind:sec:zeros} is used nowhere else, and
section~\ref{ind:sec:periodrelations} nowhere.}
\label{ind:fig:map}
\end{figure}

{\em Conventions.} Lie algebras of real groups are denoted by Gothic letters and are complexified unless
the contrary is stated; $(\lieg,K)$ and $(\lieh,L)$ are the associated pairs. A linear form on a
Harish-Chandra module is continuous if it is continuous for the topology induced from the Casselman--Wallach
globalization (Definition \ref{ind:def:continuous}).

\subsection{Concurrent work}\label{ind:sec:xue}
After the main results of this paper were obtained, Hang~Xue sent the author two preliminary manuscripts (personal
communication, 2026). The first concerns archimedean local integrals of Ichino--Ikeda type for discrete series
representations of unitary groups, the second the theta correspondence for real unitary groups. For the discrete series
representations considered by Grobner, Harris and Lin, the author has computed such integrals in \cite{januszewskighl}.
For the pairs $\U(p+1,q)\times\U(p,q)$ with $q\geq1$, the cohomologically induced
functional is not defined for compact-Levi $\theta$-stable parabolic subalgebras
\cite[Remark~\xnum{mult:rmk:ggpbeyond}{8.43}\,(b)]{multone}, and the manuscripts do not bear on the results of this
paper. Their relation to \cite{multone} is described in section~\xnum{mult:sec:xue}{1.6} there.
\clearpage
\endgroup

\section{Data, globalizations and the functionals}\label{ind:sec:data}

In this section we fix the local datum to which the results of this paper apply, recall the Casselman--Wallach
globalization, and construct the cohomologically induced functionals $\eta_{\lieh,q}$. We also establish the
properties used below: their restriction to the bottom layer, their explicit description on the level of complexes,
their behaviour under complex realization of locally algebraic data, and a criterion for their non-vanishing on the
bottom layer. The construction is Sun's \cite{sun2019}, in the
functorial form of \cite{januszewskiperiodrelations}; sections
\ref{ind:sec:locallyalgebraic}--\ref{ind:sec:nonvanishingcriterion} give it over $\CC$, which is
all we need. Section~\ref{ind:sec:rsdatum} records the
Rankin--Selberg datum.

\subsection{The datum}\label{ind:sec:datum}

Let $G$ be a real reductive group of Harish-Chandra class with Cartan involution $\theta$
and maximal compact subgroup $K=G^\theta$, which need not be connected. Let $H\subseteq G$
be a closed $\theta$-stable reductive subgroup, $L=H\cap K$, $\psi:H\to\CC^\times$ a
continuous character and $\varepsilon:=\psi|_L$. We write $\lieg$, $\liek$, $\lieh$,
$\liel$ for the complexified Lie algebras, $\lieg_\RR$, $\lieh_\RR$ for the real Lie
algebras of $G$ and $H$, $\lieg=\liek\oplus\lies$ for the Cartan decomposition, and
$(\lieg,K)$, $(\lieh,L)$ for the associated pairs. (The letter $\liep$ is reserved for
parabolic subalgebras of $\lieh$, as in section~\ref{ind:sec:inducedfunctionals}.) Two shapes
of $H$ occur:
\begin{itemize}
\item[(a)] the {\em symmetric shape}: $H$ is an open subgroup of the fixed points $G^\sigma$
of an involution $\sigma$ of $G$ commuting with $\theta$;
\item[(b)] the {\em Gan--Gross--Prasad shape}: $G=G'\times H'$ with $H'\subseteq G'$ a
closed $\theta$-stable reductive subgroup, and $H=\Delta H'$ embedded diagonally.
\end{itemize}

Let $V$ be a Harish-Chandra module of finite length for $(\lieg,K)$, in the shape (b) of
the form $V=\pi\otimes\sigma$ with Harish-Chandra modules $\pi$ for $G'$ and $\sigma$ for
$H'$, and let $B\subseteq V$ be a finite-dimensional $K$-stable subspace, the {\em bottom
layer} (in the shape (b) the tensor product of the bottom layers of $\pi$ and $\sigma$).
In \cite{multone} these data are completed by a realization variety, on which the
geometric hypotheses of the localization along orbits are formulated; it plays no role
here.

For a $(\lieh,L)$-module $V$ put
$$
W_\psi(V)\;:=\;{\rm span}\{Xv-d\psi(X)v,\;lv-\psi(l)v\mid X\in\lieh,\;l\in L,\;v\in V\},
$$
so that $\Hom_{\lieh,L}(V,\psi)$ is the dual of $V/W_\psi(V)$. We say that $V$ is {\em
generated by $B$ modulo $\psi$} if
\begin{equation}
V\;=\;B+W_\psi(V),
\label{ind:eq:bottomlayergeneration}
\end{equation}
equivalently, if restriction $\Hom_{\lieh,L}(V,\psi)\to\Hom_L(B,\varepsilon)$ is injective.

\begin{lemma}\label{ind:lem:localglobal}
Let $V=\bigotimes_vV_v$, $B=\bigotimes_vB_v$, $L=\prod_vL_v$, $\lieh=\bigoplus_v\lieh_v$ and
$\psi=\bigotimes_v\psi_v$ be finite products of data as above. Then
$$
V/W_\psi(V)\;=\;\bigotimes_vV_v/W_{\psi_v}(V_v).
$$
In particular, if $V_v=B_v+W_{\psi_v}(V_v)$ for every $v$, then $V=B+W_\psi(V)$.
\end{lemma}

\begin{proof}
As $\lieh$ and $L$ act factorwise, and
$l_1l_2v-\psi(l_1l_2)v=l_1(l_2v-\psi(l_2)v)+\psi(l_2)(l_1v-\psi(l_1)v)$, we have
$W_\psi(V)=\sum_vW_{\psi_v}(V_v)\otimes\bigotimes_{w\neq v}V_w$, whence the first
assertion. The map from $B=\bigotimes_vB_v$ to $V/W_\psi(V)$ is the tensor product of the
local maps, which are surjective by hypothesis.
\end{proof}

When we say that a statement holds at every archimedean place and for finitely many archimedean places, we mean
that it holds for the datum at one archimedean place of a number field, and for the finite products of such data
as in Lemma \ref{ind:lem:localglobal}.

\subsection{Globalizations}\label{ind:sec:globalizations}

By the theorem of Casselman and Wallach \cite{casselman1989}, \cite[Chapter 11]{wallach1992},
\cite[Theorem 1.1]{bernsteinkrotz2014}, a Harish-Chandra module $V$ admits a unique smooth
Fr\'echet globalization of moderate growth $V^\infty$, the {\em Casselman--Wallach
globalization}, and $V$ is dense in $V^\infty$ \cite[11.5.6, Theorem 11.6.7\,(1)]{wallach1992}. If $V$ is the space of $K$-finite vectors of
a unitary representation on a Hilbert space $\Hh$, then $V^\infty=\Hh^\infty$ is the space of
smooth vectors of $\Hh$, with the topology defined by the seminorms $v\mapsto\|d\pi(u)v\|$,
$u\in U(\lieg)$ \cite[Chapter 11]{wallach1992}. The same holds after a twist by a continuous
character $\nu$ of $G$: the globalization of $V\otimes\nu$ is $V^\infty\otimes\nu$ as a
topological vector space.

In the shape (b) we take as part of the datum that
\begin{equation}
V^\infty\;=\;\pi^\infty\,\hat\otimes\,\sigma^\infty,
\label{ind:eq:tensorglobalization}
\end{equation}
the completed projective tensor product, and likewise
$V^\infty=\hat\bigotimes_vV_v^\infty$ for finite products over places.

\begin{definition}\label{ind:def:continuous}
A linear functional $\eta:V\to\CC$ is {\em continuous} if it is continuous for the
topology induced from $V^\infty$, i.\,e.\ if it extends, necessarily uniquely, to a
continuous linear functional on $V^\infty$.
\end{definition}

Restriction to $V$ defines a map
\begin{equation}
\Hom_H(V^\infty,\psi)\;\to\;\Hom_{\lieh,L}(V,\psi),
\label{ind:eq:restrictiontoV}
\end{equation}
where the left hand side denotes the continuous $H$-equivariant functionals. It is well defined: for such a functional $\tilde\eta$, $w\in V$ and $X\in\lieh_\RR$, the map $t\mapsto\exp(tX)w$ is
differentiable in $V^\infty$ with derivative $Xw$ at $t=0$. Differentiating
$\tilde\eta(\exp(tX)w)=\psi(\exp(tX))\tilde\eta(w)$ at $t=0$ gives $\tilde\eta(Xw)=d\psi(X)\tilde\eta(w)$, which
extends by linearity to all $X\in\lieh$, while $L$-equivariance follows from $L\subseteq H$. The map is injective
because $V$ is dense in $V^\infty$. Its image consists of continuous functionals, and
conversely we have the following lemma, which transports $(\lieh,L)$-equivariance to the
globalization.

\begin{lemma}\label{ind:lem:equivariantextension}
Let $H\subseteq G$ be a closed subgroup with Lie algebra $\lieh_\RR$ and $L\subseteq H\cap K$
a subgroup with $H=L\cdot H^0$, and let $\psi:H\to\CC^\times$ be a continuous character. Let
$\eta:V\to\CC$ be $(\lieh,L)$-equivariant for $\psi$. If $\eta$ is continuous, its extension
$\tilde\eta$ to $V^\infty$ satisfies $\tilde\eta(hw)=\psi(h)\tilde\eta(w)$ for all $h\in H$
and $w\in V^\infty$.
\end{lemma}

\begin{proof}
Since $V$ is dense in $V^\infty$ and $\lieg$ and $K$ act continuously on $V^\infty$, the
identities $\tilde\eta(Xw)=d\psi(X)\tilde\eta(w)$ and $\tilde\eta(lw)=\psi(l)\tilde\eta(w)$
hold for $w\in V^\infty$, $X\in\lieh$, $l\in L$. Fix $X\in\lieh_\RR$ and $w\in V^\infty$, and
put $f(t)=\tilde\eta(\exp(tX)w)$. As $V^\infty$ is a smooth representation,
$t\mapsto\exp(tX)w$ is differentiable in $V^\infty$ with derivative $\exp(tX)Xw=X\exp(tX)w$,
whence $f'(t)=d\psi(X)f(t)$ and $f(t)=\psi(\exp tX)f(0)$. Since $H^0$ is generated by
$\exp(\lieh_\RR)$ and $H=L\cdot H^0$, the claim follows.
\end{proof}

The hypothesis $H=L\cdot H^0$ holds for every reductive $H$ with maximal compact subgroup
$L$, by the Cartan decomposition. Hence \eqref{ind:eq:restrictiontoV} is a bijection onto
the continuous elements of $\Hom_{\lieh,L}(V,\psi)$. The question this paper addresses is
whether every element of $\Hom_{\lieh,L}(V,\psi)$ is continuous, and in particular whether
the cohomologically induced functional $\eta_{\lieh,0}$ of section
\ref{ind:sec:etaconstruction} is.

\begin{remark}\label{ind:rmk:notused}
We do not consider two stronger properties of a functional on a unitarizable $V$:
boundedness for the norm of the unitary completion, and polynomial bounds for its norms on
the $K$-isotypic components. Neither is used in this paper.
\end{remark}

\subsection{Locally algebraic modules and complex realization}\label{ind:sec:locallyalgebraic}

The rationality theory of \PaperOne{} is formulated for locally algebraic modules, i.\,e.\ for modules over a pair augmented by a
commuting action of the group of connected components of $K$. Continuity is a statement
about the complex realization alone. We record the formalism over $\CC$, and why it does
not interfere with the questions of this paper.

We say that a pair $(\liea,B)$ is a {\em pair} in the sense of
\cite[Chapter I, (1.64)]{book_knappvogan1995}: $\liea$ is a finite-dimensional complex Lie algebra,
$B$ a compact Lie group, with an action of $B$ on $\liea$ by automorphisms and a
$B$-equivariant injection of the complexified Lie algebra of $B$ into $\liea$, such that the
action of $B$ extends the adjoint action and its differential is the adjoint action of the
image. We write $\mathcal C(\liea,B)$ for the category of $(\liea,B)$-modules, i.\,e.\ of
approximately unital modules over the Hecke algebra $R(\liea,B)$ of loc.\ cit.

In this subsection $G=\mathbf G(\RR)$ for a connected reductive linear algebraic group
$\mathbf G$ over $\RR$, and $K\subseteq G$ is a maximal compact subgroup. In the
applications $\mathbf G$ is the restriction of scalars to $\RR$ of a connected reductive
group over a number field, and $G$ is the product of its archimedean components. By a
theorem of Matsumoto \cite{matsumoto}, the finite group
$$
\Pi\;:=\;\pi_0(K)\;=\;\pi_0(G)
$$
is an elementary abelian $2$-group. In particular every character of $\Pi$ takes values in
$\{\pm1\}$. We write $\Pi^\vee$ for the character group.

\begin{definition}[Locally algebraic modules over pairs]\label{ind:def:locallyalgebraicpairmodule}
Let $(\liea,B)$ be a pair. A {\em locally algebraic $(\liea,B)$-module} is a pair
$X=(X_0,\rho_\Pi)$ consisting of an $(\liea,B)$-module $X_0$ and a $\CC$-linear action
$\rho_\Pi$ of $\Pi$ on $X_0$ which commutes with the actions of $\liea$ and $B$ on $X_0$.
Morphisms of locally algebraic $(\liea,B)$-modules are morphisms of $(\liea,B)$-modules
commuting with the given actions of $\Pi$.
\end{definition}

For $(\liea,B)=(\lieg,K)$ this is the complex form of the notion of a locally algebraic
$(\lieg,K)$-module of \PaperOneLocAlgGK, where $\Pi$ is carried as the constant group scheme
attached to $\pi_0(K)$. We denote the category of locally algebraic $(\liea,B)$-modules
by $\mathcal C(\liea,B\times\Pi)$; the notation is justified by the following lemma.

\begin{lemma}[The augmented pair]\label{ind:lem:augmentedpair}
Let $(\liea,B)$ be a pair and let $\Pi$ act trivially on $\liea$. Then $(\liea,B\times\Pi)$
is again a pair, and the category of locally algebraic $(\liea,B)$-modules is canonically
isomorphic to the category of $(\liea,B\times\Pi)$-modules. Under this identification, every
map $\iota:(\liea,B)\to(\liec,H)$ of pairs induces a map
$$
\iota\times1\colon\quad(\liea,B\times\Pi)\;\to\;(\liec,H\times\Pi)
$$
of the augmented pairs.
\end{lemma}

\begin{proof}
The product $B\times\Pi$ is a compact Lie group with identity component $B^0$. Since $\Pi$
is finite, $\Lie(B\times\Pi)=\Lie(B)$, and the action of $B\times\Pi$ on $\liea$ through
the projection onto $B$ satisfies the axioms of a pair. A vector space with commuting
locally finite actions of $B$ and $\Pi$ is a locally finite $B\times\Pi$-module: every
finite-dimensional $B$-stable subspace $W$ is contained in the finite-dimensional
$B\times\Pi$-stable subspace $\sum_{\delta\in\Pi}\rho_\Pi(\delta)W$. The compatibility
conditions in the definition of an $(\liea,B\times\Pi)$-module reduce to those of an
$(\liea,B)$-module together with the commutation of $\rho_\Pi$ with the actions of $\liea$
and $B$, since $\Pi$ acts trivially on $\liea$. The remaining statements are clear.
\end{proof}

\begin{lemma}[Eigenspace decomposition]\label{ind:lem:eigenspacedecomposition}
The group algebra of $\Pi$ decomposes as
$$
\CC[\Pi]\;=\;\bigoplus_{\chi\in\Pi^\vee}\CC\cdot e_\chi,\quad
e_\chi\;:=\;\frac{1}{\#\Pi}\sum_{\delta\in\Pi}\chi(\delta)\,\delta,
$$
the primitive idempotents $e_\chi$ having rational coefficients. Consequently every locally
algebraic $(\liea,B)$-module $X$ decomposes canonically as
$$
X\;=\;\bigoplus_{\chi\in\Pi^\vee}X_\chi,\quad
X_\chi\;:=\;e_\chi X\;=\;\{x\in X\mid\forall\delta\in\Pi\colon\rho_\Pi(\delta)x=\chi(\delta)x\},
$$
into $(\liea,B)$-submodules, and every morphism of locally algebraic $(\liea,B)$-modules
preserves this decomposition.
\end{lemma}

\begin{proof}
Since $\Pi$ is an elementary abelian $2$-group, its irreducible representations are its
characters, with values in $\{\pm1\}$, and the group algebra is split semisimple with the
$e_\chi$ as its primitive idempotents. The actions of $\liea$ and $B$ on $X$ commute with the
$e_\chi$, whence the $X_\chi$ are $(\liea,B)$-submodules, and morphisms of locally algebraic
modules commute with the $e_\chi$ as well.
\end{proof}

\begin{proposition}[Irreducible locally algebraic modules]\label{ind:prop:locallyalgebraicirreducibles}
Let $X$ be an irreducible locally algebraic $(\liea,B)$-module. Then $\Pi$ acts on $X$ by a
character $\chi_X\in\Pi^\vee$, the underlying $(\liea,B)$-module $X_0$ is irreducible, and
$X\mapsto(X_0,\chi_X)$ defines a bijection between the isomorphism classes of irreducible
locally algebraic $(\liea,B)$-modules and the pairs consisting of an isomorphism class of
irreducible $(\liea,B)$-modules and a character of $\Pi$.
\end{proposition}

\begin{proof}
By Lemma \ref{ind:lem:eigenspacedecomposition}, $X=\bigoplus_\chi X_\chi$ with
$(\liea,B\times\Pi)$-submodules $X_\chi$, so that $X=X_{\chi_X}$ for a single character
$\chi_X$. Every $(\liea,B)$-submodule of $X_0$ is then stable under $\rho_\Pi$, whence $X_0$ is
irreducible. The inverse of the asserted bijection sends $(X_0,\chi)$ to $X_0$ with $\Pi$
acting by the scalars $\chi(\delta)$.
\end{proof}

Let now $(\liea,B)$ be a subpair of $(\lieg,K)$, i.\,e.\ $\liea\subseteq\lieg$ and
$B\subseteq K$ closed, and write $\pi_0:K\to\Pi$ for the projection. The {\em complex
realization} $X_\CC$ of a locally algebraic $(\liea,B)$-module $X$ is the $(\liea,B)$-module
with underlying space $X_0$ on which $\liea$ acts as on $X_0$ and $B$ acts by
$$
b\ast x\;=\;\rho_\Pi(\pi_0(b))\left(b\cdot x\right),
$$
i.\,e.\ the module obtained by restriction along the \lq{}diagonal\rq{} map of pairs
$$
(\liea,B)\;\to\;(\liea,B\times\Pi),\quad b\;\mapsto\;(b,\pi_0(b)),
$$
cf.\ \PaperOneComplexModule. For $\chi\in\Pi^\vee$ write $\widetilde\chi:=\chi\circ\pi_0$ for the
corresponding character of $K$, trivial on $K^0$, and also for its restriction to $B$.
On the $\chi$-eigenspace the realization is the twist by $\widetilde\chi$, so that
\begin{equation}
X_\CC\;=\;\bigoplus_{\chi\in\Pi^\vee}X_\chi\otimes\widetilde\chi
\label{ind:eq:complexrealization}
\end{equation}
as $(\liea,B)$-modules. The functor $X\mapsto X_\CC$ is exact and faithful, but not full: non-isomorphic locally algebraic modules may have
isomorphic complex realizations, because the eigenspace decomposition is forgotten.

\begin{remark}\label{ind:rmk:realizationcontinuity}
We record why the additional structure does not interfere with the questions of this
paper. The Casselman--Wallach globalization of a Harish-Chandra module, and hence the
notion of continuity of Definition \ref{ind:def:continuous}, depends only on the underlying
$(\lieg,K)$-module, i.\,e.\ on the complex realization. Restriction along
$(\lieg,K^0)\to(\lieg,K)$ does not change the underlying vector space, and a functional is
$(\lieh,L)$-equivariant for $\psi$ if and only if it is $(\lieh,L^0)$-equivariant and
satisfies $\eta(lv)=\psi(l)\eta(v)$ for a set of representatives $l$ of $L/L^0$. In section
\ref{ind:sec:complexrealizationeta} we show that the cohomologically induced functional of
locally algebraic data realizes to the functional of the realized data
(Proposition \ref{ind:prop:complexrealization}). From now on all modules are
$(\liea,B)$-modules in the classical sense unless locally algebraic data are explicitly
referred to.
\end{remark}

\subsection{Bernstein and Zuckerman functors, Hard Duality}\label{ind:sec:functors}

We use the Hecke algebras $R(B)$ and $R(\liea,B)$ of a compact Lie group $B$ and of a pair
$(\liea,B)$ \cite[Chapter I]{book_knappvogan1995}. Fixing a Haar measure $db$ on $B$
identifies $R(B)$ with $\OO(B)\,db$, $\OO(B)$ denoting the algebra of $B$-finite continuous
functions on $B$. For an irreducible representation $Z$ of $B$ we write $1_Z\in R(B)$ for the
element which acts as the identity on every $Z$-isotypic component and as zero on every
other isotypic component of a $B$-module; their finite sums form an approximate identity of
$R(B)$, and of $R(\liea,B)$.

Let $\iota:(\liea,B)\to(\liec,H)$ be a map of pairs. Following \cite[Chapter
II]{book_knappvogan1995} we put
$$
P_\iota\;:=\;R(\liec,H)\otimes_{R(\liea,B)}(-),\qquad
I_\iota\;:=\;\Hom_{R(\liea,B)}(R(\liec,H),-)_H,
$$
the {\em Bernstein} and the {\em Zuckerman functor}, where $(-)_H$ denotes the
$H$-finite vectors, and
$$
\mathcal F^\vee_\iota(-)\;:=\;\Hom_{R(\liec,H)}(R(\liec,H),-)_B.
$$
The functor $P_\iota$ is right exact \cite[Proposition 2.9]{book_knappvogan1995} and left adjoint to $\mathcal F^\vee_\iota$
\cite[Proposition 2.34]{book_knappvogan1995}, and $I_\iota$ is left exact \cite[Proposition 2.11]{book_knappvogan1995} and right adjoint
to the forgetful functor $\mathcal F_\iota$ along $\iota$ \cite[Proposition
2.21]{book_knappvogan1995}; there is a canonical monomorphism $\mathcal
F_\iota\to\mathcal F^\vee_\iota$ \cite[Proposition 2.33]{book_knappvogan1995}. As $\mathcal
F_\iota$ and $\mathcal F^\vee_\iota$ are exact \cite[(2.20a), Proposition 2.33]{book_knappvogan1995}, $P_\iota$ preserves projectives and
$I_\iota$ preserves injectives \cite[Corollaries 2.35, 2.23]{book_knappvogan1995}. The derived functors $L_qP_\iota$ and $R^qI_\iota$ are
computed by the standard complexes of \cite[Chapter II, \S7]{book_knappvogan1995}. For a
$(\liea,B)$-module $V$ we write $V^\vee=\Hom_\CC(V,\CC)_B$ for its contragredient.

\begin{theorem}[Hard Duality]\label{ind:thm:hardduality}
Let $L\subseteq K$ be a closed subgroup, $\iota:(\lieg,L)\to(\lieg,K)$ the map of pairs given by
the identity of $\lieg$ and the inclusion of $L$, $\lier$ an $L$-invariant complement of
$\Lie(L)_\CC$ in $\liek$, $m=\dim\lier$, and let $\bigwedge^m\lier$ carry the action of $(\lieg,L)$ of
\cite[p.~183]{book_knappvogan1995}. For every choice of a Haar measure $dk$ on $K$ there are
isomorphisms
\begin{eqnarray*}
\mathcal D_\iota^{dk}:\quad L_jP_\iota\big(V\otimes(\textstyle\bigwedge^m\lier)^*\big) &\cong& R^{m-j}I_\iota(V),\\
L_jP_\iota\big(V\otimes\textstyle\bigwedge^m\lier\big)^\vee &\cong& L_{m-j}P_\iota(V^\vee),\\
R^jI_\iota\big(V\otimes\textstyle\bigwedge^m\lier\big)^\vee &\cong& R^{m-j}I_\iota(V^\vee),
\end{eqnarray*}
$0\leq j\leq m$, natural in the $(\lieg,L)$-module $V$; for $c>0$ we have $\mathcal D_\iota^{c\,dk}=c^{-1}\mathcal D_\iota^{dk}$.
\end{theorem}

\begin{proof}
This is the Hard Duality Theorem \cite[Theorem 3.5\,(b), (c)]{book_knappvogan1995}, applied with $\lieh=\lieg$, so that
$\iota^{-1}(\liek)=\liek$ and $\lier$ is the complement $\liec$ of loc.\ cit.; (c) follows from (b) and Easy Duality
\cite[Theorem 3.1]{book_knappvogan1995}. The functors vanish in degrees $j>m$ \cite[Theorem 3.5\,(a)]{book_knappvogan1995}; for
the dependence on $dk$ see (3.31) of loc.\ cit.
\end{proof}

For the theorem of Borel, Weil and Bott let $K$ be a compact Lie group, not necessarily
connected, $\lieq_K=\liec_K\oplus\lieu_K\subseteq\liek$ a parabolic subalgebra, and
$C\subseteq K$ a closed subgroup normalizing $\lieq_K$ with $\Lie(C)_\CC=\liec_K$. Fix a Borel
subalgebra $\lieb\subseteq\lieq_K$ with $\lieb=(\lieb\cap\liec_K)+\lieu_K$ and a Cartan
subalgebra $\liet\subseteq\lieb\cap\liec_K$. Put $S:=\dim\lieu_K$ and let
$i:(\lieq_K,C)\to(\liek,K)$ be the inclusion and $p:(\lieq_K,C)\to(\liec_K,C)$ the
projection.

\begin{theorem}[Borel--Bott--Weil]\label{ind:thm:borelbottweil}
Assume that $C$ meets every connected component of $K$. Let $Z$ be an irreducible
$(\liec_K,C)$-module whose $\lieb\cap\liec_K$-highest weights are $\lieb$-dominant. Then the
$(\liek,K)$-modules
$$
L_qP_i\big(\mathcal F_p(Z\otimes\textstyle\bigwedge^S\lieu_K)^\vee\big)
\quad\text{and}\quad
R^qI_i\big(\mathcal F_p(Z\otimes\textstyle\bigwedge^S\lieu_K)\big)
$$
are non-zero if and only if $q=S$. In that case they are irreducible and characterized by
$$
H_0\big(\lieu_K;L_SP_i(\mathcal F_p(Z\otimes\textstyle\bigwedge^S\lieu_K)^\vee)\big)\;\cong\;Z^\vee,
\qquad
H^0\big(\lieu_K;R^SI_i(\mathcal F_p(Z\otimes\textstyle\bigwedge^S\lieu_K))\big)\;\cong\;Z,
$$
respectively.
\end{theorem}

\begin{proof}
This is \cite[Proposition 4.173]{book_knappvogan1995}, with $\mathcal L_S$ and $\mathcal R^S$ as in (4.169) of
loc.\ cit., applied for the Bernstein functor to
$Z^\vee$ and the parabolic subalgebra $\overline\lieq_K$, as $(Z\otimes\bigwedge^S\lieu_K)^\vee\cong
Z^\vee\otimes\bigwedge^S\overline\lieu_K$ and $H^0(\overline\lieu_K;W)\cong H_0(\lieu_K;W)$ for a
finite-dimensional irreducible $W$. For the Zuckerman functor the statement is that of loc.\ cit.\ verbatim; it also
follows from that of the Bernstein functor by Theorem \ref{ind:thm:hardduality}.
\end{proof}

The hypothesis that $C$ meets every component of $K$ cannot be omitted: if it fails, the
modules of the theorem are induced from $CK^0$ and may be reducible. This is the point of
section~\ref{ind:sec:nonvanishingcriterion}.

For an irreducible $(\liec_K,C)$-module $Z$ whose highest weights are not
$\lieb$-dominant the modules of the theorem vanish in degree $S$, under the same hypothesis on $C$;
in particular, in degree $S$ they are irreducible or zero for every irreducible $Z$. This follows
from (4.174a), (4.174b), Lemma 4.82 and Theorem 4.83\,(b)--(d) of \cite{book_knappvogan1995}, as in
the proof of Proposition 4.173 there, and is the form used in the proof of Theorem
\ref{ind:thm:nonvanishing}. In the other degrees the theorem of Bott
\cite[Corollary 4.160]{book_knappvogan1995} assumes $K$ connected; for disconnected $K$ the modules
need not be irreducible (the fifth remark following loc.\ cit., p.~321; \cite[pp.~310--311]{book_knappvogan1995}).

\subsection{Cohomologically induced functionals}\label{ind:sec:inducedfunctionals}

We give the functorial description of Sun's cohomologically induced functionals
\cite{sun2019} by base change morphisms and Hard Duality.

\subsubsection{Base change morphisms}\label{ind:sec:basechangemorphisms}

We consider a commutative square of pairs
\begin{equation}
\begin{CD}
(\lieg,K)@<j_K<<(\liel,M)\\
@Ai_{\lieq}AA @Ai_{\liep}AA\\
(\lieq,L)@<j_L<<(\liep,N)\\
\end{CD}
\label{ind:eq:basechangesquare}
\end{equation}
For any $(\lieq,L)$-module $X$, the image of the identity under the map
$$
\Hom_{\liep,N}(\mathcal F_{j_L}(X),\mathcal F_{j_L}(X))\to
\Hom_{\liep,N}(\mathcal F_{j_L}\mathcal F_{i_\lieq}I_{i_\lieq}(X),\mathcal F_{j_L}(X))
$$
induced by the counit $\mathcal F_{i_\lieq}I_{i_\lieq}\to 1$ gives us a natural
$(\liel,M)$-morphism, the {\em base change map}
\begin{equation}
\alpha:\;\;\;\mathcal F_{j_K}I_{i_\lieq}(X)\to I_{i_\liep}\mathcal F_{j_L}(X),
\label{ind:eq:basechangealpha}
\end{equation}
by the commutativity of the above diagram. Dually we obtain a natural {\em base change map}
\begin{equation}
\beta:\;\;\;P_{i_\liep}\mathcal F^\vee_{j_L}(X)\to\mathcal F^\vee_{j_K}P_{i_{\lieq}}(X).
\label{ind:eq:basechangebeta}
\end{equation}
These maps share the naturality of the functors with respect to commutative squares. (In this subsection only, $L$, $M$, $N$ denote arbitrary
compact groups of the pairs in \eqref{ind:eq:basechangesquare}.)

\subsubsection{Cohomologically induced morphisms}\label{ind:sec:etaconstruction}

Consider an inclusion of reductive pairs $i_L:(\lieh,L)\to(\lieg,K)$ attached to real
reductive groups $H\subseteq G$ as in section~\ref{ind:sec:datum}. In particular $\lieh$ is the
complexification of a $\theta$-stable real subalgebra $\lieh_\RR\subseteq\lieg_\RR$. We write $\liel$ and $\liek$ for the complexified Lie algebras of $L$ and $K$ respectively, and by complex
conjugation we mean the conjugation of $\lieg$ with respect to the real form $\lieg_\RR$. Assume further that we are
given $\theta$-stable parabolic subpairs $(\lieq,C)$ of $(\lieg,K)$ and $(\liep,D)$ of $(\lieh,L)$, with associated
Levi pairs $(\liec,C)$ and $(\lied,D)$ and nilpotent radicals $\lieu$ and $\liev$.

We consider the commutative diagram of pairs
\begin{equation}
\begin{CD}
(\lieg,K)@<j_{K}<<(\lieh,L)@>1>>(\lieh,L)\\
@Ai_{\lieg}AA @AAi_{\lieg\cap \liel}A @AAi_{\liel}A\\
(\lieg,C)@<j_{C\cap D}<<(\lieh,C\cap D)@>j_{D}>>(\lieh,D)\\
@Ai_{\lieq}AA @Ai_{\lieq\cap\liep}AA @AAi_{\liep}A\\
(\lieq,C)@<k_{C}<<(\lieq\cap\liep,C\cap D)@>k_{D}>>(\liep,D)\\
\end{CD}
\label{ind:diag:gtol}
\end{equation}
In this diagram all maps are inclusions that we denote as indicated. We number the small
commutative squares from left to right and top to bottom and denote the corresponding base
change maps by $\alpha_1$, $\alpha_2$, etc.

By our assumptions complex conjugation sends $\lieq$ and $\liep$ to their corresponding
opposites, and we denote the resulting inclusions by $i_{\overline{\lieq}}$ and
$i_{\overline{\liep}}$ respectively. Define the degrees
$$
S_\lieq\;:=\;\dim\liek/\liek\cap\lieq,\quad
S_\liep\;:=\;\dim\liel/\liel\cap\liep,\quad
T_{\lieq\cap\liep}\;:=\;\dim\liel/(\liel\cap\liec\cap\lied).
$$
We assume that the three conditions
\begin{eqnarray}
\lieg&=&\lieh+\lieq,
\label{ind:cond:sum}\\
\lieh\cap\lieq&=&\liep\cap\lieq,
\label{ind:cond:int}\\
\dim\,(\liel\cap\lieq\cap\liep)/(\liel\cap\liec\cap\lied)&=&S_\liep,
\label{ind:cond:num}
\end{eqnarray}
are satisfied. Conditions \eqref{ind:cond:sum} and \eqref{ind:cond:int} are essential for the
construction, and under those two conditions, condition \eqref{ind:cond:num} becomes
equivalent to $T_{\lieq\cap\liep}=S_\lieq\;+\;S_\liep,$ which means that the defect in the
degrees in our construction vanishes. This is a condition one may drop but for the
applications we have in mind it is always satisfied. For $\liep=\lieh$, $D=L$, condition
\eqref{ind:cond:num} reads $\liel\cap\lieq=\liel\cap\liec$. In the quotients $\liek/\liec$,
$\liel/\lied$ and $\liel/\liec\cap\lied$ below, $\liec$, $\lied$ and $\liec\cap\lied$ stand for the
Lie algebras of $C$, $D$ and $C\cap D$.

Define the dualizing modules
$$
D_{\liek}\;:=\;
\wedge^{2S_{\lieq}}(\liek/\liec),\quad
D_{\liel}\;:=\;
\wedge^{2S_{\liep}}(\liel/\lied),\quad
D_{\lieq\cap\liep}\;:=\;
\wedge^{T_{\lieq\cap\liep}}(\liel/\liec\cap\lied),
$$
with the respective actions of $(\lieg,C)$, $(\lieh,D)$, and $(\lieh, C\cap D)$ as in
Theorem \ref{ind:thm:hardduality}. We remark that $D_{\liek}$ and $D_{\liel}$ are trivial
modules, and we assume that the same is true for $D_{\lieq\cap\liep}$. Then we may consider all
these dualizing modules as trivial $(\lieg,K)$ and trivial $(\lieh,L)$-modules respectively.
This allows us also to fix an isomorphism
\begin{equation}
\pi^*:\quad D_{\lieq\cap\liep}^*\;\to\;D_{\liel}^*
\label{ind:eq:dualizingiso}
\end{equation}
of $(\lieh,L)$-modules.

Fix a $(\lieq,C)$-module $X$ and a $(\liep,D)$-module $Y$, both with trivial actions of the
nilpotent radicals and admissible for the actions of the Levi factors.

For any $(\lieq\cap\liep,C\cap D)$-equivariant map
$$
\eta_{\lieq\cap \liep}:\;\;\;\mathcal F_{k_{C}}(X)\;\to\;\mathcal F^\vee_{k_{D}}(Y),
$$
we are going to construct for each $q\in\ZZ$ a natural $(\lieh,L)$-equivariant map
$$
\eta_{\lieh,q}:\;
\mathcal F_{j_{K}}L_{S_\lieq+q}P_{i_\lieg\circ i_{\overline{\lieq}}}(X)\otimes D_\liek^*
\;\to\;
L_{S_\liep+q}P_{i_\liel\circ i_{\overline{\liep}}}(Y)\otimes D_{\liel}^*.
$$
Here naturality is understood with respect to $X,Y$, $\eta_{\lieq\cap\liep}$ and $\pi^*$; in particular, the
construction is functorial in the data of diagram \eqref{ind:diag:gtol}. We use this functoriality to study the
effect on the bottom layer, as required for our applications. We assume that $\eta_{\lieq\cap\liep}$ is also
equivariant for $\overline{\lieq\cap\liep}$, where $\overline{\lieu}$ and $\overline{\liev}$ act trivially on $X$
and $Y$; this is automatic if $\lieq\cap\liep=\overline{\lieq\cap\liep}$, as in our applications.

Fix a Haar measure $dk$ on $K$. Then Hard Duality provides us with an isomorphism
$$
\mathcal D_\lieg:=\mathcal D_{i_\lieg}^{dk}:\;\;\;
(L_{S_\lieq+q}P_{i_\lieg})P_{i_{\overline{\lieq}}}(X)\otimes D_{\liek}^*\to
(R^{S_\lieq-q}I_{i_\lieg})P_{i_{\overline{\lieq}}}(X).
$$
We have the natural map
$$
\alpha_1:\;\;\;
\mathcal F_{j_K}(R^{S_\lieq-q}I_{i_\lieg})P_{i_{\overline{\lieq}}}(X)\to
R^{S_\lieq-q}(I_{i_{\lieg\cap\liel}}\mathcal F_{j_{C\cap D}})P_{i_{\overline{\lieq}}}(X),
$$
induced by base change, as $I_{i_\lieg}$ sends injectives to injectives and the functor
$\mathcal F_{j_K}$ is exact. Since right derived functors are universal $\delta$-functors in
the sense of \cite{grothendieck1957}, we get a natural map
\begin{equation}
\delta:\;\;\;
R^{S_\lieq-q}(I_{i_{\lieg\cap\liel}}\mathcal F_{j_{C\cap D}})P_{i_{\overline{\lieq}}}(X)\to
(R^{S_\lieq-q}I_{i_{\lieg\cap\liel}})\mathcal F_{j_{C\cap D}}P_{i_{\overline{\lieq}}}(X).
\label{ind:eq:deltamap}
\end{equation}
We invoke Hard Duality again (fixing a Haar measure $dl$ on $L$) and obtain an isomorphism
$$
\mathcal D_{\lieg\cap\liel}^{-1}:\quad
(R^{S_\lieq-q}I_{i_{\lieg\cap\liel}})\mathcal F_{j_{C\cap D}}P_{i_{\overline{\lieq}}}(X)
\;\to\;
(L_{S_\liep+q}P_{i_{\lieg\cap\liel}})
\mathcal F_{j_{C\cap D}}P_{i_{\overline{\lieq}}}(X)\otimes D_{\lieq\cap\liep}^*
$$
by condition \eqref{ind:cond:num}. By \eqref{ind:cond:sum} and \eqref{ind:cond:int}, the third commutative square yields a base change map
$$
\beta_3^{-1}\otimes 1_{D_{\lieq\cap\liep}^*}:\;\;\;
\mathcal F_{j_{C\cap D}}P_{i_{\overline{\lieq}}}(X)\otimes D_{\lieq\cap\liep}^*\;\to\;
P_{i_{\overline{\lieq\cap\liep}}}\mathcal F_{k_{C}}(X)\otimes D_{\lieq\cap\liep}^*.
$$
Applying $\eta_{\lieq\cap\liep}$ inside the argument and $\pi^*$ on the second outer tensor factor yields
$$
P_{i_{\overline{\lieq\cap\liep}}}\mathcal F_{k_{C}}(\eta_{\lieq\cap\liep})\otimes\pi^*:\quad
P_{i_{\overline{\lieq\cap\liep}}}\mathcal F_{k_{C}}(X)\otimes D_{\lieq\cap\liep}^*\;\to\;
P_{i_{\overline{\lieq\cap\liep}}}\mathcal F_{k_{D}}^\vee(Y)\otimes D_{\liel}^*.
$$
We next apply the base change map
$$
\beta_4\otimes 1_{D_{\liel}^*}:\;\;\;
P_{i_{\overline{\lieq\cap\liep}}}\mathcal F_{k_{D}}^\vee(Y)\otimes D_{\liel}^*\;\to\;
\mathcal F_{j_{D}}^\vee P_{i_{\overline{\liep}}}(Y)\otimes D_{\liel}^*.
$$
Together with the same universal $\delta$-functor argument as above, a further base change gives
$$
\beta_2\otimes 1_{D_{\liel}^*}:\;\;\;
(L_{S_\liep+q}P_{i_{\lieg\cap\liel}})
\mathcal F_{j_{D}}^\vee P_{i_{\overline{\liep}}}(Y)\otimes D_{\liel}^*
\;\;\to\;\;
L_{S_\liep+q}P_{i_{\liel}\circ i_{\overline{\liep}}}(Y)\otimes D_{\liel}^*.
$$
Finally we define $\eta_{\lieh,q}$ as the composition of these maps:
\begin{equation}
\eta_{\lieh,q}\;:=\;
\left((\beta_2\circ\beta_4\circ P_{i_{\overline{\lieq\cap\liep}}}\mathcal F_{k_{C}}(\eta_{\lieq\cap\liep})\circ\beta_3^{-1})\otimes\pi^*\right)\circ
\mathcal D_{\lieg\cap\liel}^{-1}\circ\delta\circ\alpha_1\circ\mathcal D_{\lieg}.
\label{ind:eq:etadefinition}
\end{equation}
Then $\eta_{\lieh,q}$ is $(\lieh,L)$-equivariant by construction, since all individual maps
are $(\lieh,L)$-equivariant. We call $\eta_{\lieq\cap\liep}$ the {\em seed} of
$\eta_{\lieh,q}$. By construction $\eta_{\lieh,q}$ depends linearly on the seed; the other
choices, $dk$, $dl$ and $\pi^*$, enter through non-zero scalars.

\begin{remark}\label{ind:rmk:etaprovenance}
The construction, including the conditions \eqref{ind:cond:sum}--\eqref{ind:cond:num}, is that
of \cite[v2, section 3]{januszewskiperiodrelations}, there carried out over an arbitrary field of
characteristic $0$, with \eqref{ind:cond:num} in corrected form; the rationality statements proved there (commutation with base change
of the field) are not used in this paper. For $\liep=\lieh$, $q=0$ and one-dimensional $Y$ the
functional $\eta_{\lieh,0}$ is expected to agree, up to a non-zero scalar, with the functional of
\cite[Lemma 3.3, Proposition 3.4]{sun2019}, by the explicit formula of Corollary
\ref{ind:cor:expliciteta} below. We do not use this identification.
\end{remark}

\subsubsection{Restriction to the bottom layer}\label{ind:sec:bottomlayer}

One of the main features of $\eta_{\lieh,q}$ is that we can explicitly compute it on the
bottom layer due to functoriality of its construction. Restricting diagram
\eqref{ind:diag:gtol} to the underlying compact pairs we obtain the diagram
$$
\begin{CD}
(\liek,K)@<j_{K}<<(\liel,L)@>1>>(\liel,L)\\
@Ai_{\liek}AA @AAi_{\liek\cap \liel}A @AAi_{\liel}A\\
(\liek,C)@<j_{C\cap D}<<(\liel,C\cap D)@>j_{D}>>(\liel,D)\\
@Ai_{\lieq\cap\liek}AA @Ai_{\lieq\cap\liep}AA @AAi_{\liep\cap\liel}A\\
(\lieq\cap\liek,C)@<k_{C}<<(\lieq\cap\liep\cap\liel,C\cap D)@>k_{D}>>(\liep\cap\liel,D)\\
\end{CD}
$$
which again satisfies conditions \eqref{ind:cond:sum}, \eqref{ind:cond:int}, \eqref{ind:cond:num}
due to the $\theta$-stability of the involved parabolic subalgebras.

Now $\eta_{\lieq\cap\liep}$ induces a $(\lieq\cap\liep,C\cap D)$-map
$\eta_{\lieq\cap\liep}:\mathcal F_{k_{C}}(X)\to\mathcal F^\vee_{k_{D}}(Y),$ and we obtain by the
construction in section~\ref{ind:sec:etaconstruction} a natural $(\liel,L)$-equivariant map
$$
\eta_{\liel,q}:\;
\mathcal F_{j_{K}}L_{S_\lieq+q}P_{i_\liek\circ i_{\overline{\lieq}\cap\liek}}(X)\otimes D_\liek^*
\;\to\;
L_{S_\liep+q}P_{i_\liel\circ i_{\overline{\liep}\cap\liel}}(Y)\otimes D_{\liel}^*.
$$
The bottom layer map is the canonical map
$$
\mathcal B_{\lieg,q}:\;\;\;
L_{S_\lieq+q}P_{i_\liek i_{\overline{\lieq}\cap\liek}}(X)\to
\mathcal F_{(\liek,K)\to(\lieg,K)}
L_{S_\lieq+q}P_{i_\lieg i_{\overline{\lieq}}}(X),
$$
and similarly for $(\lieh,L)$. For $q=0$ and $X$ with an infinitesimal character it is a
monomorphism, by Theorem 5.80\,(a) of \cite{book_knappvogan1995} if $C$ meets every connected
component of $K$, and in general by passage to $CK^0$, cf.\ \eqref{ind:eq:gammacomposition}. Its
image is the {\em bottom layer}.

\begin{proposition}\label{ind:prop:bottomlayer}
The restriction of $\eta_{\lieh,q}$ to the bottom layer equals $\eta_{\liel,q}$, and its image
lies in the bottom layer again.
\end{proposition}

\begin{proof}
The statement of the proposition amounts to the commutativity of the diagram
$$
\begin{CD}
L_{S_\lieq+q}P_{i_\liek i_{\overline{\lieq}\cap\liek}}(X)\otimes D_\liek^*
@>{\mathcal B_{\lieg,q}\otimes 1_{D_\liek^*}}>>
\mathcal F_{(\liek,K)\to(\lieg,K)}L_{S_\lieq+q}P_{i_\lieg i_{\overline{\lieq}}}(X)\otimes D_\liek^*\\
@V{\eta_{\liel,q}}VV @VV{\eta_{\lieh,q}}V\\
L_{S_\liep+q}P_{i_\liel i_{\overline{\liep}\cap\liel}}(Y)\otimes D_{\liel}^*
@>{\mathcal B_{\lieh,q}\otimes 1_{D_\liel^*}}>>
\mathcal F_{(\liel,L)\to(\lieh,L)}L_{S_\liep+q}P_{i_\liel i_{\overline{\liep}}}(Y)\otimes D_{\liel}^*
\end{CD}
$$
This may be verified step by step, and the only non-trivial cases are the ones involving
hard duality. Hard duality for $(\liek,K)$ is compatible with hard duality for $(\lieg,K)$, and similarly for $(\liel,L)$ and
$(\lieh,L)$. This follows from the proof of Proposition 6.35 in \cite{book_knappvogan1995}, namely (6.43) and (6.44)
of loc.\ cit.\ (cf.\ p.~417, and Theorem 6.55\,(b) of loc.\ cit.\ when $C$ does not meet every component of $K$). This concludes the
proof.
\end{proof}

\subsubsection{Duality}\label{ind:sec:duality}

In this subsection we work in the general setting of section \ref{ind:sec:etaconstruction}. We assume in addition
that $Y$ is admissible, which implies that it is reflexive as a $(\liep,D)$-module; its images under the
cohomological induction and production functors are again admissible and hence reflexive as well. We also assume that
the natural map $P_{i_\liep}(Y^\vee)\to P_{i_{\overline{\liep}}}(Y)^\vee$ is an isomorphism; this holds trivially for
$\liep=\lieh$.

By easy and hard duality
$$
L_{S_\liep+q}P_{i_\liel i_{\overline{\liep}}}
(Y)^\vee\;=\;
L_{S_\liep-q}P_{i_\liel i_{\liep}}
(Y^\vee)\otimes D_{\liel}^*.
$$
Due to the reflexivity of this module and the triviality of $D_{\Delta(\liel)}^*$, we have a
natural isomorphism
$$
\Hom_{\lieh,L}(
L_{S_\lieq+q}P_{i_\lieg i_{\overline{\lieq}}}(X)\otimes D_{\liek}^*,
L_{S_\liep+q}P_{i_\liel i_{\overline{\liep}}}(Y)\otimes D_{\liel}^*
)
\;\to\;
$$
$$
\Hom_{\Delta(\lieh),\Delta(L)}(
L_{S_\lieq+q}P_{i_\lieg i_{\overline{\lieq}}}(X)\otimes D_{\liek}^*
\otimes
L_{S_\liep-q}P_{i_\liel i_{\liep}}(Y^\vee)\otimes D_{\liel}^*,
D_{\Delta(\liel)}^*
),
$$
for $\Delta$ the diagonal embedding and $D_{\Delta(\liel)}$ the module $D_\liel$, considered as
a $(\Delta(\lieh),\Delta(L))$-module via $\Delta$. Under this isomorphism, after a choice of basis of
$D_{\liel}^*$, the map $\eta_{\lieh,q}$ corresponds to a $(\Delta(\lieh),\Delta(L))$-equivariant
functional
$$
\eta_{\Delta(\lieh)}:\;\;
L_{S_\lieq+q}P_{i_\lieg i_{\overline{\lieq}}}(X)\otimes D_{\liek}^*
\otimes
L_{S_\liep-q}P_{i_\liel i_{\liep}}(Y^\vee)\otimes D_{\liel}^*
\;\to\;D_{\Delta(\liel)}^*.
$$
We assume that $\lieh=(\lieq\cap\liep)+\overline{\liep}$. Then the reductive pair $(\lieg\times\lieh,K\times L)$ and
the parabolic pair $(\lieq\times\overline{\liep},C\times D)$ satisfy conditions \eqref{ind:cond:sum},
\eqref{ind:cond:int} and \eqref{ind:cond:num} with respect to the reductive pair $(\Delta(\lieh),\Delta(L))$ and its
parabolic subpair $(\Delta(\lieh),\Delta(L))$. Indeed, by \eqref{ind:cond:int} the first condition reduces to
\eqref{ind:cond:sum} for the given data together with our assumption, the second is trivial, and the third is
$T_{\lieq\cap\liep}=S_\lieq+S_\liep$. Replacing $X$ by $X\otimes Y^\vee$ and $Y$ by the trivial module yields a
functional $\eta_{\Delta(\lieh),0}$ which, up to a choice of basis of $D_{\liel}^*$ and pullback along the K\"unneth
map
$$
L_{S_\lieq+q}P_{i_\lieg i_{\overline{\lieq}}}(X)\otimes D_{\liek}^*
\otimes
L_{S_\liep-q}P_{i_\liel i_{\liep}}(Y^\vee)\otimes D_{\liel}^*\;\to\;
L_{S_\lieq+S_\liep}P_{i_{\lieg\times\liel} i_{\overline{\lieq}\times\liep}}
(X\otimes Y^\vee\otimes D_{\liek\times\liel}^*),
$$
equals $\eta_{\Delta(\lieh)}$. Whenever $Y$ is admissible, this reduces us to the case where $\liep=\lieh$, $D=L$,
$S_\liep=0$ and $q=0$.

If for $q\neq 0$ we have
$$
L_{S_\lieq+q}P_{i_\lieg i_{\overline{\lieq}}}(X)\otimes D_{\liek}^*
\otimes
L_{S_\liep-q}P_{i_\liel i_{\liep}}(Y^\vee)\otimes D_{\liel}^*\;=\;0,
$$
then the K\"unneth map is an isomorphism for $q=0$.

\subsection{Explicit formulae}\label{ind:sec:explicitformulae}
In this section we give an explicit description of $\eta_{\lieh,q}$ on the level of complexes. For our purpose it suffices to restrict our attention to $K$-equivariant complexes.

Let $W$ be a $C$-module, and let $C$ act on $\OO(K)\otimes W$ by right translation on $\OO(K)$ and by the given action on $W$. The averaging map $$f\otimes w\;\mapsto\;\int_C f(\cdot\, c)\otimes c\cdot w\;dc,$$ $dc$ denoting the Haar measure of total mass $1$ on $C$, identifies $\OO(K)dk\otimes_{R(C)}W$ with the space of invariants $(\OO(K)\otimes W)^C$, cf.\ \cite[(3.29), p.~193]{book_knappvogan1995}; likewise for $L$ and $C\cap D$.
We remark that all formulae below which involve the restriction of functions from $K$ to $L$ are to be applied to $C$-invariant representatives, i.\,e.\ to elements of $(\OO(K)\otimes W)^C$. On arbitrary representatives they are not well defined, since restriction to $L$ does not commute with right translation by $C$: for $K=C=U(1)$, $L=1$ and $0\neq w\in W$ of weight $1$ the class of $1\otimes w$ is $0$, but the restriction of $1\otimes w$ to $L$ is not.
\begin{proposition}\label{ind:prop:explicitddeltaalphad}
As an $(\liel,L)$-morphism, the map
$$
\mathcal D_{\lieg\cap\liel}^{-1}\circ\delta\circ \alpha_1\circ \mathcal D_{\lieg}
$$
is, up to normalization of the Haar measures $dk$ and $dm$ on $K$ and $L$, given on the level of
complexes, on $C$-invariant representatives, by the restriction map
$$
\OO(K)dk\otimes_{R(C)}
(\wedge^{S_\lieq+q}(\liek/\liec)\otimes
P_{i_{\overline{\lieq}}}(X))\otimes
\wedge^{2S_\lieq}(\liek/\liec)^*\to
$$
$$
\OO(L)dm\otimes_{R(C\cap D)}
(\wedge^{S_\liep+q}(\liel/\liec\cap\lied)\otimes
P_{i_{\overline{\lieq}}}(X))\otimes
\wedge^{T_{\lieq\cap\liep}}(\liel/\liec\cap\lied)^*.
$$
induced by the canonical map $\OO(K)\to \OO(L)$ and the natural map
$$
\wedge^{S_\lieq+q}(\liek/\liec)\otimes
\wedge^{2S_\lieq}(\liek/\liec)^*=
\wedge^{S_\lieq-q}(\liek/\liec)^*
\;\to\;
\wedge^{S_{\lieq}-q}(\liel/\liec\cap\lied)^*=
\wedge^{S_\liep+q}(\liel/\liec\cap\lied)\otimes\wedge^{T_{\lieq\cap\liep}}(\liel/\liec\cap\lied)^*.
$$
\end{proposition}

\begin{proof}
We identify $R(K)$ with $\OO(K)$ via our choice of Haar measure and similarly for the other
compact groups involved. On the level of complexes $\delta\circ \alpha_1$ is induced by the
composition of the two maps
$$
\Hom_{\liek,C}(R(K),\Hom_\CC(U(\liek)\otimes_{U(\liec)}\wedge^j(\liek/\liec),U(\lieg)\otimes_{U(\overline{\lieq})} X)_{C})_K\to
$$
$$
\Hom_{\liel,C\cap D}(R(L),\Hom_\CC(U(\liek)\otimes_{U(\liec)}\wedge^j(\liek/\liec),U(\lieg)\otimes_{U(\overline{\lieq})} X)_{C})_L\to
$$
$$
\Hom_{\liel,C\cap D}(R(L),\Hom_\CC(U(\liel)\otimes_{U(\liec\cap\lied)}\wedge^j(\liel/\liec\cap\lied),U(\lieg)\otimes_{U(\overline{\lieq})} X)_{C\cap D})_L,
$$
where the two maps are defined as follows. A $K$-finite element of the first space vanishes on all but finitely many isotypic components of $R(K)$, and therefore extends canonically to $\OO(K)^*$, the product of all isotypic components of $R(K)$.
The first map is pullback of this extension along $R(L)\subseteq\OO(L)^*\to\OO(K)^*$, the transpose of the map $\OO(K)\to\OO(L)$; the image of $R(L)$ is in general not contained in $R(K)$. This map is $L$-equivariant and hence takes values in the $L$-finite vectors, and it is the base change map underlying $\alpha_1$, since the natural map $I_{i_\lieg}(M)\to M$ is evaluation of the extension at the unit of $\OO(K)^*$. The second map is restriction along
$$
U(\liel)\otimes_{U(\liec\cap\lied)}\wedge^j(\liel/\liec\cap\lied)\;\to\;
U(\liek)\otimes_{U(\liec)}\wedge^j(\liek/\liec).
$$
For every $(\liek,C)$-module $M$ we have a natural isomorphism
$$
\Hom_{\liek,C}(R(K),\Hom_\CC(U(\liek)\otimes_{U(\liec)}\wedge^j(\liek/\liec),M)_{C})_K\;\cong\;
\Hom_{C}(R(K),\Hom_\CC(\wedge^j(\liek/\liec),M))_K,
$$
and likewise for $(\liel,C\cap D)$ and the $L$-finite vectors. Under these isomorphisms the composition is, on the standard complexes, pullback along $R(L)\to\OO(K)^*$ as above and restriction along $\wedge^j(\liel/\liec\cap\lied)\to\wedge^j(\liek/\liec)$.
The isomorphism (3.31) of \cite{book_knappvogan1995}, which realizes Hard Duality on these complexes, is given on $C$-invariant representatives by $f\otimes\xi\otimes v\otimes\varepsilon\mapsto(T\mapsto\varepsilon(\xi\wedge-)T(f^t)v)$, $f^t(k)=f(k^{-1})$, and the extension to $T\in\OO(K)^*$ is given by the same formula.
For $T\in R(L)$ we have $T(f^t)=T((f|_L)^t)$, so that on $C$-invariant representatives the first map is restriction of functions to $L$; the restriction of a $C$-invariant element is $C\cap D$-invariant.
Application of (3.31) on both sides concludes the proof.
\end{proof}

The map $\beta_3$ in the construction of $\eta_{\lieh,q}$ is the natural isomorphism
\begin{equation}
U(\lieh)\otimes_{U(\overline{\lieq\cap\liep})} X
\to
U(\lieg)\otimes_{U(\overline{\lieq})} X,\;\;\;l\otimes x\mapsto l\otimes x,
\label{ind:eq:beta3}
\end{equation}
and $\beta_4$ is given by the natural map
$$
U(\lieh)\otimes_{U(\overline{\lieq\cap\liep})} Y
\to
U(\lieh)\otimes_{U(\overline{\liep})} Y,\;\;\;l\otimes y\mapsto l\otimes y.
$$

On the level of complexes the map $\beta_2$ is given by the projection map
$$
R(L)\otimes_{R(C\cap D)}
(\wedge^{S_\liep+q}(\liel/\liec\cap\lied)\otimes
P_{i_{\overline{\liep}}}(Y))\;\to\;
R(L)\otimes_{R(D)}
(\wedge^{S_\liep+q}(\liel/\lied)\otimes
P_{i_{\overline{\liep}}}(Y)).
$$

Assume for the moment that $\liep=\lieh$, so that $D=L$. By section~\ref{ind:sec:duality} this is not a serious
restriction under the assumptions made there, but it simplifies the formulation considerably. Under these assumptions
$S_\liep=0$, so only $q=0$ is of interest. On the level of complexes, the term of degree $0$ computing
$(L_{0}P_{i_{\lieg\cap\liel}})\mathcal F_{j_{D}}^\vee P_{i_{\overline{\liep}}}(Y)$ is then
$$
R(L)\otimes_{R(C\cap L)} Y,
$$
and $L_{0}P_{i_{\liel}\circ i_{\overline{\liep}}}(Y)=Y.$ Since $D=L$, $Y$ is an $L$-module and decomposes into
isotypic components $Y=\bigoplus_j Y_j.$ Each $Y_j$ corresponds to a unique irreducible representation $Z_j$ of $L$,
with associated approximate identity $1_{Z_j}\in R(L)$ from section~\ref{ind:sec:functors}, which we denote simply by
$1_j$. Each $1_j$ acts as the identity on $Z_j$, and hence on $Y_j$, and as zero on all other isotypic components.

Then each element $y\in R(L)\otimes_{R(C\cap L)} Y$ may be represented as a finite sum
\begin{equation}
y = \sum_{k}r_k\otimes y_k,\;\;\;\;\;\;r_k\in R(L),\;y_k\in Y_{j(k)},
\label{ind:eq:ysum}
\end{equation}
for some index $j(k)$ depending on $k$.

\begin{proposition}[Counit formula]\label{ind:prop:beta2}
If $\liep=\lieh$, then $\beta_2$ is the counit
$$
P_{i_{\lieg\cap\liel}}\circ\mathcal F_{i_{\lieg\cap\liel}}^\vee
\;\to\;
{\bf1},
$$
i.\,e.\ for any $y\in R(L)\otimes_{R(C\cap L)}Y$ we have the explicit formula
$$
\beta_2(y)\;=\;
\sum_{k}r_k\cdot y_k\;=\;\sum_k(r_k\cdot 1_{j(k)})\cdot y_k\;\in\;Y
$$
in the notation of \eqref{ind:eq:ysum}.
\end{proposition}

\begin{proof}
This is formal.
\end{proof}

\begin{proposition}\label{ind:prop:expliciteta}
If $\liep=\lieh$, then on the level of complexes the map $\eta_{\lieh,0}$ is given, as an
$(\liel,L)$-morphism and on $C$-invariant representatives, by the map
$$
\OO(K)\otimes_{R(C)}
(
\wedge^{S_\lieq}(\liek/\liec)\otimes
U(\lieg)\otimes_{U(\overline{\lieq})}X)\otimes
\wedge^{2S_\lieq}(\liek/\liec)^*
\;\to\;Y,
$$
$$
f\otimes (u\otimes l\otimes x)\otimes \varepsilon
\;\;\mapsto\;\;
\pi^*(\varepsilon(u\wedge -))\cdot f|_L\cdot (l\cdot\eta_{\lieq\cap\liep}(x))
$$
with the elements in the corresponding factors. Here $f|_L\in\OO(L)$ is the canonical image of
$f\in\OO(K)$ under the restriction map $\OO(K)\to\OO(L)$, and $l\in U(\lieh)\subseteq U(\lieg)$.
\end{proposition}

We remark that we abuse the notation by describing the map without explicitly taking the
relative tensor products over $R(C)$ and $U(\overline{\lieq})$ into account. The formula is to be applied term by term to $C$-invariant sums of elements $f\otimes(u\otimes l\otimes x)\otimes\varepsilon$, where by \eqref{ind:eq:beta3} we may take $l\in U(\lieh)$. (The letter
$\varepsilon$ denotes here an element of $\wedge^{2S_\lieq}(\liek/\liec)^*$, not the character
$\psi|_L$ of section~\ref{ind:sec:datum}.)

\begin{proof}
By Proposition \ref{ind:prop:explicitddeltaalphad} this follows from our preceding discussion.
\end{proof}

If $Y$ is one-dimensional, the sum \eqref{ind:eq:ysum} collapses to a single summand, hence

\begin{corollary}\label{ind:cor:expliciteta}
If $\liep=\lieh$ and $Y$ is one-dimensional, then for a suitable choice of Haar measures $dk$
on $K$ and $dl$ on $L$ the map $\eta_{\lieh,0}$ is on the level of complexes, on $C$-invariant representatives, explicitly given by
$$
f\otimes (u\otimes l\otimes x)\otimes\varepsilon
\;\mapsto\;
\pi^*(\varepsilon(u\wedge -))\cdot
(f|_L\cdot 1_Y)
\cdot
(l\cdot\eta_{\lieq\cap\liep}(x)),
$$
where $1_Y\in R(L)$ denotes the approximate identity corresponding to the isomorphism class of
$Y$.
\end{corollary}

\subsection{Locally algebraic data and complex realization}\label{ind:sec:complexrealizationeta}

Assume that the data entering the construction of $\eta_{\lieh,q}$ are locally algebraic in the
sense of Definition \ref{ind:def:locallyalgebraicpairmodule}: $X$ and $Y$ carry commuting actions
of $\Pi=\pi_0(K)$ as $(\lieq,C)$- and $(\liep,D)$-modules, and $\eta_{\lieq\cap\liep}$ is
$\Pi$-equivariant. By Lemma \ref{ind:lem:augmentedpair} the construction of section
\ref{ind:sec:etaconstruction} applies to the augmented diagram, obtained from
\eqref{ind:diag:gtol} by replacing every group $B$ by $B\times\Pi$ and every map $\iota$ by
$\iota\times1$; the conditions \eqref{ind:cond:sum}--\eqref{ind:cond:num}, the degrees and the
dualizing modules, on which $\Pi$ acts trivially, are unchanged. We also write $\eta_{\lieh,q}$ for the resulting morphism of locally algebraic $(\lieh,L)$-modules. Because the base
change maps and $\delta$ are natural transformations and the Hard Duality isomorphisms are natural in the module,
each constituent of \eqref{ind:eq:etadefinition} commutes with the action of $\Pi$. Hence $\eta_{\lieh,q}$
preserves the eigenspace decompositions of Lemma \ref{ind:lem:eigenspacedecomposition}.

The comparison with the complex realization rests on the following elementary lemma.

\begin{lemma}\label{ind:lem:characterswap}
Let $\iota:(\liea,B)\to(\liec,H)$ be a map of pairs and let $\varepsilon:H\to\{\pm1\}$ be a
continuous character which is trivial on $H^0$, considered as a one-dimensional $(\liec,H)$-module
with trivial $\liec$-action. Then there are isomorphisms
$$
P_{\iota}(V\otimes\mathcal F_{\iota}(\varepsilon))\;\cong\;P_{\iota}(V)\otimes\varepsilon,
\qquad
I_{\iota}(V\otimes\mathcal F_{\iota}(\varepsilon))\;\cong\;I_{\iota}(V)\otimes\varepsilon,
$$
natural in $V$, which on the level of the standard complexes are induced by twisting each term;
they are compatible with the differentials, hence with the derived functors, and with the base
change maps $\alpha$, $\beta$, $\delta$ of section~\ref{ind:sec:inducedfunctionals} and the Hard
Duality isomorphisms of Theorem \ref{ind:thm:hardduality} for a fixed Haar measure.
\end{lemma}

\begin{proof}
Define $\tau_\varepsilon:R(H)\to R(H)$ by $\tau_\varepsilon(f\,dh)=(\varepsilon f)\,dh$. As
$\varepsilon$ is a character, $(\varepsilon f_1)\ast(\varepsilon f_2)=\varepsilon\cdot(f_1\ast f_2)$
for the convolution, so that $\tau_\varepsilon$ is an algebra automorphism, involutive as
$\varepsilon^2=1$; multiplication by $\varepsilon$ permutes the $H$-isotypic subspaces of
$\OO(H)$, so $\tau_\varepsilon$ preserves the approximate identity. As $\varepsilon$ is constant
$1$ on the open subgroup $H^0$, $\tau_\varepsilon$ fixes the distributions supported at the
identity, i.\,e.\ the image of $U(\Lie(H)_\CC)$, and as $\varepsilon$ is invariant under
conjugation, $\tau_\varepsilon$ commutes with the action of $H$ by conjugation. Hence $\tau_\varepsilon$
is compatible with the defining relations of $R(\liec,H)$ \cite[Chapter I, Definitions 1.94, 1.115 and Lemma 1.113]{book_knappvogan1995}
and induces an involutive automorphism, again denoted $\tau_\varepsilon$, of $R(\liec,H)$ which
fixes $U(\liec)$. For an approximately unital $R(\liec,H)$-module $M$ the twist $M\otimes\varepsilon$
is the same vector space with the action pulled back along $\tau_\varepsilon$: for $T=f\,dh$ and
$v\in M$, $T\cdot_{M\otimes\varepsilon}v=\int_Hf(h)\varepsilon(h)\,hv\,dh=\tau_\varepsilon(T)\cdot v$,
and $\liec$ acts in the same way on $M$ and $M\otimes\varepsilon$. The map $r\otimes v\mapsto\tau_\varepsilon(r)\otimes v$ then defines the first isomorphism. Indeed, restriction of
functions along $B\to H$ commutes with multiplication by $\varepsilon$, so the structure map
$R(\liea,B)\to R(\liec,H)$ intertwines $\tau_{\varepsilon|_B}$ and $\tau_\varepsilon$, which gives balancedness
over $R(\liea,B)$. The second isomorphism is $T\mapsto T\circ\tau_\varepsilon$. On the standard complexes every term
is built from $R(\liec,H)$, $U(\liec)$, exterior powers of quotients of $\liec$, and the coefficient module, and the
isomorphisms above are induced termwise by $\tau_\varepsilon$. Since the differentials, the maps of the proof of Hard
Duality, and the maps $\alpha$, $\beta$, $\delta$ are all given by pullback, restriction and structure maps
compatible with $\tau_\varepsilon$, they commute with the twist.
\end{proof}

\begin{proposition}[Complex realization]\label{ind:prop:complexrealization}
Consider locally algebraic data as above, all pairs being subpairs of $(\lieg,K)$.
\begin{itemize}
\item[(i)] Complex realization commutes with the functors: there are natural isomorphisms
$$
\left(L_qP_{\iota}(X)\right)_\CC\;\cong\;L_qP_{\iota}(X_\CC),\qquad
\left(R^qI_{\iota}(X)\right)_\CC\;\cong\;R^qI_{\iota}(X_\CC),
$$
compatible with the Hard Duality isomorphisms and with the base change maps $\alpha$, $\beta$,
$\delta$.
\item[(ii)] The realized data $(X_\CC,Y_\CC,\eta_{\lieq\cap\liep})$ again satisfy the hypotheses of
section~\ref{ind:sec:etaconstruction}, and under the identifications of (i) the complex realization
of $\eta_{\lieh,q}$ is the map $\eta_{\lieh,q}$ constructed from the realized data, with the same
underlying seed.
\item[(iii)] The restriction of $\eta_{\lieh,q}$ to the bottom layer equals $\eta_{\liel,q}$ also in
the locally algebraic sense, and Propositions \ref{ind:prop:explicitddeltaalphad},
\ref{ind:prop:beta2}, \ref{ind:prop:expliciteta} and Corollary \ref{ind:cor:expliciteta} hold verbatim for
locally algebraic data; for one-dimensional locally algebraic $Y$, on which $\Pi$ acts by
$\chi_Y$, the approximate identity of the augmented group $L\times\Pi$ attached to $Y$ is
$1_Y\otimes e_{\chi_Y}$.
\end{itemize}
\end{proposition}

\begin{proof}
Decompose $X=\bigoplus_\chi X_\chi$ and $Y=\bigoplus_\chi Y_\chi$ as in Lemma
\ref{ind:lem:eigenspacedecomposition}. On the $\chi$-eigenspace, complex realization is the twist by
$\widetilde\chi$, restricted to the groups of the pairs at hand, by \eqref{ind:eq:complexrealization};
$\widetilde\chi$ has order dividing $2$ and is trivial on the identity components, so Lemma
\ref{ind:lem:characterswap} applies. Since the functors preserve the eigenspace decompositions,
summing over $\chi$ yields (i). The hypotheses of section~\ref{ind:sec:etaconstruction} for the
realized data are immediate: the conditions \eqref{ind:cond:sum}--\eqref{ind:cond:num} do not involve
the modules, and $\eta_{\lieq\cap\liep}$ is $(\lieq\cap\liep,C\cap D)$-equivariant for the twisted
actions because it preserves eigenspaces. Each constituent of \eqref{ind:eq:etadefinition} commutes
with the twist by Lemma \ref{ind:lem:characterswap}, eigenspace by eigenspace, whence (ii). For (iii),
the bottom layer maps are natural in the module and hence $\Pi$-equivariant, and the propositions
cited describe the constituents of $\eta_{\lieh,q}$ on the level of the standard complexes, which are
unchanged by the augmentation; the idempotent of $R(L\times\Pi)=R(L)\otimes\CC[\Pi]$ acting as the
identity on $Y$ and as zero on every irreducible not isomorphic to $Y$ is $1_Y\otimes e_{\chi_Y}$.
\end{proof}

In particular, $\eta_{\lieh,0}$ is non-zero, continuous, or non-zero on the bottom layer if and
only if its complex realization is, and for these questions we may and do work with classical
$(\lieg,K)$-modules.

\subsection{A non-vanishing criterion}\label{ind:sec:nonvanishingcriterion}

The following theorem is a generalization of the computation of Lemma 3.3 and Proposition 3.4
in \cite{sun2019}. For a $\theta$-stable parabolic subalgebra $\lieq=\liec\oplus\lieu$ with Levi
pair $(\liec,C)$, let $\liez$ be the centre of $\liec$ and $\liet\subseteq\liec$ a Cartan subalgebra. We say
that a $(\liec,C)$-module with infinitesimal character $\lambda\in\liet^*$ has its infinitesimal
character {\em within the fair range} (for $\lieq$) \cite[Definition 0.52]{book_knappvogan1995} if
$$
{\rm Re}\,\langle(\lambda+\rho(\lieu))|_\liez,\,\alpha|_\liez\rangle\;>\;0
\qquad\mbox{for all}\;\alpha\in\Delta(\lieu,\liet),
$$
the pairing being induced by an invariant form; this condition depends only on the centre. This condition holds whenever ${\rm Re}\,\langle\lambda+\rho(\lieu),\alpha\rangle>0$ for all
$\alpha\in\Delta(\lieu,\liet)$ (the good range \cite[Definition 0.49]{book_knappvogan1995}), since
$\alpha|_\liez$ is the average of the $W(\liec,\liet)$-conjugates of $\alpha$, which all lie in
$\Delta(\lieu,\liet)$.

\begin{theorem}\label{ind:thm:nonvanishing}
Assume that $\liep=\lieh$ and $D=L$, that $(\lieg,K)$, $(\lieh,L)$, $\lieq$ satisfy
\eqref{ind:cond:sum} and \eqref{ind:cond:num}, that $X$ and $Y$ are one-dimensional, that $C$ meets
every connected component of $K$, and that $X\otimes\wedge^{\dim\lieu}\overline{\lieu}$ has its
infinitesimal character within the fair range. Then the restriction of
$\sum_{q\in\ZZ}\eta_{\lieh,q}$ to the bottom layer, i.\,e.\ the map
$$
\sum_{q\in\ZZ} \eta_{\liel,q}\;:\;\;\;
\bigoplus_{q\in\ZZ}
\mathcal F_{j_{K}}L_{S_\lieq+q}P_{i_\liek\circ i_{\overline{\lieq}\cap\liek}}(X)
\otimes D_\liek^*
\;\to\;
\bigoplus_{q\in\ZZ}
L_{S_\liep+q}P_{i_\liel\circ i_{\overline{\liep}\cap\liel}}(Y)\otimes D_\liel^*
$$
is non-zero if and only if there exists an $x\in X$ with the following three properties:
\begin{itemize}
\item[(i)] $x$ generates an irreducible $C$-subrepresentation $\xi\subseteq X$,
\item[(ii)] $\eta_{\lieq\cap\liep}(x)$ generates a non-zero $D$-subrepresentation $\varrho\subseteq Y$,
\item[(iii)] the natural map
$$
\Hom_{L}(
L_{S_\liep}P_{i_\liel i_{\overline{\liep}\cap\liel}}\varrho,
\mathcal F_{L\to K}L_{S_\lieq}P_{i_\liek i_{\overline{\lieq}\cap\liek}}\xi)
\;\to\;
\Hom_\CC(
H^0(\liev\cap\liel;
L_{S_\liep}P_{i_\liel i_{\overline{\liep}\cap\liel}}\varrho),
H_0(\overline{\lieu}\cap\liek;L_{S_\lieq}P_{i_\liek i_{\overline{\lieq}\cap\liek}}\xi))
$$
is non-zero.
\end{itemize}
\end{theorem}

Another way to phrase condition (iii) is the following. Remark that
$$
Z\;:=\;1_Y\cdot \mathcal F_{L\to K}L_{S_\lieq}P_{i_\liek i_{\overline{\lieq}\cap\liek}}\xi
$$
is the union of the images of all $L$-equivariant maps
$$
L_{S_\liep}P_{i_\liel i_{\overline{\liep}\cap\liel}}\varrho
\;\to\;
\mathcal F_{L\to K}L_{S_\lieq}P_{i_\liek i_{\overline{\lieq}\cap\liek}}\xi.
$$
Then (iii) is equivalent to saying that the natural map
$$
H^0(\liev\cap\liel;Z)\;\to\;
H_0(\overline{\lieu}\cap\liek;L_{S_\lieq}P_{i_\liek i_{\overline{\lieq}\cap\liek}}\xi)
$$
has non-zero image.

\begin{proof}
Proposition \ref{ind:prop:bottomlayer} reduces us to the situation where $\lieg=\liek$,
$\lieh=\liel$, and $q=0$, the target being $0$ for $q\neq0$.
Here $S_\lieq=T_{\lieq\cap\liep}=\dim\liel/(\liel\cap\liec)=\dim\lieu.$ Then $D_\liel^*=\CC$ canonically for
trivial reasons and $D_\liek^*$ is a trivial $(\lieg,C)$-module, that we may consider as a trivial
$(\lieg,K)$-module without loss of generality, and as a trivial $(\lieq,C)$-module as well.

The adjointness relation for $\mathcal F_{j_K}$ and $I_{j_K}$ and the theorem of Borel, Bott and Weil
(cf.\ Theorem \ref{ind:thm:borelbottweil}) show that
$\Hom_{L}(\mathcal F_{L\to K}L_{S_\lieq}P_{i_\liek i_{\overline{\lieq}}}X\otimes D_\liek^*,Y)$
is naturally isomorphic to
\begin{equation}
\begin{CD}
\Hom_{K}(
L_{S_\lieq}P_{i_\liek i_{\overline{\lieq}}}X\otimes D_\liek^*,
I_{j_K}
Y)@>\sim>>
\end{CD}
\Hom_{C}(
X\otimes D_\liek^*,
H^{S_\lieq}(\overline{\lieu};
I_{j_K}
Y)).
\label{ind:iso:bbw}
\end{equation}
On the level of complexes, the isomorphism \eqref{ind:iso:bbw} is given by the map which associates
to
$$
f:\;\;\;
R(K)\otimes_{R(C)}
\left(
\wedge^{S_\lieq}(\liek/\liec)\otimes
U(\liek)\otimes_{U(\overline{\lieq})} X
\right)\otimes D_\liek^*
\;\to\;
R(K)\otimes_{R(L)}
Y
$$
the map
$$
r(f)\;:\;\;\;X\otimes D_\liek^*\;\to\; \Hom_\CC(\wedge^{S_\lieq}\overline{\lieu},\;R(K)\otimes_{R(L)}Y),
$$
$$
x\otimes\varepsilon\;\;\;\mapsto\;\;\;\left[\;u\;\mapsto\;
\sum_{Z\in\widehat{C}}
f(1_{L_{S_\lieq}P_{i_\liek i_{\overline{\lieq}}}(Z)}\otimes
u\otimes 1\otimes
(1_Z\cdot x)\otimes\varepsilon)\;\right].
$$
The approximate identity $1_{L_{S_\lieq}P_{i_\liek i_{\overline{\lieq}}}(Z)}$ is well defined, since
$L_{S_\lieq}P_{i_\liek i_{\overline{\lieq}}}(Z)$ is either irreducible or $0$. This follows from
Theorem \ref{ind:thm:borelbottweil} and the remarks following it, which cover every $Z\in\widehat{C}$
in degree $S_\lieq$ because $C$ meets every component of $K$; this is where the hypothesis on the
components of $K$ enters. This also shows that there
are only finitely many non-zero summands. Furthermore, by Poincar\'e duality the cohomology class
associated to $r(f)(x\otimes\varepsilon)$ is non-zero if and only if for some $Z\in\widehat{C}$ the
element
$$
f(1_{L_{S_\lieq}P_{i_\liek i_{\overline{\lieq}}}(Z)}\otimes
u\otimes 1\otimes
(1_Z\cdot x)\otimes\varepsilon)\;\in\;
L_{S_\lieq}P_{i_\liek i_{\overline{\lieq}}}(Z)\otimes
(L_{S_\lieq}P_{i_\liek i_{\overline{\lieq}}}(Z)^\vee\otimes_L Y)
\;\subseteq\;
R(K)\otimes_{R(L)}Y
$$
contributes to
$
H_0(\overline{\lieu};L_{S_\lieq}P_{i_\liek i_{\overline{\lieq}}}(Z)).
$
By Corollary \ref{ind:cor:expliciteta} the map corresponding to $\eta_{\liel,0}$ under $r$ is the
map that sends $x\otimes \varepsilon\in D_\liek^*\otimes X$ to
$$
u\;\mapsto\;
\pi^*(\varepsilon(u\wedge-))\cdot\!\!
\sum_{Z\in\widehat{C}}
1_{L_{S_\lieq}P_{i_\liek i_{\overline{\lieq}}}(Z)}\otimes
\eta_{\lieq\cap\liep}(1_Z\cdot x),
$$
as for $W=L_{S_\lieq}P_{i_\liek i_{\overline{\lieq}}}(Z)$ and $y\in Y$ the function
$k\mapsto((k^{-1}\cdot1_W)|_L\cdot1_Y)\cdot y$ on $K$ corresponds to the element $1_W\otimes y$ of $R(K)\otimes_{R(L)}Y$.
Strictly, the formula applies to the average of the representative over $C$. This replaces $1_W$ by
$1_W\cdot1_\chi$, where $\chi$ denotes the character of $C$ on
$X\otimes\bigwedge^{S_\lieq}\overline{\lieu}$. Since $C$ acts by $\chi$ on
$H_0(\overline{\lieu};W)\cong X\otimes\bigwedge^{S_\lieq}\overline{\lieu}$, the image in
$H_0(\overline{\lieu};W)$ is the same. For $u\neq 0$ and $\varepsilon\neq 0$ we always have
$\pi^*(\varepsilon(u\wedge-))\neq 0$. Therefore
the non-vanishing of the above cohomology class is equivalent to the existence of an $x\in X$ with
$\eta_{\lieq\cap\liep}(x)\neq 0$, generating an irreducible $C$-representation $\xi\subseteq X$ with
the property that the $L$-submodule
$
1_Y\cdot \mathcal F_{L\to K}L_{S_\lieq}P_{i_\liek i_{\overline{\lieq}}}(\xi)
$
contributes non-trivially to $H_0(\overline{\lieu};L_{S_\lieq}P_{i_\liek i_{\overline{\lieq}}}(\xi))$.
\end{proof}

\begin{remark}\label{ind:rmk:nonvanishingcomponents}
The proof applies Theorem \ref{ind:thm:borelbottweil} twice. The first application, the isomorphism
\eqref{ind:iso:bbw}, holds for every compact $K$. The second uses that $L_{S_\lieq}P_{i_\liek i_{\overline{\lieq}}}(Z)$ is irreducible and that its
$\overline{\lieu}$-homology in degree $0$ is isomorphic to
$Z\otimes\bigwedge^{S_\lieq}\overline{\lieu}$. This requires $C$ to meet every component of $K$.
Otherwise the module is induced from $CK^0$ and may be reducible, and its $\overline{\lieu}$-homology
is the sum of the contributions of the translates by $K/CK^0$, of which the class in the proof sees
only one. This is why the hypothesis is part of the statement. In \cite[v2, Theorem
3.8]{januszewskiperiodrelations} the criterion is stated without this hypothesis, and for general $\liep$, $X$ and $Y$; for
$X$ of dimension greater than one the conditions (i)--(iii) are not sufficient. The case above is the one used in this paper. At the real
places of the Rankin--Selberg case $C$ does not meet every component of $K$ (Remark
\ref{ind:rmk:choiceofC} below), and we pass to $CK^0$ there.
The passage to $CK^0$ is Theorem \ref{ind:thm:N}, with Lemmas \ref{ind:lem:A} and \ref{ind:lem:R}.
\end{remark}

\begin{remark}\label{ind:rmk:locallyalgebraicnonvanishing}
Theorem \ref{ind:thm:nonvanishing} applies verbatim to locally algebraic data in the sense of section
\ref{ind:sec:complexrealizationeta}: its hypotheses concern the underlying pairs, parabolic
subalgebras and infinitesimal characters, none of which is affected by the commuting action of $\Pi$.
If $X$, $Y$ and $\eta_{\lieq\cap\liep}$ are locally algebraic, $\Pi$ acts on the one-dimensional modules $X$
and $Y$ by characters, which agree if $\eta_{\lieq\cap\liep}\neq0$.
\end{remark}

\subsection{The Rankin--Selberg datum}\label{ind:sec:rsdatum}

Let $F_v\in\{\RR,\CC\}$, $n\geq1$, and
$$
G\;=\;\GL_{n+1}(F_v)\times\GL_n(F_v),\qquad
H\;=\;\GL_n(F_v),\quad h\;\mapsto\;(\diag(h,1),h),
$$
with the Cartan involution $\theta(g)=\overline{g}^{-t}$ on both factors, so that
$K=\Oo(n+1)\times\Oo(n)$ if $F_v=\RR$ and $K=\U(n+1)\times\U(n)$ if $F_v=\CC$, and
$L=H\cap K$ is $\Oo(n)$, resp.\ $\U(n)$, embedded in the same way. This is the shape (b) of
section~\ref{ind:sec:datum} with $G'=\GL_{n+1}(F_v)$, $H'=\GL_n(F_v)$. We identify $\lieh$
with the complexified Lie algebra of $\GL_n(F_v)$ via $X\mapsto(\diag(X,0),X)$.

\subsubsection{A $\theta$-stable Borel subalgebra transversal to $\lieh$}\label{ind:sec:transversalborel}

We fix a $\theta$-stable Borel subalgebra $\lieq\subseteq\lieg$ with
\begin{equation}
\lieg\;=\;\lieq\oplus\lieh.
\label{ind:eq:transversalityborel}
\end{equation}
As $\dim\lieq+\dim\lieh=\dim\lieg$ in both cases, \eqref{ind:eq:transversalityborel} says that
$\lieq\cap\lieh=0$. Since $\lieh$ is defined over $\RR$ and complex conjugation maps $\lieq$ to
the opposite Borel subalgebra $\overline\lieq$, \eqref{ind:eq:transversalityborel} implies
$\lieg=\overline\lieq\oplus\lieh$. Condition \eqref{ind:cond:sum} holds for $\lieq$, and
\eqref{ind:cond:int}, \eqref{ind:cond:num} hold for $\liep=\lieh$, both sides being $0$.

{\em Real places.} Let $F_v=\RR$, so that $\lieg=\liegl_{n+1}\times\liegl_n$ over $\CC$ and
$\theta(X)=-X^t$. Let $m\in\{n+1,n\}$, let $e_1,\dots,e_m$ be the standard basis of $\CC^m$ and
$\langle x,y\rangle=x^ty$. Let $\liec_m\subseteq\liegl_m$ be the $\theta$-stable Cartan subalgebra
defined inductively by $\liec_m=\liec_{m-2}\times\liec_2$ for $m\geq3$, with $\liec_1=\CC$ and
$$
\liec_2\;=\;\left\{\begin{pmatrix}a&ib\\-ib&a\end{pmatrix}\;\middle|\;a,b\in\CC\right\},
$$
so that the $\liegl_2$-blocks sit in the positions $\{a,a+1\}$, $a\equiv m+1\pmod2$. Its eigenlines
are spanned by $e_1$, if $m$ is odd, and by the isotropic vectors $e_a\pm ie_{a+1}$. A Borel
subalgebra $\lieq_m\supseteq\liec_m$ of $\liegl_m$ is the stabilizer of a complete flag
$V_1\subset\cdots\subset V_{m-1}$ of sums of these lines, and it is $\theta$-stable if and only if
$V_{m-j}=V_j^\perp$ for all $j$. In that case $X\in\lieq_m$ if and only if $X$ and $X^t$
stabilize $V_1,\dots,V_{\lfloor m/2\rfloor}$, as $X$ stabilizes $V^\perp$ if and only if $X^t$
stabilizes $V$. We call $\lieq_m$ {\em descending} if
$$
V_j\;\subseteq\;\langle e_{m-2j+1},\dots,e_m\rangle,\qquad 1\leq j\leq m/2,
$$
i.\,e.\ if $V_j=\langle e_{m-2l+1}+\epsilon_lie_{m-2l+2}:1\leq l\leq j\rangle$ with signs
$\epsilon_l$. There are $2^{\lfloor m/2\rfloor}$ descending $\lieq_m$.

\begin{lemma}\label{ind:lem:transversalborel}
Let $\lieq=\lieq_{n+1}\times\lieq_n$, with $\lieq_m$ a $\theta$-stable Borel subalgebra of
$\liegl_m$ containing $\liec_m$. If $\lieq_{n+1}$ and $\lieq_n$ are descending, then
$\lieq\cap\lieh=0$ and $\lieg=\lieq\oplus\lieh$.
\end{lemma}

\begin{proof}
As $\dim\lieq+\dim\lieh=(n+1)^2+n^2=\dim\lieg$, it suffices to show $\lieq\cap\lieh=0$. As
$\diag(X,0)^t=\diag(X^t,0)$, the space $\lieq\cap\lieh$ is stable under $X\mapsto X^t$. We argue
by induction on $n$. Write $V_\bullet$ and $W_\bullet$ for the flags of $\lieq_{n+1}$ and
$\lieq_n$. As $\lieq_{n+1}$ is descending, $V_1=\CC u$ with $u=e_n\pm ie_{n+1}$. Let
$X\in\lieq\cap\lieh$. Then $\diag(X,0)u=Xe_n$ lies in $V_1\cap\CC^n=0$, and likewise
$X^te_n=0$, whence $X=\diag(X',0)$ with $X'\in\liegl_{n-1}$. For $n=1$ this is $X=0$. Let
$n\geq2$. For $j\leq(n+1)/2$ we have $V_j=V_1\oplus V'_{j-1}$ with $V'_{j-1}=V_j\cap\CC^{n-1}$, as
$V_j$ is isotropic and hence contains neither the line $\CC\overline u$ nor $\CC e_1$, so that its
eigenlines other than $V_1$ lie in $\CC^{n-1}$. As $\liec_{n+1}=\liec_{n-1}\times\liec_2$, the spaces
$V'_{j-1}$ make up the isotropic half of the flag of a $\theta$-stable Borel subalgebra
$\lieq'_{n-1}\supseteq\liec_{n-1}$ of $\liegl_{n-1}$, and
$V_j\subseteq\langle e_{n-2j+2},\dots,e_{n+1}\rangle$ gives
$V'_{j-1}\subseteq\langle e_{(n-1)-2(j-1)+1},\dots,e_{n-1}\rangle$, i.\,e.\ $\lieq'_{n-1}$ is
descending. The matrix $\diag(X',0,0)$ annihilates $u$ and maps $V_j$ into $\CC^{n-1}$, so that
$X'V'_{j-1}\subseteq V_j\cap\CC^{n-1}=V'_{j-1}$, and likewise for $X'^t$; hence
$X'\in\lieq'_{n-1}$, and $\diag(X',0)=X\in\lieq_n$. Thus $X'$ lies in
$(\lieq_n\times\lieq'_{n-1})\cap\lieh'$, where
$\lieh'=\{(\diag(X',0),X')\}\subseteq\liegl_n\times\liegl_{n-1}$. This is the situation of the lemma
for $n-1$, with $\lieq_n$ in the role of the larger factor, both factors being descending, and
$X'=0$ by induction.
\end{proof}

Not every $\theta$-stable Borel subalgebra containing $\liec=\liec_{n+1}\times\liec_n$ satisfies
\eqref{ind:eq:transversalityborel}. If $n\geq3$ and $V_1=\CC u$ with $u\in\CC^{n-1}$, then for
$0\neq w\in W_1$ the matrix $X=uw^t$ is a non-zero element of $\lieq\cap\lieh$, since the image of
$\diag(X,0)$ is $V_1\subseteq V_j$ and $X$ annihilates $w^\perp=W_{n-1}\supseteq W_j$. At a
real place we take $\lieq=\lieq_{n+1}\times\lieq_n$ with both factors descending.

{\em Complex places.} Let $F_v=\CC$ and $\lieg_v=\liegl_{n+1}(\CC)\times\liegl_n(\CC)$, the real Lie
algebra of $G$. The isomorphism $\lieg_v\otimes_\RR\CC\to\lieg_v\times\lieg_v$,
$X\otimes z\mapsto(zX,z\overline{X})$, transforms $\theta$ into $(A,B)\mapsto(-B^t,-A^t)$. Hence
$\liek=\{(A,-A^t)\}$, the $\theta$-stable Borel subalgebras of $\lieg$ are exactly the
$$
\lieq\;=\;\lieb\times\lieb^t,
$$
with $\lieb\subseteq\lieg_v$ a Borel subalgebra, and $\lieq\cap\liek$ is the image of $\lieb$ under
$A\mapsto(A,-A^t)$. The subalgebra $\lieh_v=\liegl_n(\CC)$, embedded via $X\mapsto(\diag(X,0),X)$, is
stable under transposition, so that
$$
\lieq\cap\lieh\;=\;(\lieb\cap\lieh_v)\times(\lieb\cap\lieh_v)^t,
\qquad
\lieq\cap\liel\;\cong\;\lieb\cap\lieh_v.
$$
As $\dim\lieb+\dim\lieh_v=(n+1)^2+n^2=\dim\lieg_v$, condition \eqref{ind:eq:transversalityborel} is
therefore equivalent to $\lieq\cap\liel=0$, and it says that $\lieb$ lies in the open orbit of
$\GL_n(\CC)$ on the flag variety of $\lieg_v$. Such $\lieb$ exist: let $\lieb'\subseteq\liegl_{n+1}(\CC)$
be the stabilizer of the flag $V_1\subset\cdots\subset V_n$ with
$V_k=\langle e_1+e_{n+1},\dots,e_k+e_{n+1}\rangle$, and $\lieb''\subseteq\liegl_n(\CC)$ the lower
triangular Borel subalgebra. If $X\in(\lieb'\times\lieb'')\cap\lieh_v$, then $X$ is lower triangular
and $Xe_k\in V_k\cap\CC^n=\{\sum_{j\leq k}a_je_j\mid\sum_ja_j=0\}$ for $1\leq k\leq n$; since
$Xe_k\in\langle e_k,\dots,e_n\rangle$, this forces $Xe_k=0$, whence $X=0$. At a complex place we
take $\lieq=\lieb\times\lieb^t$ with $\lieb$ in the open orbit. No $\theta$-stable Borel subalgebra
containing the diagonal Cartan subalgebra satisfies \eqref{ind:eq:transversalityborel}, as it contains the
diagonal of $\lieh_v$.

\subsubsection{The Levi pair and the modules}\label{ind:sec:rslevi}

In both cases $\liec:=\lieq\cap\overline\lieq$ is a $\theta$-stable Cartan subalgebra, and we write
$\lieu$ for the nilpotent radical of $\lieq$; then
$\lieq\cap\liek=(\liec\cap\liek)\oplus(\lieu\cap\liek)$ is a Borel subalgebra of $\liek$. Writing
$K=K_{n+1}\times K_n$ and $\liec=\liec_{n+1}\times\liec_n$ accordingly, we set
$$
C_m\;:=\;Z_{K_m}(\liec_m),\qquad C\;:=\;C_{n+1}\times C_n.
$$
As $C$ centralizes $\liec$, it normalizes $\lieq$, and $(\lieq,C)$ is a $\theta$-stable parabolic
pair with $\Lie(C)_\CC=\liec\cap\liek$.

\begin{remark}\label{ind:rmk:choiceofC}
At a complex place $K$ is connected, and $C$ is a maximal torus of $K$. At a real place, if $m$ is
even then $C_m\subseteq K_m^0$, and if $m$ is odd then $C_m$ meets every connected component of
$K_m=\Oo(m)$. Indeed, an element of $\Oo(m)$ centralizing $\liec_m$ preserves its eigenlines, hence
acts on each block $\{a,a+1\}$ by an element of $\Oo(2)$ commuting with
$\left(\begin{smallmatrix}0&i\\-i&0\end{smallmatrix}\right)$, i.\,e.\ by a rotation, and, for $m$ odd,
by $\pm1$ on $e_1$; so $C_m\cong\SO(2)^{\lfloor m/2\rfloor}$ for $m$ even and
$C_m\cong\SO(2)^{\lfloor m/2\rfloor}\times\Oo(1)$ for $m$ odd. Exactly one of $n+1$, $n$ is even, and
writing $m_0$ for it,
\begin{equation}
K/CK^0\;\cong\;\pi_0(K_{m_0})\;\cong\;\{\pm1\}
\label{ind:eq:ckzeroindex}
\end{equation}
at a real place, via the determinant on the factor $K_{m_0}$. In particular $C$ does not meet every
connected component of $K$ at a real place, and Theorem \ref{ind:thm:nonvanishing} does not apply to
$(\lieg,K)$ there; it applies to $(\lieg,CK^0)$.
\end{remark}

\begin{lemma}\label{ind:lem:LCK}
At every archimedean place $L\cdot CK^0=K$.
\end{lemma}

\begin{proof}
At a complex place $K$ is connected. At a real place, by \eqref{ind:eq:ckzeroindex} it suffices that
$\det$ on the factor $K_{m_0}$ takes the value $-1$ on $L=\Oo(n)$, embedded via
$l\mapsto(\diag(l,1),l)$. If $m_0=n$ this is $\det l$; if $m_0=n+1$ it is $\det\diag(l,1)=\det l$.
\end{proof}

Let $M(\mu)$ be an irreducible finite-dimensional representation of $G$ which is the restriction of
an algebraic representation of the complexification of $G$, and let $\mu$ be its highest weight with
respect to $\lieq$. As $C$ normalizes $\lieq$, it acts on the line $H^0(\lieu;M(\mu))$, which is
therefore a character of the pair $(\lieq,C)$ with trivial action of $\lieu$; we denote it by $\mu$
again. Put $S_\lieq=\dim\lieu\cap\liek$ and consider the inclusions of pairs
$$
i_{\overline\lieq}:(\overline{\lieq},C)\to(\lieg,C),\quad
i_\lieg:(\lieg,C)\to(\lieg,K),\quad
i_\lieg^\circ:(\lieg,C)\to(\lieg,CK^0).
$$
For the associated Bernstein functors we have the relation
$P_{i_\lieg}=\ind_{CK^0}^K\circ\,P_{i_\lieg^\circ}$, $\ind_{CK^0}^K$ being the Bernstein functor of
the inclusion of the open subgroup $CK^0$ of finite index; it is exact, and $P_{i_\lieg^\circ}$
sends projectives to projectives, so that the Grothendieck spectral sequence degenerates and gives a
natural isomorphism
\begin{equation}
L_qP_{i_\lieg}\;=\;\ind_{CK^0}^K\circ\,L_qP_{i_\lieg^\circ}
\label{ind:eq:gammacomposition}
\end{equation}
in every degree $q$. We define
$$
A_\lieq(\mu)\;:=\;L_{S_\lieq}P_{i_\lieg\circ i_{\overline\lieq}}\left(\mu\otimes\textstyle\bigwedge^{\dim\lieu}\lieu\right),
\qquad
A_\lieq^\circ(\mu)\;:=\;L_{S_\lieq}P_{i_\lieg^\circ\circ i_{\overline\lieq}}\left(\mu\otimes\textstyle\bigwedge^{\dim\lieu}\lieu\right).
$$
Then $A_\lieq^\circ(\mu)$ is a $(\lieg,CK^0)$-submodule of $A_\lieq(\mu)$, and by
\eqref{ind:eq:gammacomposition}
\begin{equation}
A_\lieq(\mu)\;=\;\ind_{CK^0}^{K}A_\lieq^\circ(\mu)\;=\;\bigoplus_{\gamma}\gamma\, A_\lieq^\circ(\mu),
\label{ind:eq:aqintermediateinduction}
\end{equation}
$\gamma$ running through a system of representatives of $K/CK^0$. This is the module $V$ of the
datum of section~\ref{ind:sec:datum} in the Rankin--Selberg case. If the archimedean component of a
cuspidal automorphic representation of $\GL_{n+1}\times\GL_n$ has non-zero relative Lie algebra
cohomology with coefficients in $M(\mu)^\vee$, its Harish-Chandra module is of the form
$A_{\lieq'}(\lambda)$ for a $\theta$-stable parabolic subalgebra $\lieq'$ by
\cite{voganzuckerman1984}. That $\lieq'$ may be taken to be a Borel subalgebra uses in addition the
genericity of the archimedean components of cuspidal representations, and at a real place the
module is then $A_\lieq(\mu)$ up to a twist by a character of $\pi_0(G)$, which relative Lie
algebra cohomology for $(\lieg,K^0)$ does not detect. This is the situation of interest.

We formulate the hypothesis under which the analytic results of this paper are proved.
\begin{itemize}
\item[(T)] At each archimedean place $v$ under consideration the two factors of $A_\lieq(\mu)_v$ are irreducible
and essentially tempered, and have non-zero $(\lieg,K^0)$-cohomology with coefficients in the corresponding
factor of $M(\mu)^\vee$.
\end{itemize}
By the above, (T) holds if $A_\lieq(\mu)$, or its twist by a character of $\pi_0(G)$, is the Harish-Chandra
module of the archimedean component of a cuspidal automorphic representation which is cohomological with respect
to $M(\mu)^\vee$ \cite[Lemme 4.9]{clozel1990}; the twist does not change the restriction to $(\lieg,K^0)$. We do
not use (T) in sections~\ref{ind:sec:inducedimage} and \ref{ind:sec:nonvanishing}, except in Corollary
\ref{ind:cor:Ncases}\,(a),\,(b) and in the comparison with \cite{multone} following it.

The bottom layer is
$$
B_\lieq(\mu)\;:=\;L_{S_\lieq}P_{i_\liek\circ i_{\overline\lieq\cap\liek}}\left(\mu\otimes\textstyle\bigwedge^{\dim\lieu}\lieu\right)
\;\subseteq\;A_\lieq(\mu),
$$
embedded by the bottom layer map of section~\ref{ind:sec:bottomlayer}, $i_\liek$ denoting the inclusion
$(\liek,C)\to(\liek,K)$. As in the non-compact case we introduce the intermediate module
$$
B_{\lieq}^\circ(\mu)\;:=\;L_{S_\lieq}P_{i_\liek^\circ\circ i_{\overline\lieq\cap\liek}}\left(\mu\otimes\textstyle\bigwedge^{\dim\lieu}\lieu\right)
\;\subseteq\;A_{\lieq}^\circ(\mu),
$$
$i_\liek^\circ$ denoting the inclusion $(\liek,C)\to(\liek,CK^0)$. As $C$ meets every component of
$CK^0$, Theorem \ref{ind:thm:borelbottweil} applies to $B_\lieq^\circ(\mu)$ (Proposition
\ref{ind:prop:ktypeweight} below). The restriction to $K^0$ of an irreducible $(\liek,CK^0)$-module is irreducible, since $CK^0$ is the
product of $K^0$ and a central subgroup of order dividing $2$. At a complex place $K$ is connected;
at a real place this central subgroup is generated by $-{\bf 1}_m$ on the factor $K_m$ with $m$ odd,
which is central of determinant $-1$ and lies in $C_m$ by Remark \ref{ind:rmk:choiceofC}.
Again by \eqref{ind:eq:gammacomposition}, for the pair $(\liek,K)$,
\begin{equation}
B_\lieq(\mu)\;=\;\ind_{CK^0}^{K}B_\lieq^\circ(\mu),
\label{ind:eq:bqintermediateinduction}
\end{equation}
the decomposition of $B_\lieq(\mu)$ into $CK^0$-isotypic pieces.

We determine the highest weight of $B_\lieq^\circ(\mu)$. For the dominance hypothesis of Theorem \ref{ind:thm:borelbottweil} we need the following
lemma, which we formulate for an arbitrary $\theta$-stable parabolic subalgebra.

\begin{lemma}\label{ind:lem:rhodominant}
Let $\lieg$ be a complex reductive Lie algebra with an involution $\theta$, $\lieg=\liek\oplus\lies$ the
decomposition into eigenspaces, $\lieq'=\liel'\oplus\lieu'$ a $\theta$-stable parabolic subalgebra and
$\liet\subseteq\liel'\cap\liek$ a Cartan subalgebra of $\liek$. Let $2\rho(\lieu'\cap\lies)$ be the sum of the
weights of $\liet$ on $\lieu'\cap\lies$, counted with multiplicity. Then
$2\rho(\lieu'\cap\lies)(H_\alpha)\geq0$ for every $\alpha\in\Delta(\lieu'\cap\liek,\liet)$, $H_\alpha\in\liet$
denoting the coroot.
\end{lemma}

\begin{proof}
Let $\alpha\in\Delta(\lieu'\cap\liek,\liet)$. As $\liet$ is a Cartan subalgebra of $\liek$, the root space
$\liek_\alpha$ is a line, and it lies in $\lieu'\cap\liek$, which is $\liet$-stable. Let $(E,H_\alpha,F)$ be an
$\liesl_2$-triple with $E\in\liek_\alpha$, $F\in\liek_{-\alpha}$. As $[\liek,\lies]\subseteq\lies$, the space
$\lies$ is a finite-dimensional module for this triple; writing $\lies_j$ for the eigenspace of $\ad H_\alpha$
with eigenvalue $j\in\ZZ$, the map $(\ad E)^j:\lies_{-j}\to\lies_j$ is bijective for $j>0$. The space
$U:=\lieu'\cap\lies$ is stable under $\ad\liet$, as $\liet\subseteq\liel'$, and under $\ad E$, as
$[\lieu',\lieu']\subseteq\lieu'$. So $U=\bigoplus_jU_j$ with $U_j=U\cap\lies_j$, and $(\ad E)^j$ maps $U_{-j}$
injectively into $U_j$. Hence
$$
2\rho(\lieu'\cap\lies)(H_\alpha)\;=\;\tr(\ad H_\alpha|_U)\;=\;\sum_{j>0}j\,(\dim U_j-\dim U_{-j})\;\geq\;0.
$$
\end{proof}

\begin{proposition}\label{ind:prop:ktypeweight}
At every archimedean place and for every $\mu$ the module $B_\lieq^\circ(\mu)$ is non-zero and
irreducible, its restriction to $K^0$ is irreducible, and the highest weight of $B_\lieq^\circ(\mu)|_{K^0}$
with respect to the Borel subalgebra $\lieq\cap\liek$ of $\liek$ is
\begin{equation}
\mu_K\;:=\;\mu|_{\liec\cap\liek}+2\rho(\lieu\cap\lies),
\label{ind:eq:ktypeweight}
\end{equation}
$2\rho(\lieu\cap\lies)$ denoting the sum of the weights of $\liec\cap\liek$ on
$\lieu\cap\lies\cong\lieu/\lieu\cap\liek$, counted with multiplicity.
\end{proposition}

\begin{proof}
Put $\liet:=\liec\cap\liek$, a Cartan subalgebra of $\liek$, as $\lieq\cap\liek=\liet\oplus(\lieu\cap\liek)$ is a
Borel subalgebra of $\liek$. We apply Theorem \ref{ind:thm:borelbottweil} to the compact group $CK^0$,
whose components $C$ meets, with
$$
\lieq_K\;:=\;\overline\lieq\cap\liek\;=\;\liet\oplus(\overline\lieu\cap\liek),\qquad
\liec_K\;=\;\liet\;=\;\Lie(C)_\CC,\qquad\lieb\;=\;\lieq_K,
$$
and $S=\dim\overline\lieu\cap\liek=S_\lieq$; $C$ normalizes $\overline\lieq$, as it centralizes $\liec$. As
$\lieu$ is $\theta$-stable and $C\subseteq K$, we have $\lieu=(\lieu\cap\liek)\oplus(\lieu\cap\lies)$ as
$C$-modules, and an invariant non-degenerate symmetric bilinear form on $\liek$ identifies
$\lieu\cap\liek$ with the dual of $\overline\lieu\cap\liek$ as a $C$-module. Let $Z$ be the dual of the
character $\mu\otimes\bigwedge^{\rm top}(\lieu\cap\lies)$ of $C$, a one-dimensional $(\liet,C)$-module of weight
$-\lambda$, where $\lambda:=\mu|_\liet+2\rho(\lieu\cap\lies)$. Then
$$
\mu\otimes\textstyle\bigwedge^{\dim\lieu}\lieu\;\cong\;\mu\otimes\bigwedge^{\rm top}(\lieu\cap\lies)\otimes
\bigwedge^{S}(\lieu\cap\liek)\;\cong\;\big(Z\otimes\bigwedge^S(\overline\lieu\cap\liek)\big)^\vee
$$
as $C$-modules, and as $(\overline\lieq\cap\liek,C)$-modules the left hand side is
$\mathcal F_p\big(Z\otimes\bigwedge^S(\overline\lieu\cap\liek)\big)^\vee$, since
$\overline\lieu\cap\liek=[\liet,\overline\lieu\cap\liek]$ acts by zero on every one-dimensional
$\overline\lieq\cap\liek$-module.

The roots of $\liet$ in $\overline\lieu\cap\liek$ are the negatives of those in $\lieu\cap\liek$. So $Z$ is
$\lieb$-dominant if and only if $\lambda(H_\alpha)\geq0$ for every $\alpha\in\Delta(\lieu\cap\liek,\liet)$. This
holds for $2\rho(\lieu\cap\lies)$ by Lemma \ref{ind:lem:rhodominant}, applied to $\lieq$ and $\liet$. It holds for
$\mu|_\liet$, the weight of the line $H^0(\lieu;M(\mu))$: this line is annihilated by $\lieu\cap\liek$, so that it
is spanned by a highest weight vector for $\lieq\cap\liek$ of the finite-dimensional $\liek$-module $M(\mu)$.
Hence Theorem \ref{ind:thm:borelbottweil} applies: $B_\lieq^\circ(\mu)$ is non-zero and irreducible, and
$H_0(\overline\lieu\cap\liek;B_\lieq^\circ(\mu))\cong Z^\vee$ is of weight $\lambda$. Its restriction to $K^0$ is
irreducible, as said above. For an irreducible finite-dimensional $\liek$-module $W$ with highest weight
space $W^{\rm top}$ with respect to $\lieq\cap\liek$ we have $W=W^{\rm top}\oplus(\overline\lieu\cap\liek)W$,
so that $H_0(\overline\lieu\cap\liek;W)$ is of the highest weight. Hence $\mu_K=\lambda$.
\end{proof}

For finitely many archimedean places $v$ one takes the products of the data above; then
$A_\lieq(\mu)=\bigotimes_vA_{\lieq_v}(\mu_v)$ and $B_\lieq(\mu)=\bigotimes_vB_{\lieq_v}(\mu_v)$.
The characters $\psi$ of $H$ entering the functionals are those attached to quasi-characters
$\chi$ of $H$, $\psi=\chi^{-1}$; they are introduced with the Rankin--Selberg functional in section
\ref{ind:sec:rsfunctional}.

\subsection{Quasi-characters and the Rankin--Selberg functional}\label{ind:sec:rsfunctional}

We keep the Rankin--Selberg datum of section~\ref{ind:sec:rsdatum} at one archimedean place $v$.
Every continuous character of $H=\GL_n(F_v)$ factors through the determinant, as
$[H,H]=\SL_n(F_v)$. A {\em quasi-character} of $H$ is a character of the form
$$
\chi\;=\;(\sgn^\delta\circ\det)\otimes|\det|_v^{s},\qquad\delta\in\{0,1\},\;s\in\CC,
$$
with $\delta=0$ if $F_v=\CC$; in particular a quasi-character is trivial on $\U(n)$ at a complex
place. The {\em connected component} of $\chi$ is the set of the $\chi_s:=\chi\otimes|\det|_v^s$,
$s\in\CC$; all of them have the same restriction to $L$. To $\chi$ we attach the one-dimensional
$(\lieh,L)$-module
$$
Y\;=\;\psi\;:=\;\chi^{-1},
$$
and we write $\psi_s=\chi_s^{-1}$ and $\varepsilon=\psi|_L=\psi_s|_L$. For finitely many places one takes
the exterior products, with one and the same $s$ at all places. The functional $\eta_{\lieh,0}$ of
section~\ref{ind:sec:etaconstruction} for the data of section~\ref{ind:sec:rsdatum}, with
$\liep=\lieh$, $D=L$, $X=\mu\otimes\bigwedge^{\dim\lieu}\lieu$, $Y=\psi_s$ and a fixed seed, is
denoted $\eta_s$.

\begin{lemma}\label{ind:lem:rsfairrange}
For the data of section~\ref{ind:sec:rsdatum}, $X=\mu\otimes\bigwedge^{\dim\lieu}\lieu$ and every
quasi-character $\chi$, the fair range hypothesis of Theorem \ref{ind:thm:nonvanishing} is
satisfied: $X\otimes\bigwedge^{\dim\lieu}\overline\lieu$ has its infinitesimal character in the
good range, hence in the fair range.
\end{lemma}

\begin{proof}
As $\lieq$ is a Borel subalgebra, $\liec$ is a Cartan subalgebra, and the infinitesimal
character of the one-dimensional $\liec$-module $X\otimes\bigwedge^{\dim\lieu}\overline\lieu$
is its weight, which is $\mu$, the weights $2\rho(\lieu)$ of $\bigwedge^{\dim\lieu}\lieu$ and
$-2\rho(\lieu)$ of $\bigwedge^{\dim\lieu}\overline\lieu$ cancelling. As $\mu$ is the highest
weight of $M(\mu)$ with respect to $\lieq$, $\langle\mu,\alpha^\vee\rangle$ is a non-negative
integer for every $\alpha\in\Delta(\lieu,\liec)$, and $\langle\rho(\lieu),\alpha^\vee\rangle\geq1$,
$\rho(\lieu)$ being the half sum of the positive roots of the positive system
$\Delta(\lieu,\liec)$. So $\langle\mu+\rho(\lieu),\alpha^\vee\rangle\geq1$, and $\langle\mu+\rho(\lieu),\alpha\rangle$
is a positive multiple of it for an invariant form which is positive definite on the real span of
the roots. This is the good range, which is contained in the fair range by the remark preceding
Theorem \ref{ind:thm:nonvanishing}.
\end{proof}

\begin{lemma}\label{ind:lem:etapolynomial}
Let $\chi$ be a quasi-character and $\eta_s$ the functional $\eta_{\lieh,0}$ attached to
$\chi_s$ and a fixed seed. Then for every $v\in A_\lieq(\mu)\otimes D_\liek^*$ the function
$s\mapsto\eta_s(v)$ is a polynomial, and the restriction of $\eta_s$ to the bottom layer is
$\eta_{\liel,0}$, which does not depend on $s$.
\end{lemma}

\begin{proof}
The line underlying $Y=\psi_s$ does not depend on $s$, and we regard the $\eta_s$ as linear forms with
values in one complex line. By \eqref{ind:eq:transversalityborel}, $\lieg=\lieh\oplus\overline\lieq$, so
that $U(\lieg)=U(\lieh)\otimes U(\overline\lieq)$ and every element of
$U(\lieg)\otimes_{U(\overline\lieq)}X$ is a sum of elements $l\otimes x$ with $l\in U(\lieh)$. In the formula of Proposition \ref{ind:prop:expliciteta}, the source complex depends only on $X$,
$\lieq$ and $K$, so that $v$ has a single $C$-invariant representative for all $s$. The factor $f|_L$
acts on $Y$ through $\psi_s|_L=\varepsilon$, and the seed $\eta_{\lieq\cap\liep}$ (which is a
$C\cap L$-map, since $\lieq\cap\lieh=0$) depends only on $\varepsilon$. Thus $s$ enters only through
the action of $l\in U(\lieh)$ on $Y$, which is a polynomial in $s$ because the differential of
$\psi_s$ is affine in $s$. This proves the first assertion. By Proposition \ref{ind:prop:bottomlayer} the restriction of
$\eta_s$ to the bottom layer is $\eta_{\liel,0}$, which is constructed from $X$ and
$Y|_{(\liel,L)}=\varepsilon$ alone.
\end{proof}

Since $\eta_{\liel,0}$ depends only on $\varepsilon$, the non-vanishing of $\eta_s$ on the bottom layer
depends only on the connected component of $\chi$.

We turn to the archimedean Rankin--Selberg integrals of Jacquet \cite{jacquet2009}, which provide the
continuous functionals. We use one fact from the literature.
\begin{itemize}
\item[(D)] Every irreducible cohomological essentially tempered $(\lieg,K)$-module of $\GL_m(\RR)$ or
$\GL_m(\CC)$ is the space of $K$-finite vectors of an irreducible induced representation
$I_{\varsigma,u}$ in the sense of \cite[\S2, following (2.3)]{jacquet2009}, with all $u_i$ equal.
\end{itemize}
Indeed, the irreducible tempered representations of $\GL_m(\RR)$ are the irreducible constituents of
the representations unitarily induced from discrete series of $\GL_2(\RR)$ and unitary characters of
$\GL_1(\RR)$, and these induced representations are irreducible \cite[\S2, Theorem 1, p.~400, and
p.~401]{knapp1994}. For $\GL_m(\CC)$ see \cite[\S4, Theorem 4, p.~405]{knapp1994}; for the irreducibility see \cite[\S2, after Lemma 2.5]{jacquet2009}, where an $I_{\varsigma,u}$ whose Langlands
quotient is generic is shown to be irreducible. The infinitesimal character of a cohomological representation is regular and
integral up to the central twist, so that at a real place at most one factor $\GL_1$ occurs, and the
essentially tempered representation is such an induced representation twisted by $|\det|^t$, i.\,e.\
all $u_i$ equal $t$. The inducing data are given explicitly in the proof of Lemme 3.14 of
\cite{clozel1990}, pp.~114--120.

Let $\tau$ be a finite-dimensional semisimple representation of the Weil group $W_{F_v}$,
$L(s,\tau)$ its $L$-factor, and $\mathcal L(\tau)$ the space of \cite[\S2, before (2.4)]{jacquet2009}: the
meromorphic functions $f$ such that $f/L(\cdot,\tau)$ is entire and $Pf$ is bounded in
$A\leq{\rm Re}\,s\leq B$ for every polynomial $P$ and all $A<B$ such that $P\,L(\cdot,\tau)$ is
holomorphic there, with the seminorms $\mu_{P,A,B}(f)=\sup_{A\leq{\rm Re}\,s\leq B}|P(s)f(s)|$.

\begin{lemma}\label{ind:lem:Levaluation}
For $s_0\in\CC$ the map $e_{s_0}:f\mapsto(f/L(\cdot,\tau))(s_0)$ is a continuous linear form on
$\mathcal L(\tau)$.
\end{lemma}

\begin{proof}
$L(s,\tau)$ is a finite product of exponentials and of factors $\Gamma(s/2+a)$, $\Gamma(s+a)$
\cite[\S16]{jacquet2009}; it has no zeros, and its poles are discrete, with real parts
bounded above. Choose $A<{\rm Re}\,s_0<B$. Finitely many poles lie in the closed strip $A\leq{\rm
Re}\,s\leq B$; let $P$ be the product of the $(s-\varrho)^{m_\varrho}$ over these poles $\varrho$,
$m_\varrho$ the order of $\varrho$. Then $P\,L(\cdot,\tau)$ is holomorphic and without zeros on the
closed strip. For $f\in\mathcal L(\tau)$ write $f=h\,L(\cdot,\tau)$ with $h$ entire; then
$h(s_0)=(Pf)(s_0)/(P\,L(\cdot,\tau))(s_0)$, so that
$|e_{s_0}(f)|\leq|(P\,L(\cdot,\tau))(s_0)|^{-1}\mu_{P,A,B}(f)$.
\end{proof}

Fix the standard additive character $\vartheta$ of $F_v$ \cite[\S2, before Theorem 2.7]{jacquet2009}.
It is needed for (c) below, since Proposition 8.1 of
loc.\ cit.\ (\S8.4) is proved by an induction with standard Schwartz functions; the choice is free. For a continuous character $\xi$ of $F_v^\times$ and a
representation $\sigma$ of $\GL_n(F_v)$ let $\sigma^\xi=\sigma\otimes(\xi\circ\det)$, on the same space.

\begin{lemma}\label{ind:lem:rsfunctional}
Let $\pi$, $\sigma$ be irreducible essentially tempered Casselman--Wallach representations of
$\GL_{n+1}(F_v)$ and $\GL_n(F_v)$ which are irreducible induced representations $I_{\varsigma,u}$,
$I_{\varsigma',u'}$ in the sense of \cite{jacquet2009}, with all $u_i$ equal and all $u'_j$ equal, $V$ the
space of $K$-finite vectors of $\pi\hat\otimes\sigma$, and $\psi=\omega\circ\det$ a continuous character
of $H$. Let $\xi$ be a continuous character of $F_v^\times$ and $s_0\in\CC$ with
$\xi^{-1}|\cdot|_v^{\frac12-s_0}=\omega$, and put $\psi^\xi_s=(\xi^{-1}|\cdot|_v^{\frac12-s})\circ\det$, so that
$\psi=\psi^\xi_{s_0}$. Then the linear form $\Lambda_\psi$ on $\pi\hat\otimes\sigma$ defined in
\eqref{ind:eq:rsfunctional} below is continuous, and:
\begin{itemize}
\item[(a)] $\Lambda_\psi(hx)=\psi(h)\Lambda_\psi(x)$ for $h\in H$ and $x\in\pi\hat\otimes\sigma$;
\item[(b)] there is $x_1\in V$, depending on $\xi$ only, with $\Lambda_\psi(x_1)=1$;
\item[(c)] for $x\in V$, $s\mapsto\Lambda_{\psi^\xi_s}(x)$ is a polynomial, $\Lambda_{\psi^\xi_s}$ being
formed with the same $\xi$.
\end{itemize}
\end{lemma}

\begin{proof}
Write $\xi=\xi_0|\cdot|_v^t$ with $t\in\CC$, and $\xi_0\in\{1,\sgn\}$ at a real place, $\xi_0$ unitary at a complex place. The map $f\mapsto f\cdot(\xi\circ\det)$ is a topological
isomorphism of $I_{\varsigma',u'}$ onto the representation induced from the twists by $\xi\circ\det$ of the
inducing data, and the twist of a discrete series of $\GL_2(\RR)$ or of a unitary character by
$\xi_0\circ\det$ is again such a representation, as
$D_k\otimes\sgn\cong D_k$ for the discrete series $D_k$ of $\GL_2(\RR)$. So $\sigma^\xi\cong
I_{\varsigma'\otimes\xi_0,u'+t}$ is again an irreducible induced representation. Fix a $\vartheta$-form
$\lambda$ on $\pi$ and a $\bar\vartheta$-form $\lambda'$ on $\sigma$ \cite[\S2, before (2.4)]{jacquet2009}; they exist,
and are unique up to scalars, for every $u$, $u'$ (loc.\ cit., \S2, following (2.3)), so that $\pi$, $\sigma$ are
generic. As $\xi\circ\det$ is trivial on the unipotent upper triangular matrices, $\lambda'$ is a
$\bar\vartheta$-form on $\sigma^\xi$, and its Whittaker functions are the $\xi(\det g)W_{f'}(g)$. For
$x\in\pi\hat\otimes\sigma$ put $W^\xi_x(g,g')=(\lambda\otimes\lambda')\big((\pi(g)\otimes\sigma^\xi(g'))x\big)$
and
$$
\Psi(s,W^\xi_x)\;=\;\int_{N_n\backslash\GL_n(F_v)}W^\xi_x(\diag(g,1),g)\,|\det g|_v^{s-\frac12}\,dg,
$$
the integral (2.4) of loc.\ cit., which is defined on $\pi\hat\otimes\sigma$ with the properties stated
in Theorems 2.1 and 2.3 of loc.\ cit.\ (for the completed tensor product see the paragraph following Theorem 2.3 there). Put
\begin{equation}
\Lambda_\psi(x)\;=\;e_{s_0}\big(\Psi(\cdot,W^\xi_x)\big)\;=\;\frac{\Psi(s,W^\xi_x)}{L(s,\pi\times\sigma^\xi)}\Big|_{s=s_0},
\label{ind:eq:rsfunctional}
\end{equation}
$L(s,\pi\times\sigma^\xi)$ the $L$-factor of loc.\ cit.\ attached to the inducing data of $\pi$ and of
$\sigma^\xi$.

{\em Continuity.} By \cite[Theorem 2.3\,(i)]{jacquet2009} the bilinear map
$(f,f')\mapsto\Psi(s,W_f,W^\xi_{f'})$ from $I_{\varsigma,u}\times I_{\varsigma'\otimes\xi_0,u'+t}$ to
$\mathcal L(\tau)$, $\tau$ the representation of $W_{F_v}$ attached to $\pi$ and $\sigma^\xi$, is
continuous. It therefore defines a continuous linear map on the completed projective tensor product,
which is $x\mapsto\Psi(\cdot,W^\xi_x)$; that the two continuity statements amount to the same is noted in
loc.\ cit., \S15. Lemma \ref{ind:lem:Levaluation} gives the continuity of $\Lambda_\psi$.

(a) For pure tensors $x$ and ${\rm Re}\,s$ large the integral converges absolutely
\cite[Theorem 2.1\,(i)]{jacquet2009}. The measure on $N_n\backslash\GL_n(F_v)$ being right invariant, the
substitution $g\mapsto gh^{-1}$ gives $\Psi(s,W^\xi_{h\cdot_\xi x})=|\det h|_v^{\frac12-s}\Psi(s,W^\xi_x)$,
where $h\cdot_\xi x$ denotes the action of $h$ through $\pi\otimes\sigma^\xi$. Both sides are holomorphic
multiples of the $L$-factor (loc.\ cit., Theorem 2.1\,(ii)), so the identity holds for all $s$; we divide
by the $L$-factor and evaluate at $s_0$. The action of $h$ through $\pi\otimes\sigma$ is $\xi(\det h)^{-1}$
times its action through $\pi\otimes\sigma^\xi$, so that
$\Lambda_\psi(hx)=\xi(\det h)^{-1}|\det h|_v^{\frac12-s_0}\Lambda_\psi(x)=\psi(h)\Lambda_\psi(x)$ for the
finite sums of pure tensors. These are dense, and both sides are continuous in $x$, $H$ acting
continuously on $\pi\hat\otimes\sigma$.

(b) $\pi$ and $\sigma^\xi$ are irreducible induced representations, so by \cite[Theorem
2.7\,(i)]{jacquet2009}, for the pair $(\GL_{n+1},\GL_n)$, there is a $K$-finite $f$ in the algebraic
tensor product of $I_{\varsigma,u}$ and $I_{\varsigma'\otimes\xi_0,u'+t}$ with
$\Psi(s,W^\xi_f)=L(s,\pi\times\sigma^\xi)$. As $\xi\circ\det$ restricts to a character of $K_n$,
$K$-finiteness for $\pi\otimes\sigma^\xi$ and for $\pi\otimes\sigma$ agree; so $x_1=f\in V$, and
$\Lambda_\psi(x_1)=1$ for every $s_0$.

(c) For $x\in V$, by the proof of Theorem 2.7 in \cite[\S15]{jacquet2009}, through Lemma 2.5
(the irreducible induced representations are closed subrepresentations of principal series) and
Proposition 8.1 of loc.\ cit., $\Psi(s,W^\xi_x)=P_x(s)\,L(s,\pi\times\sigma^\xi)$ with a polynomial $P_x$;
so $\Lambda_{\psi^\xi_s}(x)=P_x(s)$. In Proposition 8.1 and in \S15 the exponents are real and ordered. Here all $u_i$ equal some $a+i\tau_0$ and all $u'_j+t$ equal some $a'+i\tau'_0$, with
$a,a',\tau_0,\tau'_0$ real. Hence $\pi=\pi_a\otimes|\det|_v^{i\tau_0}$ and
$\sigma^\xi=\sigma^\xi_{a'}\otimes|\det|_v^{i\tau'_0}$ with real exponents, and the exponents of
the principal series of \S15 are real and can be ordered as there. Since
$|\det\diag(g,1)|=|\det g|$, we have
$\Psi(s,W\cdot|\det|_v^{i\tau_0},W'\cdot|\det|_v^{i\tau'_0})=\Psi(s+i\tau_0+i\tau'_0,W,W')$ and
$L(s,\pi\times\sigma^\xi)=L(s+i\tau_0+i\tau'_0,\pi_a\times\sigma^\xi_{a'})$. Polynomiality for real
exponents therefore gives it in general, with $P_x$ replaced by $P_x(\cdot+i\tau_0+i\tau'_0)$.
\end{proof}

Instead of (b), Theorem 2.6\,(i) of loc.\ cit., which needs only the ordering of the real parts of the
exponents, gives $x\in\pi\hat\otimes\sigma$ with $\Psi(s,W^\xi_x)=L(s,\pi\times\sigma^\xi)$; then
$\Lambda_\psi\neq0$, and $\Lambda_\psi|_V\neq0$ by density.

For a quasi-character $\chi$ we take $\xi=\chi|\cdot|_v^{\frac12}$, regarded as a character of
$F_v^\times$; then $\psi^\xi_s=\chi_s^{-1}=\psi_s$, and we write $\Lambda_s:=\Lambda_{\psi_s}$. By (D) the lemma applies to $V=A_\lieq(\mu)$ under (T) of section~\ref{ind:sec:rslevi}. For every
$s\in\CC$, $\Lambda_s$ is then a non-zero continuous $H$-equivariant functional $V^\infty\to\psi_s$.
In addition, $s\mapsto\Lambda_s(x)$ is a polynomial for every $x\in V$, and $\Lambda_s(x_1)=1$ for
all $s$. The same holds for finitely many places, with
$V^\infty=\hat\bigotimes_vV_v^\infty$ and the tensor product of the local functionals
\eqref{ind:eq:tensorglobalization}. In the terminology of \cite[section~\xnum{mult:sec:hypothesesA}{5.6}]{multone}, $\Lambda_0$
is an instance of (An) and $(\psi_s,\Lambda_s)_s$ one of (An$'$).

The bottom layer generates modulo every character in the smallest non-trivial case at a real place.
This is a theorem of Kasten and Schmidt, and we record why.

\begin{proposition}[after Kasten--Schmidt]\label{ind:prop:kastenschmidt}
Let $F_v=\RR$, $n=2$, and let $V=\pi\otimes\sigma$ with $\pi$ an irreducible cohomological
$(\liegl_3,\Oo(3))$-module and $\sigma$ a discrete series $(\liegl_2,\Oo(2))$-module, such that the minimal $\SO(3)$-type $D_a$ of $\pi$ and the minimal $\SO(2)$-types
$D_{\pm b}$ of $\sigma$, in the notation of \cite[\S4.1, \S4.4]{kastenschmidt2008}, satisfy $a>b\geq2$, each of
multiplicity one, and
$B=D_a\otimes(D_b\oplus D_{-b})$. Then $V=B+W_\psi(V)$ for every continuous character $\psi$ of $H$, i.\,e.\
restriction $\Hom_{\lieh,L}(V,\psi)\to\Hom_L(B,\psi|_L)$ is injective.
\end{proposition}

\begin{proof}
Let $\lambda\in\Hom_{\lieh,L^0}(V,\psi)$ vanish on $B$. The character $\psi$ factors through the
determinant, so that it is trivial on $L^0=\SO(2)$ and $d\psi$ vanishes on $\liesl_2$. Hence the
pairing $\langle r,s\rangle=\lambda(r\otimes s)$ on $\pi\times\sigma$ is $(\liesl_2,\SO(2))$-equivariant and
satisfies $\langle Xr,s\rangle+\langle r,Xs\rangle=d\psi(X)\langle r,s\rangle$ for $X\in\liegl_2$; it is weakly
equivariant in the sense of \cite[Definition 4.1]{kastenschmidt2008}, with $c=d\psi$. By
\cite[Theorem 4.4]{kastenschmidt2008} a non-trivial such pairing is non-trivial on $D_a\times D_{\pm b}$.
Hence $\lambda=0$. The proof of loc.\ cit., Theorem 4.4 and Proposition 4.5, uses the Whittaker models
only through the irreducibility of $\pi$ and $\sigma$ and the multiplicity one of their minimal $K$-types
\cite[Remark, p.~247]{kastenschmidt2008}, so that it applies to $V$ as it stands; and it holds for an
arbitrary scalar $c(X)$, i.\,e.\ for every $\psi$. So
$\Hom_{\lieh,L^0}(V,\psi)\to\Hom_{L^0}(B,\psi)$ is injective, and with it the restriction of this map to
the subspace $\Hom_{\lieh,L}(V,\psi)$, which takes values in $\Hom_L(B,\psi|_L)$. This is equivalent to
$V=B+W_\psi(V)$ (section~\ref{ind:sec:datum}).
\end{proof}

Assume that $\mu$ satisfies (T) of section \ref{ind:sec:rslevi}, that $V=A_\lieq(\mu)$ and that its bottom layer $B_\lieq(\mu)$ is $D_a\otimes(D_b\oplus D_{-b})$ (this identification is
not proved here, see the comment below). Let $\mu$ be such that, at a real place with $n=2$, the highest weights of the two factors of $A_\lieq(\mu)$
satisfy the interlacing condition of \cite[\S4.4]{kastenschmidt2008} (the existence of a pair of weights
$\mu_3\leq-(\nu_1+j)\leq\mu_2\leq-(\nu_2+j)\leq\mu_1$ for some $j$, in the notation there); then the minimal $K$-types
satisfy $a>b\geq2$ \cite[p.~240]{kastenschmidt2008}, and the bottom layer $B_\lieq(\mu)$ is the tensor
product of the minimal $K$-types, each of multiplicity one. For finitely many real places Lemma
\ref{ind:lem:localglobal} gives $V=B+W_\psi(V)$ for every continuous character $\psi$ of $H$. With Lemma
\ref{ind:lem:rsfunctional}, the restriction map of Proposition \ref{ind:prop:kastenschmidt} is
then injective with non-zero source, for every quasi-character.

\section{The Hodge filtration and the geometric realization}\label{ind:sec:realization}

For general $G$, we establish the properties of the Hodge filtration of the modules $\Gamma(\mathcal X_\lieq,i_*\Mm)$
attached to a closed $K_\CC$-orbit and identify them with $A_\lieq(\lambda)$ as $(\lieg,K^0)$-modules. From this we
obtain the description of the irreducible cohomological essentially tempered representations of $\GL_m(\RR)$ and
$\GL_m(\CC)$ in Corollary \ref{ind:cor:R1R2}. The filtration is the Hodge filtration of the $\D$-module on the closed $K_\CC$-orbit
whose global sections are the representation. In section~\ref{ind:sec:rsweights} we compute the weights in the
Rankin--Selberg case.

\subsection{The Hodge filtration on a closed orbit}\label{ind:sec:hodge}

Let $G_\CC$ be a connected reductive group over $\CC$, $\theta$ a holomorphic involution of $G_\CC$, and
$G\subseteq G_\CC$ a real form of Harish-Chandra class, stable under $\theta$, on which $\theta$ is a Cartan
involution. Let $K=G^\theta$, let $K_\CC$ be its complexification in $G_\CC$ with identity component $K^0_\CC$, and write
$\lieg=\liek\oplus\lies$. Fix a non-degenerate invariant symmetric bilinear form $\langle\cdot,\cdot\rangle$ on
$\lieg$ which is $\theta$-invariant (the Killing form on $[\lieg,\lieg]$ plus a $\theta$-invariant non-degenerate
form on the centre $\liez$); then $\liek\perp\lies$, and we identify $\lies$ with $\lies^*$. Let
$\liet\subseteq\liek$ be a Cartan subalgebra, and let $\liec=Z_\lieg(\liet)=\liet\oplus\liea$ be the corresponding
$\theta$-stable fundamental Cartan subalgebra. Choose $\xi\in\liet$ on which all roots of $(\lieg,\liec)$ take real
values, and let $\lieq=\liel_\lieq\oplus\lieu$ be the sum of the eigenspaces of $\ad\xi$ with non-negative
eigenvalues, where $\lieu$ is the sum of those with positive eigenvalues. Then $\lieq$ is a $\theta$-stable
parabolic subalgebra with $\liec\subseteq\liel_\lieq$, and we write $L_\lieq=N_G(\lieq)$ (not to be confused with
$L=H\cap K$). For $\xi$ regular, $\lieq=\lieb$ is a $\theta$-stable Borel subalgebra
containing $\liec$, and $L_\lieb\cap K=Z_K(\liec)$ is the compact Levi group $C$ of sections
\ref{ind:sec:etaconstruction} and~\ref{ind:sec:rslevi}. We write $\Delta(\lieu\cap\liek)$ and $\Delta(\lieu\cap\lies)$ for the multisets of $\liet$-weights of
$\lieu\cap\liek$ and $\lieu\cap\lies$ (all of them non-zero, since they are positive on $\xi$), and
$2\rho(\lieu\cap\liek)$ and $2\rho(\lieu\cap\lies)$ for their sums. We also write $\Delta(\liel_\lieq\cap\liek)$
for the roots of $(\liel_\lieq\cap\liek,\liet)$, that is, the roots of $\liek$ orthogonal to $\xi$. We fix a
positive system $\Delta_K^+$ of $(\liek,\liet)$ containing $\Delta(\lieu\cap\liek)$, so that $\xi$ is
$\Delta_K^+$-dominant and $\Delta_K^+$ is the disjoint union of $\Delta(\lieu\cap\liek)$ and
$\Delta^+(\liel_\lieq\cap\liek)=\Delta_K^+\cap\Delta(\liel_\lieq\cap\liek)$. Let $\rho_K$ be the half sum of
$\Delta_K^+$, and let $w_{0,K}$ be the longest element of $W(\liek,\liet)$.

Let $\mathcal X_\lieq$ be the variety of parabolic subalgebras of $\lieg$ conjugate to $\lieq$ under
$\Int(\lieg)$, $x\in\mathcal X_\lieq$ the point $\lieq$, $P_K=N_{K_\CC}(\lieq)$ its stabilizer in $K_\CC$, and
$Q_\lieq=K_\CC\cdot x\cong K_\CC/P_K$, $Q^0_\lieq=K^0_\CC\cdot x$. The Lie algebra of $P_K$ is the normalizer $\liek\cap\lieq$ of $\lieq$ in $\liek$, which is a parabolic subalgebra
of $\liek$. Since parabolic subgroups are their own normalizers, $P_K\cap K^0_\CC$ is the parabolic subgroup
$P^0_K$ of $K^0_\CC$ with this Lie algebra. Thus $Q^0_\lieq\cong K^0_\CC/P^0_K$ is a partial flag variety of
$K^0_\CC$, and $Q_\lieq$ is the finite union of its translates and a smooth closed subvariety of
$\mathcal X_\lieq$. We also have $P_K\cap K=L_\lieq\cap K$. Let
$K_1\subseteq K$ be the stabilizer of $Q^0_\lieq$; it contains $K^0$, and $K$ permutes the components of
$Q_\lieq$ transitively, with stabilizer $K_1$. For $\lieq=\lieb$, $\mathcal X_\lieb=\mathcal X_\lieg$ is the flag
variety and $Q_\lieb$ is the closed $K_\CC$-orbit of the flag variety. As $\lieq$ is
$\theta$-stable, $\liek+\lieq=\liek\oplus(\lies\cap\lieq)$, so that
$$
T_xQ_\lieq=\liek/(\liek\cap\lieq),\qquad N_\lieq:=N_{Q_\lieq/\mathcal X_\lieq},\quad N_{\lieq,x}=\lies/(\lies\cap\lieq),
\qquad c:=\mathrm{codim}\,Q_\lieq=\dim(\lieu\cap\lies).
$$
With respect to $\langle\cdot,\cdot\rangle$, we have $\lieq^\perp=\lieu$. For $y\in Q_\lieq$, writing $\lieq_y$ for
the parabolic subalgebra $y$ and $\lieu_y$ for its nilpotent radical, we therefore have
$(\liek+\lieq_y)^\perp=\lies\cap\lieu_y$, so the conormal bundle $\mathcal Y_\lieq=T^*_{Q_\lieq}\mathcal X_\lieq$ is
the subbundle of $Q_\lieq\times\lies$ with fibres $\lies\cap\lieu_y$. For the projection
$\pr:\mathcal Y_\lieq\to Q_\lieq$, we have $\pr_*\OO_{\mathcal Y_\lieq}=S(N_\lieq)$. Hence, for a
$K_\CC$-equivariant line bundle $\Ll$ on $Q_\lieq$,
$$
\Gamma(\mathcal Y_\lieq,\pr^*\Ll)\;=\;\bigoplus_{r\geq0}\Gamma(Q_\lieq,\Ll\otimes S^rN_\lieq)
$$
is a graded $(S(\lies),K_\CC)$-module, where $S(\lies)$ acts through $\mathcal Y_\lieq\to\lies$, i.\,e.\ through
$\lies\otimes\OO_{Q_\lieq}\to N_\lieq$.

For a character $\kappa$ of $P_K$, trivial on its unipotent radical, we write $\Ll_\nu$ for the
$K_\CC$-equivariant line bundle $K_\CC\times^{P_K}\CC_\kappa$, where $-\nu$ is the differential of $\kappa$ on
$\liet$; so the fibre of $\Ll_\nu$ at $x$ has the literal weight $-\nu$, and $\nu$ is orthogonal to
$\Delta(\liel_\lieq\cap\liek)$. The bundle $\Ll_\nu$ depends on $\kappa$, not only on $\nu$, when $K$ is
disconnected; we keep $\kappa$ in the notation only where it matters. By the Borel--Weil theorem for
$K^0_\CC/P^0_K$ \cite[II.2.6, II.4.6, II.5.6]{jantzen2003}, $\Gamma(Q^0_\lieq,\Ll_\nu)\neq0$ if and only if
$\nu$ is $\Delta_K^+$-dominant, and then it is the irreducible $K^0$-module $V_{-w_{0,K}\nu}$ of highest
weight $-w_{0,K}\nu$. By \cite[II.4.4 and the remark following its proof]{jantzen2003}, $\Ll_\nu$ is ample
on $Q^0_\lieq$ if and only if $\langle\nu,\alpha^\vee\rangle>0$ for every simple root $\alpha$ of $\Delta_K^+$ not in
$\Delta(\liel_\lieq\cap\liek)$. The tangent bundle and the normal bundle are
$K_\CC\times^{P_K}(\liek/(\liek\cap\lieq))$ and $K_\CC\times^{P_K}(\lies/(\lies\cap\lieq))$, with $\liet$-weights
$-\Delta(\lieu\cap\liek)$ and $-\Delta(\lieu\cap\lies)$ on the fibres at $x$; hence
\begin{equation}
\omega_{Q_\lieq}=\Ll_{-2\rho(\lieu\cap\liek)},\qquad\det N_\lieq=\Ll_{2\rho(\lieu\cap\lies)},
\label{ind:eq:canonicalbundles}
\end{equation}
with the characters $\det$ of the coadjoint, resp.\ the adjoint, action of $P_K$ on these fibres. The
weight $2\rho(\lieu\cap\liek)$ is orthogonal to $\Delta(\liel_\lieq\cap\liek)$, the Weyl group of
$\liel_\lieq\cap\liek$ permuting $\Delta(\lieu\cap\liek)$.

The data consist of an $\Int(\lieg)$-homogeneous twisted sheaf of differential operators $\D$ on
$\mathcal X_\lieq$, with structure map $\Psi:U(\lieg)\to\Gamma(\mathcal X_\lieq,\D)$, and an irreducible
$K_\CC$-homogeneous $\D|_{Q_\lieq}$-connection $\Mm$ on $Q_\lieq$ of rank one, where $K_\CC$ acts on $\D$ through
$K_\CC\to\Int(\lieg)$. The underlying line bundle of $\Mm$ is $\Ll_\lambda=K_\CC\times^{P_K}\CC_{\kappa_\lambda}$
for a character $\kappa_\lambda$ of $P_K$ and a weight $\lambda$ of $\liet$ orthogonal to
$\Delta(\liel_\lieq\cap\liek)$; the fibre of $\Mm$ at $x$ has the literal weight $-\lambda$ on $\liet$. (For
$\lieq=\lieb$, every irreducible $K_\CC$-homogeneous connection on $Q_\lieb$ has rank one, because the quotient of
$P_K$ by its unipotent radical is abelian; for $\lieq\neq\lieb$, having rank one is an assumption.) Let
$i:Q_\lieq\to\mathcal X_\lieq$ be the inclusion, put $\mathcal N=i_*\Mm$, and let
$\mathcal J\subseteq\OO_{\mathcal X_\lieq}$ be the ideal of $Q_\lieq$. Let $F_\bullet\D$ be the filtration of $\D$
by order and $\sigma_k:F_k\D\to S^kT_{\mathcal X_\lieq}$ the principal symbol, so that
$\mathrm{gr}\,\D=\varpi_*\OO_{T^*\mathcal X_\lieq}$ for the projection
$\varpi:T^*\mathcal X_\lieq\to\mathcal X_\lieq$. Put
$$
\mathcal N^{\mathcal J}=\{t\in\mathcal N:\mathcal Jt=0\},\qquad F_{c+k}\mathcal N=F_k\D\cdot\mathcal N^{\mathcal J}\quad(k\geq0),
\qquad F_p\mathcal N=0\quad(p<c),
$$
and
$$
\pi=\Gamma(\mathcal X_\lieq,\mathcal N),\qquad F^H_p\pi=\Gamma(\mathcal X_\lieq,F_p\mathcal N),\qquad
\mu_K=\lambda+2\rho(\lieu\cap\lies),\qquad\Ll_{\mu_K}=\Ll_\lambda\otimes\det N_\lieq.
$$
For $\lieq=\lieb$ this is the Hodge filtration of $\pi$ in the sense of Davis and Vilonen
\cite{davisvilonenunitary}: the Hodge filtration of $\Mm$ is concentrated in one degree, and the Hodge
filtration of its direct image under a closed immersion is $F_\bullet\mathcal N$ \cite[\S5]{davisvilonen}. We
use only the definition. We consider the conditions
\begin{itemize}
\item[(K-amp)] $\langle\lambda+2\rho(\lieu\cap\liek),\alpha^\vee\rangle>0$ for every $\alpha\in\Delta(\lieu\cap\liek)$;
\item[(Out)] for every $k\in K\smallsetminus K_1$ the $K^0$-modules $\Gamma(Q^0_\lieq,\Ll_{\mu_K})$ and
$\Gamma(k\cdot Q^0_\lieq,\Ll_{\mu_K})$ are not isomorphic.
\end{itemize}
By the criterion above, (K-amp) holds if and only if $\Ll_{\lambda+2\rho(\lieu\cap\liek)}$ is ample on
$Q^0_\lieq$; it suffices to require it for the simple roots of $\Delta_K^+$ in $\Delta(\lieu\cap\liek)$, as
$\lambda+2\rho(\lieu\cap\liek)$ is orthogonal to $\Delta(\liel_\lieq\cap\liek)$. The $K^0$-module
$\Gamma(k\cdot Q^0_\lieq,\Ll_{\mu_K})$ is the conjugate of $\Gamma(Q^0_\lieq,\Ll_{\mu_K})$ by $k$; (Out) is void if
$K=K_1$, in particular if $K$ is connected.

\begin{theorem}\label{ind:thm:hodge}
Let the data be as above.
\begin{itemize}
\item[(i)] $F^H_\bullet\pi$ is an exhaustive $K_\CC$-stable filtration of $\pi$, with
$\lieg F^H_p\pi\subseteq F^H_{p+1}\pi$ and $\liek F^H_p\pi\subseteq F^H_p\pi$; $F^H_p\pi=0$ for $p<c$, and
$F^H_c\pi=\Gamma(Q_\lieq,\Ll_{\mu_K})$. As a $K$-module, $F^H_c\pi$ is induced from the $K_1$-module
$\Gamma(Q^0_\lieq,\Ll_{\mu_K})$. Moreover $\mathrm{gr}_{c+\bullet}\mathcal N\cong(\varpi|_{\mathcal Y_\lieq})_*\pr^*\Ll_{\mu_K}$
as graded modules over $\mathrm{gr}\,\D$.
\item[(ii)] Under \textup{(K-amp)}, $\mathrm{gr}^H_p\pi=\Gamma(\mathcal X_\lieq,\mathrm{gr}_p\mathcal N)$ for every $p$, and
there is an isomorphism
$$
\mathrm{gr}^H_{c+\bullet}\pi\;\cong\;\Gamma(\mathcal Y_\lieq,\pr^*\Ll_{\mu_K})\;=\;\bigoplus_{r\geq0}\Gamma(Q_\lieq,\Ll_{\mu_K}\otimes S^rN_\lieq)
$$
of graded $(S(\lies),K_\CC)$-modules,
$S(\lies)$ acting on the left by principal symbols.
\item[(iii)] Under \textup{(K-amp)}, $H^i(Q_\lieq,\Ll_{\mu_K}\otimes S^rN_\lieq)=0$ for all $i>0$ and all $r\geq0$. Hence
$H^i(\mathcal X_\lieq,F_p\mathcal N)=0$ and $H^i(\mathcal X_\lieq,\mathcal N)=0$ for all $i>0$ and all $p$.
\item[(iv)] If $\mu_K$ is $\Delta_K^+$-dominant, $\Gamma(Q^0_\lieq,\Ll_{\mu_K})$ is the irreducible $K^0$-module
$V_{-w_{0,K}\mu_K}$; otherwise $F^H_c\pi=0$. If $\mu_K$ is $\Delta_K^+$-dominant and \textup{(Out)} holds,
$F^H_c\pi$ is an irreducible $K$-module.
\end{itemize}
\end{theorem}

\begin{proof}
We write $N=N_\lieq$, and proceed in six steps.

{\em Step 1: symbols.} For $\zeta\in\lieg$, $\Psi(\zeta)\in\Gamma(\mathcal X_\lieq,F_1\D)$, and its principal symbol
is the vector field $(\zeta_{\mathcal X_\lieq}f)(y)=\frac{d}{dt}f(\exp(-t\zeta)y)|_{t=0}$: for a homogeneous
twisted sheaf of differential operators this is part of the definition, and for the sheaf of differential
operators on a $G_\CC$-equivariant line bundle it is the Leibniz rule $[\Psi(\zeta),f]=\zeta_{\mathcal
X_\lieq}f$ \cite[(11.1.7), Remark 11.1.1]{hottatakeuchitanisaki}. We identify $T_y\mathcal X_\lieq$ with
$\lieg/\lieq_y$ by $\zeta\mapsto\frac{d}{dt}\exp(t\zeta)y|_{t=0}$, and $T^*_y\mathcal X_\lieq$ with
$\lieq_y^\perp\subseteq\lieg^*$; this defines the moment map $\phi:T^*\mathcal X_\lieq\to\lieg^*$,
$\phi(y,\eta)=\eta$. Under $T_y\mathcal X_\lieq=\lieg/\lieq_y$ the vector $\zeta_{\mathcal X_\lieq}(y)$ is the class of
$-\zeta$, and the function on $T^*\mathcal X_\lieq$ defined by a vector field $u$ is
$(y,\eta)\mapsto\langle\eta,u(y)\rangle$. Hence, as a function on $T^*\mathcal X_\lieq$,
$\sigma_1(\Psi(\zeta))=-\phi^*\zeta$. For $\zeta\in\liek$ the vector field $\zeta_{\mathcal X_\lieq}$ is tangent to
the $K_\CC$-orbit $Q_\lieq$. The restriction of $\phi$ to $\mathcal Y_\lieq$ is the inclusion
$\mathcal Y_\lieq\subseteq Q_\lieq\times\lies$ followed by the projection, as $(\mathcal Y_\lieq)_y=(\liek+\lieq_y)^\perp$.

{\em Step 2: the bottom piece.} Let $U\subseteq\mathcal X_\lieq$ be open, with functions
$y_1,\dots,y_c,x_1,\dots,x_d$ on $U$ such that the $dy_j,dx_i$ form a basis of $\Omega^1_U$ and
$y_1,\dots,y_c$ generate $\mathcal J|_U$, and let $\partial_{y_j},\partial_{x_i}$ be the dual basis of $T_U$; such
$U$ cover $Q_\lieq$, as $Q_\lieq$ is smooth, and we may assume $\D|_U\cong\D_U$. An isomorphism of twisted
sheaves of differential operators is the identity on $\OO$, so it respects $F_\bullet$ and $\sigma$, both being
defined by commutators with $\OO$; and
$F_k\D_U=\bigoplus_{|\alpha|+|\beta|\leq k}\OO_U\partial_x^\alpha\partial_y^\beta$. By the definition of the direct
image through the transfer bimodule
$\D_{\mathcal X_\lieq\leftarrow Q_\lieq}=i^{-1}(\D_{\mathcal X_\lieq}\otimes\omega_{\mathcal X_\lieq}^{-1})\otimes_{i^{-1}\OO_{\mathcal X_\lieq}}\omega_{Q_\lieq}$
\cite[Definition 1.3.3, Lemma 1.3.4]{hottatakeuchitanisaki} and its local description
\cite[Example 1.3.5, (1.3.2)]{hottatakeuchitanisaki},
$$
\mathcal N|_U\;=\;\bigoplus_{\beta\in\NN^c}\partial_y^\beta\,\big(\omega_{Q_\lieq/\mathcal X_\lieq}\otimes\Mm\big)|_U,
\qquad\omega_{Q_\lieq/\mathcal X_\lieq}=\omega_{Q_\lieq}\otimes i^*\omega_{\mathcal X_\lieq}^{-1}=\det N,
$$
the summand $\beta=0$ being the image of the canonical map $i_*(\omega_{Q_\lieq/\mathcal X_\lieq}\otimes\Mm)\to\mathcal N$
defined by $1\in\D$, which is $K_\CC$-equivariant. As $y_j\partial_y^\beta t=-\beta_j\partial_y^{\beta-e_j}t$ for $t$ in
the summand $\beta=0$, the latter is $\mathcal N^{\mathcal J}$. Hence $\mathcal N^{\mathcal J}=i_*(\Mm\otimes\det N)$,
$K_\CC$-equivariantly; its line bundle is $\Ll_\lambda\otimes\det N=\Ll_{\mu_K}$ by
\eqref{ind:eq:canonicalbundles}. Moreover $\mathcal N|_U=\bigoplus_\beta\partial_y^\beta\mathcal N^{\mathcal J}|_U$, which is
also the local form of Kashiwara's equivalence \cite[Theorem 1.6.1 and its proof]{hottatakeuchitanisaki}.

{\em Step 3: the graded sheaf.} The $F_p\mathcal N$ are coherent and $K_\CC$-stable, as $\mathcal J$ and $F_k\D$
are, and $F_k\D\cdot F_p\mathcal N\subseteq F_{p+k}\mathcal N$. On $U$, $\partial_{x_i}$ commutes with the $y_j$ and
preserves $\mathcal N^{\mathcal J}$, and $f\partial_y^\beta t\in\sum_{\beta'\leq\beta}\partial_y^{\beta'}\mathcal N^{\mathcal J}$ for
$f\in\OO_U$, $t\in\mathcal N^{\mathcal J}$. Hence $F_{c+k}\mathcal N|_U=\bigoplus_{|\beta|\leq k}\partial_y^\beta\mathcal N^{\mathcal J}|_U$,
so that the filtration is exhaustive, and $\mathrm{gr}_{c+k}\mathcal N|_U=\bigoplus_{|\beta|=k}\partial_y^\beta\mathcal N^{\mathcal J}|_U$.
Globally, for $k\geq0$ consider
$$
\sigma^{\mathcal N}_k:\;i_*\big(S^kN\otimes\Ll_{\mu_K}\big)\to\mathrm{gr}_{c+k}\mathcal N,\qquad
\bar u_1\cdots\bar u_k\otimes t\;\mapsto\;P_1\cdots P_kt\bmod F_{c+k-1}\mathcal N,
$$
for $P_i\in F_1\D$ with symbols $u_i$, $\bar u_i$ the image of $u_i|_{Q_\lieq}$ in
$N=T_{\mathcal X_\lieq}|_{Q_\lieq}/T_{Q_\lieq}$, and $t\in\mathcal N^{\mathcal J}$. It is well defined: if $\sigma_1(P_i)=0$
then $P_i\in\OO_{\mathcal X_\lieq}$ and the product lies in $F_{k-1}\D$; moving a function past $P_j$ lowers the
order, and $\OO_{\mathcal X_\lieq}$ acts on $\mathcal N^{\mathcal J}$ through $\OO_{Q_\lieq}$, so that the expression is
$\OO$-multilinear modulo $F_{c+k-1}\mathcal N$; it is symmetric, as $[P_i,P_j]\in F_1\D$; and if $u_k$ is tangent
to $Q_\lieq$, then $fP_kt=-u_k(f)t=0$ for $f\in\mathcal J$, so that $P_kt\in\mathcal N^{\mathcal J}$ and the product lies
in $F_{c+k-1}\mathcal N$, and by symmetry this holds for every $i$. It is $K_\CC$-equivariant, being defined by
the equivariant structures alone, and it is bijective, since on $U$ it maps $\bar\partial_y^\beta\otimes t$ to
$\partial_y^\beta t$, the $\bar\partial_{y_j}$ forming a basis of $N$. By construction, for $P\in F_l\D$ the map
$\mathrm{gr}_{c+k}\mathcal N\to\mathrm{gr}_{c+k+l}\mathcal N$ induced by $P$ corresponds to multiplication by the image of
$\sigma_l(P)$ in $S^lN$; in particular $\mathcal J$ acts by $0$ on $\mathrm{gr}\,\mathcal N$. As $\mathcal Y_\lieq$ is the
dual of $N$, $\pr_*\OO_{\mathcal Y_\lieq}=S(N)$, and the restriction of functions from $T^*\mathcal X_\lieq$ to $\mathcal
Y_\lieq$ is induced by $T_{\mathcal X_\lieq}|_{Q_\lieq}\to N$, this says
$\mathrm{gr}_{c+\bullet}\mathcal N\cong(\varpi|_{\mathcal Y_\lieq})_*\pr^*\Ll_{\mu_K}$ as a graded module over
$\mathrm{gr}\,\D=\varpi_*\OO_{T^*\mathcal X_\lieq}$. This is the last assertion of (i).

{\em Step 4: vanishing.} Let $A=\Ll_{\mu_K}\otimes\omega_{Q_\lieq}^{-1}\otimes\det N^{-1}$. By
\eqref{ind:eq:canonicalbundles}, $A=\Ll_{\lambda+2\rho(\lieu\cap\liek)}$, and by (K-amp) $A$ is ample on
$Q^0_\lieq$; for $k\in K$, translation by $k$ is an isomorphism $Q^0_\lieq\to k\cdot Q^0_\lieq$ carrying $A$ to $A$,
$A$ being $K_\CC$-equivariant, so that $A$ is ample on $Q_\lieq$. If $c=0$, then $N=0$, and
$H^i(Q_\lieq,\Ll_{\mu_K})=H^i(Q_\lieq,\omega_{Q_\lieq}\otimes A)=0$ for $i>0$ by the Kodaira vanishing theorem. If
$c\geq1$, let $\varpi_N:P=\PP(N)=\mathrm{Proj}\,\Sym N\to Q_\lieq$, so that $\varpi_{N*}\OO_P(r)=S^rN$ and
$R^j\varpi_{N*}\OO_P(r)=0$ for $j>0$, $r\geq0$, and, by the relative Euler sequence,
$\omega_P=\varpi_N^*(\omega_{Q_\lieq}\otimes\det N)\otimes\OO_P(-c)$. Hence
$$
H^i(Q_\lieq,\Ll_{\mu_K}\otimes S^rN)\;=\;H^i(Q_\lieq,\omega_{Q_\lieq}\otimes\det N\otimes A\otimes S^rN)
\;=\;H^i\big(P,\omega_P\otimes\OO_P(r+c)\otimes\varpi_N^*A\big).
$$
The surjection $\lies\otimes\OO_{Q_\lieq}\to N$ gives a closed immersion $P\to Q_\lieq\times\PP(\lies)$, $\OO_P(1)$
being the restriction of $\OO_{\PP(\lies)}(1)$; so $\OO_P(1)\otimes\varpi_N^*A$, the restriction of
$A\boxtimes\OO(1)$, is ample, and as $\OO_P(1)$ is generated by global sections and $r+c\geq1$, so is
$\OO_P(r+c)\otimes\varpi_N^*A$. As $P$ is smooth and projective, the Kodaira vanishing theorem
\cite[III, Remark 7.15]{hartshorne1977}, \cite[Theorem 4.2.1]{lazarsfeld2004} gives the first assertion of
(iii). The second follows by induction on $p$ from the exact sequences
$0\to F_{p-1}\mathcal N\to F_p\mathcal N\to\mathrm{gr}_p\mathcal N\to0$, as $\mathrm{gr}_{c+r}\mathcal N=i_*(\Ll_{\mu_K}\otimes S^rN)$
by Step 3, and $\mathcal X_\lieq$ being noetherian, cohomology commutes with the filtered union $\mathcal
N=\bigcup_pF_p\mathcal N$.

{\em Step 5: global sections.} By the left exactness of $\Gamma$, the $F^H_p\pi$ form an increasing
filtration of $\pi$, which is exhaustive, $\mathcal X_\lieq$ being noetherian, so that $\Gamma$ commutes with the
filtered union. It is $K_\CC$-stable by Step 3, and $\lieg F^H_p\pi\subseteq F^H_{p+1}\pi$ by Step 1. For
$\zeta\in\liek$, $\zeta_{\mathcal X_\lieq}$ is tangent to $Q_\lieq$, so that by Step 3 the map
$\mathrm{gr}_p\mathcal N\to\mathrm{gr}_{p+1}\mathcal N$ induced by $\Psi(\zeta)$ is zero, i.\,e.\
$\Psi(\zeta)F_p\mathcal N\subseteq F_p\mathcal N$. By Step 2, $F^H_c\pi=\Gamma(Q_\lieq,\Ll_{\mu_K})$, the direct sum of
the $\Gamma(k\cdot Q^0_\lieq,\Ll_{\mu_K})$ over $k\in K/K_1$, which is the $K$-module induced from the $K_1$-module
$\Gamma(Q^0_\lieq,\Ll_{\mu_K})$. This proves (i). Under (K-amp), by (iii) the sequences
$0\to F^H_{p-1}\pi\to F^H_p\pi\to\Gamma(\mathcal X_\lieq,\mathrm{gr}_p\mathcal N)\to0$ are exact, which is the first
assertion of (ii). By the Borel--Weil theorem $\Gamma(Q^0_\lieq,\Ll_{\mu_K})$ is $0$ unless $\mu_K$ is
$\Delta_K^+$-dominant, and then it is $V_{-w_{0,K}\mu_K}$, irreducible under $K^0$. Under (Out) the summands
$\Gamma(k\cdot Q^0_\lieq,\Ll_{\mu_K})$, $k\in K/K_1$, are then pairwise non-isomorphic irreducible $K^0$-modules, the
summands for $k$ and $k'$ differing by the conjugation by $k$ of the pair for $k^{-1}k'\notin K_1$. A non-zero
$K$-submodule of $F^H_c\pi$ is a sum of some of them and stable under $K$, which permutes them transitively; so it
is $F^H_c\pi$. This is (iv).

{\em Step 6: $S(\lies)$-linearity.} Under (K-amp), Steps 3 and 5 give an isomorphism of graded
$K_\CC$-modules $\Phi:\mathrm{gr}^H_{c+\bullet}\pi\to\bigoplus_r\Gamma(Q_\lieq,\Ll_{\mu_K}\otimes S^rN)=\Gamma(\mathcal
Y_\lieq,\pr^*\Ll_{\mu_K})$. By (i), $[\lies,\lies]\subseteq\liek$ maps $F^H_p\pi$ into $F^H_p\pi$, so that $S(\lies)$
acts on $\mathrm{gr}^H\pi$ by principal symbols. For $\zeta\in\lieg$ and $v\in F^H_p\pi$ the class of $\Psi(\zeta)v$
in $\mathrm{gr}^H_{p+1}\pi$ is the image of the class of $v$ under the map $\mathrm{gr}_p\mathcal N\to\mathrm{gr}_{p+1}\mathcal
N$ induced by $\Psi(\zeta)$, which by Steps 1 and 3 is multiplication by the restriction to $\mathcal Y_\lieq$ of
$-\phi^*\zeta$. For $\zeta\in\lies$, as $\liek\perp\lies$, the restriction of $\phi^*\zeta$ to $\mathcal Y_\lieq\subseteq
Q_\lieq\times\lies$ is $(y,\eta)\mapsto\langle\zeta,\eta\rangle$, i.\,e.\ the action of $\zeta$ through $\mathcal
Y_\lieq\to\lies$. Hence $\Phi(\zeta w)=-\zeta\,\Phi(w)$, and $\Phi'=(-1)^r\Phi$ on $\mathrm{gr}^H_{c+r}\pi$ is
$S(\lies)$-linear; it is $K_\CC$-equivariant, as $\Phi$ is and the sign is a scalar in each degree. This is
(ii).
\end{proof}

The sign in Step 6 depends only on the conventions for $\Psi$ and $\phi$; for any choice the graded modules are
isomorphic. Steps 1--3 hold for every closed $K_\CC$-orbit and every twist. In Step 4 the bundle $A$ is
ample, and the vanishing is Griffiths' vanishing theorem for the globally generated bundle $N$ and the ample
line bundle $A$. The range of (K-amp) is described by the following two lemmas.

\begin{lemma}\label{ind:lem:kampsimple}
For every simple root $\alpha$ of $\Delta_K^+$ in $\Delta(\lieu\cap\liek)$,
$\langle2\rho(\lieu\cap\liek),\alpha^\vee\rangle\geq2$. In particular \textup{(K-amp)} holds if
$\langle\lambda,\alpha^\vee\rangle\geq-1$ for these $\alpha$, and if $\lambda$ is $\Delta_K^+$-dominant.
\end{lemma}

\begin{proof}
We have $2\rho(\lieu\cap\liek)=2\rho_K-2\rho(\liel_\lieq\cap\liek)$ and $\langle2\rho_K,\alpha^\vee\rangle=2$. A root
$\beta\in\Delta^+(\liel_\lieq\cap\liek)$ is a non-negative integral combination of simple roots of $\Delta_K^+$; as
$\langle\beta,\xi\rangle=0$ and $\xi$ is $\Delta_K^+$-dominant, only simple roots orthogonal to $\xi$ occur, hence not
$\alpha$, as $\langle\alpha,\xi\rangle>0$. So $\langle\beta,\alpha^\vee\rangle\leq0$, and
$\langle2\rho(\liel_\lieq\cap\liek),\alpha^\vee\rangle\leq0$. The last assertions follow, as $\lambda$, being the weight
of a character of $P^0_K$, is integral, and as (K-amp) needs only to be checked on these $\alpha$.
\end{proof}

\begin{lemma}\label{ind:lem:rhonkdominant}
$2\rho(\lieu\cap\lies)$ is $\Delta_K^+$-dominant.
\end{lemma}

\begin{proof}
Let $\alpha$ be a simple root of $\Delta_K^+$. If $\alpha\in\Delta(\liel_\lieq\cap\liek)$, the reflection $s_\alpha$ lies in
the Weyl group of $\liel_\lieq\cap\liek$, which permutes $\Delta(\lieu\cap\lies)$, $\liel_\lieq\cap\liek$ normalizing
$\lieu\cap\lies$; so $\langle2\rho(\lieu\cap\lies),\alpha^\vee\rangle=0$. Otherwise $\alpha\in\Delta(\lieu\cap\liek)$ and
$\langle\alpha,\xi\rangle>0$. Decompose $\lies$ under the subalgebra $\liet+\liesl_2(\alpha)\subseteq\liek$ into irreducible
summands; the $\liet$-weights of a summand form a string $\nu,\nu+\alpha,\dots,\nu+k\alpha$ with
$\langle\nu,\alpha^\vee\rangle=-k$, each with the same multiplicity. Along the string $\langle\cdot,\xi\rangle$ increases,
so that the weights of the string occurring in $\lieu\cap\lies$, those positive on $\xi$, are
$\nu+j\alpha,\dots,\nu+k\alpha$ for some $j$, and their pairings with $\alpha^\vee$ add up to
$\sum_{i=j}^k(2i-k)=j(k-j+1)\geq0$. As $\Delta(\lieu\cap\lies)$ is the union of these segments,
$\langle2\rho(\lieu\cap\lies),\alpha^\vee\rangle\geq0$.
\end{proof}

We say that $\lambda$ is {\em admissible} if it is the restriction to $\liet$ of the differential, denoted
$\lambda$ on $\liec\cap\lieg'$, of a one-dimensional unitary representation of $L_\lieq$, with $\langle\lambda,\alpha\rangle\geq0$ for
every root $\alpha$ of $\liec$ in $\lieu$ \cite[(5.1)]{voganzuckerman1984}, and $\lambda|_{\liea\cap[\lieg,\lieg]}=0$.
The group $L_\lieq$ need not be connected, whereas the group $L$ of \cite{voganzuckerman1984} is connected;
unitarity on all of $L_\lieq$ is a stronger condition, which suffices for what follows. Since every $\liet$-weight of $\lieu\cap\liek$ is the restriction of a root of $\liec$ in $\lieu$, an admissible
$\lambda$ is dominant for $\Delta(\lieu\cap\liek)$. By Lemmas \ref{ind:lem:kampsimple} and
\ref{ind:lem:rhonkdominant}, it follows that (K-amp) holds and $\mu_K=\lambda+2\rho(\lieu\cap\lies)$ is
$\Delta_K^+$-dominant, so Theorem \ref{ind:thm:hodge}\,(i)--(iv) applies with $F^H_c\pi\neq0$. In particular it applies to every $\lieq$ and every $\lambda$ for which
$A_\lieq(\lambda)$ has non-zero cohomology with coefficients \cite[Theorems 5.5, 5.6]{voganzuckerman1984}.

\subsection{The geometric realization}\label{ind:sec:geometricrealization}

We prove that for an integral twist the modules $\pi$ of section~\ref{ind:sec:hodge} are irreducible and that
their components are the modules $A_\lieq(\lambda)$. From the theory of $\D$-modules, the proof uses only the equivalence of Beilinson and Bernstein for integral
regular antidominant twists and Kashiwara's equivalence, both in the form of \cite{hottatakeuchitanisaki}. From
representation theory, it uses only the characterization of $A_\lieq(\lambda)$ in
\cite[Theorem 5.3]{voganzuckerman1984}. Section 5 of loc.\ cit.\ states its results without detailed proofs, and
Theorem 5.3 is proved in the same way as Theorem 2.5 there. The uniqueness in Theorem 2.5 rests on
Proposition 2.8 and Lemma 2.7 there, and hence on \cite[Theorem 3.14]{vogan1979} and the theorem of Casselman and
Osborne \cite{casselmanosborne1975} (for $\lieu$-cohomology, see \cite[Theorem 4.149]{book_knappvogan1995}). We
use Theorem 5.3 as stated. Although loc.\ cit.\ assumes $G$ to be connected and semisimple, Theorem 5.3 is a
statement on $\lieg$-modules with a locally finite action of $\liek$; for $\lieg=\lieg'\oplus\liez$ with
$\lieg'=[\lieg,\lieg]$ and $\liez$ acting by scalars, we apply it to $\lieg'$.

Let $\mathcal X$ be the flag variety, $p:\mathcal X\to\mathcal X_\lieq$ the map sending a Borel subalgebra to the
unique conjugate of $\lieq$ containing it, $\lieb\subseteq\lieq$ a Borel subalgebra containing $\liec$,
$\Delta^+$ the set of roots of $\liec$ in $\lieb$, so that $\Delta(\lieu)\subseteq\Delta^+$, and $\rho$ the half sum of
$\Delta^+$. The centre $\liez=(\liez\cap\liet)\oplus(\liez\cap\liea)$ of $\lieg$ acts on $\mathcal X_\lieq$ by zero
vector fields, so that $\Psi(\liez)\subseteq\Gamma(\mathcal X_\lieq,\OO_{\mathcal X_\lieq})=\CC$, and $\Psi|_\liez\in\liez^*$ is part
of the datum. On $\liez\cap\liet$ it is determined by $\Mm$: the derivative of the action of $K_\CC$ on $\Mm$ is the
action of $\Psi(\liek)$, and $\liez\cap\liet$ fixes every point of $Q_\lieq$ and acts on the fibre at $x$ by $-\lambda$, so
that $\Psi|_{\liez\cap\liet}=-\lambda|_{\liez\cap\liet}$. On $\liez\cap\liea$ it is not determined by $\Mm$. We extend
$\lambda$ to $\liec$ by $\lambda|_{\liea\cap\lieg'}=0$ and $\lambda|_{\liea\cap\liez}=\Psi|_{\liea\cap\liez}$, and say that $\lambda$ is {\em integral} if
$\langle\lambda,\alpha^\vee\rangle\in\ZZ$ for every root $\alpha$ of $(\lieg,\liec)$. By the vanishing part of
\cite[Theorem 5.5]{voganzuckerman1984}, applied to $\lieg'$, this holds whenever $A_\lieq(\lambda)$ has non-zero cohomology
with coefficients in an irreducible finite-dimensional representation $F$: on $\liec\cap\lieg'$, $-\lambda$ is then the
lowest weight of $F$ with respect to a positive system containing $\Delta(\lieu)$, hence a weight of $F$.

Let $\tilde w\in N_{K^0}(\liet)$ represent $w_{0,K}$, let $\lieq'$ be the $\theta$-stable parabolic subalgebra
defined by $-w_{0,K}\xi$, with nilpotent radical $\lieu'=\Ad(\tilde w)\overline\lieu$, and let $\lambda'$ be the
weight with $\lambda'|_\liet=-w_{0,K}\lambda$ and $\lambda'|_\liea=\lambda|_\liea$. Since $w_{0,K}$ fixes
$\liez\cap\liet$ pointwise, we have $\lambda'|_\liez=\Psi|_\liez$; we write $A_{\lieq'}(\lambda')$ for the module
of \cite{voganzuckerman1984} for $\lieg'$, with $\liez$ acting by $\lambda'|_\liez$. Here $\rho'$ is the half sum
of the positive roots for a positive system containing the roots in $\lieu'$, and
$\mu_K'=-w_{0,K}\mu_K=\lambda'|_\liet+2\rho(\lieu'\cap\lies)$, since
$\Delta(\lieu'\cap\lies)=-w_{0,K}\Delta(\lieu\cap\lies)$. If $-w_{0,K}=1$ on $\liet$, then
$(\lieq',\lambda')=(\lieq,\lambda)$. Consider the set of pairs $(\lieq,\lambda)$ consisting of a $\theta$-stable
parabolic subalgebra $\lieq$ containing $\liec$ with $\Delta(\lieu\cap\liek)\subseteq\Delta_K^+$ and an admissible
$\lambda$. The map $(\lieq,\lambda)\mapsto(\lieq',\lambda')$ is a bijection of this set onto itself, and it
preserves integrality.

Let $\lambda$ be admissible and integral. Then $-\lambda$ is an integral character of $\liel_\lieq\cap\lieg'$, and we
write $\Ll_\lieq(-\lambda)$ for the $G'_\CC$-equivariant line bundle on $\mathcal X_\lieq$ with
$p^*\Ll_\lieq(-\lambda)=\Ll(-\lambda)$, where $G'_\CC$ is the simply connected group with Lie algebra $\lieg'$ and
$\Ll(-\lambda)$ is the line bundle of \cite[(11.2.1)]{hottatakeuchitanisaki} on $\mathcal X$. From now on
$\D=\D_{\mathcal X_\lieq}^{\Ll_\lieq(-\lambda)}$ is the sheaf of differential operators on $\Ll_\lieq(-\lambda)$, and its
pull-back to $\mathcal X$ is $\D'=\D_{\mathcal X}^{\Ll(-\lambda)}$. Put
$$
\lambda_0=-(\lambda+\rho)|_{\liec\cap\lieg'},\qquad\mathcal N^0=i_*(\Mm|_{Q^0_\lieq}),\qquad\pi^0=\Gamma(\mathcal X_\lieq,\mathcal N^0).
$$
In the normalization of the Harish-Chandra isomorphism of \cite[(2.9)]{voganzuckerman1984} the character
$\chi_{\lambda_0}$ of the centre of $U(\lieg')$ is $\chi_{\lambda'+\rho'}$, as $\lambda'+\rho'=-w_{0,K}(\lambda+\rho)$ on
$\liec\cap\lieg'$, $w_{0,K}$ being regarded as an element of $W(\lieg,\liec)$.

\begin{theorem}\label{ind:thm:realization}
Let $\lambda$ be admissible and integral.
\begin{itemize}
\item[(i)] $H^i(\mathcal X_\lieq,\mathcal N)=0$ for $i>0$.
\item[(ii)] For every $k\in K$, $k\cdot\pi^0=\Gamma(\mathcal X_\lieq,i_*(\Mm|_{k\cdot Q^0_\lieq}))$ is a non-zero
irreducible $\lieg$-module, on which the centre of $U(\lieg')$ acts by the character $\chi_{\lambda_0}$ of
\cite[(9.4.9)]{hottatakeuchitanisaki} and $\liez$ by scalars, and $\End_\lieg(k\cdot\pi^0)=\CC$. For $k\notin K_1$ the
$\lieg$-modules $\pi^0$ and $k\cdot\pi^0$ are not isomorphic.
\item[(iii)] $\pi^0$ is a $(\lieg,K_1)$-submodule of $\pi$, $\pi=\bigoplus_{k\in K/K_1}k\cdot\pi^0$, the natural map
$\ind_{K_1}^K\pi^0\to\pi$ is an isomorphism, and $\pi$ is an irreducible $(\lieg,K)$-module.
\item[(iv)] As $(\lieg,K^0)$-modules, $\pi^0\cong A_{\lieq'}(\lambda')$.
\end{itemize}
\end{theorem}

The condition (Out) is not needed here. It is needed for the irreducibility of the $K$-module $F^H_c\pi$ in
Theorem \ref{ind:thm:hodge}\,(iv).

\begin{lemma}\label{ind:lem:realizationirreducible}
Let $Z$ be a smooth connected closed subvariety of a smooth variety $W$, $i:Z\to W$ the inclusion, $\Ll$ a line
bundle on $W$, $\D_W^\Ll$ the sheaf of differential operators on $\Ll$, and $\Mm$ a $\D_Z^{\Ll|_Z}$-connection on $Z$
of rank one, i.\,e.\ a $\D_Z^{\Ll|_Z}$-module which is a line bundle; here $\D_Z^{\Ll|_Z}=i^\#\D_W^\Ll$. Then $i_*\Mm$
is a simple object of the category of $\OO_W$-quasi-coherent $\D_W^\Ll$-modules, and its endomorphisms are the
scalars.
\end{lemma}

\begin{proof}
By $\D^\Ll_W=\Ll\otimes\D_W\otimes\Ll^{-1}$ \cite[(11.1.4)]{hottatakeuchitanisaki}, tensoring with $\Ll^{-1}$ is an
equivalence onto the category of $\D_W$-modules, compatible with restriction to $Z$ and with $i_*$; so we may
assume $\Ll=\OO_W$. By Kashiwara's equivalence \cite[Theorem 1.6.1]{hottatakeuchitanisaki}, a quasi-coherent
sub-$\D_W$-module of $i_*\Mm$, being supported on $Z$, is $i_*\Mm'$ for a quasi-coherent sub-$\D_Z$-module $\Mm'$ of
$\Mm$, and $\End(i_*\Mm)=\End(\Mm)$. As $\Mm$ is coherent over $\OO_Z$, so are $\Mm'$ and $\Mm/\Mm'$, and both are
locally free by \cite[Theorem 1.4.10]{hottatakeuchitanisaki}. Their ranks add up to one, and $Z$ is connected; so
$\Mm'=0$ or $\Mm'=\Mm$. An endomorphism of $\Mm$ is an $\OO_Z$-linear endomorphism of a line bundle, i.\,e.\ a
function on $Z$, which is horizontal, hence locally constant, hence constant.
\end{proof}

\begin{lemma}\label{ind:lem:realizationpullback}
Let $\lambda$ be admissible and integral, $Q'=p^{-1}(Q^0_\lieq)$, $i':Q'\to\mathcal X$ the inclusion and
$\Mm'=p|_{Q'}^*(\Mm|_{Q^0_\lieq})$, with its connection. Then $Q'$ is smooth, closed and connected, $\Mm'$ is a
$\D'|_{Q'}$-connection of rank one, $p^*\mathcal N^0\cong i'_*\Mm'$ as $\D'$-modules, and $H^j(\mathcal
X,i'_*\Mm')=H^j(\mathcal X_\lieq,\mathcal N^0)$ for all $j$, compatibly with the action of $\lieg$.
\end{lemma}

\begin{proof}
The map $p$ is smooth and proper, with fibres the flag variety of $\liel_\lieq$, which is connected. So $Q'$ is
smooth, closed and connected, and $p^*\mathcal N^0\cong i'_*\Mm'$ by the base change theorem \cite[Theorem
1.7.3]{hottatakeuchitanisaki} for the cartesian square formed by $p$ and the inclusion of $Q^0_\lieq$, $p$ being
smooth, applied after tensoring with $\Ll_\lieq(-\lambda)^{-1}$, resp.\ $p^*\Ll_\lieq(-\lambda)^{-1}$, as in the proof of
Lemma \ref{ind:lem:realizationirreducible}. The pull-back of $\D$ is $\D^{p^*\Ll_\lieq(-\lambda)}_{\mathcal X}=\D'$,
compatibly with the structure maps from $U(\lieg)$. By the Borel--Weil theorem for the fibres,
$p_*\OO_{\mathcal X}=\OO_{\mathcal X_\lieq}$ and $R^jp_*\OO_{\mathcal X}=0$ for $j>0$; as
$p^*=\OO_{\mathcal X}\otimes_{p^{-1}\OO_{\mathcal X_\lieq}}p^{-1}(-)$, the projection formula gives $Rp_*p^*\mathcal
N^0=\mathcal N^0$, and the Leray spectral sequence gives the last assertion.
\end{proof}

\begin{lemma}\label{ind:lem:realizationantidominant}
Let $\lambda$ be admissible and integral. Then $\D'=\D_{\lambda_0}$ in the notation of
\cite[(11.2.1)]{hottatakeuchitanisaki}, for $G'_\CC$ and the Borel subgroup with Lie algebra $\lieb\cap\lieg'$,
$\lambda_0$ is integral, and $\langle\lambda_0,\alpha^\vee\rangle\leq-1$ for every $\alpha\in\Delta^+$.
\end{lemma}

\begin{proof}
By \cite[(11.2.1)]{hottatakeuchitanisaki}, $\D_\nu=\D_{\mathcal X}^{\Ll(\nu+\rho)}$, so that
$\D'=\D^{\Ll(-\lambda)}_{\mathcal X}=\D_{-\lambda-\rho}=\D_{\lambda_0}$; the positive roots there are those of the Borel
subalgebra at the base point \cite[Chapter 10, preamble]{hottatakeuchitanisaki}, as in Example 11.2.1 of loc.\
cit. By integrality, $\lambda_0$ is a weight of $G'_\CC$. For $\alpha\in\Delta^+\cap\Delta(\liel_\lieq)$,
$\langle\lambda,\alpha^\vee\rangle=0$, as $\lambda$ is the differential of a character of $L_\lieq$. For
$\alpha\in\Delta(\lieu)$, $\langle\lambda,\alpha^\vee\rangle\geq0$ by \cite[(5.1)]{voganzuckerman1984}. In both cases
$\langle\rho,\alpha^\vee\rangle\geq1$, and the assertion follows.
\end{proof}

\begin{proof}[Proof of Theorem \ref{ind:thm:realization}]
(i) This is Theorem \ref{ind:thm:hodge}\,(iii), (K-amp) being implied by admissibility. It also follows from
\cite[Theorem 11.2.3]{hottatakeuchitanisaki} and Lemmas \ref{ind:lem:realizationpullback},
\ref{ind:lem:realizationantidominant}.

(ii) It suffices to treat $k=1$, translation by $k$ carrying $\mathcal N^0$ to $i_*(\Mm|_{k\cdot Q^0_\lieq})$ and
$\pi^0$ to $k\cdot\pi^0$. By Lemmas \ref{ind:lem:realizationpullback} and \ref{ind:lem:realizationirreducible},
$p^*\mathcal N^0=i'_*\Mm'$ is a simple quasi-coherent $\D_{\lambda_0}$-module with endomorphisms $\CC$, and
$\pi^0=\Gamma(\mathcal X,i'_*\Mm')$ as $\lieg$-modules. By Lemma \ref{ind:lem:realizationantidominant}, $\lambda_0$
satisfies \cite[(11.2.10)]{hottatakeuchitanisaki}. So $\Gamma(\mathcal X,-)$ is an equivalence of abelian
categories from the quasi-coherent $\D_{\lambda_0}$-modules onto the $\lieg'$-modules on which the centre of
$U(\lieg')$ acts by $\chi_{\lambda_0}$ \cite[Corollary 11.2.6\,(ii)]{hottatakeuchitanisaki}, the centre acting on
global sections by $\chi_{\lambda_0}$ \cite[Theorem 11.2.2\,(ii)]{hottatakeuchitanisaki}. Hence $\pi^0$ is a non-zero
simple $\lieg'$-module with $\End_{\lieg'}(\pi^0)=\CC$; $\liez$ acts on it through
$\Psi(\liez)\subseteq\Gamma(\mathcal X_\lieq,\OO_{\mathcal X_\lieq})=\CC$, so that $\pi^0$ is a simple $\lieg$-module with
$\End_\lieg(\pi^0)=\CC$. For $k\notin K_1$ the components $Q^0_\lieq$ and $k\cdot Q^0_\lieq$ of $Q_\lieq$ are disjoint,
and the simple $\D_{\lambda_0}$-modules $p^*\mathcal N^0$ and $p^*(i_*(\Mm|_{k\cdot Q^0_\lieq}))$, supported on
$p^{-1}(Q^0_\lieq)$ and $p^{-1}(k\cdot Q^0_\lieq)$, are not isomorphic. By the equivalence, $\pi^0\not\cong k\cdot\pi^0$
as $\lieg'$-modules, hence as $\lieg$-modules.

(iii) $\mathcal N$ is the direct sum of the $i_*(\Mm|_{k\cdot Q^0_\lieq})$, $k\in K/K_1$, which $K$ permutes
transitively, $K_1$ stabilizing $\mathcal N^0$; the set $K/K_1$ is finite, $K$ being compact. This gives the first
two assertions and the isomorphism with the induced module. By (ii), the $\lieg$-module $\pi$ is a finite direct
sum of pairwise non-isomorphic simple modules. So its $\lieg$-submodules are the partial sums, and the only
$K$-stable ones are $0$ and $\pi$, as $K$ permutes the summands transitively.

(iv) We verify conditions (a)--(c) of \cite[Theorem 5.3]{voganzuckerman1984} for $(\lieq',\lambda')$ and the
$(\lieg,K^0)$-module $\pi^0$, $\mu_K'$ being the weight $\mu(\lieq',\lambda')$ of loc.\ cit.
\begin{itemize}
\item[(a)] By Theorem \ref{ind:thm:hodge}\,(i) and (iv), restricted to $Q^0_\lieq$, $\mu_K$ being $\Delta_K^+$-dominant by
admissibility, $F^H_c\pi^0=\Gamma(Q^0_\lieq,\Ll_{\mu_K})$ is the irreducible $K^0$-module of highest weight $\mu_K'$.
\item[(b)] By (ii) and the remark preceding the theorem, the centre of $U(\lieg')$ acts by
$\chi_{\lambda_0}=\chi_{\lambda'+\rho'}$.
\item[(c)] The filtration $F^H_\bullet\pi^0$ is exhaustive, and by Theorem \ref{ind:thm:hodge}\,(ii),
$\mathrm{gr}^H_{c+r}\pi^0\cong\Gamma(Q^0_\lieq,\Ll_{\mu_K}\otimes S^rN_\lieq)$. Filtering $\Ll_{\mu_K}\otimes S^rN_\lieq$ by
homogeneous subbundles with irreducible subquotients and using the left exactness of $\Gamma$ and the
Borel--Weil theorem, the $K^0$-types of $\mathrm{gr}^H_{c+r}\pi^0$ have highest weights
$\mu_K'+\sum_\beta n_\beta\beta$, $\beta\in\Delta(\lieu'\cap\lies)$, $n_\beta\in\NN$, $\sum_\beta n_\beta=r$.
\end{itemize}
Condition (5.1) of loc.\ cit.\ is the admissibility of $\lambda'$. As $K^0$ is connected, the
$(\lieg,K^0)$-submodules of $\pi^0$ are its $\lieg$-submodules, and $\pi^0$ is irreducible by (ii). Theorem 5.3 of
loc.\ cit.\ gives $\pi^0\cong A_{\lieq'}(\lambda')$. On $\liez$, which Theorem 5.3 applied to $\lieg'$ does not see, both
act by $\lambda'|_\liez=\Psi|_\liez$: on $\pi^0$ through $\Psi$, by (ii), and on $A_{\lieq'}(\lambda')$ by $\lambda'|_\liez$,
$\liez$ acting trivially on $\lieu'$.
\end{proof}

By (c), any $K^0$-type $\mu_K'+\sum_\beta n_\beta\beta$ with $\sum_\beta n_\beta=r\geq1$ has a strictly larger
pairing with $-w_{0,K}\xi$ than $\mu_K'$ does. Hence the $K^0$-type $\mu_K'$ occurs in $\pi^0$ exactly once, namely
in $F^H_c\pi^0$. Since $(\lieq,\lambda)\mapsto(\lieq',\lambda')$ is a bijection, every $A_\lieq(\lambda)$ with
$\lambda$ admissible and integral arises as a $\pi^0$ for a suitable choice of the data of the closed orbit.

For $K$ disconnected, Theorem \ref{ind:thm:realization} identifies only the $(\lieg,K^0)$-module $\pi^0$. We
compare $\pi$ with the irreducible $(\lieg,K)$-modules containing $\pi^0$.

\begin{lemma}\label{ind:lem:quotients}
Let $\lambda$ be admissible and integral.
\begin{itemize}
\item[(i)] Every irreducible $(\lieg,K_1)$-module $V$ with $\Hom_{\lieg,K^0}(\pi^0,V)\neq0$ is isomorphic to
$\pi^0\otimes W$ for an irreducible representation $W$ of $K_1/K^0$.
\item[(ii)] Every irreducible $(\lieg,K)$-module $A$ whose restriction to $(\lieg,K^0)$ contains $\pi^0$ is
isomorphic to $\ind_{K_1}^K(\pi^0\otimes W)$ for such a $W$, and these induced modules are irreducible.
\end{itemize}
\end{lemma}

\begin{proof}
(i) $\pi^0$ is irreducible as a $(\lieg,K^0)$-module, with $\End_{\lieg}(\pi^0)=\CC$ by Theorem
\ref{ind:thm:realization}\,(ii). The group $K_1$ acts on $W'=\Hom_{\lieg,K^0}(\pi^0,V)$ by $(kf)(v)=kf(k^{-1}v)$,
through $K_1/K^0$; let $W\subseteq W'$ be an irreducible subrepresentation. The evaluation $\pi^0\otimes W\to V$ is a
non-zero map of $(\lieg,K_1)$-modules, hence onto. The $(\lieg,K^0)$-submodules of the isotypic module
$\pi^0\otimes W$ are the $\pi^0\otimes W''$, $W''\subseteq W$, and the $K_1$-stable ones are those with $W''$ stable;
so $\pi^0\otimes W$ is irreducible, and the evaluation is an isomorphism.

(ii) The restriction of $A$ to $(\lieg,K^0)$ is the sum of the $K$-translates of the image of $\pi^0$, an
irreducible $(\lieg,K^0)$-submodule, hence semisimple. Its restriction to $(\lieg,K_1)$ is semisimple: if
$A'\subseteq A$ is a $(\lieg,K_1)$-submodule and $p'$ a $(\lieg,K^0)$-linear projection onto $A'$, then the
average of the $kp'k^{-1}$ over $K_1/K^0$ is a $(\lieg,K_1)$-linear projection onto $A'$, $K^0$ being normal in
$K_1$. Let $V$ be an irreducible $(\lieg,K_1)$-summand with $\Hom_{\lieg,K^0}(\pi^0,V)\neq0$. By (i)
$V\cong\pi^0\otimes W$, and by Frobenius reciprocity the inclusion $V\to A$ gives a non-zero, hence surjective,
map $\ind_{K_1}^K(\pi^0\otimes W)\to A$. The restriction of $\ind_{K_1}^K(\pi^0\otimes W)$ to $(\lieg,K^0)$ is the
direct sum over $k\in K/K_1$ of the isotypic modules $k\cdot(\pi^0\otimes W)$ of type $k\cdot\pi^0$, which are
pairwise non-isomorphic by Theorem \ref{ind:thm:realization}\,(ii), applied to $k^{-1}k'\notin K_1$. A non-zero
$(\lieg,K)$-submodule is the sum of its intersections with them, and contains one of them, by the irreducibility
of $\pi^0\otimes W$; by the transitivity of $K$ it contains all of them. So the induced module is irreducible,
and the surjection is an isomorphism.
\end{proof}

If $K_1=K^0$, then $W=\CC$ and $A\cong\ind_{K^0}^K\pi^0\cong\pi$ by Theorem \ref{ind:thm:realization}\,(iii).

\begin{proposition}\label{ind:prop:cohomologicalrealization}
Let $A$ be an irreducible unitary $(\lieg,K)$-module with $H^*(\lieg,K;A\otimes F)\neq0$ for a
finite-dimensional representation $F$ of $G$. Then there are a $\theta$-stable parabolic subalgebra $\lieq$ as in
section~\ref{ind:sec:hodge} and an admissible integral $\lambda$ such that $A\cong\ind_{K_1}^K(\pi^0\otimes W)$ for an
irreducible representation $W$ of $K_1/K^0$, and $A\cong\pi$ if $K_1=K^0$.
\end{proposition}

\begin{proof}
As $K/K^0$ is finite, $H^*(\lieg,K^0;A\otimes F)\neq0$, and the restriction of $A$ to $(\lieg,K^0)$ is a finite
direct sum of irreducible $(\lieg,K^0)$-modules, which are unitary, the sum being orthogonal; one of them, $X$, has
non-zero cohomology. We apply \cite[Theorem 5.6]{voganzuckerman1984} to $\lieg'$ and $K^0\cap G'$, $G'$ the
derived group: $\liez$ acts on $X$ by scalars and the connected central torus of $K^0$ by one character, so that $X$
remains irreducible as a $(\lieg',K^0\cap G')$-module, and $F$ is decomposed under $G'$. So $X\cong
A_{\lieq_1}(\lambda_1)$ for some $\theta$-stable $\lieq_1$ and admissible $\lambda_1$, which is integral by
\cite[Theorem 5.6\,(a)]{voganzuckerman1984}. The parabolic subalgebra $\lieq_1$ is determined up to conjugation by
$K^0$, which does not change $A_{\lieq_1}(\lambda_1)$; we conjugate it so that it contains $\liec$ and
$\Delta(\lieu_1\cap\liek)\subseteq\Delta_K^+$, and extend $\lambda_1$ to $\liez$ by the character by which $\liez$
acts on $A$. We choose $(\lieq,\lambda)$ with $(\lieq',\lambda')=(\lieq_1,\lambda_1)$, and the datum with
$\Psi|_{\liea\cap\liez}=\lambda_1|_{\liea\cap\liez}$, so that $\Psi|_\liez=\lambda_1|_\liez$; $\lambda$ is admissible and integral.
By Theorem \ref{ind:thm:realization}\,(iv), $X\cong\pi^0$, and Lemma \ref{ind:lem:quotients}\,(ii) and the remark
following it give the claim.
\end{proof}

\begin{corollary}\label{ind:cor:R1R2}
Let $G=\GL_m(F_v)$, $F_v\in\{\RR,\CC\}$, and let $V$ be an irreducible cohomological essentially tempered
$(\lieg,K)$-module. Then there are a $\theta$-stable Borel subalgebra $\lieb\supseteq\liec$, an admissible
integral $\lambda$, and a character $\chi_V$ of $G$ such that $V\otimes\chi_V^{-1}\cong\pi=\Gamma(\mathcal
X_\lieg,i_*\Mm)$ for the data of section~\ref{ind:sec:hodge} with $\lieq=\lieb$. The condition \textup{(Out)} holds,
$F^H_c\pi$ is an irreducible $K$-type of multiplicity one in $\pi$, and with $\mathrm{Fil}_r=F^H_{c+r}\pi$ and
$B=F^H_c\pi\otimes\chi_V$ the following hold: the filtration $\mathrm{Fil}_\bullet$ of $V\otimes\chi_V^{-1}\cong\pi$ is
exhaustive and $K$-stable, with $\lies\,\mathrm{Fil}_{r-1}\subseteq\mathrm{Fil}_r$ and $\mathrm{Fil}_0=B\otimes\chi_V^{-1}$; its
graded module is isomorphic to $\Gamma(\mathcal Y_\lieb,\pr^*\Ll_{\mu_K})$ as a graded $(S(\lies),K)$-module; and
$H^i(Q_\lieb,\Ll_{\mu_K}\otimes S^rN_\lieb)=0$ for $i>0$ and $r\geq0$.
\end{corollary}

\begin{proof}
There is a character $\nu$ of $G$ such that $A:=V\otimes\nu^{-1}$ is unitary with non-zero cohomology, and $A$ is
cohomologically induced from a $\theta$-stable Borel subalgebra containing a fundamental Cartan subalgebra
\cite[Theorem 5.6, Proposition 6.3\,(c)]{voganzuckerman1984}. In Proposition \ref{ind:prop:cohomologicalrealization}
we may therefore take $\lieq_1=\lieb_1$ to be a Borel subalgebra: by Theorem 6.16 of loc.\ cit.\ (cf.\
Proposition 6.3\,(c) and the remark following Theorem 2.5 there), temperedness of $A$ forces
$[\liel_1,\liel_1]\subseteq\liek$, which for $\liegl_m$ means that $\liel_1$ is a Cartan subalgebra. Then
$\lieq=\lieb$ is also a Borel subalgebra. If $F_v=\CC$, $K=\U(m)$ is connected,
$K_1=K=K^0$, (Out) is void, and $A\cong\pi$; we put $\chi_V=\nu$. Let $F_v=\RR$,
$K=\Oo(m)$. In coordinates $e_1,\dots,e_l$ of $\liet$, numbered and signed so that $\xi_1>\cdots>\xi_l>0$ (no root
vanishes on $\xi$), the multiset $\Delta(\lieu\cap\lies)$ consists of the $2e_i$ and the $e_i\pm e_j$, $i<j$, and of the $e_i$ if
$m$ is odd, each once: the weights of $\liet$ on $\CC^m$ are the $\pm e_j$, and $0$ if $m$ is odd, each once, those on
$\lies\cong\mathrm{Sym}^2\CC^m$ are therefore the $\pm2e_i$, the $\pm e_i\pm e_j$, $i<j$, and the $\pm e_i$ if $m$ is odd, each once,
and $0$, and $\lieu\cap\lies$ is the sum of the eigenspaces of $\ad\xi$ on $\lies$ with positive eigenvalue. If $m$ is odd, $-{\bf 1}_m\in L_\lieb\cap K$ lies
in $K_1$ and meets $\Oo(m)\smallsetminus\SO(m)$, so that $K_1=K$, (Out) is void, and $A\cong\pi^0\otimes W=\pi\otimes W$
with $W$ trivial or the restriction of $\sgn\circ\det$, by Proposition \ref{ind:prop:cohomologicalrealization}; we put
$\chi_V=\nu$, resp.\ $\chi_V=\nu\cdot(\sgn\circ\det)$. If $m=2l$ is even, $Q_\lieb$ has two components, interchanged by $\Oo(m)\smallsetminus\SO(m)$, and $K_1=\SO(m)=K^0$;
so $A\cong\pi$ by Proposition \ref{ind:prop:cohomologicalrealization}, and we put $\chi_V=\nu$. The coefficient of $e_l$ in
$2\rho(\lieu\cap\lies)$ is $2$, the contributions of the $e_i+e_l$ and $e_i-e_l$, $i<l$, cancelling, and the
coefficient $\lambda_l$ of $\lambda$ is non-negative, $2e_l$ being an imaginary root of $\liec$ in $\lieb$; so the last
coordinate of $\mu_K$ is positive, $\mu_K$ is not fixed by the outer automorphism of $\SO(m)$, and (Out) holds.
In both cases $\mu_K$ is $\Delta_K^+$-dominant, and since (Out) holds or is void, $F^H_c\pi$ is
an irreducible $K$-module by Theorem \ref{ind:thm:hodge}\,(iv). It has multiplicity one in $\pi$ by the remark following the proof of
Theorem \ref{ind:thm:realization}, and for $m$ even this holds in $\pi=\pi^0\oplus k\pi^0$ as well. Indeed,
conjugating $\mu_K'$ by $k$ changes the sign of its last coordinate, which is non-zero and has the same sign as that
of $-w_{0,K}\xi$ because the last coordinates of $\mu_K$ and $\xi$ are positive. Thus this conjugate has a strictly
smaller pairing with $-w_{0,K}\xi$ than $\mu_K'$ does, whereas every $K^0$-type of $\pi^0$ has a pairing at least as large as that of $\mu_K'$; hence $\mu_K'$ does not occur in $k\pi^0$. We call $F^H_c\pi$ the bottom layer of $\pi$; its identification with the
$K$-type of the bottom layer in the sense of Knapp and Vogan is Lemma \ref{ind:lem:bottomgeo} (cf.\ Remark \ref{ind:rmk:coefficientweight}). By Theorem \ref{ind:thm:hodge}\,(i) the filtration $\mathrm{Fil}_r=F^H_{c+r}\pi$ of
$V\otimes\chi_V^{-1}\cong\pi$ is exhaustive and $K$-stable, with $\lies\,\mathrm{Fil}_{r-1}\subseteq\mathrm{Fil}_r$ and
$\mathrm{Fil}_0=B\otimes\chi_V^{-1}$; by (ii) its graded module is $\Gamma(\mathcal Y_\lieb,\pr^*\Ll_{\mu_K})$ as a graded
$(S(\lies),K)$-module; and (iii) is the vanishing.
\end{proof}

For the Rankin--Selberg datum, where $V=\pi\otimes\sigma$ with $\pi$ and $\sigma$ as in
Corollary \ref{ind:cor:R1R2} for $\GL_{n+1}(F_v)$ and $\GL_n(F_v)$, the product filtration has the same properties,
with $\chi_V=\chi_\pi\otimes\chi_\sigma$ and $B$ the tensor product of the $K$-types of the bottom layers. This
follows from the K\"unneth formula for $\Gamma$ and $H^i$ on the product of the two closed orbits, together with
$S^r(N'\boxplus N'')=\bigoplus S^iN'\boxtimes S^jN''$. The same holds for finitely many
places. In \cite{multone} these are the hypotheses (R1) and (R2) of Theorem A there.

\subsection{Weights in the Rankin--Selberg case}\label{ind:sec:rsweights}

We compare the weights of the realization with the coefficient systems, and record the branching laws which turn
conditions on the bottom layers into conditions on highest weights. We use the following fact from the literature.
\begin{itemize}
\item[(Br)] The branching laws from $\SO(m+1)$ to $\SO(m)$, from $\GL_{m+1}(\CC)$ to $\GL_m(\CC)$ and from
$\U(m+1)$ to $\U(m)$ are multiplicity free, the constituents being given by interlacing
\cite[(25.34), (25.35), p.~426, and Exercise 6.12, p.~80]{fultonharris1991}.
\end{itemize}
In \cite{fultonharris1991}, the orthogonal case is stated without proof (with a reference to Zhelobenko), and the
case $\GL_m\subseteq\GL_{m+1}$ is stated for polynomial representations. The rational representations are twists of
these by powers of $\det$, and the law for $\U(m+1)\supseteq\U(m)$ follows by restricting the holomorphic
representations.

Let $\lieb\supseteq\liec$ be a
$\theta$-stable Borel subalgebra with $\Delta(\lieu\cap\liek)\subseteq\Delta_K^+$, $\lambda$ admissible and integral, and $\pi^0$
as in Theorem \ref{ind:thm:realization} for $\lieq=\lieb$.

\begin{lemma}\label{ind:lem:coefficientweight}
Assume that $H^*(\lieg,K^0;\pi^0\otimes F)\neq0$ for an irreducible finite-dimensional representation $F$ of $\lieg$. Then
$\lambda|_\liet$ is the restriction to $\liet$ of the highest weight of $F$ with respect to $\lieb$.
\end{lemma}

\begin{proof}
By Theorem \ref{ind:thm:realization}\,(iv), $\pi^0\cong A_{\lieb'}(\lambda')$. By the vanishing part of
\cite[Theorem 5.5]{voganzuckerman1984}, a consequence of Theorem 5.3\,(b) there and Wigner's lemma, applied to $\lieg'$ as
in the proof of Proposition \ref{ind:prop:cohomologicalrealization}, the restriction of $-\lambda'$ to $\liec\cap\lieg'$ is the
lowest weight of $F$ with respect to $\lieb'$. The element $\tilde w$ normalizes $\liec$, the centralizer of $\liet$ in $\lieg$,
and $\Ad(\tilde w)^{-1}\lieb'=\liec\oplus\overline\lieu=\overline\lieb$; so $w_{0,K}$, regarded as an element of
$W(\lieg,\liec)$, which permutes the weights of $F$, maps the lowest weight of $F$ with respect to $\overline\lieb$, i.\,e.\ its
highest weight with respect to $\lieb$, onto its lowest weight with respect to $\lieb'$. On $\liet\cap\lieg'$ the former is
therefore $w_{0,K}(-\lambda'|_{\liet\cap\lieg'})=w_{0,K}w_{0,K}\lambda|_{\liet\cap\lieg'}=\lambda|_{\liet\cap\lieg'}$. Finally
$\liet=(\liet\cap\lieg')\oplus(\liez\cap\liek)$. The centre $\liez$ acts on $\pi^0$ by scalars (Theorem
\ref{ind:thm:realization}\,(ii)), on $\liez\cap\liek$ by the restriction of the highest weight
$\mu_K'=\lambda'|_\liet+2\rho(\lieu'\cap\lies)$ of a $K^0$-type of $\pi^0$, which is $-\lambda|_{\liez\cap\liek}$, as $\liez$ acts
trivially on $\lieu'$ and $w_{0,K}$ trivially on $\liez\cap\liek$. By Wigner's
lemma \cite[Chapter I, Theorem 5.3\,(ii)]{borelwallach2000} (cf.\ \cite[Proposition 7.212]{book_knappvogan1995}) $\liez$ acts trivially on $\pi^0\otimes F$, so that every weight of $F$ is $\lambda$ on $\liez\cap\liek$.
\end{proof}

\begin{remark}\label{ind:rmk:coefficientweight}
We compare the lemma with the weight \eqref{ind:eq:ktypeweight} of section~\ref{ind:sec:rslevi}, where the module
$A_\lieq(\mu)$ has cohomology with coefficients in $M(\mu)^\vee$. Let $F=M(\mu)^\vee$, $\mu$ denoting the highest weight of
$M(\mu)$ with respect to $\lieb'$, and assume that $H^*(\lieg,K^0;\pi^0\otimes F)\neq0$, the hypothesis of the lemma. The proof of the lemma gives $\lambda'|_\liet=\mu|_\liet$, i.\,e.\
$\lambda|_\liet=-w_{0,K}\mu|_\liet$, and so the highest weight of the $K^0$-type $F^H_c\pi^0=\Gamma(Q^0_\lieb,\Ll_{\mu_K})$ of $\pi^0$
(Theorem \ref{ind:thm:hodge}\,(iv)) is
$$
\mu_K'\;=\;-w_{0,K}\mu_K\;=\;\lambda'|_\liet+2\rho(\lieu'\cap\lies)\;=\;\mu|_\liet+2\rho(\lieu'\cap\lies),
$$
with respect to $\Delta_K^+$, which is the set of roots of $\liet$ in $\lieb'\cap\liek$: as $\lieb\cap\liek$ is a Borel subalgebra
of $\liek$, $\Delta(\lieu\cap\liek)=\Delta_K^+$, and $\Delta(\lieu'\cap\liek)=-w_{0,K}\Delta_K^+=\Delta_K^+$. This is
\eqref{ind:eq:ktypeweight} for $\lieq=\lieb'$ and the coefficient module $M(\mu)$ (Proposition \ref{ind:prop:ktypeweight}). For
the Rankin--Selberg datum the identification of the bottom layer $B$ with $\Gamma(Q,\Ll_{\mu_K})$ is Lemma
\ref{ind:lem:bottomgeo}, and at a real place (Wt) below is the lemma in coordinates.
\end{remark}

{\em The bottom layers at a real place.} Let $n\geq1$, $F_v=\RR$, and let $\pi$ and $\sigma$ be irreducible
cohomological essentially tempered $(\lieg,K)$-modules of $\GL_{n+1}(\RR)$ and $\GL_n(\RR)$. In the coordinates of the proof of Corollary \ref{ind:cor:R1R2}, using the data $(\lieb,\lambda)$ constructed there,
let $\mu_\pi=(k_1,\dots,k_{\lfloor(n+1)/2\rfloor})$ and $\mu_\sigma=(l_1,\dots,l_{\lfloor n/2\rfloor})$ be the
weights $\mu_K$ of that corollary for $\pi$ and $\sigma$. By Theorem \ref{ind:thm:hodge}\,(iv), the highest weights
of the bottom layers are $-w_{0,K}\mu_\pi$ and $-w_{0,K}\mu_\sigma$, which differ from $\mu_\pi$ and $\mu_\sigma$
at most by the sign of the last coordinate. We have $k_1\geq k_2\geq\cdots>0$ and $l_1\geq l_2\geq\cdots>0$; write
$\lambda_\pi=\mu_\pi-2\rho(\lieu\cap\lies)$ and $\lambda_\sigma=\mu_\sigma-2\rho(\lieu\cap\lies)$ for the
corresponding weights $\lambda|_\liet$. From the multiset $\Delta(\lieu\cap\lies)$ determined in that proof, the
coefficient of $e_j$ in $2\rho(\lieu\cap\lies)$ for $\GL_m(\RR)$ is $2+2(r-j)$ for $m=2r$ and $3+2(r-j)$ for
$m=2r+1$, i.\,e.\ $m+2-2j$. Hence $\lambda_{\pi,j}=k_j-(n+3-2j)$ and $\lambda_{\sigma,j}=l_j-(n+2-2j)$. We consider
the condition
\begin{itemize}
\item[(Il)] $k_j>l_j>k_{j+1}$ whenever the terms are defined.
\end{itemize}

\begin{lemma}\label{ind:lem:rsrealinterlacing}
Let $\pi$, $\sigma$ be cohomological for the irreducible algebraic representations $M_\mu$, $M_\nu$ of
$\GL_{n+1}$ and $\GL_n$, of highest weights $\mu=(\mu_1,\dots,\mu_{n+1})$ and $\nu=(\nu_1,\dots,\nu_n)$, i.\,e.\
$H^*(\lieg,K^0;\pi\otimes M_\mu)\neq0$ and $H^*(\lieg,K^0;\sigma\otimes M_\nu)\neq0$. Then, in these coordinates,
$$
\lambda_\pi\;=\;(\mu_j-\mu_{n+2-j})_j,\qquad\lambda_\sigma\;=\;(\nu_j-\nu_{n+1-j})_j.
\leqno{(\mathrm{Wt})}
$$
If moreover
$$
\Hom_{\GL_n(\CC)}\big(M_\mu\otimes M_\nu,\det{}^{\,a}\big)\;\neq\;0\quad\mbox{for some }a\in\ZZ,
\leqno{(\mathrm{Bal}_\RR)}
$$
then \textup{(Il)} holds.
\end{lemma}

\begin{proof}
Let $m\in\{n,n+1\}$, $r=\lfloor m/2\rfloor$, and let $V'$ be $\pi$ or $\sigma$, cohomological for $M=M_\mu$, resp.\ $M_\nu$. Let
$\omega$ be the character $\nu$ of the proof of Corollary \ref{ind:cor:R1R2} for $V'$, so that $A=V'\otimes\omega^{-1}$ is unitary, and
$F=M\otimes\omega$. Then $H^*(\lieg,K^0;A\otimes F)\neq0$. The restriction of $A$ to $(\lieg,K^0)$ is isomorphic to the sum of the $k\cdot\pi^0$, $k\in
K/K_1$ ($W$ being trivial on $(\lieg,K^0)$ if $m$ is odd), and $F$ is a representation of $G$; so $H^*(\lieg,K^0;\pi^0\otimes F)\neq0$.
By Lemma \ref{ind:lem:coefficientweight}, $\lambda|_\liet$ is the restriction to $\liet$ of the highest weight of $F$ with
respect to $\lieb$, which is that of $M$, the differential of $\omega$ vanishing on $\liet\subseteq[\lieg,\lieg]$. The
$\liet$-weights of $\CC^m$ are the $\pm e_j$, $j\leq r$, and $0$ if $m$ is odd, each once, as those of $\lies=\mathrm{Sym}^2\CC^m$
are the $\pm2e_i$, $\pm e_i\pm e_j$, the $\pm e_i$ if $m$ is odd, and $0$ (proof of Corollary \ref{ind:cor:R1R2}). So the
weights $f_1,\dots,f_m$ of $\liec$ on $\CC^m$ have distinct restrictions to $\liet$, and we number them so that
$f_j|_\liet=e_j$ and $f_{m+1-j}|_\liet=-e_j$ for $j\leq r$. The roots $f_i-f_j$ of $\liec$ in $\lieg$ are then non-zero on
$\liet$, and $\lieb$, defined by $\xi\in\liet$ with $\xi_1>\cdots>\xi_r>0$, has the positive roots $f_i-f_j$ with
$f_i(\xi)>f_j(\xi)$, i.\,e.\ with $i<j$. Hence the highest weight of $M$ with respect to $\lieb$ is $\sum_j\mu_jf_j$, resp.\
$\sum_j\nu_jf_j$, whose restriction to $\liet$ is $(\mu_j-\mu_{m+1-j})_j$, resp.\ $(\nu_j-\nu_{m+1-j})_j$. This is (Wt).

By (Wt), $k_j=\mu_j-\mu_{n+2-j}+n+3-2j$ and $l_j=\nu_j-\nu_{n+1-j}+n+2-2j$. By
(Br) for $\GL_{n+1}\supseteq\GL_n$, $(\mathrm{Bal}_\RR)$ gives
$\mu_1\geq a-\nu_n\geq\mu_2\geq a-\nu_{n-1}\geq\cdots\geq\mu_n\geq a-\nu_1\geq\mu_{n+1}$. Put $\nu'_i=a-\nu_{n+1-i}$, so
that $\mu_i\geq\nu'_i\geq\mu_{i+1}$ and $l_j=\nu'_j-\nu'_{n+1-j}+n+2-2j$. Then
$$
k_j-l_j\;=\;(\mu_j-\nu'_j)+(\nu'_{n+1-j}-\mu_{n+2-j})+1,\qquad
l_j-k_{j+1}\;=\;(\nu'_j-\mu_{j+1})+(\mu_{n+1-j}-\nu'_{n+1-j})+1
$$
are at least $1$.
\end{proof}
The formula (Wt) is invariant under $\mu\mapsto\mu^\vee$, so that it does not matter whether one asks for cohomology with
coefficients in $M_\mu$ or in its dual.

{\em The bottom layers at a complex place.} Let $n\geq1$ and $F_v=\CC$, so that $K=\U(n+1)\times\U(n)$ and
$L=\U(n)$. Let $\pi$ and $\sigma$ be irreducible cohomological essentially tempered $(\lieg,K)$-modules of
$\GL_{n+1}(\CC)$ and $\GL_n(\CC)$, put $V=\pi\otimes\sigma$, and let $B=B_\pi\otimes B_\sigma$ be the tensor
product of their bottom layers (Corollary \ref{ind:cor:R1R2}). Let $a\in\ZZ^{n+1}$ and $b\in\ZZ^n$ be the highest
weights of $B_\pi$ and $B_\sigma$ as representations of $\U(n+1)$ and $\U(n)$. For $l\in\ZZ$, put
$\lambda(b,l)=(l-b_n,\dots,l-b_1)$, which is the highest weight of $B_\sigma^*\otimes\det^l$, and set
$$
\mathrm{dist}(a,\lambda)\;=\;\sum_{i=1}^n\big((\lambda_i-a_i)_++(a_{i+1}-\lambda_i)_+\big),
$$
the $\ell^1$-distance from $\lambda$ to the set of weights interlacing $a$. By (Br) for $\U(n+1)\supseteq\U(n)$,
$\Hom_L(B,\det^l)\neq0$ if and only if $\mathrm{dist}(a,\lambda(b,l))=0$, and then it is a line.

\begingroup\emergencystretch=3em

\section{The image of the induction map}\label{ind:sec:inducedimage}

In this and the following two sections we study the functional $\eta_{\lieh,0}$ of section~\ref{ind:sec:etaconstruction}
itself, in the Rankin--Selberg case, rather than the space of all equivariant functionals, which is the subject of
\cite{multone}. We
consider the two properties
\begin{itemize}
\item[(N)] $\eta_{\liel,0}:=\eta_{\lieh,0}|_B\neq0$, $B$ the bottom layer;
\item[(C)] $\eta_{\lieh,0}$ is continuous for the topology induced from the Casselman--Wallach
globalization $V^\infty$, i.\,e.\ it extends to a continuous $H$-equivariant functional on
$V^\infty$.
\end{itemize}
In section~\ref{ind:sec:nonvanishing} we show that (N) holds exactly when the compact branching
allows it. In section~\ref{ind:sec:genericvanishing} we show that $\eta_{\lieh,0}$ is a multiple
of the archimedean Rankin--Selberg functional for every quasi-character, using a vanishing
theorem for the boundary of the open orbit of $H_\CC$ on the flag variety at all but a discrete
set of parameters. Under (T) of section~\ref{ind:sec:rslevi}, this gives (C) for every
quasi-character. Section~\ref{ind:sec:geometriccomparison} compares $\eta_{\lieh,0}$ with the
functional obtained from the open orbit directly. The present section isolates the algebraic
content: the source of the induction map is a line, and its image is described by an exact
sequence.

\subsection{The data}\label{ind:sec:inducedimagedata}

We fix an archimedean place $v$, or finitely many archimedean places, and use the data of
section~\ref{ind:sec:etaconstruction} for the Rankin--Selberg datum of section~\ref{ind:sec:rsdatum}.
Thus $(\lieg,K)\supseteq(\lieh,L)$, with $\liep=\lieh$, $D=L$, $S_\liep=0$, and $q=0$, while
$\lieq$ is the $\theta$-stable Borel subalgebra and $C$ the compact Levi group normalizing it
(sections~\ref{ind:sec:transversalborel} and~\ref{ind:sec:rslevi}, respectively). By
\eqref{ind:eq:transversalityborel}, $\lieg=\lieh\oplus\lieq$; since $\lieh$ is defined over $\RR$,
we also have $\lieh\cap\overline\lieq=0$, as well as $\liel\cap\lieq=0$. Let
$X=\mu\otimes\bigwedge^{\dim\lieu}\lieu$, a one-dimensional $(\lieq,C)$-module. For a
quasi-character $\chi$, we view $Y=\psi:=\chi^{-1}$ as a one-dimensional $(\lieh,L)$-module
(section~\ref{ind:sec:rsfunctional}) and set $\varepsilon:=\psi|_L$. Finally, let
$V=A_\lieq(\mu)\otimes D_\liek^*$, let $B\subseteq V$ be the bottom layer, and let $W_\psi(V)$ be
as in section~\ref{ind:sec:datum}.

With $\liep=\lieh$, $D=L$ and $q=0$, the functional $\eta_{\lieh,0}$ of \eqref{ind:eq:etadefinition}
is the composition of
$$
\rho\;:=\;\mathcal D_{\lieg\cap\liel}^{-1}\circ\delta\circ\alpha_1\circ\mathcal D_\lieg:\quad
V\;\to\;I:=P_{i_{\lieg\cap\liel}}\mathcal F_{j_{C\cap D}}P_{i_{\overline\lieq}}(X)\otimes D_{\lieq\cap\liep}^*
$$
with the map
$$
\operatorname{aug}\;:=\;(\beta_2\circ\beta_4\circ P_{i_{\overline{\lieq\cap\lieh}}}\mathcal F_{k_{C}}(\eta_{\lieq\cap\lieh})\circ\beta_3^{-1})\otimes\pi^*:\quad I\;\to\;Y\otimes D_\liel^*\;=\;\psi;
$$
for $\liep=\lieh$ the target $L_0P_{i_\liel\circ i_{\overline\liep}}(Y)$ is $Y$ itself. By the base
change $\beta_3$,
$$
I\;=\;P^{(\lieh,L)}_{(0,C\cap L)}\big(X\otimes D_{\lieq\cap\liep}^*\big)
$$
is the module induced from the $(\lieq\cap\lieh,C\cap L)=(0,C\cap L)$-module $X\otimes
D_{\lieq\cap\liep}^*$ to $(\lieh,L)$, and $\operatorname{aug}$ corresponds under Frobenius
reciprocity
\begin{equation}\label{ind:eq:frobenius}
\mathrm{Fr}:\;\Hom_{C\cap L}\big(X\otimes D_{\lieq\cap\liep}^*,Y\big)\;\xrightarrow{\;\sim\;}\;\Hom_{\lieh,L}(I,\psi)
\end{equation}
to the seed $\eta_{\lieq\cap\lieh}$. In what follows we suppress the one-dimensional twists
$D_\liek^*$ and $D_\liel^*$ in the notation, and regard $\rho$ as a map $V\to I$.

\begin{proposition}\label{ind:prop:factorization}
Assume $\eta_{\lieq\cap\lieh}\neq0$. Then $\operatorname{aug}$ induces an isomorphism
$I/W_\psi(I)\to\psi$, and
$$
\eta_{\lieh,0}\;=\;\operatorname{aug}\circ\rho,\qquad
\ker\eta_{\lieh,0}\;=\;\rho^{-1}(W_\psi(I)),\qquad
\ker\eta_{\lieh,0}/W_\psi(V)\;\cong\;\ker H_0(\rho),
$$
where $H_0(\rho):V/W_\psi(V)\to I/W_\psi(I)$ is the map induced by $\rho$. In particular, if
$\eta_{\lieh,0}\neq0$, then $\ker\eta_{\lieh,0}=W_\psi(V)$ if and only if
$\dim\Hom_{\lieh,L}(V,\psi)=1$.
\end{proposition}

\begin{proof}
The first identity is the definition \eqref{ind:eq:etadefinition} with $q=0$. By Frobenius
reciprocity $\Hom_{\lieh,L}(I,\psi)=\Hom_{C\cap L}(X\otimes D_{\lieq\cap\liep}^*,\psi)$, which is at
most a line, $X$ being one-dimensional, and contains $\operatorname{aug}\neq0$; so $I/W_\psi(I)$ is a
line and $\ker\operatorname{aug}=W_\psi(I)$. Since $\rho$ is $(\lieh,L)$-equivariant,
$\rho(W_\psi(V))\subseteq W_\psi(I)$, and $\eta_{\lieh,0}$ factors as
$V\to V/W_\psi(V)\xrightarrow{H_0(\rho)}I/W_\psi(I)\cong\psi$. The remaining assertions follow,
$V/W_\psi(V)$ being dual to $\Hom_{\lieh,L}(V,\psi)$.
\end{proof}

We call
$$
\operatorname{Ind}\;:=\;\rho^*\circ\mathrm{Fr}:\;\Hom_{C\cap L}\big(X\otimes D_{\lieq\cap\liep}^*,Y\big)\;\to\;\Hom_{\lieh,L}(V,\psi),\qquad
\eta_{\lieq\cap\lieh}\;\mapsto\;\eta_{\lieh,0},
$$
the {\em induction map}. All other choices (the measures and $\pi^*$ of section
\ref{ind:sec:etaconstruction}) are fixed, and $\operatorname{Ind}$ is linear in the seed. The Levi group
enters only through the finite group $C\cap L$, because $\liec\cap\liel\subseteq\lieq\cap\liel=0$.

\begin{lemma}\label{ind:lem:cl}
At every archimedean place $C\cap L=\{1\}$. In particular $D_{\lieq\cap\liep}$ is the trivial
$(0,C\cap L)$-module, and the source of $\operatorname{Ind}$ is $\Hom_\CC(X,Y)$, a line, for
every $n$, every $\mu$ and every $\chi$.
\end{lemma}

\begin{proof}
Let $x:=x_{\overline\lieq}\in\mathcal X$ be the point of the flag variety with stabilizer
$\overline\lieq$. As $C$ is compact and normalizes $\lieq$, it normalizes $\overline\lieq$
and fixes $x$. By \eqref{ind:eq:transversalityborel} and $\lieh\cap\overline\lieq=0$ the orbit map
$H_\CC\to\mathcal X$, $h\mapsto hx$, is submersive at $1$, so $x$ lies in the open $H_\CC$-orbit,
whose stabilizers are trivial by Lemma \ref{ind:lem:mirabolic} below and the paragraph following
it (which are elementary and use nothing of what precedes them). Hence $C\cap
L\subseteq\mathrm{Stab}_{H_\CC}(x)=\{1\}$. The dualizing line $D_{\lieq\cap\liep}$ is
$\bigwedge^{\dim\liel}\liel$, as $\liel\cap\liec=0$, with the trivial action of $C\cap L=\{1\}$.
\end{proof}

At a real place the lemma can also be checked directly on the tori of section
\ref{ind:sec:transversalborel}, running through the $\SO(2)$-blocks of $C$ alternately in the two
factors $\Oo(n+1)$ and $\Oo(n)$, from the block $\{n,n+1\}$ of $\diag(x,1)$ downwards.

\begin{corollary}\label{ind:cor:imind}
$\Image(\operatorname{Ind})=\CC\cdot\eta_{\lieh,0}$, for any non-zero seed. In particular
$\Lambda\in\Hom_{\lieh,L}(V,\psi)$ lies in $\Image(\operatorname{Ind})$ if and only if
$\Lambda\in\CC\cdot\eta_{\lieh,0}$.
\end{corollary}

\begin{proof}
The source is a line by Lemma \ref{ind:lem:cl}, and $\operatorname{Ind}$ is linear.
\end{proof}

So the statement \lq{}$\Lambda_\psi\in\Image(\operatorname{Ind})$\rq{} for the archimedean
Rankin--Selberg functional $\Lambda_\psi$ of Lemma \ref{ind:lem:rsfunctional} is equivalent to
$\eta_{\lieh,0}\in\CC^\times\cdot\Lambda_\psi|_V$ if $\eta_{\lieh,0}\neq0$; it is therefore not
weaker than (C) and (N) together. What remains is the non-vanishing of $\eta_{\lieh,0}$ and the
position of $\Lambda_\psi$ relative to $\rho$, which we now make precise.

\subsection{The boundary module and the exact sequence}\label{ind:sec:boundarymodule}

Put $N:=\ker\rho$, $V':=\rho(V)$, and call $\mathcal T:=I/V'$ the {\em boundary module}. For an
$(\lieh,L)$-module $M$ we write $H_i(\lieh,L;M)$ for relative Lie algebra homology; as
$L$ is compact and $M$ is a locally finite $L$-module,
$\Hom_{\lieh,L}(M,\psi)=H_0(\lieh,L;M\otimes\psi^{-1})^*$.

\begin{proposition}\label{ind:prop:imsequence}\leavevmode
\begin{itemize}
\item[(i)] The sequence
$$
0\to\Hom_{\lieh,L}(\mathcal T,\psi)\to\Hom_{\lieh,L}(I,\psi)\xrightarrow{\;\rho^*\;}
\Hom_{\lieh,L}(V',\psi)\xrightarrow{\;\partial\;}H_1(\lieh,L;\mathcal T\otimes\psi^{-1})^*\to0
$$
is exact, where $\Hom_{\lieh,L}(V',\psi)$ is the space of elements of
$\Hom_{\lieh,L}(V,\psi)$ vanishing on $N$, and $\Hom_{\lieh,L}(I,\psi)$ is identified with
the source of $\operatorname{Ind}$ by \eqref{ind:eq:frobenius}.
\item[(ii)] If the seed is non-zero, then $\eta_{\lieh,0}=0$ if and only if
$\operatorname{aug}$ factors through $\mathcal T$, if and only if $\Hom_{\lieh,L}(\mathcal T,\psi)\neq0$.
\item[(iii)] For $\lambda\in\Hom_{\lieh,L}(V,\psi)$ the following are equivalent:
$\lambda\in\Image(\operatorname{Ind})$; $\lambda|_N=0$ and $\partial\lambda=0$;
$\lambda=\tilde\lambda\circ\rho$ for some $\tilde\lambda\in\Hom_{\lieh,L}(I,\psi)$. If
$\eta_{\lieh,0}\neq0$ they are equivalent to $\lambda|_{\ker\eta_{\lieh,0}}=0$.
Explicitly, $\partial\lambda$ is evaluated on a cycle $\sum_iZ_i\otimes c_i$ with
$\sum_i(Z_i-\psi(Z_i))c_i=0$ in $\mathcal T$ by lifting the $c_i$ to $\hat c_i\in I$; then
$\partial\lambda(\sum_iZ_i\otimes c_i)=\bar\lambda\big(\sum_i(Z_i-\psi(Z_i))\hat c_i\big)$,
the argument lying in $V'$, $\bar\lambda$ the functional induced by $\lambda$ on $V'$.
\item[(iv)] If $N=0$, then, with $h_i:=\dim H_i(\lieh,L;\mathcal T\otimes\psi^{-1})$, one has
$h_0\leq1$ and $\dim\Hom_{\lieh,L}(V,\psi)=1-h_0+h_1$ for a non-zero seed (both sides
possibly infinite). In particular $\Hom_{\lieh,L}(V,\psi)=\CC\cdot\eta_{\lieh,0}\neq0$ if
and only if $h_0=h_1=0$.
\end{itemize}
\end{proposition}

\begin{proof}
Since $C\cap L$ is finite, every $(0,C\cap L)$-module is projective
\cite[Lemma 2.4]{book_knappvogan1995}, and $P^{(\lieh,L)}_{(0,C\cap L)}$ sends projectives to
projectives \cite[p.~105]{book_knappvogan1995}. By the Mackey isomorphism
\cite[Theorem 2.103]{book_knappvogan1995},
$I\otimes\psi^{-1}\cong P^{(\lieh,L)}_{(0,C\cap L)}\big(X\otimes D^*_{\lieq\cap\liep}\otimes\psi^{-1}\big)$,
which is therefore projective in $\mathcal C(\lieh,L)$, and
$$
H_i(\lieh,L;I\otimes\psi^{-1})\;=\;0\qquad(i\geq1),
$$
relative Lie algebra homology being the derived functor of the coinvariants
\cite[(2.113)]{book_knappvogan1995}.
The long exact homology sequence of
$0\to V'\to I\to\mathcal T\to0$, twisted by $\psi^{-1}$, therefore ends with
$$
0\to H_1(\lieh,L;\mathcal T\otimes\psi^{-1})\to H_0(\lieh,L;V'\otimes\psi^{-1})\to
H_0(\lieh,L;I\otimes\psi^{-1})\to H_0(\lieh,L;\mathcal T\otimes\psi^{-1})\to0,
$$
and dualizing gives (i). (ii): the seed being non-zero, $\Hom_{\lieh,L}(I,\psi)=
\CC\cdot\operatorname{aug}$, and $\eta_{\lieh,0}=\rho^*(\operatorname{aug})$ vanishes if and
only if $\operatorname{aug}$ lies in the image of $\Hom_{\lieh,L}(\mathcal T,\psi)$. (iii): the
first two conditions are equivalent by (i), the second and the third by the definition of
$\partial$ as the connecting map; if $\eta_{\lieh,0}\neq0$, then $\ker\eta_{\lieh,0}=
\rho^{-1}(W_\psi(I))$ by Proposition \ref{ind:prop:factorization}, and $\lambda$ factors
through $\rho$ if and only if it vanishes on $\rho^{-1}(W_\psi(I))$, $I/W_\psi(I)$ being a
line. The formula for $\partial$ is that of the connecting homomorphism. (iv): by (i), with
$V'=V$, $\dim\Hom_{\lieh,L}(V,\psi)=\dim\Hom_{\lieh,L}(I,\psi)-h_0+h_1$, and
$\dim\Hom_{\lieh,L}(I,\psi)=1$; $h_0\leq1$ as $H_0(\mathcal T\otimes\psi^{-1})$ is a quotient of the
line $H_0(I\otimes\psi^{-1})$.
\end{proof}

Part (iii) is Proposition \ref{ind:prop:factorization} in another form. The new ingredient
is the boundary module $\mathcal T$, which carries the obstruction. We remark that the condition $\partial\Lambda=0$ for the single functional $\Lambda$ is weaker
than $\partial=0$ on all of $\Hom_{\lieh,L}(V',\psi)$ as soon as the latter has dimension greater
than one.

\begin{remark}\label{ind:rmk:imgeometric}
Of the Rankin--Selberg data, the proposition uses only that $\lieq\cap\lieh=0$ and that $C\cap L$
is finite. For a pair with $\lieq\cap\lieh\neq0$ (the Shalika case, the linear periods at the
complex places), $H_1(\lieh,L;I\otimes\psi^{-1})$ is replaced by
$H_1(\lieq\cap\lieh,C\cap L;X\otimes\psi^{-1})$ instead of vanishing, and (i) acquires a
correction term. On the flag variety one expects $I$ to be the module of sections over the open
$H_\CC$-orbit $O_H$ of the standard module realizing $V$, $\rho$ to be the restriction, and
$\mathcal T$ to be the module of local cohomology along $\mathcal X\smallsetminus O_H$, supported
on the intersection of the closed $K_\CC$-orbit with the boundary. Under (T), the first two
assertions are proved, up to isomorphisms and a non-zero constant, in
sections~\ref{ind:sec:bc}--\ref{ind:sec:bccomparison} below (Theorem \ref{ind:thm:bc}). This is
not used in section~\ref{ind:sec:nonvanishing} or in
sections~\ref{ind:sec:axiomsII}--\ref{ind:sec:continuityRS}, which work directly with the
geometric module.
\end{remark}
\endgroup

\begingroup\emergencystretch=3em
\section{Non-vanishing on the bottom layer}\label{ind:sec:nonvanishing}

We prove that (N) holds, i.\,e.\ that $\eta_{\liel,0}=\eta_{\lieh,0}|_B$ is non-zero, if and only if
$\Hom_L(B,\varepsilon)\neq0$, for a class of pairs containing the Rankin--Selberg pairs at every
archimedean place. The criterion of Theorem \ref{ind:thm:nonvanishing} reduces this to a statement on
the compact data. Its proof uses the theorem of Borel, Bott and Weil (Theorem
\ref{ind:thm:borelbottweil}) for the Levi group $C$, which requires $C$ to meet every connected
component of $K$; at the real places of the Rankin--Selberg case it does not (Remark
\ref{ind:rmk:choiceofC}). We therefore pass to the subgroup $CK^0$, on which the theorem applies, and
back.

\subsection{Hypotheses}\label{ind:sec:cohhypotheses}

Let $(\lieg,K)\supseteq(\lieh,L)$ be reductive pairs with $\lieh$ and $\liel$ defined
over $\RR$ and $\theta$-stable, $L=K\cap H$, and use the data of section~\ref{ind:sec:etaconstruction} with
$\liep=\lieh$, $D=L$, $q=0$ and $Y=\psi$ one-dimensional, $\varepsilon:=\psi|_L$. Put
$K':=CK^0$, an open and closed subgroup of $K$, and $L':=L\cap K'$. We assume the following.
\begin{itemize}
\item[(Coh1)] $\lieq=\liec\oplus\lieu$ is a $\theta$-stable parabolic subalgebra, $C\subseteq K$
a closed subgroup normalizing $\lieq$ with $\Lie(C)_\CC=\liec\cap\liek_\CC$, and $X$ a
one-dimensional $(\lieq,C)$-module such that $X\otimes\bigwedge^{\dim\lieu}\overline\lieu$ has its
infinitesimal character within the fair range for $\lieq$.
\item[(Coh2)] $\lieg=\lieh+\lieq$ (condition \eqref{ind:cond:sum}).
\item[(Coh3)] $\lieq\cap\lieh=\overline\lieq\cap\lieh$, and $\liel\cap\lieq=\Lie(C\cap L)_\CC$.
\item[(Coh4)] The seed $\eta_{\lieq\cap\lieh}:X\otimes D^*_{\lieq\cap\lieh}\to Y$ is non-zero.
\item[(Coh5)] $L\cdot K'=K$, i.\,e.\ $L$ meets every coset of $CK^0$ in $K$.
\item[(Coh6)] $D_{\lieq\cap\lieh}$ is the trivial $(\lieq\cap\lieh,C\cap L)$-module.
\end{itemize}
The second condition in (Coh3) is condition \eqref{ind:cond:num} for $\liep=\lieh$. The first is
not among the conditions of section~\ref{ind:sec:etaconstruction}, where \eqref{ind:cond:int} is
empty for $\liep=\lieh$; it ensures that the seed is also equivariant for
$\overline{\lieq\cap\lieh}$, as is assumed there. Condition (Coh6) is the standing assumption of
section~\ref{ind:sec:etaconstruction}, under which Theorem \ref{ind:thm:nonvanishing} is proved.
We assume neither that $B$ is irreducible, nor that $CK^0=K$ or $L\cap CK^0=L^0$.

As in section~\ref{ind:sec:rslevi}, the relation \eqref{ind:eq:gammacomposition}, whose proof uses only
that $K'$ is an open subgroup of finite index, and \eqref{ind:eq:bqintermediateinduction} show that the
bottom layer is induced,
\begin{equation}\label{ind:eq:bottominduced}
B\;=\;\ind_{K'}^KB^\circ,
\end{equation}
$B^\circ$ the intermediate module of loc.\ cit., i.\,e.\ the bottom layer for the pair
$(\lieg,K')$, obtained from $X|_C$ by the Bernstein functor from $(\liek,C)$ to $(\liek,K')$ in
degree $S_\lieq$ (we suppress the twists as in section~\ref{ind:sec:inducedimagedata}); the
decomposition \eqref{ind:eq:bottominduced} is the decomposition into $CK^0$-isotypic pieces. Since $C$
meets every component of $K'$, Theorem \ref{ind:thm:borelbottweil} applies to $K'$: $B^\circ$ is
irreducible or zero, and $H_0(\overline\lieu\cap\liek;B^\circ)$ is a line if $B^\circ\neq0$.

\subsection{Three lemmas}\label{ind:sec:threelemmas}

\begin{lemma}[after {\cite[Lemma 3.6]{sun2019}}]\label{ind:lem:P}
Let $\liek$ be a Lie algebra over a field of characteristic $0$, $\liel,\lieb\subseteq\liek$
subalgebras with $\liek=\liel+\lieb$, $\lien\subseteq\lieb$ an ideal of $\lieb$, and $W$ a
completely reducible $\liek$-module which is a direct sum of finite-dimensional
$\liek$-modules on each of which every element of $\lien$ acts nilpotently. Let
$\lambda$ be a character of $\liel$ and $W^{(\liel,\lambda)}$ the space of vectors on which
$\liel$ acts by $\lambda$. Then $W^{(\liel,\lambda)}\cap\lien W=0$, i.\,e.\ the projection
$W^{(\liel,\lambda)}\to W/\lien W$ is injective.
\end{lemma}

\begin{proof}
Put $S:=W^{(\liel,\lambda)}\cap\lien W$; it is $\liel$-stable, $\liel$ acting on it by
scalars. As $\liek=\lieb+\liel$, the theorem of Poincar\'e, Birkhoff and Witt gives
$U(\liek)=U(\lieb)U(\liel)$, and $U(\lieb)\lien W\subseteq\lien W$ since
$[\lieb,\lien]\subseteq\lien$. Hence $M:=U(\liek)S=U(\lieb)S\subseteq\lien W$. $M$ is a
$\liek$-submodule; write $W=M\oplus M'$. Then $\lien W=\lien M\oplus\lien M'$ with
$\lien M\subseteq M$, $\lien M'\subseteq M'$, so that $M\subseteq\lien M$. $M$ is a direct
sum of simple modules $M_i$, each finite-dimensional, being generated by one vector of a
finite sum of the given summands of $W$, and $M_i\subseteq\lien M_i$. Every element of
$\lien$ acts nilpotently on $M_i$, so $\lien M_i\neq M_i$ for $M_i\neq0$ by the theorem of
Engel. Hence $M=0$, and $S=0$.
\end{proof}

Complete reducibility cannot be omitted: for $\liek=\lieb=\lien$ one-dimensional, $\liel=0$,
and $W$ a nilpotent Jordan block of size two, $W^{(\liel,0)}\cap\lien W=\lien W\neq0$. For
$K$ connected and $W$ irreducible the lemma is \cite[Lemma 3.6]{sun2019}. A second proof, by the density of the
$L_\CC^0$-orbit of the point $\lieb$ in the flag variety of $K^0_\CC$, is the model of the
proof of Theorem \ref{ind:thm:geometricN} below. We apply the lemma to $\liek_\CC$,
$\liel_\CC$, $\lieb=\overline\lieq\cap\liek_\CC$, $\lien=\overline\lieu\cap\liek_\CC$,
$\lambda=d\varepsilon$ and $W=B^\circ$. The hypothesis $\liek_\CC=\liel_\CC+
\overline\lieq\cap\liek_\CC$ follows from (Coh2): applying $\frac12(1+\theta)$ to
$\lieg=\lieh+\lieq$, both summands being $\theta$-stable, gives $\liek=\liel+\lieq\cap\liek$,
and complex conjugation gives the assertion for $\overline\lieq$; the elements of
$\overline\lieu\cap\liek_\CC$ are nilpotent elements of the reductive Lie algebra
$\liek_\CC$ and act nilpotently in every finite-dimensional representation. The remaining
hypotheses on $W=B^\circ$ are contained in the following.

\begin{lemma}\label{ind:lem:Bcompletelyreducible}
$B^\circ$ is a finite-dimensional, completely reducible $\liek_\CC$-module, and a completely reducible
representation of $K^0$ and of $K'$.
\end{lemma}

\begin{proof}
$K'$ being open in $K$, $\liek$ acts on the $(\liek,K')$-module
$B^\circ$ by the differential of the action of $K'$, so that every $K'$-submodule of $B^\circ$ is a
$(\liek,K')$-submodule; hence $B^\circ$ is an irreducible representation of the compact group $K'$
or zero, and therefore finite-dimensional. Its restriction to the compact group $K^0$ is completely
reducible, and its $K^0$-submodules are its $\liek$-submodules, $K^0$ being connected. Thus
$B^\circ$ is a finite-dimensional, completely reducible $\liek_\CC$-module.
\end{proof}

\begin{lemma}\label{ind:lem:A}
Assume (Coh5). Restriction $\lambda\mapsto\lambda|_{B^\circ}$ is an isomorphism
$$
\Hom_L(B,\varepsilon)\;\xrightarrow{\;\sim\;}\;\Hom_{L'}(B^\circ,\varepsilon|_{L'}).
$$
\end{lemma}

\begin{proof}
By (Coh5) there is one double coset $L\backslash K/K'$, so Mackey's formula gives
$B|_L=\ind_{L'}^L(B^\circ|_{L'})$, and the assertion is Frobenius reciprocity, induction and
coinduction agreeing for subgroups of finite index.
\end{proof}

Let $\eta^\circ_{\liel,0}$ be the functional on $B^\circ$ constructed in section~\ref{ind:sec:etaconstruction}
for the pairs $(\lieg,K')\supseteq(\lieh,L')$, with the same $\lieq$, $C$, $X$, with
$Y|_{(\lieh,L')}$ and the same seed. These data satisfy (Coh1)--(Coh4) and (Coh6): the
conditions on Lie algebras and the fair range do not see the components, and
$C\cap L'=C\cap L$ since $C\subseteq K'$.

\begin{lemma}\label{ind:lem:R}
Assume (Coh1)--(Coh6). Then $\eta_{\liel,0}|_{B^\circ}=c\cdot\eta^\circ_{\liel,0}$ for a
constant $c\neq0$ which depends only on the normalizations of the Haar measures.
\end{lemma}

\begin{proof}
We use the explicit formula of Corollary~\ref{ind:cor:expliciteta} for one-dimensional $Y$ and $\liep=\lieh$
on the compact data (Proposition~\ref{ind:prop:bottomlayer}): for $f\in\OO(K)$, on $C$-invariant representatives,
$$
\eta_{\liel,0}\big(f\otimes(u\otimes l\otimes x)\otimes\epsilon\big)\;=\;
\pi^*(\epsilon(u\wedge-))\cdot(f|_L\cdot1_Y)\cdot\big(l\cdot\eta_{\lieq\cap\lieh}(x)\big).
$$
The module $B$ is computed by the standard complex $R(K)\otimes_{R(C)}(\text{Koszul
complex})$ of Proposition~\ref{ind:prop:expliciteta}, with $R(K)=\OO(K)\,dk$, and $B^\circ$ by the same complex for
$K'$. Extension by zero $\OO(K')\to\OO(K)$, $f'\mapsto f'^0$, with $dk|_{K'}$ as the Haar
measure on $K'$, identifies $R(K')$ with the distributions supported on $K'$; it is left
$K'$-, right $C$- and right $\liek$-equivariant, so that it preserves $C$-invariant representatives, and $R(K)=\bigoplus_{\gamma\in K/K'}
\delta_\gamma R(K')$, which is the identity behind \eqref{ind:eq:gammacomposition}. Since the
differentials act through the right structure and the second tensor factor, extension by
zero is an injective map of complexes onto a direct summand, and it induces on $H_{S_\lieq}$
the unit $B^\circ\to\ind_{K'}^KB^\circ=B$ of the adjunction, i.\,e.\ the inclusion of
\eqref{ind:eq:bottominduced}. For $f=f'^0$ the restriction $f|_L$ is supported on
$L\cap K'=L'$ and equals $f'|_{L'}$ there, so that $f|_L\cdot1_Y=c\cdot(f'|_{L'}\cdot
1_{Y|L'})$, $c$ a ratio of the normalizations of the Haar measures on $L$ and $L'$; the
other two factors are the same for $K$ and $K'$.
\end{proof}

\subsection{Theorem N}\label{ind:sec:theoremN}

\begin{theorem}\label{ind:thm:N}
Assume (Coh1)--(Coh6). Then
\begin{itemize}
\item[(i)] $\dim\Hom_L(B,\varepsilon)\leq1$;
\item[(ii)] $\eta_{\liel,0}\neq0$ if and only if $\Hom_L(B,\varepsilon)\neq0$.
\end{itemize}
\end{theorem}

The proof uses Theorem~\ref{ind:thm:nonvanishing} for the pairs $(\lieg,CK^0)\supseteq(\lieh,L\cap CK^0)$,
where its hypotheses hold, and Corollary~\ref{ind:cor:expliciteta} through Lemma \ref{ind:lem:R}; both are
in section~\ref{ind:sec:inducedfunctionals}.

\begin{proof}
(i) By Lemma \ref{ind:lem:A}, $\Hom_L(B,\varepsilon)\cong\Hom_{L'}(B^\circ,\varepsilon)$, the
dual of $(B^\circ)^{(L',\varepsilon)}$, $B^\circ$ being a finite-dimensional, hence completely
reducible, representation of the compact group $L'$. This space lies in
$(B^\circ)^{(\liel,d\varepsilon)}$: $L'$ is open in $L$, $K'$ being open in $K$, so that $\liel$ is
the complexified Lie algebra of $L'$, and $\liel$ acts on the $(\liek,K')$-module $B^\circ$ by the
differential of the action of $L'$. The space $(B^\circ)^{(\liel,d\varepsilon)}$ injects into the line
$H_0(\overline\lieu\cap\liek;B^\circ)$ by Lemma \ref{ind:lem:P}.

(ii) If $\eta_{\liel,0}\neq0$, it is a non-zero element of $\Hom_L(B,\varepsilon)$, being
$(\liel,L)$-equivariant by the construction of section~\ref{ind:sec:etaconstruction}. Conversely, let $\Hom_L(B,\varepsilon)\neq0$; by Lemma \ref{ind:lem:A}
there is $0\neq v\in(B^\circ)^{(L',\varepsilon)}$. We apply Theorem~\ref{ind:thm:nonvanishing} to
$(\lieg,K')\supseteq(\lieh,L')$. Here $\liep=\lieh$, $D=L'$, $X$ and $Y$ are one-dimensional, and $C$ meets every
component of $K'=CK^0$; the conditions \eqref{ind:cond:sum}--\eqref{ind:cond:num}, the fair range and the triviality of
$D_{\lieq\cap\lieh}$ hold by (Coh1)--(Coh3), (Coh6). Its condition (i) holds for every
$x\neq0$, $X$ being one-dimensional, and (ii) is (Coh4). As
$\liev=0$, its condition (iii) asks that the natural map
$(B^\circ)^{(L',\varepsilon)}\to H_0(\overline\lieu\cap\liek;B^\circ)$ be non-zero, which
holds at $v$ by Lemma \ref{ind:lem:P}. Hence $\eta^\circ_{\liel,0}\neq0$, and
$\eta_{\liel,0}|_{B^\circ}\neq0$ by Lemma \ref{ind:lem:R}.
\end{proof}

\begin{remark}\label{ind:rmk:nonvanishinggap}
Theorem \ref{ind:thm:N} extends Theorem \ref{ind:thm:nonvanishing} to pairs for which $C$ does not meet every component of $K$, under (Coh5).
The obstruction is the one recorded in Remark \ref{ind:rmk:nonvanishingcomponents}: for $CK^0\neq K$
the module $L_{S_\lieq}P(Z)=\ind_{K'}^KB^\circ_Z$ may be reducible, and
$H_0(\overline\lieu\cap\liek;\ind_{K'}^KB^\circ_Z)=\bigoplus_{\gamma\in
K/K'}H_0(\overline\lieu\cap\liek;\gamma B^\circ_Z)$, of which the class in the proof of Theorem
\ref{ind:thm:nonvanishing} sees only the summand $\gamma=1$. For one-dimensional $Y$ and $L\cdot
CK^0=K$, Lemmas \ref{ind:lem:A} and \ref{ind:lem:R} reduce the question to $K'$, where Theorem
\ref{ind:thm:nonvanishing} applies. For higher-dimensional $Y$, or $L\cdot CK^0\neq K$, we have
neither a proof nor a counterexample; neither case occurs in this paper.
\end{remark}

\subsection{The Rankin--Selberg case}\label{ind:sec:nonvanishingRS}

\begin{theorem}\label{ind:thm:NR}
In the Rankin--Selberg data of section~\ref{ind:sec:inducedimagedata}, at every archimedean
place and for finitely many archimedean places, for every $n\geq1$, every $\mu$,
every quasi-character $\chi$ and every non-zero seed,
$$
\eta_{\liel,0}\neq0\quad\Longleftrightarrow\quad\Hom_L\big(B,\chi^{-1}|_L\big)\neq0,
$$
and $\dim\Hom_L(B,\chi^{-1}|_L)\leq1$.
\end{theorem}

\begin{proof}
We verify (Coh1)--(Coh6). (Coh1): $\lieq$ is the $\theta$-stable Borel subalgebra of section
\ref{ind:sec:transversalborel}, $C$ its compact Levi group (section~\ref{ind:sec:rslevi}), and
$X\otimes\bigwedge^{\dim\lieu}\overline\lieu$ has its infinitesimal character in the fair range by
Lemma \ref{ind:lem:rsfairrange}. (Coh2) is \eqref{ind:eq:transversalityborel}. (Coh3)
and (Coh6): $\lieq\cap\lieh=\overline\lieq\cap\lieh=0$ (section~\ref{ind:sec:transversalborel}), and
$\liel\cap\lieq=0=\Lie(C\cap L)_\CC$, $C\cap L$ being trivial by Lemma \ref{ind:lem:cl}. (Coh4) is the
assumption on the seed. (Coh5) is Lemma \ref{ind:lem:LCK}. For finitely many places one applies the
same to $\prod_vK_v\supseteq\prod_vL_v$, with $B=\bigotimes_vB_v$. Theorem \ref{ind:thm:N} applies.
\end{proof}

The proof uses section~\ref{ind:sec:inducedfunctionals} through Theorem
\ref{ind:thm:nonvanishing} and Corollary \ref{ind:cor:expliciteta}, only sections~\ref{ind:sec:rsdatum} and~\ref{ind:sec:rsfunctional} of the Rankin--Selberg datum, and Lemma
\ref{ind:lem:cl}, which rests on the elementary Lemma \ref{ind:lem:mirabolic}. The condition $\Hom_L(B,\varepsilon)\neq0$ is one of
compact branching. We record the cases in which it is verified in this paper.

\begin{corollary}\label{ind:cor:Ncases}
In the situation of Theorem \ref{ind:thm:NR}, \textup{(N)} holds for every quasi-character $\chi$ and
every non-zero seed in each of the following cases:
\begin{itemize}
\item[(a)] $F_v=\RR$, $n\geq3$, $\mu$ satisfies \textup{(T)} of section~\ref{ind:sec:rslevi}, and the two factors of
$V$ satisfy \textup{(Il)} of section~\ref{ind:sec:rsweights};
\item[(b)] $F_v=\RR$, $n=2$, under the hypotheses of the paragraph following Proposition
\ref{ind:prop:kastenschmidt};
\item[(c)] $F_v=\RR$, $n=1$, for every $\mu$;
\item[(d)] $F_v=\CC$, if $\mathrm{dist}(a,\lambda(b,0))=0$, $a$ and $b$ denoting the highest weights of the two factors
of $B$, and $\lambda(b,0)$ and $\mathrm{dist}$ being as in section~\ref{ind:sec:rsweights};
\item[(e)] $F_v=\RR$, every $n\geq1$, if the highest weights $k=(k_1,\dots,k_{\lfloor(n+1)/2\rfloor})$ and
$l=(l_1,\dots,l_{\lfloor n/2\rfloor})$ of the two factors of the irreducible $\SO(n+1)\times\SO(n)$-module
$B^\circ|_{K^0}$ satisfy $k_1\geq l_1\geq k_2\geq l_2\geq\cdots$, the last inequality being $k_r\geq|l_r|$ for
$n=2r$ and $l_{r-1}\geq|k_r|$ for $n=2r-1\geq3$.
\end{itemize}
For finitely many places \textup{(N)} holds if it holds at every place.
\end{corollary}

\begin{proof}
By Theorem \ref{ind:thm:NR} it suffices that $\Hom_L(B,\varepsilon)\neq0$, and for finitely many places
$\Hom_L(B,\varepsilon)=\bigotimes_v\Hom_{L_v}(B_v,\varepsilon_v)$. (a): under (Il) the highest weights of section
\ref{ind:sec:rsweights} satisfy the condition of (e), and by Lemma \ref{ind:lem:bottomgeo} they are those of
$B^\circ|_{K^0}$ up to the sign of the last coordinate; so (a) is contained in (e), whose proof does not use
\cite{multone} (it is also \cite[Theorem~\xnum{mult:thm:rsreal}{8.12}\,(ii)]{multone}). (b): by
the paragraph following Proposition \ref{ind:prop:kastenschmidt} the restriction map
$\Hom_{\lieh,L}(V,\psi)\to\Hom_L(B,\varepsilon)$ is injective with non-zero source. (c): here
$K=\Oo(2)\times\Oo(1)$, $C=C_2\times C_1$ with $C_2\cong\SO(2)$ and $C_1=\Oo(1)$ (Remark
\ref{ind:rmk:choiceofC}), so that $K'=CK^0=\SO(2)\times\Oo(1)$, and the element $(\diag(-1,1),-1)$ of
$L=\Oo(1)$ does not lie in $K'$; so $L'=\{1\}$, and by Lemma \ref{ind:lem:A}, (Coh5) holding by Lemma
\ref{ind:lem:LCK}, $\Hom_L(B,\varepsilon)\cong\Hom_\CC(B^\circ,\CC)$. Here $K'=C$, and $S_\lieq=\dim\lieu\cap\liek=0$,
$\liek$ being contained in $\liec$; so $B^\circ$ is the line $X|_C$ itself, and $\Hom_\CC(B^\circ,\CC)\neq0$. (d): at a
complex place a quasi-character is trivial on $L=\U(n)$, so that $\varepsilon=1$, and by (Br) for
$\U(n+1)\supseteq\U(n)$, as in section~\ref{ind:sec:rsweights}, $\Hom_L(B,\det^0)\neq0$ if and only if
$\mathrm{dist}(a,\lambda(b,0))=0$; the statement of (Br) there holds for every $n\geq1$. (e): by
\eqref{ind:eq:ckzeroindex}, $CK^0$ is the kernel of the determinant on the factor $K_{m_0}$, which on
$L=\Oo(n)$ is $\det l$ (proof of Lemma \ref{ind:lem:LCK}); so $L'=\SO(n)\subseteq K^0$, on which
$\varepsilon$ is trivial, a quasi-character factoring through the determinant. By Lemma \ref{ind:lem:A},
$\Hom_L(B,\varepsilon)\cong\Hom_{\SO(n)}(B^\circ,\CC)$, which is non-zero if and only if the dual of the module of
highest weight $l$, of highest weight $-w_0l$, occurs in the restriction to $\SO(n)$ of the module of highest
weight $k$; as $-w_0l$ differs from $l$ at most by the sign of the last coordinate, and (Br) from
$\SO(n+1)$ to $\SO(n)$ involves the last coordinate only through its absolute value, this is the condition
of (e).
\end{proof}

Case (c) is the case $n=1$ of (e), where the condition is empty. For the trivial coefficient system $\mu=0$ the conditions of (d) and (e)
hold at every place (Proposition \ref{ind:prop:Nzero} below).

Conversely, $\Hom_L(B,\varepsilon)=0$ at a real place where the highest weights $k$, $l$ of (e)
violate the condition there, and at a complex place with $\mathrm{dist}(a,\lambda(b,0))>0$, by Lemma
\ref{ind:lem:A} and (Br) as in the proof of (e) and (d). Under (T), by Lemma
\ref{ind:lem:bottomgeo}, the violation of the condition of (e) is the case $\mathrm{dist}(\mu_\pi,\mu_\sigma)>0$ in the
notation of \cite[Remark~\xnum{mult:rmk:rsrealrange}{8.13}]{multone}; the Euler identity there is not used. Theorem \ref{ind:thm:NR} says that (N) then fails for every seed, so
that $\eta_{\lieh,0}$ vanishes on the bottom layer for every $s$ (Lemma \ref{ind:lem:etapolynomial}).
Under (T) it does not vanish identically in $s$ (Corollary \ref{ind:cor:bc}); the input is the following proposition for the
trivial coefficient system.

\begin{proposition}\label{ind:prop:Nzero}
Let $\mu=0$. At every archimedean place and for finitely many archimedean places, for every $n\geq1$ and
every quasi-character $\chi$,
$$
\Hom_L\big(B,\chi^{-1}|_L\big)\;\neq\;0,
$$
and the same holds for the bottom layer of the twist of $A_\lieq(0)$ by a character of $\pi_0(G)$. Hence, by Theorem
\ref{ind:thm:NR}, \textup{(N)} holds for $\mu=0$, every quasi-character $\chi$ and every non-zero
seed.
\end{proposition}

\begin{proof}
For finitely many places $\Hom_L(B,\varepsilon)=\bigotimes_v\Hom_{L_v}(B_v,\varepsilon_v)$, and it suffices to
treat one place. The twists of section~\ref{ind:sec:inducedimagedata} by $D_\liek^*$, and of $A_\lieq(\mu)$ by a
character of $\pi_0(G)$, are trivial on $K^0$; so by Proposition \ref{ind:prop:ktypeweight} at $\mu=0$ the module
$B^\circ|_{K^0}$ is irreducible of highest weight $2\rho(\lieu\cap\lies)$ with respect to $\lieq\cap\liek$. At a
real place the coefficient of $e_j$ in $2\rho(\lieu\cap\lies)$ is $m+2-2j$ for $\GL_m(\RR)$, in coordinates of $\liet$
numbered and signed as in the proof of Corollary \ref{ind:cor:R1R2} for the Borel subalgebra $\lieq$, where the multiset
$\Delta(\lieu\cap\lies)$ is determined (section~\ref{ind:sec:rsweights}); $\lieq$ is defined by an element $\xi\in\liet$ as there, the
half sum of its positive coroots being fixed by $\theta$; in the standard coordinates of $\SO(m)$ this holds up to the
sign of the last coordinate if $m$ is even. So, up to the sign of the last coordinate, $k_j=n+3-2j$ and
$l_j=n+2-2j$ in Corollary \ref{ind:cor:Ncases}\,(e); then $k_j-l_j=1=l_j-k_{j+1}$, and the last inequality of (e)
is $k_r=3\geq2=|l_r|$ for $n=2r$ and $l_{r-1}=3\geq2=|k_r|$ for $n=2r-1\geq3$, the condition being empty for
$n=1$. So (e) applies, for every $n\geq1$ and every quasi-character $\chi$. At a complex place, with $\lieq=\lieb\times\lieb^t$ as in
section~\ref{ind:sec:transversalborel} and $\lien$ the nilpotent radical of $\lieb$, we have
$\lieu\cap\lies=\{(X,X^t)\}$ and $\lieu\cap\liek=\{(X,-X^t)\}$, $X\in\lien$, and $(H,-H^t)\in\liec\cap\liek$ maps
$(X,\pm X^t)$ to $([H,X],\pm[H,X]^t)$; so $2\rho(\lieu\cap\lies)=2\rho(\lieu\cap\liek)$ is, on the factor $\U(m)$, the sum
$(m-1,m-3,\dots,1-m)$ of the positive roots. Thus $a=(n,n-2,\dots,-n)$ and $b=(n-1,n-3,\dots,1-n)$, and
$\lambda(b,0)=b$ interlaces $a$. A quasi-character is of the form of section
\ref{ind:sec:rsfunctional} with $\delta=0$ at a complex place, hence trivial on $L=\U(n)$, and (d) applies, for
every quasi-character $\chi$.
\end{proof}

The proof uses neither (Wt) nor (Il). At a complex place the assertion for every
$\chi$ rests on the definition of a quasi-character, which is trivial on $\U(n)$.

\begin{remark}\label{ind:rmk:Nliterature}
At the complex places, where $K$ and $C$ are connected, Theorem \ref{ind:thm:NR} is also a
consequence of \cite[Theorem 1.7, Theorem 1.10, Lemma 3.6]{sun2019}, granted the identification of
Sun's functional with $\eta_{\liel,0}$ (Remark \ref{ind:rmk:etaprovenance}). Sun's Theorem 1.7 concerns a
compact connected group and a subgroup satisfying his condition (41), which holds for the
Rankin--Selberg compact data, both intersections being zero. At the real places Sun's Proposition 1.9
and Theorem 1.10 assume the Levi group connected, which fails (Remark \ref{ind:rmk:choiceofC}), and his
Theorem 1.7 gives the statement at the level of $K^0$ only. The reduction through $CK^0$ and Lemmas
\ref{ind:lem:A}, \ref{ind:lem:R} is what is needed there. Theorem \ref{ind:thm:N} applies beyond the
Rankin--Selberg case, e.\,g.\ to the linear periods of \cite[section~\xnum{mult:sec:caseFJ}{8.5}]{multone} and to the orthogonal
Gan--Gross--Prasad pairs $\SO(n,1)\times\SO(n-1,1)$ of \cite[section~\xnum{mult:sec:caseOGGP}{8.8}]{multone}, where $L\cap CK^0\neq
L^0$ may occur.
\end{remark}

\begin{remark}\label{ind:rmk:seed}
(N) and (C) are statements over $\CC$ and use no equivariance of the seed under a component group:
$C\cap L=\{1\}$ (Lemma \ref{ind:lem:cl}), and for locally algebraic data the functional is that of the
underlying complex data (Proposition \ref{ind:prop:complexrealization}).
\end{remark}
\endgroup

\begingroup\emergencystretch=3em
\section{Generic vanishing on the boundary and \texorpdfstring{$\eta_s=a(s)\Lambda_s$}{the comparison of the functionals}}\label{ind:sec:genericvanishing}

Let $\Lambda_s$ be the archimedean Rankin--Selberg functional of section~\ref{ind:sec:rsfunctional} at
the quasi-character $\chi_s=\chi\otimes|\det|^s$. We show that under (T) of section~\ref{ind:sec:rslevi} the functional $\eta_s$, i.\,e.\
$\eta_{\lieh,0}$ at $\chi_s$, is $a(s)\Lambda_s|_V$ for every $s$, with $a$ a polynomial. The argument has two parts. For
all $s$ outside a discrete set $E$ the restriction to the open $H_\CC$-orbit induces an
isomorphism on $(\lieh,\psi_s)$-coinvariants (Theorem \ref{ind:thm:genericvanishing}),
because every stabilizer on the boundary contains a torus on which the central character
$\nu$ of $H$ is non-trivial; this gives multiplicity one off $E$. Two holomorphic families
of equivariant functionals which are proportional off a set with empty interior are then
proportional everywhere (Theorem \ref{ind:thm:rigidity}). Multiplicity one at
$s\in E$ is not used, and (N) is used only to show that $a$ has no zeros. The method needs a
split central torus in $H$, and does not reach the orthogonal or unitary Gan--Gross--Prasad
pairs. In section~\ref{ind:sec:geometriccomparison} we compare $\eta_s$ with the functional obtained
from the open orbit and show that $a$ is not identically zero, for every coefficient system satisfying (T), using
Proposition \ref{ind:prop:Nzero}. The last subsection, \ref{ind:sec:zeros}, concerns the order of the zeros of $a'$ and is independent of the rest of the argument.

\subsection{Datum and axioms}\label{ind:sec:axiomsII}

Let $G$ be a real reductive group of Harish-Chandra class, $H\subseteq G$ a closed reductive
subgroup, and $K\subseteq G$ a maximal compact subgroup such that $L:=H\cap K$ is maximal compact in
$H$. Write $(\lieg,K)\supseteq(\lieh,L)$ for the associated pairs, and let $G_\CC\supseteq H_\CC$ and
$K_\CC\supseteq L_\CC$ be the complexifications. Here $L_\CC$ is the Zariski closure of $L$ in $H_\CC$,
that is, the algebraic group associated with the compact group $L$ \cite[Chapter~VI, \S VIII,
Definition~3, p.~197, Proposition~3 and the remark following it, p.~198]{chevalley1946}. Let $\mathcal X$ be the flag variety of
$\lieg$, and $\D_\lambda$ the sheaf of $G_\CC$-equivariant twisted differential operators
on $\mathcal X$ attached to $\lambda$; it is locally isomorphic to $\D_{\mathcal X}$. Let
$V$ be a $(\lieg,K)$-module with Casselman--Wallach globalization $V^\infty$.

\smallskip
\noindent{\em Split centre.} There is an algebraic character $\nu:H_\CC\to\Gm$, defined over
$\RR$, with $|\nu|$ non-trivial on $H(\RR)$. For a continuous character $\psi_0$ of $H(\RR)$ and $c\in\CC^\times$, put
$\psi_s:=\psi_0\cdot|\nu|^{cs}$, so that
$$
d\psi_s\;=\;d\psi_0+s\,c\,d\nu\quad\text{on }\lieh,\qquad
\psi_s|_L\;=\;\psi_0|_L\;=:\;\varepsilon\quad\text{for all }s,
$$
since $|\nu|$ is trivial on $L$. We assume that $d\psi_s$ is invariant under $\Ad(H_\CC)$; this is
automatic if $H_\CC$ is connected. For $\SO(n)\subset\SO(n+1)\times\SO(n)$ and
$\U(n)\subset\U(n+1)\times\U(n)$ every character of $H(\RR)$ is unitary, and there is no
such family.

\smallskip
We formulate the following axioms.
\begin{itemize}
\item[(Orb)] $H_\CC$ has finitely many orbits on $\mathcal X$, and an open orbit
$O_H=H_\CC\cdot x_0$ with finite stabilizer. Put $S:=\mathcal X\smallsetminus
O_H$. Then $O_H\cong H_\CC/H_{\CC,x_0}$ is affine, and so is the
inclusion $j:O_H\hookrightarrow\mathcal X$.
\item[(Tr$_\nu$)] For every $y\in S$ the character $\nu$ is non-trivial on the identity component
$H_{\CC,y}^0$ of the stabilizer; equivalently, there is a cocharacter
$\tau_y:\Gm\to H^0_{\CC,y}$ with $m_y:=\langle\nu,\tau_y\rangle\neq0$.
\item[(Re)] There are a character $\varepsilon_G$ of $G$ with $d\varepsilon_G|_\lieh=0$, a
closed $K_\CC$-orbit $Q\subseteq\mathcal X$, and a strongly $K_\CC$-equivariant twisted line bundle
(equivariant in the sense of \cite[4.7, p.~83]{kashiwara1989})
$\Ll_Q$ on $Q$, such that $\Mm:=i_+\Ll_Q$ satisfies $H^{>0}(\mathcal X,\Mm)=0$ and
$V\otimes\varepsilon_G\cong\Gamma(\mathcal X,\Mm)$ as $(\lieg,K)$-modules.
\item[(Op)] $Q\cap O_H$ is a single $L_\CC$-orbit $Z=L_\CC\cdot x$, with finite
stabilizer $L_{\CC,x}$.
\item[(An$''$)] There is a family $\Lambda_s\in\Hom_H(V^\infty,\psi_s)$, $s\in\CC$, of
continuous non-zero functionals such that $s\mapsto\Lambda_s(v)$ is entire for every
$v\in V$.
\end{itemize}
(An$''$) is a strengthening of the hypothesis (An$'$) of \cite[section~\xnum{mult:sec:hypothesesA}{5.6}]{multone}, which asks for
polynomiality at one vector of the bottom layer only. (Tr$_\nu$) is a sufficient condition only; it fails, for example, at orbits with unipotent
stabilizer, and vanishing may hold there for other reasons. In (Re) the character
$\varepsilon_G$ changes $\psi_0$ only on $L$, and neither Theorem
\ref{ind:thm:genericvanishing} nor (Op) is affected by it. Only the orbits whose closure
meets the support of the module considered enter the proof of Theorem
\ref{ind:thm:genericvanishing}; for the Rankin--Selberg pairs (Tr$_\nu$) holds at every orbit
(Lemma \ref{ind:lem:mirabolic}), and we do not use this refinement.

\subsection{Standard facts}\label{ind:sec:standardfacts}

The proofs of this section use the following facts on (twisted) $\D$-modules, which are
standard. We list them with locators. Where we know no printed statement, a proof is given
after the list. For a closed immersion we
use left modules after side change.
\begin{itemize}
\item[(St1)] The Chevalley--Eilenberg complex of a bounded complex of quasi-coherent
$\D_\lambda$-modules commutes with $R\Gamma$: its differentials are differential operators,
and \v{C}ech complexes for an affine cover compute it termwise. We know no printed
statement for complexes whose differentials are only additive; see the proof below.
\item[(St2)] Kashiwara's equivalence for quasi-coherent $\D_\lambda$-modules supported on a
smooth closed subvariety, $i_+=i_*(\D_{U\leftarrow O}\otimes_{\D_O}-)$, and local freeness
of $\D_{U\leftarrow O}$ over $\D_O$: \cite[Theorem 1.6.1, p.~48, Corollary 1.6.2, p.~50,
Definition 1.3.3, p.~23, Example 1.3.5, p.~24]{hottatakeuchitanisaki},
\cite[VI, Theorems 7.11, 7.13]{borel1987}; twisted:
\cite[4.16, pp.~87--88]{kashiwara1989} (local triviality of an equivariant TDO on a
homogeneous space), \cite[Theorem 3.7.21(3), Corollary 3.7.22, Lemma 3.7.10]{hayashijanuszewski}.
\item[(St3)] Associativity of tensor products over $\D$, the projection formula for $Ru_*$,
and the side change $\D_{Y\leftarrow X}\cong f^{-1}(\D_Y\otimes\omega_Y^{-1})\otimes\omega_X$:
\cite[proof of Proposition 1.5.21, pp.~41--42, Proposition 1.2.12, p.~21, Lemma 1.3.4,
p.~24]{hottatakeuchitanisaki}; twisted: \cite[Lemma 2.11.1 and (2.11.1),
pp.~72--73]{kashiwara1989}, \cite[Lemma 3.7.32(1)]{hayashijanuszewski}.
\item[(St4)] The triangle $R\Gamma_{S'}\Mm\to\Mm\to Ru_*u^*\Mm\to$ for $S'$ closed with open
complement $u$: \cite[Proposition 1.7.1(i), p.~54]{hottatakeuchitanisaki}.
\item[(St5)] On a homogeneous space $H_\CC/H_y$, $H_\CC$-equivariant quasi-coherent
$\OO$-modules correspond to locally finite rational $H_y$-modules by taking the fibre at
$y$ \cite[Theorem 4.8.1, p.~84]{kashiwara1989}; for an $H_\CC$-equivariant TDO an element
$Y\in\lieh_y$ acts on the fibre of a right module by the scalar
$\lambda_y(Y)+\tr(\ad Y\,|\,\lieh/\lieh_y)$, $\lambda_y$ the TDO constant at $y$, defined
in the proof below.
\item[(St6)] The derivative of the adjoint action on a $G_\CC$-equivariant TDO is the
commutator with the image of $\lieg$ \cite[4.2--4.6, pp.~81--83]{kashiwara1989}; for
$\D_\lambda$ the action is the one induced from the presentation (TD2) of
section~\ref{ind:sec:centre}, and a proof is given below.
\item[(St7)] The quotient $H_\CC/F$ is affine for $F$ reductive (here finite, or $F=L_\CC$); see
\cite[Theorem 1.1, p.~27, Amplification 1.3, p.~30]{mumfordfogartykirwan1994},
\cite[Proposition 0.1, pp.~4--5]{mumfordfogartykirwan1994}, and \cite[II.6.3, p.~95, Theorem II.6.8,
p.~98]{borel1991}. For an affine algebraic group $G'$ acting on a variety and a point $x$, the orbit
map induces $G'/G'_x\cong G'\cdot x$ \cite[Proposition II.6.7, p.~98]{borel1991}, since the orbit
map is separable in characteristic $0$. See the proof below.
\item[(St8)] For a free open orbit, $\D_\lambda|_{O_H}\cong\D_{H_\CC}$ compatibly with
$\lieh\to\D_\lambda$, and the Chevalley--Eilenberg complex $CE_\bullet(\lieh;M\otimes\psi^{-1})$
of a $\D_{H_\CC}$-module $M$ is the de Rham complex of $M\otimes(\OO,d-\psi)$ in the
right-invariant frame. A proof is given below using PBW for the action algebroid
\cite[Theorem 3.1, p.~198]{rinehart1963}, Cartan's formula for the de Rham differential, and
Poincar\'e duality \cite[Corollary 3.6, p.~185]{book_knappvogan1995}.
\item[(St9)] We use the de Rham cohomology of $i_+$ along a closed embedding (shift by the
codimension), the projection formula for a flat line bundle, and the comparison of algebraic
de Rham cohomology of $L_\CC$ with singular cohomology; see \cite[Proposition 1.5.28(i), p.~46, Proposition 1.5.21, p.~41, Proposition 1.5.24, p.~42,
Corollary 1.7.5, p.~56]{hottatakeuchitanisaki}, \cite[Theorem~1, p.~95]{grothendieck1966}. By
\cite[Chapter~VI, \S IX, Proposition~2, p.~200, \S XII, Theorem~4, p.~211]{chevalley1946}, $L_\CC$
is homeomorphic to $L\times\RR^{\dim L}$, so that $\pi_0(L)=\pi_0(L_\CC)$ and
$L\cap L^0_\CC=L^0$. For the right module $\omega$ of a smooth variety, $\omega\otimes^L_{\D}\OO$
is the de Rham complex shifted by the dimension
\cite[Lemma 1.5.27, (1.5.6), p.~44]{hottatakeuchitanisaki}. The shift by the codimension is
derived in the proof below.
\item[(St10)] A strongly equivariant $\D$-module on a torsor is $\OO\otimes(\text{fibre})$. This is
Lemma \ref{ind:lem:trivialconnection} with trivial stabilizer (strong equivariance is defined before
that lemma); cf.\ \cite[4.6, 4.7, pp.~82--83, Theorem 4.10.2, p.~85, Proposition 4.11.1,
p.~86]{kashiwara1989}, where the proof is sketched, and, in the untwisted coherent case,
\cite[proof of Theorem 11.6.1(i), p.~287]{hottatakeuchitanisaki}. The action of an algebraic group
on the global sections of an equivariant quasi-coherent sheaf is locally finite, by the argument of
\cite[I.1.9, Proposition, p.~54]{borel1991}; see the proof below.
\end{itemize}

For $Y\in\lieg$ we write $\xi_Y$ for the vector field $(\xi_Yf)(x)=\frac{d}{dt}f(\exp(-tY)x)|_{t=0}$,
so that $Y\mapsto\xi_Y$ is a homomorphism of Lie algebras, and $\partial:U(\lieg)\to\Gamma(\mathcal X,\D_\lambda)$
for the structure map, with (TD1) and (TD2) of section~\ref{ind:sec:centre}.

\begin{proof}[Proof of (St1)]
Let $\Nn$ be a bounded complex of $\D_\lambda$-modules which are quasi-coherent over $\OO$, $\lieh$ acting
through $\lieh\to\Gamma(\mathcal X,\D_\lambda)$, and $CE_\bullet(\lieh;\Nn\otimes\psi^{-1})$ the total complex of the
double complex of sheaves of vector spaces $\bigwedge^p\lieh\otimes\Nn^q$. We show
$$
\CC_\psi\otimes^L_{U(\lieh)}R\Gamma(\mathcal X,\Nn)\;\cong\;R\Gamma\big(\mathcal X,CE_\bullet(\lieh;\Nn\otimes\psi^{-1})\big).
$$
Fix a finite cover $\mathfrak U$ of $\mathcal X$ by affine open subsets $U_i$, and for a sheaf $\Ff$ of vector
spaces let $\mathcal C^\bullet(\mathfrak U,\Ff)$, $\mathcal C^k(\mathfrak U,\Ff)=\bigoplus_{i_0<\dots<i_k}j_{I*}(\Ff|_{U_I})$,
$U_I=U_{i_0}\cap\dots\cap U_{i_k}$, be the sheafified \v{C}ech complex. It is a resolution of $\Ff$
\cite[III, Lemma 4.2]{hartshorne1977}, functorial for additive maps of sheaves; for a $\D_\lambda$-module its
terms are $\D_\lambda$-modules and its differentials are $\D_\lambda$-linear. As $\mathcal X$ is separated, $U_I$
and $j_I$ are affine, so for $\Ff$ quasi-coherent over $\OO$ the terms are $\Gamma$-acyclic. Injective
$\D_\lambda$-modules are flasque (the proof of \cite[III, Lemma 2.4]{hartshorne1977} applies to any sheaf of
rings), so $R\Gamma(\mathcal X,\Nn)$ is represented, as a complex of $U(\lieh)$-modules, by the bounded complex
$\check C=\Gamma(\mathcal X,\mathrm{Tot}\,\mathcal C^\bullet(\mathfrak U,\Nn))$, on which $\lieh$ acts sectionwise.
The complex $\bigwedge^\bullet\lieh\otimes U(\lieh)$ is a resolution of finite length of $\CC_\psi$ by free right
$U(\lieh)$-modules: \cite[(2.120a), (2.121a), Theorem 2.122, pp.~160--162]{book_knappvogan1995}, with $K=\{1\}$,
give the resolution $U(\lieh)\otimes\bigwedge^\bullet\lieh$ of the trivial module by free left $U(\lieh)$-modules,
and we pass to right modules by $Y\mapsto-Y$ and twist by $\psi$; so $\CC_\psi\otimes^L_{U(\lieh)}\check C=CE_\bullet(\lieh;\check C\otimes\psi^{-1})$. The
Chevalley--Eilenberg differential is defined sectionwise and commutes with the restriction maps, so that
$$
CE_\bullet(\lieh;\check C\otimes\psi^{-1})\;=\;\Gamma\big(\mathcal X,\mathrm{Tot}\,\mathcal C^\bullet(\mathfrak U,
CE_\bullet(\lieh;\Nn\otimes\psi^{-1}))\big).
$$
The terms of the bounded complex on the right are \v{C}ech terms of the quasi-coherent sheaves
$\bigwedge^p\lieh\otimes\Nn^q$, hence $\Gamma$-acyclic, and, the \v{C}ech resolution being functorial for additive
maps, it is a resolution of $CE_\bullet(\lieh;\Nn\otimes\psi^{-1})$. Its global sections therefore compute the right
side.
\end{proof}

\begin{proof}[Proof of (St5), second assertion]
Let $O=H_\CC\cdot y$ and $\D_O$ an $H_\CC$-equivariant TDO on $O$ with a homomorphism $\lieh\to\Gamma(O,\D_O)$,
$Y\mapsto\partial_Y$, such that $[\partial_Y,f]=\xi_Yf$; in our application $\D_O$ and $\partial$ are induced by
$\D_\lambda$ and (TD1). Let $Y\in\lieh_y$, so that $\xi_Y(y)=0$. In a trivialization $\D_O|_U\cong\D_U$ near
$y$ write $\partial_Y=\xi_Y+g_Y$, $g_Y\in\OO(U)$. Two trivializations differ by $\partial\mapsto\partial+
\langle\omega,\partial\rangle$ for a closed $1$-form $\omega$, which changes $g_Y$ by $\langle\omega,\xi_Y\rangle$,
zero at $y$; so the TDO constant $\lambda_y(Y):=g_Y(y)$ does not depend on the trivialization. Let $\Bb$ be a
right $\D_O$-module, quasi-coherent over $\OO_O$, $\lien_y$ the maximal ideal at $y$, and $W=\Bb/\Bb\lien_y$.
Choose \'etale coordinates $x_1,\dots,x_n$ at $y$ and write $\xi_Y=\sum_if_i\partial_i$, $f_i(y)=0$. For
$f\in\lien_y$ we have $(bf)\partial_Y=(b\partial_Y)f-b\,\xi_Y(f)$ and $\xi_Y(f)\in\lien_y$, so right multiplication
by $\partial_Y$ preserves $\Bb\lien_y$. As $bf_i\partial_i=(b\partial_i)f_i-b\,\partial_i(f_i)$ and $b\,g_Y\equiv
g_Y(y)\,b$ modulo $\Bb\lien_y$, it acts on $W$ by $g_Y(y)-(\mathrm{div}\,\xi_Y)(y)$, $\mathrm{div}\,\xi_Y=
\sum_i\partial_i(f_i)$. Let $A_Y$ be the endomorphism of $T_yO$ with matrix $(\partial_jf_i(y))$, so that
$\tr A_Y=(\mathrm{div}\,\xi_Y)(y)$. For $Z\in\lieh$ one finds $[\xi_Z,\xi_Y](y)=A_Y\xi_Z(y)$, the $f_j$ vanishing at
$y$; as $[\xi_Z,\xi_Y]=\xi_{[Z,Y]}$ and $Z\mapsto\xi_Z(y)$ identifies $\lieh/\lieh_y$ with $T_yO$, $A_Y=-\ad Y$ on
$\lieh/\lieh_y$. Hence $\partial_Y$ acts on $W$ by $\lambda_y(Y)+\tr(\ad Y\,|\,\lieh/\lieh_y)$.
\end{proof}

\begin{proof}[Proof of (St6)]
Let $\mathcal U=\OO_{\mathcal X}\otimes U(\lieg)$ with the ring structure of \cite[4.2, pp.~81--82]{kashiwara1989},
given by the relations (4.2.1)--(4.2.3) of loc.\ cit., the last being $[1\otimes Y,f\otimes1]=\xi_Yf\otimes1$. An
element $g\in G_\CC$ acts on $\mathcal U$ by $f\otimes u\mapsto(f\circ g^{-1})\otimes\Ad(g)u$; this respects the
relations, as $\xi_{\Ad(g)Y}(f\circ g^{-1})=(\xi_Yf)\circ g^{-1}$. It maps $\lieb^\circ$ to itself and the fibre
$\lieb_y$ to $\lieb_{gy}$, and it preserves $\tilde\lambda$, the identification $\lieb_y/\lien_y\cong\lieh_{\rm abs}$
being $G_\CC$-invariant; so it preserves the ideal of (TD2) and induces an action of $G_\CC$ on $\D_\lambda$ by ring
automorphisms, covering the action on $\mathcal X$ and algebraic on each $\OO_{\mathcal X}\otimes U_{\leq n}(\lieg)$.
This is the action of (St6) and of Step 2 of the proof of Theorem \ref{ind:thm:genericvanishing}. For $Y\in\lieg$
the derivative at $t=0$ of $f\otimes u\mapsto(f\circ\exp(tY)^{-1})\otimes\Ad(\exp tY)u$ is $\xi_Yf\otimes u+
f\otimes[Y,u]$, which is $[1\otimes Y,f\otimes u]$ in $\mathcal U$. In the quotient $\D_\lambda$ the derivative is
therefore $D\mapsto[\partial_Y,D]$.
\end{proof}

\begin{proof}[Proof of (St7)]
$F$ is reductive in the sense of \cite[Definition 1.4, p.~26]{mumfordfogartykirwan1994} and acts on the affine
variety $H_\CC$ by right translation, with closed orbits $hF$. By \cite[Theorem 1.1, p.~27]{mumfordfogartykirwan1994}
the affine variety $\mathcal Y=\Spec\OO(H_\CC)^F$ is a categorical quotient, and by Amplification 1.3, p.~30, of loc.\ cit.\
a geometric one, all orbits being closed. The quotient $H_\CC\to H_\CC/F$ exists \cite[Theorem II.6.8,
p.~98]{borel1991} and has the universal property for morphisms constant on the cosets \cite[II.6.3,
p.~95]{borel1991}; $\mathcal Y$ has the same property \cite[Proposition 0.1, pp.~4--5]{mumfordfogartykirwan1994}. Hence
$H_\CC/F\cong\mathcal Y$ is affine. For the second assertion, the orbit map $\pi:G'\to G'\cdot x$ has surjective differential
at some point by generic smoothness, hence at every point by homogeneity, in particular at $e$; by
\cite[Proposition II.6.7, p.~98]{borel1991} it is a quotient of $G'$ by $G'_x$. With $F=H_{\CC,x_0}$ finite this gives
the affineness of $O_H$ in (Orb); $j$ is affine, as for $U\subseteq\mathcal X$ affine $j^{-1}(U)$ is closed in the
affine variety $O_H\times U$, $\mathcal X$ being separated.
\end{proof}

\begin{proof}[Proof of (St8)]
Assume $H_{\CC,x_0}=\{1\}$. By (St7) the orbit map $a:H_\CC\to O_H$, $h\mapsto h\cdot x_0$, is an isomorphism,
equivariant for left translation, which carries $\xi_Y$ to the right-invariant vector field of $Y\in\lieh$, again
denoted $\xi_Y$; and $O_H$ is affine. Let $\mathcal U_\lieh=\OO_{H_\CC}\otimes U(\lieh)$ with the ring structure of
\cite[4.2]{kashiwara1989} for the action $Y\mapsto\xi_Y$. By (TD1), $f\otimes u\mapsto f\partial_u$ and $f\otimes
u\mapsto f\xi_u$ define ring homomorphisms $\alpha:\mathcal U_\lieh\to a^{-1}(\D_\lambda|_{O_H})$ and
$\beta:\mathcal U_\lieh\to\D_{H_\CC}$, compatible with the filtration by the degree in $U(\lieh)$ and the order
filtration. On global sections $\Gamma(H_\CC,\mathcal U_\lieh)$ is the algebra $V(R,L)$ of \cite{rinehart1963} for
$R=\OO(H_\CC)$ and the free $R$-module $L=R\otimes\lieh$, with the bracket
$[f\otimes Y,g\otimes Z]=fg\otimes[Y,Z]+f\xi_Y(g)\otimes Z-g\xi_Z(f)\otimes Y$ and the action $f\otimes Y\mapsto f\xi_Y$
on $R$, so that $\mathrm{gr}\,V(R,L)\cong S_R(L)$
\cite[Theorem 3.1, p.~198]{rinehart1963}. The graded maps $\mathrm{gr}\,\alpha$, $\mathrm{gr}\,\beta$ to $S_R(\Theta)$,
$\Theta$ the tangent sheaf, are induced by $R\otimes\lieh\to\Theta$, $f\otimes Y\mapsto f\xi_Y$, the principal symbol of
$\partial_Y$ being $\xi_Y$ by (TD1). This map is an isomorphism, as $Y\mapsto\xi_Y(x)$ is the differential of the
orbit map at every point $x$. A filtered map of exhaustive filtrations bounded below whose graded map is an
isomorphism is an isomorphism; so $\alpha$ and $\beta$ are isomorphisms, and $\beta\circ\alpha^{-1}$ is the
isomorphism $\D_\lambda|_{O_H}\cong\D_{H_\CC}$, which is the identity on $\OO$ and sends $\partial_Y$ to $\xi_Y$; it
is unique with these properties, $\OO$ and the $\partial_Y$ generating.

Let $M$ be a $\D_{H_\CC}$-module, $m=\dim\lieh$, and $\psi$ a character of $\lieh$, regarded also as the closed
right-invariant $1$-form with $\psi(\xi_Y)=\psi(Y)$. Let $Y_1,\dots,Y_m$ be a basis of $\lieh$ and
$\omega^1,\dots,\omega^m$ the right-invariant frame of $\Omega^1$ dual to $\xi_{Y_1},\dots,\xi_{Y_m}$. Then
$\Gamma(H_\CC,\Omega^p\otimes M)=\bigwedge^p\lieh^*\otimes\Gamma(M)$, the frame being global. The connection of $M\otimes(\OO,d-\psi)$ is $\nabla_{\xi_Y}=\xi_Y-\psi(Y)$, which is flat because
$\psi([\lieh,\lieh])=0$. By Cartan's formula,
$$
(d\alpha)(X_0,\dots,X_p)=\sum_i(-1)^i\nabla_{X_i}\alpha(\dots\widehat{X_i}\dots)+\sum_{i<j}(-1)^{i+j}
\alpha([X_i,X_j],\dots\widehat{X_i}\dots\widehat{X_j}\dots),
$$
evaluated on the frame (where $[\xi_Y,\xi_Z]=\xi_{[Y,Z]}$), the de Rham complex on global sections
is the Chevalley--Eilenberg cochain complex $C^\bullet(\lieh;\Gamma(M)\otimes\psi^{-1})$. Since
$H_\CC$ is affine, this complex computes de Rham cohomology. By Poincar\'e duality
\cite[Corollary 3.6, p.~185]{book_knappvogan1995}, with $K=\{1\}$,
$H_i(\lieh;N\otimes(\bigwedge^m\lieh)^*)\cong H^{m-i}(\lieh;N)$, and for $\lieh$ unimodular $\bigwedge^m\lieh$
is the trivial module.
\end{proof}

\begin{proof}[Proof of (St9), shift by the codimension]
For a smooth variety $X$ and a quasi-coherent left $\D_X$-module $M$ put $H^k_{\rm dR}(X;M)=H^kR\Gamma(X,
\Omega^\bullet_X\otimes_{\OO_X}M)$. By \cite[Proposition 1.5.28(i), p.~46]{hottatakeuchitanisaki}, with the point as
base, the direct image $\int_{a_X}M$ to the point satisfies $H^j(\int_{a_X}M)=H^{j+\dim X}_{\rm dR}(X;M)$. Let
$i:Z\to U$ be a closed embedding of smooth varieties and $\Nn$ a quasi-coherent left $\D_Z$-module. Then
$\int_i\Nn=i_+\Nn$ is concentrated in degree $0$ \cite[Proposition 1.5.24, p.~42]{hottatakeuchitanisaki}, and
$\int_{a_U}\int_i=\int_{a_Z}$ \cite[Proposition 1.5.21, p.~41]{hottatakeuchitanisaki}; so
$$
H^k_{\rm dR}(U;i_+\Nn)\;\cong\;H^{k-c}_{\rm dR}(Z;\Nn),\qquad c=\dim U-\dim Z.
$$
For right modules let $\Rr=i_*(\Rr^Z\otimes_{\D_Z}\D_{Z\to U})$ be the direct image of a right $\D_Z$-module
$\Rr^Z$. By associativity (St3), $\D_{Z\to U}$ being locally free over $\D_Z$, $\Rr\otimes^L_{\D_U}\OO_U\cong i_*(\Rr^Z\otimes^L_{\D_Z}(\D_{Z\to U}
\otimes^L_{\D_U}\OO_U))$, and $\D_{Z\to U}\otimes^L_{\D_U}\OO_U=\OO_Z$, $\D_U$ being locally free over $\OO_U$; so
$\Rr\otimes^L_{\D_U}\OO_U\cong i_*(\Rr^Z\otimes^L_{\D_Z}\OO_Z)$. These statements are untwisted; they are applied
to $\D_{H_\CC}$ through (St8), and in section~\ref{ind:sec:geometriccomparison} to the untwisted $\D^{\rm u}_O$.
\end{proof}

\begin{proof}[Proof of (St10), second assertion]
Let $G'$ be an affine algebraic group acting on a separated variety $X$, and $\Ff$ a $G'$-equivariant
quasi-coherent $\OO_X$-module, $\alpha:\mu^*\Ff\cong pr^*\Ff$ \cite[4.4, pp.~81--82]{kashiwara1989}. For $V\subseteq X$ affine, we have $\Gamma(G'\times V,pr^*\Ff)=\OO(G')\otimes\Gamma(V,\Ff)$.
Computing $\Gamma(X,\Ff)$ from a finite affine cover whose intersections are affine and using the
exactness of $\OO(G')\otimes_\CC-$, we obtain
$\Gamma(G'\times X,pr^*\Ff)=\OO(G')\otimes\Gamma(X,\Ff)$. So $\alpha$ defines $c:\Gamma(X,\Ff)\to\OO(G')\otimes\Gamma(X,\Ff)$, $m\mapsto
\alpha(\mu^*m)$, and if $c(m)=\sum_if_i\otimes m_i$, restriction to $\{g\}\times X$ gives the translate of $m$ by
$g^{-1}$ as $\sum_if_i(g)m_i$. The argument of \cite[I.1.9, p.~54]{borel1991} now applies verbatim: the translates
of $m$ span a finite-dimensional $G'$-stable subspace, on which $G'$ acts through regular matrix coefficients. For
$G'=L_\CC$, $L$ acting through $L\subseteq L_\CC$, a subspace of a rational $L_\CC$-module is $L$-stable if and only
if it is $L_\CC$-stable, $L$ being Zariski dense in $L_\CC$.
\end{proof}

\subsection{Generic vanishing}\label{ind:sec:genericvanishingthm}

For an $\lieh$-module $M$, let $\CC_\psi$ be the right $U(\lieh)$-module on which $Y\in\lieh$ acts
by $\psi(Y)$, and write $H_i(\lieh;M\otimes\psi^{-1})=\Tor_i^{U(\lieh)}(\CC_\psi,M)$. This homology
is computed by the complex $\bigwedge^p\lieh\otimes M$ with differential
$$
\begin{aligned}
d(Y_1\wedge\dots\wedge Y_p\otimes m)\;=\;&\sum_i(-1)^{i+1}Y_1\wedge\dots\widehat{Y_i}\dots\wedge
Y_p\otimes(Y_i-\psi(Y_i))m\\
&+\sum_{i<j}(-1)^{i+j+1}[Y_i,Y_j]\wedge Y_1\wedge\dots\widehat{Y_i}
\dots\widehat{Y_j}\dots\wedge Y_p\otimes m,
\end{aligned}
$$
for which $d^2=0$ and $d\iota_Y+\iota_Yd=L_Y$, where $\iota_Y(\omega\otimes m)=Y\wedge\omega
\otimes m$ and $L_Y$ is the Lie derivative of $M\otimes\psi^{-1}$.

\begin{theorem}\label{ind:thm:genericvanishing}
Assume (Orb) and (Tr$_\nu$). There is a discrete set $E\subset\CC$, a finite union of cosets of the
groups $(c\,m_y)^{-1}\ZZ$, such that for $s\notin E$ and every bounded complex $\Nn$ of
quasi-coherent $\D_\lambda$-modules with cohomology supported on $S$
$$
\CC_{\psi_s}\otimes^L_{U(\lieh)}R\Gamma(\mathcal X,\Nn)\;=\;0.
$$
\end{theorem}

The proof uses (St1)--(St7).

\begin{proof}
{\em Step 1.} $\lieh$ acts on $\Nn$ through $\lieh\to\Gamma(\mathcal X,\D_\lambda)$, and by
(St1)
$$
\CC_{\psi}\otimes^L_{U(\lieh)}R\Gamma(\mathcal X,\Nn)\;\cong\;R\Gamma\big(\mathcal X,
CE_\bullet(\lieh;\Nn\otimes\psi^{-1})\big).
$$

{\em Step 2.} Put $\Pp_s:=CE_\bullet(\lieh;\D_\lambda\otimes\psi_s^{-1})=(\bigwedge^\bullet
\lieh\otimes\D_\lambda,d)$, $\lieh$ acting on $\D_\lambda$ by left multiplication. It is a
bounded complex of free right $\D_\lambda$-modules, the differential being right
$\D_\lambda$-linear, and $CE_\bullet(\lieh;\Nn\otimes\psi_s^{-1})=\Pp_s\otimes_{\D_\lambda}
\Nn=\Pp_s\otimes^L_{\D_\lambda}\Nn$. The group $H_\CC$ acts algebraically on $\D_\lambda$ by $\Ad$, via the action
$f\otimes u\mapsto(f\circ g^{-1})\otimes\Ad(g)u$ of $G_\CC$ on $\OO_{\mathcal X}\otimes U(\lieg)$,
which descends to the quotient (TD2) by the proof of (St6). It also acts on $\bigwedge\lieh$ by
$\Ad$, and $d$ is equivariant because $\psi_s$ is $\Ad$-invariant. By
(St6) the derivative of this action at $Y\in\lieh$ is
$\Theta_Y(\omega\otimes D)=\ad_Y\omega\otimes D+\omega\otimes[Y,D]$. Writing
$[Y,D]=(Y-\psi_s(Y))D-D(Y-\psi_s(Y))$ gives $\Theta_Y=L_Y-R'_Y$, $L_Y$ the Lie derivative
of the $\lieh$-module $\D_\lambda\otimes\psi_s^{-1}$ and $R'_Y$ right multiplication by
$Y-\psi_s(Y)$. As $L_Y=d\iota_Y+\iota_Yd$ and $\iota_Y$ commutes with right multiplication,
$L_Y$ induces $0$ on cohomology, so that on the cohomology sheaves of $\Pp_s$ the right action
$R_Y$ of $Y\in\lieh$ is $\psi_s(Y)-\Theta_Y$. The character $\psi_s$ need not integrate to
$H_\CC$: the group acts by $\Ad$, and the twist enters only through the comparison of the two
actions of $\lieh$.

{\em Step 3.} Filter $S$ by closed $H_\CC$-stable unions of orbits
$\emptyset=S_0\subset S_1\subset\dots\subset S_m=S$ with $O_k:=S_k\smallsetminus S_{k-1}$
one orbit, closed in $U_{k-1}:=\mathcal X\smallsetminus S_{k-1}$; this is possible by
(Orb). We show $\Pp_s\otimes^L_{\D_\lambda}\Nn=0$ for every $\Nn$ supported on $S_k$, by
induction on $k$. Let $u:U_{k-1}\hookrightarrow\mathcal X$. In the triangle
$R\Gamma_{S_{k-1}}\Nn\to\Nn\to Ru_*u^*\Nn\to$ of (St4) the first term is killed by the
induction hypothesis. For the third, $\Pp_s\otimes^LRu_*(u^*\Nn)\cong Ru_*(u^*\Pp_s
\otimes^Lu^*\Nn)$ (St3), and on $U_{k-1}$ the complex $u^*\Nn$ is supported on the closed
orbit $i:O_k\hookrightarrow U_{k-1}$, so that its cohomology sheaves are of the form
$i_+\Ff=i_*(\D_{U\leftarrow O}\otimes_{\D_O}\Ff)$ (St2). By associativity (St3),
$$
u^*\Pp_s\otimes^L_{\D_U}i_+\Ff\;\cong\;i_*\big(i^\Delta\Pp_s\otimes^L_{\D_O}\Ff\big),\qquad
i^\Delta\Pp_s:=i^{-1}\Pp_s\otimes_{i^{-1}\D_U}\D_{U\leftarrow O},
$$
and since the terms of $u^*\Pp_s$ are free right $\D_U$-modules,
$$
i^\Delta\Pp_s\;=\;\textstyle\bigwedge^\bullet\lieh\otimes\D_{U\leftarrow O}\;=\;CE_\bullet(\lieh;
\D_{U\leftarrow O}\otimes\psi_s^{-1}),
$$
$\lieh$ acting on the bimodule $\D_{U\leftarrow O}$
from the left through $\lieh\to\Gamma(U,\D_U)$. It suffices to show that this complex of
right $\D_O$-modules is acyclic.

{\em Step 4.} $\D_{U\leftarrow O}$ is an $H_\CC$-equivariant bimodule, and the derivative of
the action at $Y\in\lieh$ is left minus right multiplication by $Y$, the latter through
$\lieh\to\Gamma(O,\D_O)$ (see the proof following this one). The argument of Step 2 applies verbatim: on the cohomology sheaves
$\Bb$ of $i^\Delta\Pp_s$ one has $R_Y=\psi_s(Y)-\Theta_Y$ for $Y\in\lieh$. The $\Bb$ are
quasi-coherent right $\D_O$-modules on $O=H_\CC\cdot y\cong H_\CC/H_{\CC,y}$,
$H_\CC$-equivariant for the right $\OO_O$-structure; by (St5) such a module is determined by
its fibre $W=\Bb/\Bb\lien_y$ at $y$, $\lien_y$ the maximal ideal, a locally finite rational
$H_{\CC,y}$-module, and it vanishes if and only if $W=0$. Let $Y\in\lieh_y$. Then $\Theta_Y$
induces $d\,\mathrm{rep}_W(Y)$ on $W$, and $R_Y$ acts on $W$ by the scalar
$\lambda_y(Y)+\tr(\ad Y\,|\,\lieh/\lieh_y)$ of (St5): locally at $y$ the image of $Y$ in
$\D_O$ is $\sum_if_i\partial_i+g$ with $f_i\in\lien_y$, and $b\cdot f_i\partial_i=
(b\partial_i)f_i-b\cdot\partial_i(f_i)$, so that $R_Y$ acts on $W$ by $g(y)-(\mathrm{div}\,
\xi_Y)(y)$; as $Y\mapsto\xi_Y$ is a homomorphism of Lie algebras and $\xi_Y(y)=0$, the
linearization of $\xi_Y$ at $y$ is $-\ad Y$ on $T_yO=\lieh/\lieh_y$, and
$(\mathrm{div}\,\xi_Y)(y)=-\tr(\ad Y\,|\,\lieh/\lieh_y)$. Hence
$$
d\,\mathrm{rep}_W(Y)\;=\;\big(\psi_s(Y)-\lambda_y(Y)-\tr(\ad Y\,|\,\lieh/\lieh_y)\big)\cdot1
\qquad\text{on }W,\quad Y\in\lieh_y.
$$
Take $Y=d\tau_y(1)$, with $\tau_y$ as in (Tr$_\nu$). Because $W$ is rational and locally finite,
the left side has integral eigenvalues. The right side is the scalar $s\,c\,m_y+c_y$, where
$c_y:=d\psi_0(d\tau_y(1))-\lambda_y(d\tau_y(1))-\tr(\ad d\tau_y(1)\,|\,\lieh/\lieh_y)$. For $s\notin E_y:=\{s:s\,c\,m_y+c_y\in\ZZ\}$, a coset of $(c\,m_y)^{-1}\ZZ$, we therefore have $W=0$, so $\Bb=0$ and $i^\Delta\Pp_s$ is acyclic. Let $E$ be the union of the $E_y$ over one point $y$
in each of the finitely many orbits in $S$. Step 3 gives $\Pp_s\otimes^L\Nn=0$ for
$s\notin E$, and Step 1 the theorem.
\end{proof}

Only one semisimple element of $\lieh_y$, in the identity component, is used; the component
groups and the unipotent radicals of the stabilizers play no role. $E_y$ depends on the
choice of $\tau_y$, and $E$ can be replaced by the intersection over all choices. The
constants $c_y$, and so $E$, are not computed here.

\begin{proof}[Proof of the first assertion of Step 4]
Let $\Aa=\D_\lambda|_U$, $i:O\to U$ the closed orbit, $\mathcal I$ its ideal, and $\D_O=i^\#\Aa$ the induced twisted
ring \cite[2.8, p.~71]{kashiwara1989}, a subring of $\mathcal End_\Aa(i^*\Aa)$, $i^*\Aa=\Aa/\mathcal I\Aa$. We use
$$
\D_{U\leftarrow O}\;=\;i^*(\Aa^{\rm op})\otimes_{\OO_O}\omega_{O/U},\qquad i^*(\Aa^{\rm op})=\Aa/\Aa\mathcal I,\quad
\omega_{O/U}=\omega_O\otimes i^*\omega_U^{\otimes-1},
$$
the $(i^{-1}\Aa,\D_O)$-bimodule of \cite[Lemma 2.11.1 and (2.11.1), pp.~72--73]{kashiwara1989}, $\Aa$ acting by left
multiplication. For $Y\in\lieh$ the vector field $\xi_Y$ is tangent to $O$, so $\partial_Y\mathcal I\subseteq
\mathcal I\Aa$, and left multiplication by $\partial_Y$ induces a right $\Aa$-linear endomorphism of $i^*\Aa$, the
image $\partial^O_Y$ of $Y$ in $\D_O$. In a trivialization $\Aa|_V\cong\D_V$ with coordinates
$(x_1,\dots,x_r,z_1,\dots,z_k)$, $O\cap V=\{x=0\}$, write $\partial_Y=\xi_Y+g$,
$\xi_Y=\sum_ia_i\partial_{x_i}+\sum_jb_j\partial_{z_j}$ with $a_i\in\mathcal I$; then $\partial^O_Y=\zeta+g^0$,
$\zeta=\sum_jb^0_j\partial_{z_j}$, the superscript $0$ denoting restriction to $x=0$.

$H_\CC$ acts on $\Aa$ by ring automorphisms (proof of (St6)) and on $\OO_O$, $\omega_O$, $\omega_U$, and the
constructions of $\D_O$ and of $\D_{U\leftarrow O}$ are natural in isomorphisms; so $H_\CC$ acts on
$\D_{U\leftarrow O}$, with $h(PmQ)=h(P)\,h(m)\,h(Q)$ for $P\in\Aa$, $Q\in\D_O$. $\D_{U\leftarrow O}$ is the union of
$H_\CC$-stable coherent $\OO_O$-submodules (order filtration), and differentiating \cite[4.5, p.~82]{kashiwara1989}
gives $\Theta_Y$ with
$$
\Theta_Y(PmQ)\;=\;[\partial_Y,P]\,mQ+P\,\Theta_Y(m)\,Q+Pm\,[\partial^O_Y,Q],
$$
by (St6) for $\Aa$ and by the same argument for $\D_O$, which acts faithfully on $i^*\Aa$, the derivative there
being $m\mapsto\partial^O_Ym-m\partial_Y$. We show $\Theta_Ym=\partial_Ym-m\partial^O_Y$. Both $m\mapsto\partial_Ym-
\Theta_Ym$ and $m\mapsto m\partial^O_Y$ are left $i^{-1}\Aa$-linear, and locally $\D_{U\leftarrow O}$ is generated
over $i^{-1}\Aa$ by $e=[1]\otimes w$, $w=dz\otimes(dx\wedge dz)^{\otimes-1}$; so it suffices to compare them on $e$.
The derivative on $i^*(\Aa^{\rm op})$ kills $[1]$, and on $\omega_{O/U}$ it is the Lie derivative; as
$\mathcal L_\zeta(dz)=(\sum_j\partial_{z_j}b^0_j)\,dz$ and $\mathcal L_{\xi_Y}(dx\wedge dz)=(\sum_i\partial_{x_i}a_i+
\sum_j\partial_{z_j}b_j)\,dx\wedge dz$,
$$
\Theta_Y(e)\;=\;-\Big(\textstyle\sum_i\partial_{x_i}a_i\Big)^0e.
$$
Write $a_i=\sum_kc_{ik}x_k$. Modulo $\D_V\mathcal I$ one has $c_{ik}x_k\partial_{x_i}\equiv-\delta_{ik}c_{ik}$,
$b_j\partial_{z_j}\equiv b^0_j\partial_{z_j}$ and $f\equiv f^0$ for a function $f$, and $c_{ii}^0=(\partial_{x_i}a_i)^0$;
so $\partial_Ye=[\zeta+g^0-\sum_i(\partial_{x_i}a_i)^0]\otimes w$. In the local model of \cite[Example 1.3.5,
p.~24]{hottatakeuchitanisaki}, transported by the trivialization, $e\,\partial^O_Y=[\zeta+g^0]\otimes w$. Hence
$\partial_Ye-\Theta_Y(e)=e\,\partial^O_Y$. On $i^\Delta\Pp_s=\bigwedge^\bullet\lieh\otimes\D_{U\leftarrow O}$, with
$H_\CC$ acting by $\Ad\otimes(\cdot)$, the derivative at $Y$ is therefore $\omega\otimes m\mapsto\ad_Y\omega\otimes m+
\omega\otimes(\partial_Ym-m\partial^O_Y)$, and the differential is equivariant, as $h(\partial_Y)=\partial_{\Ad(h)Y}$
and $\psi_s$ is $\Ad$-invariant.
\end{proof}

\subsection{Multiplicity one off \texorpdfstring{$E$}{E}}\label{ind:sec:multoneoffE}

Let $I_{\rm geo}:=\Gamma(O_H,j^*\Mm)$ and $\rho_{\rm geo}:=j^*:\Gamma(\mathcal X,\Mm)
\to I_{\rm geo}$, a map of $(\lieh,L)$-modules ($L$ acts on $\mathcal X$ through
$L\subseteq K\to K_\CC$, and $j$ is $L_\CC$-equivariant).

\begin{lemma}\label{ind:lem:openorbitmodule}
Assume (Orb) and (Op), with $Q$ and $\Ll_Q$ as in (Re), and $H_{\CC,x_0}=\{1\}$. Then
$\dim\Hom_{\lieh,L}(I_{\rm geo},\psi_s)=1$ for every $s\in\CC$.
\end{lemma}

The proof uses (St7), (St8), (St9), (St10).

\begin{proof}
As the stabilizers are trivial, $O_H\cong H_\CC$, $h\mapsto h\cdot x$ for $x\in Z$,
with $H_\CC$ acting by left multiplication, and $Z\cong L_\CC$ is closed in $H_\CC$. By (St8),
$\D_\lambda|_{O_H}\cong\D_{H_\CC}$ compatibly with $\lieh\to\D$, and for a
$\D_{H_\CC}$-module $M$ the complex $CE_\bullet(\lieh;\Gamma(M)\otimes\psi^{-1})$ is the de
Rham complex of $M\otimes(\OO,d-\psi)$ in the right-invariant frame, homological degree $i$
corresponding to de Rham degree $\dim\lieh-i$ ($H_\CC$ is unimodular, $O_H$ affine).
With $M=j^*\Mm=i_{Z,+}\Nn$, $\Nn=\Ll_Q|_Z$, and (St9),
$$
H_i(\lieh;I_{\rm geo}\otimes\psi^{-1})\;\cong\;H^{\dim\liel-i}_{\rm dR}\big(L_\CC;\Nn\otimes
\OO_\psi|_{L_\CC}\big).
$$
By (Re), $\Ll_Q$ is strongly $K_\CC$-equivariant, and the isomorphism of (St8) is unique and
therefore $H_\CC$-equivariant, so that the twisted ring induced on $Z$ is identified
$L_\CC$-equivariantly with $\D_Z$. Thus $\Nn$ is strongly $L_\CC$-equivariant on the torsor
$Z\cong L_\CC$, hence $\Nn\cong(\OO_{L_\CC},d)\otimes\Nn_x$ by (St10). In addition,
$\psi_s|_\liel=d\varepsilon$ integrates to $L_\CC$, and since
$\xi_Y\varepsilon=-d\varepsilon(Y)\varepsilon$, the map $f\mapsto\varepsilon^{-1}f$ is an
isomorphism $(\OO,d)\to(\OO,d-\psi_s|_\liel)$. Now $M$ is the direct sum of its $\D$-submodules
supported on the components $Z_c=c\cdot x$, $c\in\pi_0(L_\CC)$, of $Z$, so $I_{\rm geo}$ is the
direct sum of $\lieh$-submodules $I_c$ with $l\,I_c=I_{lc}$ for $l\in L$. Applying the above to
each component $Z_c$ separately, we see from (St9) that $H_0(\lieh;I_{\rm geo}\otimes\psi_s^{-1})$
is the direct sum of the lines $H^{\dim L}(L^0;\CC)$, one for each component, permuted simply
transitively by $\pi_0(L)=\pi_0(L_\CC)$. Here $L$ acts through its action on $I_{\rm geo}$, since
$d\psi_s$ is $\Ad$-invariant and the subspace divided out is therefore $L$-stable. On the line of
$Z^0=L^0_\CC\cdot x$, the action of $L^0$ has derivative $d\psi_s|_\liel=d\varepsilon$; since this
action is locally finite by (St10) and $L^0$ is connected, $L^0$ acts by $\varepsilon$. Therefore
$H_0(\lieh;I_{\rm geo}\otimes\psi_s^{-1})\cong\operatorname{Ind}_{L^0}^L(\varepsilon|_{L^0})$. By
Frobenius reciprocity, for every character $\varepsilon'$ of $L$ with
$\varepsilon'|_{L^0}=\varepsilon|_{L^0}$, the space of $L$-equivariant linear forms on this module with values in $\varepsilon'$ is a line; for $\varepsilon'=\varepsilon$ this is
$\Hom_{\lieh,L}(I_{\rm geo},\psi_s)$.
\end{proof}

For finite non-trivial stabilizers one expects
$\Hom_{\lieh,L}(I_{\rm geo},\psi_s)\cong\Hom_{L_{\CC,x}}(\Ll'_x,\varepsilon)$,
$\Ll'=\Ll_Q|_Z\otimes\det N_{Z/O_H}$, of dimension at most one; this is not needed
for the Rankin--Selberg pairs, and we do not prove it.

\begin{corollary}\label{ind:cor:multoneoffE}
Assume (Orb), (Tr$_\nu$), (Re), (Op), with $H_{\CC,x_0}=\{1\}$, and let $s\notin E$. Then
\begin{itemize}
\item[(i)] $\rho_{\rm geo}$ induces isomorphisms $H_i(\lieh;(V\otimes\varepsilon_G)
\otimes\psi_s^{-1})\cong H_i(\lieh;I_{\rm geo}\otimes\psi_s^{-1})$ for all $i$;
\item[(ii)] $\Hom_{\lieh,L}(V,\psi_s)\cong\Hom_{\lieh,L}(I_{\rm geo},\psi_s\varepsilon_G)$,
and both are lines;
\item[(iii)] every element of $\Hom_{\lieh,L}(V,\psi_s)$, in particular $\Lambda_s|_V$ under
(An$''$), factors uniquely through $\rho_{\rm geo}$.
\end{itemize}
\end{corollary}

\begin{proof}
The triangle $R\Gamma_S\Mm\to\Mm\to Rj_*j^*\Mm\to$ (St4) gives, with $R\Gamma(\mathcal X,
Rj_*j^*\Mm)=I_{\rm geo}$ ($j$ affine) and $R\Gamma(\mathcal X,\Mm)=V\otimes\varepsilon_G$
(Re), a triangle $R\Gamma(\mathcal X,R\Gamma_S\Mm)\to V\otimes\varepsilon_G\to I_{\rm
geo}\to$. Apply $\CC_{\psi_s}\otimes^L_{U(\lieh)}-$; the first term goes to zero by Theorem
\ref{ind:thm:genericvanishing}, which is (i). Dualizing $H_0$ gives an $L$-equivariant
isomorphism $\Hom_\lieh(I_{\rm geo},\psi_s)\to\Hom_\lieh(V\otimes\varepsilon_G,\psi_s)$,
hence an isomorphism of the subspaces on which $L$ acts by a given character; as
$d\varepsilon_G|_\lieh=0$, $\Hom_{\lieh,L}(V\otimes\varepsilon_G,\psi_s\varepsilon_G)=
\Hom_{\lieh,L}(V,\psi_s)$. Because $d\varepsilon_G|_\lieh=0$ and $L^0$ is connected, the character $\varepsilon\varepsilon_G|_L$
of $L$ agrees with $\varepsilon$ on $L^0$. The proof of Lemma \ref{ind:lem:openorbitmodule}
therefore applies to $\varepsilon\varepsilon_G|_L$ and gives the dimension, and (iii) restates (ii).
\end{proof}

We note that the proof uses neither an identification of $\rho_{\rm geo}$ with the map
$\rho$ of section~\ref{ind:sec:inducedimage} nor any vanishing of sections of $\Mm$
supported on $S$.

\subsection{Rigidity}\label{ind:sec:rigidity}

\begin{theorem}\label{ind:thm:rigidity}
Let $V$ be one fixed $(\lieg,K)$-module, $(\psi_s)$ as in section~\ref{ind:sec:axiomsII},
$\Lambda_s$ as in (An$''$), and $(\eta_s)_{s\in\CC}$, $\eta_s\in\Hom_{\lieh,L}(V,\psi_s)$, a
family such that $s\mapsto\eta_s(v)$ is entire for every $v\in V$. Assume $\dim\Hom_{\lieh,L}(V,\psi_s)\leq1$
for all $s$ outside a closed set $E\subset\CC$ with empty interior. Then:
\begin{itemize}
\item[(i)] there is an entire function $a$ with $\eta_s=a(s)\Lambda_s|_V$ for every
$s\in\CC$, including $s\in E$;
\item[(ii)] $\eta_s$ extends to the continuous $H$-equivariant functional $a(s)\Lambda_s$ on
$V^\infty$ for every $s$;
\item[(iii)] $\dim\Hom_{\lieh,L}(V,\psi_s)\geq1$ for every $s$, with equality for $s\notin E$;
\item[(iv)] if $\eta_{s_0}\neq0$, then $a(s_0)\neq0$ and $\Lambda_{s_0}|_V=a(s_0)^{-1}\eta_{s_0}$.
\end{itemize}
If moreover there is $v_0\in V$ with $\Lambda_s(v_0)=1$ for all $s$, then $a(s)=\eta_s(v_0)$;
in particular $a$ is a polynomial if $s\mapsto\eta_s(v_0)$ is.
\end{theorem}

\begin{proof}
$V$ is dense in $V^\infty$ and $\Lambda_s$ is continuous and non-zero, so $\Lambda_s|_V\neq0$
for every $s$; this is (iii). For $v,w\in V$ the function $m_{v,w}(s)=\Lambda_s(v)\eta_s(w)-
\Lambda_s(w)\eta_s(v)$ is entire, and vanishes for $s\notin E$, where $\Lambda_s|_V$ spans
$\Hom_{\lieh,L}(V,\psi_s)$; as $\CC\smallsetminus E$ is dense, $m_{v,w}=0$. Fix $s_0$ and
$v_0$ with $\Lambda_{s_0}(v_0)\neq0$, and a disc $\Delta$ around $s_0$ on which
$\Lambda_s(v_0)\neq0$; put $a(s):=\eta_s(v_0)/\Lambda_s(v_0)$ on $\Delta$. Then $m_{v_0,w}=0$
gives $\eta_s(w)=a(s)\Lambda_s(w)$ for $w\in V$, $s\in\Delta$, and since $\Lambda_s|_V\neq0$,
$a(s)$ does not depend on $v_0$. So $a$ is a well-defined entire function, which is (i); (ii)
and (iv) follow, and the last assertion is (i) at $v_0$.
\end{proof}

Only the values $\Lambda_s(v)$, $\eta_s(v)$ on the fixed module $V$ enter; the spaces
$\Hom_{\lieh,L}(V,\psi_s)$ vary with $s$ through $\psi_s$ only. The theorem is applied with
$\Hom_{\lieh,L}$ for the full group $L=H\cap K$ and one character $\varepsilon$ for $\eta_s$
and $\Lambda_s$; for $L^0$ in place of $L$ the dimension off $E$ is $|\pi_0(L)|$ at the
real places of the Rankin--Selberg case (proof of Lemma \ref{ind:lem:openorbitmodule}), and the
conclusion fails.

\subsection{The Rankin--Selberg case}\label{ind:sec:RSverification}

We use the Rankin--Selberg datum of section~\ref{ind:sec:rsdatum} and write $N=n+1$. At a real
place we have $G=\GL_N(\RR)\times\GL_n(\RR)$, with $H=\GL_n(\RR)$ embedded by
$h\mapsto(\diag(h,1),h)$ and $H_\CC=\GL_n(\CC)$; the flag variety is
$\mathcal X=\mathrm{Fl}_N\times\mathrm{Fl}_n$, the character is $\nu=\det$, and the maximal
compact subgroups are $K=\Oo(N)\times\Oo(n)$ and $L=\Oo(n)$. At a complex place we have
$H_\CC=\GL_n(\CC)^2$, $\mathcal X=\mathcal X_1\times\mathcal X_2$ with
$\mathcal X_i=\mathrm{Fl}_N\times\mathrm{Fl}_n$, $\nu=\det_1\det_2$, $K=\U(N)\times\U(n)$, and
$L=\U(n)$. In both cases, for $\psi_s=\chi_s^{-1}$ (section~\ref{ind:sec:rsfunctional}), we have
$d\psi_s=d\psi_0-s\,d\nu$ on $\lieh$, so that $c=-1$.

\begin{lemma}\label{ind:lem:mirabolic}
$\GL_n(\CC)$ has at most $N!\,2^N$ orbits on $\mathrm{Fl}_N\times\mathrm{Fl}_n$. The open
orbit is unique and has trivial stabilizer. The stabilizer of every point not in the open
orbit contains the cocharacter $\tau(t)=1+(t-1)X$, $X$ a rank one idempotent of trace one,
and $\det\tau(t)=t$.
\end{lemma}

\begin{proof}
$\diag(\GL_n,1)$ is the stabilizer in $\GL_N$ of the pair consisting of the vector $e_N$ and
the hyperplane $\CC^n$, and $\GL_N$ acts transitively on the pairs $(v,P)$ with $v\notin P$.
So $(V_\bullet,W_\bullet)\mapsto(V_\bullet,W'_\bullet,e_N)$, $W'_\bullet=(W_1\subset\dots
\subset W_n=\CC^n\subset\CC^N)$, is a bijection, preserving stabilizers, from the
$H_\CC$-orbits on $\mathcal X$ onto the $\GL_N$-orbits on the triples $(F,F',v)\in
\mathrm{Fl}_N\times\mathrm{Fl}_N\times\CC^N$ with $v\notin F'_{N-1}$. An element $g$ of the
stabilizer of $(v,F'_{N-1})$ induces the identity on $\CC^N/F'_{N-1}=\CC\bar v$, so
$\det g=\det(g|_{F'_{N-1}})$, and $\nu$ corresponds to $\det$ on $\GL_N$.

The $\GL_N$-orbits on $\mathrm{Fl}_N\times\mathrm{Fl}_N$ are the Bruhat cells, with
representatives $(F_{\rm std},wF_{\rm std})$ and stabilizers $B\cap wBw^{-1}\supseteq T$.
Under $T$ every vector is conjugate to ${\bf 1}_\beta:=\sum_{i\in\beta}e_i$, $\beta$ its
support; so every orbit of triples contains a point $(F_{\rm std},wF_{\rm std},{\bf
1}_\beta)$, which gives the bound. The Lie algebra of its stabilizer is $\{X\in\lieb\cap
\Ad(w)\lieb:X{\bf 1}_\beta=0\}$. If $\beta\neq\{1,\dots,N\}$, take $k\notin\beta$ and
$X=E_{kk}$. If $\beta=\{1,\dots,N\}$ and $\lieb\cap\Ad(w)\lieb$ contains a root vector
$E_{ij}$, $i<j$, take $X=E_{ii}-E_{ij}$; then $X{\bf 1}=0$ and $X^2=X$. In both cases $X$ is
an idempotent of rank one and trace one, and as $\lieb\cap\Ad(w)\lieb$ is a unital
associative subalgebra, $\tau(t)=1+(t-1)X$ lies in $B\cap wBw^{-1}$, fixes ${\bf 1}_\beta$,
and has $\det\tau(t)=t$. Let $g\in\GL_N$ carry $(F_{\rm std},wF_{\rm std},{\bf 1}_\beta)$, a triple with ${\bf 1}_\beta\notin(wF_{\rm std})_{N-1}$, to a point $(V_\bullet,W'_\bullet,e_N)$ of its
orbit. Then $g\tau(t)g^{-1}$ fixes $e_N$ and preserves $W'_{N-1}=\CC^n$, so $gXg^{-1}=\diag(X',0)$ with $X'$ a rank one
idempotent of trace one in $\mathfrak{gl}_n$; the cocharacter $1+(t-1)X'$ of $\GL_n(\CC)$ lies in the stabilizer of
$(V_\bullet,W_\bullet)$, and $\det(1+(t-1)X')=\det\tau(t)=t$. In the remaining case $w=w_0$, $\lieb\cap\Ad(w_0)\lieb=\liet$, and
the stabilizer is $\{t\in T:t{\bf1}={\bf1}\}=\{1\}$; as $N^2=\dim(\mathrm{Fl}_N\times
\mathrm{Fl}_N\times\CC^N)$, this orbit is open, and it is the only orbit with finite
stabilizer, since every other stabilizer contains the cocharacter $\tau$; so the open orbit is unique.
\end{proof}

At a complex place, $O_H=O_{H,1}\times O_{H,2}$ has trivial stabilizer. A point of $S$ lies outside
the open orbit in one factor, say the first, and then $\tau=(\tau_1,1)$ satisfies
$\langle\det_1\det_2,\tau\rangle=1$. The same argument applies to finitely many places, with
$H=\prod_vH_v$ and $\nu=\prod_v\nu_v$. Thus (Orb) and (Tr$_\nu$) hold, with $m_y=1$, at every
archimedean place and for finitely many places, for every $n$.

The orbits of $\GL_n(\CC)$ on $\mathrm{Fl}_N\times\mathrm{Fl}_n$ are determined in
\cite[Theorem~\xnum{mult:thm:glblock}{8.17}]{multone}, which we do not use. There are
$\sum_{k=1}^{N}\binom n{k-1}N!/k!$ orbits in total. Every orbit contains a point whose stabilizer
is $T\ltimes U$, where $U$ is unipotent and $T$ is a torus of matrices diagonal in a fixed basis of
$\CC^n$. Outside the open orbit, $T$ contains a cocharacter $\tau(t)=1+(t-1)X$ as in Lemma
\ref{ind:lem:mirabolic} with $X$ diagonal. Exactly $2n$ orbits have codimension one, and their
stabilizers are such one-dimensional tori.

\begin{lemma}\label{ind:lem:op}
Let $x=x_{\overline\lieq}$ and $Q=K_\CC\cdot x$. Then $Q\cap O_H=L_\CC\cdot x$, and
$L_\CC\to Q\cap O_H$, $l\mapsto lx$, is an isomorphism. In particular (Op) holds,
and $C\cap L\subseteq L_{\CC,x}=\{1\}$.
\end{lemma}

\begin{proof}
At a real place $\dim Q=\#\Delta^+(\liek)=(n^2-n)/2=\dim\liel$. For $y\in Q\cap O_H$,
$\liel\cap\lieb_y\subseteq\lieh\cap\lieb_y=0$ by Lemma \ref{ind:lem:mirabolic}, so $L_\CC^0\cdot
y$ is open in its irreducible component of $Q$, and each component of $Q$ meets
$O_H$ in at most one $L^0_\CC$-orbit. One of $N$, $n$ is even, so $Q$ has two
components, and an element $h\in L=\Oo(n)$ with $\det h=-1$ acts by $(\diag(h,1),h)$, which
exchanges them. The point $x$ lies in $O_H$ by \eqref{ind:eq:transversalityborel}. Hence
$Q\cap O_H=L_\CC\cdot x$, with $L_{\CC,x}\subseteq H_{\CC,x}=\{1\}$. At a complex
place $K$ is connected, $Q$ irreducible, and the same argument applies. $C$ fixes $x$.
\end{proof}

{\em (Re).} We assume (T) of section~\ref{ind:sec:rslevi} for (Re) and (An$''$). By Corollary \ref{ind:cor:R1R2} and Theorem \ref{ind:thm:realization}\,(i), after the twist
$T_\chi$ of Lemma \ref{ind:lem:centre}\,(iii) by a character $\chi=|\det|^t$ of $G$, the
irreducible cohomological essentially tempered $(\lieg,K)$-modules of $\GL_m(\RR)$ and
$\GL_m(\CC)$ have the form $\Gamma(\mathcal X,i_+\Ll_Q)$ ($m$ even, or $F_v=\CC$) or
$\Gamma(\mathcal X,i_+\Ll_Q)\otimes\varepsilon_G$ with $\varepsilon_G\in\{1,\sgn\circ\det\}$ ($m$
odd), for $\lieq=\lieb$, with $H^{>0}=0$. Here $i_+\Ll_Q$ is the module $\mathcal N=i_*\Mm$ of
section~\ref{ind:sec:hodge} with $\Ll_Q=\Ll_\lambda$; the twist $T_\chi$ changes $\Ll_Q$ only
through the action of $\liez$ and preserves strong equivariance and $H^{>0}=0$. This rests on Theorem \ref{ind:thm:realization} and
\cite[Theorems 5.3, 5.6, 6.16, Proposition 6.3\,(c)]{voganzuckerman1984}. For $\GL_N\times\GL_n$ take the
exterior product. Only the isomorphism class of $V$ enters, through $\dim\Hom_{\lieh,L}(V,\psi_s)$ and
one isomorphism fixed independently of $s$. $\Ll_Q$ is strongly $K_\CC$-equivariant by construction.

{\em (An$''$).} Let $\Lambda_s=\Lambda_{\psi_s}$ be the functional of Lemma \ref{ind:lem:rsfunctional},
with $\xi=\chi|\cdot|_v^{\frac12}$ as in the paragraph following it, so that $\psi^\xi_s=\psi_s$. By (D) of section~\ref{ind:sec:rsfunctional} and (T), that lemma applies to $V$. Thus $\Lambda_s$
is a continuous $H$-equivariant functional on $V^\infty$ for every $s$. By part~(c),
$s\mapsto\Lambda_s(v)$ is a polynomial, and in particular entire, for every $v\in V$. By part~(b),
there is $x_1\in V$ with $\Lambda_s(x_1)=1$ for all $s$, so that $\Lambda_s\neq0$ for every $s$. For finitely many places
one takes the tensor products of the local functionals \eqref{ind:eq:tensorglobalization}.

{\em Polynomiality.} By Lemma \ref{ind:lem:etapolynomial}, $s\mapsto\eta_s(v)$ is a polynomial for every
$v\in V$. By construction $\eta_s\in\Hom_{\lieh,L}(V,\psi_s)$ for the full group $L$, with the same
character $\varepsilon$ as $\Lambda_s$.

\subsection{Continuity in the Rankin--Selberg case}\label{ind:sec:continuityRS}

\begin{corollary}\label{ind:cor:C}
At every archimedean place and for finitely many archimedean places, for every $n\geq1$, every
$\mu$ satisfying \textup{(T)} of section~\ref{ind:sec:rslevi} and every quasi-character $\chi$: $\dim\Hom_{\lieh,L}(V,\psi_s)=1$ for $s$ outside a finite union
$E$ of cosets of $\ZZ$, and $\eta_s=a(s)\Lambda_s|_V$ for every $s\in\CC$, with $a$ a polynomial,
$a(s)=\eta_s(x_1)$. In particular $\eta_{\lieh,0}$ extends to the continuous $H$-equivariant
functional $a(0)\Lambda_0$ on $V^\infty$, i.\,e.\ \textup{(C)} holds.
\end{corollary}

\begin{proof}
By Lemmas \ref{ind:lem:mirabolic} and \ref{ind:lem:op} and the paragraphs following them, (Orb),
(Tr$_\nu$), and (Op) hold at every archimedean place and for finitely many places, with
$H_{\CC,x_0}=\{1\}$ and $m_y=1$, and under (T) both (Re) and (An$''$) hold as well. Corollary
\ref{ind:cor:multoneoffE} gives $\dim\Hom_{\lieh,L}(V,\psi_s)\leq1$ for $s\notin E$, and Theorem
\ref{ind:thm:rigidity}, applied with $v_0=x_1$ and the polynomiality of $s\mapsto\eta_s(x_1)$,
gives the rest. Every quasi-character lies in
a family $\chi_s$.
\end{proof}

The proof uses Theorem \ref{ind:thm:genericvanishing} and Lemma \ref{ind:lem:openorbitmodule}, hence the standard facts
(St1)--(St10); the realization Theorem \ref{ind:thm:realization} together with
\cite{voganzuckerman1984}; and \cite{jacquet2009} for (An$''$). From
section~\ref{ind:sec:inducedfunctionals}, it uses only the construction of $\eta_s$ and its
polynomiality. In particular the proof is independent of
(N), and of the localization along orbits and Theorem A of \cite{multone}.

What is proved is $\eta_s\in\CC\cdot\Lambda_s|_V$. Where $a(s_0)=0$ the statement at $s_0$ is
$\eta_{s_0}=0$. For $\mu$ with $\Hom_L(B,\varepsilon)=0$ condition (N) fails (Theorem
\ref{ind:thm:NR}), and $a\neq0$ is not proved in this subsection; were $a$ identically zero, (C) would be
the trivial statement there. That $a\neq0$ for every $\mu$ satisfying (T) is Corollary
\ref{ind:cor:bc}\,(ii) below.

\begin{corollary}\label{ind:cor:Cbottom}
If moreover $\Hom_L(B,\varepsilon)\neq0$, for instance in the cases of Corollary \ref{ind:cor:Ncases},
then $a$ is a non-zero constant, and for every $s\in\CC$
$$
\Lambda_s|_V\in\CC^\times\cdot\eta_s\subseteq\Image(\operatorname{Ind}),\qquad\Lambda_s|_B\neq0.
$$
\end{corollary}

\begin{proof}
By Theorem \ref{ind:thm:NR} and Lemma \ref{ind:lem:etapolynomial}, $\eta_s|_B=\eta_{\liel,0}\neq0$ for every $s$, so
$a(s)\neq0$ for every $s$ (Theorem \ref{ind:thm:rigidity}(iv)); a polynomial without zeros is
constant. The rest is Corollary \ref{ind:cor:imind}.
\end{proof}

In the cases (a) and (d) of Corollary \ref{ind:cor:Ncases}, and for $n=2$ at a real place, the corollary also follows from
\cite[Theorems~\xnum{mult:thm:rsreal}{8.12} and~\xnum{mult:thm:rscomplex}{8.19}\,(a), Propositions~\xnum{mult:prop:rsrealtwo}{8.15} and~\xnum{mult:prop:rscomplexlocal}{8.27}]{multone}, by the localization along orbits. Its proof does not use \cite{multone}; it uses, however, the compact branching input of Corollary \ref{ind:cor:Ncases},
not multiplicity one for $(\lieh,L)$. The value of the constant is not computed.

\begin{remark}\label{ind:rmk:scopeII}
Multiplicity one at $s\in E$ is not claimed.
For the linear period
$\GL_2\times\GL_2\subset\GL_4$, $\nu=\det_1\det_2^{-1}$, (Tr$_\nu$) fails: with isotropic bases
$e_1,e_2$ of $W_1$ and $f_1,f_2$ of $W_2$, the flag
$\langle e_1+f_1\rangle\subset\langle e_1+f_1,e_2-f_2\rangle\subset\langle e_1,f_1,e_2-f_2\rangle$
lies in $Q\cap S$, and its stabilizer $\{((\begin{smallmatrix}a&b\\0&c\end{smallmatrix}),
(\begin{smallmatrix}a&-b\\0&c\end{smallmatrix}))\}$ has $\det g_1=\det g_2$. This does not
contradict multiplicity one for linear periods \cite[Theorem B]{chensun2017}, proved by other
means. For the orthogonal and unitary Gan--Gross--Prasad pairs there is no family $\psi_s$;
for these the method of \cite{multone} is the only route.
\end{remark}
\endgroup

\begingroup\emergencystretch=3em
\subsection{The geometric comparison}\label{ind:sec:geometriccomparison}

We compare $\eta_s$ with the functional obtained from the open orbit. In the notation of
section~\ref{ind:sec:genericvanishing}, the restriction $\rho_{\rm geo}$ is the geometric
counterpart of the map $\rho$ of section~\ref{ind:sec:inducedimage}. We first normalize the augmentation on $I_{\rm geo}$ (section~\ref{ind:sec:augnormalization}). In
section~\ref{ind:sec:geometricN} we prove the geometric form of the non-vanishing on the bottom layer;
this uses neither Theorem \ref{ind:thm:nonvanishing} nor the lemmas of section~\ref{ind:sec:nonvanishing}.
In section~\ref{ind:sec:bc} we show that $\rho$ and $\rho_{\rm geo}$ agree up to isomorphisms and a
non-zero constant. This comparison rests on a computation of the Zuckerman functor $R\Gamma_{L,1}$ on the
standard module at $x$ by means of the open orbit (Proposition \ref{ind:prop:star}).

Throughout we use the Rankin--Selberg data and assume (T) of section~\ref{ind:sec:rslevi}. We put $x=x_{\overline\lieq}$, $Q=K_\CC\cdot x$,
$Z=Q\cap O_H=L_\CC\cdot x\cong L_\CC$ (Lemma \ref{ind:lem:op}), and fix an isomorphism
$\iota:V\otimes\varepsilon_G\to\Gamma(\mathcal X,\Mm)$ as in (Re), unique up to a scalar,
$\Gamma(\mathcal X,\Mm)$ being irreducible with $\End=\CC$ (Theorem
\ref{ind:thm:realization}(ii),(iii)). We put $\varepsilon':=\varepsilon\cdot\varepsilon_G|_L$
and regard all functionals as elements of $\Hom_{\lieh,L}(V,\psi_s)$, as in the proof of
Corollary \ref{ind:cor:multoneoffE}.

\subsubsection{Normalization of the geometric augmentation}\label{ind:sec:augnormalization}

Let $F^H_\bullet$ be the filtration of $\Mm=i_+\Ll_Q$ by the order of normal derivatives along
$Q$, i.\,e.\ $F^H_k\Mm$ is the term $F_{c+k}\mathcal N$ of section~\ref{ind:sec:hodge}, $c$ the codimension of
$Q$. Then $F^H_0\Mm=i_*\Ll_{\mu_K}$, $\Ll_{\mu_K}=\Ll_Q\otimes\det N_{Q/\mathcal X}$, and
$\Gamma(\mathcal X,F^H_0\Mm)=\Gamma(Q,\Ll_{\mu_K})$ (Theorem \ref{ind:thm:hodge}(i), with
$\lieq=\lieb$). The filtration is local, so $j^*F^H_k\Mm$ is the order filtration of
$i_{Z,+}(\Ll_Q|_Z)$ along $Z$, and we put $F^H_0I_{\rm geo}:=\Gamma(Z,\Ll_{\mu_K}|_Z)$.

\begin{lemma}\label{ind:lem:generation}
$I_{\rm geo}=U(\lieh)\cdot F^H_0I_{\rm geo}$.
\end{lemma}

\begin{proof}
On $O_H$ the map $\lieh\otimes\OO\to T_{O_H}$ is onto, the stabilizers being
trivial. By Theorem \ref{ind:thm:hodge}(i), restricted to $O_H$,
$\mathrm{gr}_kj^*\Mm\cong i_{Z*}(S^kN_{Z/O_H}\otimes\Ll_{\mu_K})$ compatibly with
$\mathrm{gr}\,\D$, so the map $\lieh\otimes\mathrm{gr}_k\to\mathrm{gr}_{k+1}$, $Y\otimes m
\mapsto Ym$, which is $\OO$-linear, is onto. As $O_H$ is affine, $\Gamma(O_H,-)$ is exact on quasi-coherent sheaves; hence $\lieh\otimes\Gamma(\mathrm{gr}_k)\to
\Gamma(\mathrm{gr}_{k+1})$ is onto, and $\Gamma(F^H_{k+1})=\lieh\cdot\Gamma(F^H_k)+\Gamma(F^H_k)$.
Induction, and exhaustiveness of the filtration, give the assertion.
\end{proof}

\begin{lemma}\label{ind:lem:auggeo}
$\Hom_L(F^H_0I_{\rm geo},\varepsilon')$ is a line, spanned by $\ell(f):=(P_{\varepsilon'}f)(x)$,
$P_{\varepsilon'}$ the projection onto the $\varepsilon'$-isotypic part. For every $s$,
restriction $\Hom_{\lieh,L}(I_{\rm geo},\psi_s\varepsilon_G)\to\Hom_L(F^H_0I_{\rm geo},\varepsilon')$
is an isomorphism.
\end{lemma}

\begin{proof}
As $Z\cong L_\CC$, $\Gamma(Z,\Ll_{\mu_K}|_Z)\cong\OO(L_\CC)\otimes(\Ll_{\mu_K})_x$ with $L$ acting by
left translation, and $\varepsilon'$ occurs once in the left regular representation. Restriction
is injective by Lemma \ref{ind:lem:generation}, and both sides are lines (Lemma
\ref{ind:lem:openorbitmodule}).
\end{proof}

Let $\operatorname{aug}^{\rm geo}_s\in\Hom_{\lieh,L}(I_{\rm geo},\psi_s\varepsilon_G)$ be the
element restricting to $\ell$, and
$$
\eta^{\rm geo}_s\;:=\;\operatorname{aug}^{\rm geo}_s\circ\rho_{\rm geo}\circ\iota\;\in\;
\Hom_{\lieh,L}(V,\psi_s).
$$
If $\rho_{\rm geo}(\iota v)=\sum_iu_iw_i$ with $u_i\in U(\lieh)$, $w_i\in F^H_0I_{\rm geo}$, one
representation serving for all $s$, then $\eta^{\rm geo}_s(v)=\sum_i\psi_s(u_i)\ell(w_i)$
is a polynomial in $s$. By Theorem \ref{ind:thm:rigidity} and Corollary
\ref{ind:cor:multoneoffE}, applied to $\eta_s$ and to $\eta^{\rm geo}_s$,
\begin{equation}\label{ind:eq:aaprime}
\eta_s\;=\;a(s)\Lambda_s|_V,\qquad\eta^{\rm geo}_s\;=\;a'(s)\Lambda_s|_V\qquad(s\in\CC),
\end{equation}
with $a$, $a'$ polynomials. We consider three forms of the comparison of
$\rho$ with $\rho_{\rm geo}$:
\begin{itemize}
\item[(BC$_{\rm mod}$)] there are an $(\lieh,L)$-isomorphism $\varphi:I_{\rm geo}\to I$, independent of
$s$, and $c\in\CC^\times$ with $\rho=c\cdot\varphi\circ\rho_{\rm geo}\circ\iota$;
\item[(BC$_{\rm fun}$)] $a=\kappa\cdot a'$ with $\kappa\in\CC^\times$, i.\,e.\
$\eta_s=\kappa\,\eta^{\rm geo}_s$ for all $s$;
\item[(BC$_{\rm weak}$)] $a$ and $a'$ have the same zeros, i.\,e.\ $\CC\eta_s=\CC\eta^{\rm geo}_s$ for
every $s$.
\end{itemize}

\begin{lemma}\label{ind:lem:BCforms}
(BC$_{\rm mod}$) implies (BC$_{\rm fun}$), which implies (BC$_{\rm weak}$); (BC$_{\rm mod}$) implies $\ker\rho=0$. Moreover
$\ker\rho_{\rm geo}=0$.
\end{lemma}

\begin{proof}
Given $\varphi$, $\operatorname{aug}_s\circ\varphi$ lies in the line spanned by
$\operatorname{aug}^{\rm geo}_s$, so $\operatorname{aug}_s\circ\varphi=k(s)\operatorname{aug}^{\rm
geo}_s$ with $k(s)=\operatorname{aug}_s(\varphi(w))/\ell(w)$ for any $w\in F^H_0I_{\rm geo}$
with $\ell(w)\neq0$. This is a polynomial in $s$. Indeed, $I$, $\varphi$ and $w$ do not depend on $s$. Since $C\cap L$ is trivial (Lemma \ref{ind:lem:cl}),
$\varphi(w)$ is a sum of elements $u\cdot(f\otimes x)$ with $u\in U(\lieh)$, $f\in R(L)$ and $x\in X$,
with one representation serving for all $s$. By \eqref{ind:eq:frobenius},
$\operatorname{aug}_s(u\cdot(f\otimes x))=\psi_s(u)\,(f\cdot\eta_{\lieq\cap\lieh}(x))$, where $f$ acts on
$Y$ through $\psi_s|_L=\varepsilon$ and the seed is fixed. Thus $s$ enters only through $\psi_s(u)$, which
is a polynomial in $s$ because the differential of $\psi_s$ is affine in $s$ (cf.\ the proof of Lemma
\ref{ind:lem:etapolynomial}). Since $\varphi$ is an isomorphism and $\operatorname{aug}_s\neq0$, we also
have $k(s)\neq0$ for every $s$. So $k$ is constant and $\eta_s=c\,k\,\eta^{\rm
geo}_s$. For $\ker\rho_{\rm geo}$: $\Gamma_S\Mm=i_+\Gamma_{S\cap Q}\Ll_Q=0$, as $S\cap Q$ is
nowhere dense in every component of $Q$, each of which meets $O_H$ (Lemma
\ref{ind:lem:op}).
\end{proof}

\subsubsection{The geometric functional on the bottom layer}\label{ind:sec:geometricN}

\begin{lemma}\label{ind:lem:bottomgeo}
$\iota(B\otimes\varepsilon_G)=\Gamma(Q,\Ll_{\mu_K})$, and $\Hom_L(\Gamma(Q,\Ll_{\mu_K}),\varepsilon')
\cong\Hom_L(B,\varepsilon)$.
\end{lemma}

\begin{proof}
$\Gamma(Q,\Ll_{\mu_K})$ is induced from the irreducible module $\Gamma(Q^0,\Ll_{\mu_K})$ of the
stabilizer of the component $Q^0$, whose highest weight is that of the minimal $K^0$-type $\mu_K'$ of $\pi^0$ (Theorem \ref{ind:thm:hodge}\,(i),\,(iv), and the proof of Theorem
\ref{ind:thm:realization}\,(iv), condition (a)). For $\GL_m(\RR)$ condition (Out) holds (Corollary
\ref{ind:cor:R1R2}), so $\Gamma(Q,\Ll_{\mu_K})$ is $K$-irreducible and its $K^0$-types occur in
$\Gamma(\mathcal X,\Mm)$ only there; for $\GL_m(\CC)$, $K$ is connected; for products,
$\mathcal X$, $Q$, $\Mm$ and $F^H_0$ are exterior products. The $K^0$-types of $B\otimes\varepsilon_G$ are those of $\Gamma(Q,\Ll_{\mu_K})$, each occurring once.
Indeed, $\varepsilon_G$ is trivial on $K^0$. By \eqref{ind:eq:bqintermediateinduction}, the $K^0$-types of
$B$ are the conjugates under $K$ of $B^\circ_\lieq(\mu)|_{K^0}$, and those of $\Gamma(Q,\Ll_{\mu_K})$ are
the conjugates of $F^H_c\pi^0$. By Proposition \ref{ind:prop:ktypeweight} and Remark
\ref{ind:rmk:coefficientweight}, whose hypothesis holds as in the proof of Lemma
\ref{ind:lem:rsrealinterlacing}, both have the highest weight \eqref{ind:eq:ktypeweight}, for $\lieq$ and
for $\lieb'$, which are conjugate under $K$. Hence the $K$-stable subspace $\iota(B\otimes\varepsilon_G)$
lies in $\Gamma(Q,\Ll_{\mu_K})$, and equals it because $\Gamma(Q,\Ll_{\mu_K})$ is $K$-irreducible. The second assertion follows, as
$\varepsilon'=\varepsilon\cdot\varepsilon_G|_L$.
\end{proof}

\begin{theorem}\label{ind:thm:geometricN}
At every archimedean place and for finitely many archimedean places, for every $n\geq1$, every
$\mu$ satisfying \textup{(T)}, every quasi-character and every $s\in\CC$:
\begin{itemize}
\item[(i)] $\eta^{\rm geo}_s(v)=\ell(\rho_{\rm geo}\iota v)$ for $v\in B$; in particular
$\eta^{\rm geo}_s|_B$ does not depend on $s$;
\item[(ii)] $\eta^{\rm geo}_s|_B\neq0$ if and only if $\Hom_L(B,\varepsilon)\neq0$;
\item[(iii)] $\dim\Hom_L(B,\varepsilon)\leq1$; hence $\eta_{\liel,0}=\kappa_B\cdot\eta^{\rm
geo}_s|_B$ for a constant $\kappa_B$, possibly zero.
\end{itemize}
\end{theorem}

\begin{proof}
(i) $\rho_{\rm geo}$ maps $\Gamma(Q,\Ll_{\mu_K})$ to $F^H_0I_{\rm geo}$ by restriction of sections to
$Z$, where $\operatorname{aug}^{\rm geo}_s=\ell$. (ii) If $\eta^{\rm geo}_s|_B\neq0$, it is a
non-zero element of $\Hom_L(B\otimes\varepsilon_G,\varepsilon')$. Conversely let $0\neq b\in
\Gamma(Q,\Ll_{\mu_K})^{(L,\varepsilon')}$ (Lemma \ref{ind:lem:bottomgeo}); then $\ell(b|_Z)=b(x)$.
The section $b$ is $L$-semi-invariant, hence $L^0_\CC$-semi-invariant by holomorphic extension,
$\Gamma(Q,\Ll_{\mu_K})$ being finite-dimensional with algebraic $K_\CC$-action. If $b(x)=0$, then
$b$ vanishes on $L_\CC\cdot x=Z$, which is dense in $Q$, being open and meeting every component
(Lemma \ref{ind:lem:op}); so $b=0$, a contradiction. Hence $\eta^{\rm geo}_s(\iota^{-1}b)=b(x)
\neq0$ for every $s$. (iii) The bound is Theorem \ref{ind:thm:NR}, and both $\eta_{\liel,0}$ and $\eta^{\rm geo}_s|_B$ lie in
$\Hom_L(B,\varepsilon)$.
\end{proof}

The proof is that of Lemma \ref{ind:lem:P} in its geometric form: the dense orbit is
$Z=Q\cap O_H$ itself, and no passage from $K^0$ to $K$ is needed, $Z$ meeting every
component of $Q$. Evaluation at $x$ annihilates $(\overline\lieu\cap\liek)\cdot\Gamma(Q,\Ll_{\mu_K})$,
so that $\ell|_B$ is, up to the choice of component at the real places, the covector of the explicit formula of
Corollary \ref{ind:cor:expliciteta} composed with $P_\varepsilon$. By (iii) we need not make this comparison.

\begin{corollary}\label{ind:cor:geometricimage}
At every archimedean place and for finitely many archimedean places, let $\mu$ satisfy \textup{(T)}, and let $\chi$ be a
quasi-character.
\begin{itemize}
\item[(i)] $a'\neq0$, and the zeros of $a'$ lie in $E$.
\item[(ii)] If $\Hom_L(B,\varepsilon)\neq0$, in particular in the cases of Corollary \ref{ind:cor:Ncases},
then $a'$ is a non-zero constant, and for every $s\in\CC$
$$
\Lambda_s|_V\;=\;a'^{-1}\cdot\operatorname{aug}^{\rm geo}_s\circ\rho_{\rm geo}\circ\iota,
\qquad\Lambda_s|_B\neq0.
$$
\item[(iii)] Under the hypotheses of (ii), (BC$_{\rm fun}$) holds, with $\kappa=a/a'=\kappa_B\neq0$.
\end{itemize}
\end{corollary}

\begin{proof}
(i) For $s\notin E$, $\rho_{\rm geo}^*$ is an isomorphism (Corollary \ref{ind:cor:multoneoffE}),
so $\eta^{\rm geo}_s\neq0$ and $a'(s)\neq0$. (ii) By Theorem \ref{ind:thm:geometricN}(ii),
$\eta^{\rm geo}_s\neq0$ for every $s$, so $a'$ has no zeros and is constant; with
$v_0=\iota^{-1}b$ as in the proof of Theorem \ref{ind:thm:geometricN}, $a'(s)\Lambda_s(v_0)=b(x)\neq0$. (iii) By Theorem
\ref{ind:thm:NR}, $\eta_s|_B=\eta_{\liel,0}\neq0$ for every $s$, so $a$ has no zeros (Theorem
\ref{ind:thm:rigidity}(iv)) and is a non-zero constant as well; $\kappa=\kappa_B$ by
Theorem \ref{ind:thm:geometricN}(iii).
\end{proof}

Part (ii) gives $\Lambda_s|_B\neq0$ for every $s$ from the geometric side alone,
without Theorem \ref{ind:thm:nonvanishing} and without section~\ref{ind:sec:nonvanishing}. It does not give (N)
for $\eta_{\lieh,0}$, which is the statement $\kappa_B\neq0$.

\subsubsection{The comparison of $\rho$ with the restriction to the open orbit}\label{ind:sec:bc}

Let $M_x:=U(\lieg)\otimes_{U(\overline\lieq)}X$ be the standard module at $x$. It is a
$(\lieg,S_x)$-module for $S_x=\mathrm{Stab}_{K_\CC}(x)$, which has Levi factor $C_\CC$ and satisfies
$S_x\cap L_\CC=\{1\}$; we also have $S_\lieq=\dim Q=\dim\liel$. Here $\lieq=\lieb$ is a Borel subalgebra
and $X$ is one-dimensional. By \eqref{ind:eq:etadefinition}, applied to the diagram \eqref{ind:diag:gtol}
with $\liep=\lieh$, $D=L$ and $q=0$ (section~\ref{ind:sec:inducedimagedata}),
$$
\rho\;=\;\mathcal D_{\lieg\cap\liel}^{-1}\circ\delta\circ\alpha_1\circ\mathcal D_\lieg,\qquad
\delta\circ\alpha_1:\;R^{S_\lieq}\Gamma_{K,C}(M_x)\;\to\;R^{S_\lieq}\Gamma^\lieh_{L,1}(M_x|_\lieh),
$$
where the outer functors are restriction from $(\lieg,K)$ to $(\lieh,L)$ and from $(\lieg,C)$ to
$(\lieh,1)$ (as $C\cap L=\{1\}$), $\alpha_1$ is the base change map \eqref{ind:eq:basechangealpha} applied
to an injective resolution, $\delta$ is the map \eqref{ind:eq:deltamap}, and $\mathcal D$ denotes the Hard
Duality isomorphisms of Theorem \ref{ind:thm:hardduality}. We work over $\CC$, as in section
\ref{ind:sec:inducedfunctionals}, and $\OO(L_\CC)$ denotes the algebra of regular functions on $L_\CC$.
The results of \cite[\S1]{milicicpandzic} that we use are stated there for a semisimple Lie algebra and a
group acting on it through $\Int$ with injective differential. At the complex places the differential of
$K_\CC\to\Int(\lieg)$ is not injective. Nevertheless, the pairs $(\lieg,H)$ for $H\in\{K,C,L,1\}$ and
$(\lieh,L)$ are Harish-Chandra pairs in the sense of \cite[1.1]{pandzic2007}, since the Lie algebra of $H$
is a subalgebra of $\lieg$, resp.\ of $\lieh$, compatibly with $\Ad$. For these pairs, \cite[1.2,
1.6]{milicicpandzic} are \cite[1.3.2, 1.3.3]{pandzic2007}, since $U(\lieg)$ and $U(\lieh)$ are flat over
the enveloping algebras of these subalgebras; the proofs of \cite[1.3, 1.4, 1.7]{milicicpandzic} use only
the inclusion of Lie algebras and its compatibility with $\Ad$. In \cite{pandzic2007}, the statements
1.3.2 and 1.3.3 are proved by reference to \cite[1.2, 1.6]{milicicpandzic}; so are the other statements of
\cite[\S1]{milicicpandzic} which we use, with 1.8 and 1.9.

From here to the end of section~\ref{ind:sec:geometriccomparison}, $\Mm:=i_+\tau$, where $\tau:=K_\CC\times^{S_x}\omega$ on $Q$ and
$\omega:=X\otimes T_x(\Omega_{\mathcal X})$; then $U(\lieg)\otimes_{U(\lieb_x)}(\omega\otimes
T_x(\Omega_{\mathcal X}^{-1}))=M_x$ \cite[(5.2)]{milicicpandzic}. The module of (Re) is $\Mm\otimes\varepsilon_G$; twisting the $K$-equivariant structure by the character
$\varepsilon_G$ changes no underlying map. Putting $\Nn:=j^*\Mm=i'_+(\tau|_Z)$, where $i':Z\to O_H$ is the
closed immersion, we keep the notation $\rho_{\rm geo}$ for the restriction
$\Gamma(\mathcal X,\Mm)\to\Gamma(O_H,\Nn)$ and $I_{\rm geo}$ for $\Gamma(O_H,\Nn)$.

\subsubsection{The map $\delta\circ\alpha_1$}\label{ind:sec:deltaalpha}

\begin{lemma}\label{ind:lem:deltaalpha}\leavevmode
\begin{itemize}
\item[(i)] $R^p\Gamma_{K,C}(M_x)=0$ and $R^p\Gamma^\lieh_{L,1}(M_x|_\lieh)=0$ for $p\neq S_\lieq$.
\item[(ii)] Let $\beta^{\rm cl}:\mathrm{For}\circ R\Gamma_{K,C}\to
R\Gamma^\lieh_{L,1}\circ\mathrm{For}$ be the mate, in the derived categories, of the
commuting square of forgetful functors. Then $\delta\circ\alpha_1=H^\bullet(\beta^{\rm cl})$.
\item[(iii)] $\delta\circ\alpha_1$ is the composite of a $(\lieg,L)$-homomorphism
$\beta:R^{S_\lieq}\Gamma_{K,C}(M_x)\to R^{S_\lieq}\Gamma^\lieg_{L,1}(M_x)$ with the base change isomorphism
$R^{S_\lieq}\Gamma^\lieg_{L,1}(M_x)\to R^{S_\lieq}\Gamma^\lieh_{L,1}(M_x|_\lieh)$.
\end{itemize}
\end{lemma}

\begin{proof}
(i) We have $M_x=U(\lieg)\otimes_{U(\overline\lieq)}X$ with $X=\mu\otimes\bigwedge^{\dim\lieu}\lieu$. By
the proof of \cite[Theorem 5.99]{book_knappvogan1995}, $U(\lieg)\otimes_{U(\overline\lieq)}X$ is isomorphic to the produced module
from $\lieq$, so $R^p\Gamma_{K,C}(M_x)$ is the module $\mathcal R^p(\mu)$ of
\cite[(5.3b)]{book_knappvogan1995}. The first assertion is therefore
\cite[Theorems 5.35\,(b), 5.99\,(b)]{book_knappvogan1995}, whose hypothesis holds in the good range; the
range is good for cohomological $\mu$ (Lemma \ref{ind:lem:rsfairrange}). For the second assertion,
$M_x|_\lieh=U(\lieh)\otimes X$ is free over $U(\liel)$, and hence so is $\OO(L_\CC)\otimes M_x$ with the
diagonal action of $\liel$. By the formula of Duflo and Vergne \cite[1.6]{milicicpandzic},
\cite[1.3.3]{pandzic2007}, we have $R^p\Gamma^\lieh_{L,1}(W)=H^p(\liel;\OO(L_\CC)\otimes W)$. For the
unimodular Lie algebra $\liel$ and a $U(\liel)$-module $P$, Poincar\'e duality
\cite[Corollary 3.6]{book_knappvogan1995} gives
$H^p(\liel;P)\cong H_{S_\lieq-p}(\liel;P\otimes\bigwedge^{S_\lieq}\liel)$. When $P$ is free, as here, this
vanishes for $p\neq S_\lieq$, since the homology of $\liel$ with coefficients in a free $U(\liel)$-module
vanishes in positive degrees.

(ii) The category of $(\lieg,C)$-modules has enough injectives, $R^p\Gamma_{K,C}$ kills them
for $p>0$ \cite[1.3, 1.4]{milicicpandzic}, \cite[1.3.2, 1.3.3]{pandzic2007}, and the forgetful functor is exact. So
$\mathrm{For}\circ R^\bullet\Gamma_{K,C}$ is effaceable in positive degrees, hence a universal
$\delta$-functor \cite[II.2.2.1]{grothendieck1957}, and a morphism of $\delta$-functors from
it is determined by its component in degree zero. $\alpha_1$ is $H^\bullet$ of the map of
complexes obtained by applying \eqref{ind:eq:basechangealpha} termwise to an injective resolution, and
$\delta$ is the canonical morphism from the derived functor of the composite; both are
morphisms of $\delta$-functors, and the degree zero component of $\delta\circ\alpha_1$ is
\eqref{ind:eq:basechangealpha}. $\beta^{\rm cl}$ is a composite of units and counits of adjunctions
between triangulated functors, so $H^\bullet(\beta^{\rm cl})$ is a morphism of
$\delta$-functors, and its degree zero component is again \eqref{ind:eq:basechangealpha}, the latter
being the adjunct of the counit.

(iii) Factor the square through $(\lieg,L)\leftarrow(\lieg,1)$. By the formula of Duflo and
Vergne, which depends only on the $\liel$-module $W$, there is an isomorphism of
$\delta$-functors $\mathrm{For}\circ R^\bullet\Gamma^\lieg_{L,1}\cong
R^\bullet\Gamma^\lieh_{L,1}\circ\mathrm{For}$ on $(\lieg,1)$-modules which in degree zero is the
base change map for the square $(\lieg,L)\leftarrow(\lieh,L)$, $(\lieg,1)\leftarrow(\lieh,1)$;
the source being universal, as in (ii), the base change map is this isomorphism. Mates compose
under pasting \cite[Proposition 2.2]{kellystreet1974}; in degree zero this gives the
factorization, and (ii) lifts it to all degrees. Put $\beta:=H^{S_\lieq}$ of the mate for the square
$(\lieg,K)\leftarrow(\lieg,L)$, $(\lieg,C)\leftarrow(\lieg,1)$, at $M_x$.
\end{proof}

\subsubsection{The centre}\label{ind:sec:centre}

Let $\liez$ be the centre of $\lieg$ and $\lieg'=[\lieg,\lieg]$, so that $\lieg=\liez\oplus\lieg'$, and
write $\xi=\xi_\liez+\xi'$ accordingly. The vector fields on $\mathcal X$ associated with elements of
$\liez$ vanish. Since $\lieh\cap\liez=0$, we also have $\liel\cap\liez=0$; at the complex places,
$\liek\cap\liez\neq0$. Let $\lieh_{\rm abs}=\liez\oplus\lieh'_{\rm abs}$ be the abstract Cartan
subalgebra, and let $\rho$ be the half sum of the positive roots (in the convention of
\cite{hottatakeuchitanisaki}, where the roots of $\lien_y$ are positive), so that $\rho|_\liez=0$. Write
$\lambda=(\nu',\psi)$ with $\nu'=\lambda|_{\lieh'_{\rm abs}}$ and $\psi=\lambda|_\liez$; in the proof of
Theorem \ref{ind:thm:bc}, for the pair of Corollary \ref{ind:cor:R1R2}, $\nu'$ is the weight $\lambda_0$
of section~\ref{ind:sec:geometricrealization}. We write
$\partial:U(\lieg)\to\Gamma(\mathcal X,\D_\lambda)$, $\xi\mapsto\partial_\xi$, for the structure map
\cite[(11.2.2)]{hottatakeuchitanisaki} and $\xi_{\mathcal X}$ for the vector field of $\xi\in\lieg$, and
we use three properties. (TD1) $\partial$ is a homomorphism of Lie algebras and
$[\partial_\xi,f]=\xi_{\mathcal X}f$. (TD2) $\D_\lambda$ is the quotient of
$\OO_{\mathcal X}\otimes U(\lieg)$ by the ideal generated by the sections $\varphi-\tilde\lambda(\varphi)$,
where $\varphi$ is a local section of $\lieb^\circ:=\ker(\OO_{\mathcal X}\otimes\lieg\to T_{\mathcal X})$,
and $\tilde\lambda(\varphi)(y)$ is the value on $\varphi(y)$ of the fixed character of the abstract Cartan
subalgebra $\lieb_y/\lien_y$ \cite[\S2, p.~16: definition of $\mathcal D_\chi$]{beilinsonbernstein1981};
the identification $\lieb_y/\lien_y\cong\lieh_{\rm abs}$ is $G_\CC$-invariant. In the notation of
\cite[\S2]{beilinsonbernstein1981}, $\tilde\lambda=\chi-\rho_{\rm BB}$, where $\chi$ denotes the weight of
loc.\ cit.\ and $\rho_{\rm BB}$ is the half sum of the roots not contained in $\lien_y$, so that
$\rho_{\rm BB}=-\rho$ and $\chi=\lambda$. We also have
$\Gamma(\mathcal X,\D_\lambda)=U(\lieg)/U(\lieg)\ker\theta$, where $\theta$ is the character of the centre
of $U(\lieg)$ attached to $\chi$ by the Harish-Chandra map \cite[\S2, Lemme 3]{beilinsonbernstein1981}.
(TD3) $\nu'$ is integral, and $\D_\lambda$ is the twisted sheaf of differential operators $\D_{\nu'}$ of
\cite[(11.2.1)]{hottatakeuchitanisaki} for $\lieg'$, with structure map
$\partial_\xi=\partial'_{\xi'}+\psi(\xi_\liez)$, where $\partial'$ is the structure map of $\D_{\nu'}$
(Lemma \ref{ind:lem:centre}). Then $\D_{\nu'}=\OO(\nu')\otimes\D_{\mathcal X}\otimes\OO(\nu')^{-1}$
\cite[(11.1.4), (11.2.1)]{hottatakeuchitanisaki}, where $\OO(\nu')$ is the line bundle of loc.\ cit., so
that the statements of \cite[\S\S1.5, 1.6]{hottatakeuchitanisaki} quoted below apply to
$\D_\lambda$-modules after twisting by $\OO(\nu')^{-1}$. The $G_\CC$-equivariant line bundles that we need
are those of Lemma \ref{ind:lem:centre}\,(ii).

We formulate the dictionary between $\lieg$ and $\lieg'$. For an integral $\nu'\in(\lieh'_{\rm abs})^*$ and
$\psi\in\liez^*$ let $\D_{(\nu',\psi)}$ be $\D_{\nu'}$ with the structure map
$\partial_\xi:=\partial'_{\xi'}+\psi(\xi_\liez)$. The group $G_\CC$ acts on $\D_{(\nu',\psi)}$ through
$G_\CC\to\Int(\lieg')$, and $\partial$ is $G_\CC$-equivariant, $G_\CC$ fixing $\liez$ pointwise. For a closed subgroup
$H\subseteq K_\CC$, a weakly $H$-equivariant $\D_{(\nu',\psi)}$-module is strongly equivariant if the
derivative of the action of $H$ is $\partial|_{\Lie(H)}$; on $\Lie(H)\cap\liez$ this is the scalar $\psi$. As
$\liel\cap\liez=0$, no condition on $\psi$ arises for $H\subseteq L_\CC$.

\begin{lemma}\label{ind:lem:centre}\leavevmode
\begin{itemize}
\item[(i)] (TD1) and (TD2) hold for $\D_{(\nu',\psi)}$ and $\lambda=(\nu',\psi)$. The centre
$Z(\lieg)=S(\liez)\otimes Z(\lieg')$ of $U(\lieg)$ acts on $\Gamma(\mathcal X,\D_{(\nu',\psi)})$ by the
character $\chi_\lambda=\psi\otimes\chi_{\nu'}$, $\chi_{\nu'}$ as in \cite[(9.4.9)]{hottatakeuchitanisaki}
for $\lieg'$; this is the character $\chi_\lambda$ of loc.\ cit.\ for $\lieg$, $\rho$ vanishing on $\liez$. And $\partial$ induces an isomorphism
$U_\theta:=U(\lieg)/U(\lieg)\ker\chi_\lambda\to\Gamma(\mathcal X,\D_{(\nu',\psi)})$.
\item[(ii)] Let $\varpi$ be an algebraic character of $B_x$, $\varpi'$ its restriction to $\lieh'_{\rm abs}$,
$\OO(\varpi):=G_\CC\times^{B_x}\CC_\varpi$ and $T_\varpi:=-\otimes_{\OO_{\mathcal X}}\OO(\varpi)$, with the tensor
product of the equivariant structures. For every closed subgroup $H\subseteq K_\CC$, $T_\varpi$ is an
equivalence of the category of weakly, resp.\ strongly, $H$-equivariant quasi-coherent
$\D_{(\nu',\psi)}$-modules with that of $\D_{(\nu'+\varpi',\psi+d\varpi|_\liez)}$-modules, with
quasi-inverse $T_{-\varpi}$, commuting with the forgetful functors.
\item[(iii)] Let $\chi$ be a character of $G$, so that $d\chi|_{\lieg'}=0$. The functor $T_\chi$ which keeps the
underlying $\OO_{\mathcal X}$-module, replaces $\partial_\xi$ by $\partial_\xi+d\chi(\xi_\liez)$, and multiplies
the action of $H\subseteq K_\CC$ by $\chi|_H$, is an isomorphism of the category of weakly, resp.\ strongly,
$H$-equivariant $\D_{(\nu',\psi)}$-modules onto that of $\D_{(\nu',\psi+d\chi|_\liez)}$-modules. It
commutes with the forgetful functors and with direct and inverse images along $K$-equivariant maps, and
$\Gamma(\mathcal X,T_\chi\mathcal F)=\Gamma(\mathcal X,\mathcal F)\otimes\chi$.
\item[(iv)] If $\nu'$ satisfies \cite[(11.2.10)]{hottatakeuchitanisaki}, then for every closed subgroup
$H\subseteq K_\CC$ the functor $\Gamma(\mathcal X,-)$ is an equivalence of the category of weakly, resp.\
strongly, $H$-equivariant quasi-coherent $\D_{(\nu',\psi)}$-modules with that of weak $(U_\theta,H)$-modules,
resp.\ of $(U_\theta,H)$-modules, with quasi-inverse $\Delta:=\D_{(\nu',\psi)}\otimes_{U_\theta}-$.
\end{itemize}
\end{lemma}

\begin{proof}
(i) $\psi$ is a character of the abelian ideal $\liez$, and $\liez\cap\lieg'=0$; so $\partial$ is a homomorphism of
Lie algebras, and $[\partial_\xi,f]=\xi'_{\mathcal X}f=\xi_{\mathcal X}f$. The kernel $\lieb^\circ$ of
$\OO_{\mathcal X}\otimes\lieg\to T_{\mathcal X}$ is $(\OO_{\mathcal X}\otimes\liez)\oplus\lieb'^\circ$, $\lieb'^\circ$ the
kernel for $\lieg'$, and $\OO_{\mathcal X}\otimes\liez$ is central in $\OO_{\mathcal X}\otimes U(\lieg)$; so the
quotient of (TD2) for $\lieg$ and $(\nu',\psi)$ is the quotient of $\OO_{\mathcal X}\otimes U(\lieg')$ of (TD2) for
$\lieg'$ and $\nu'$, which is $\D_{\nu'}$. The assertion on the global sections is
\cite[Theorem 11.2.2]{hottatakeuchitanisaki} for $\lieg'$, $Z(\lieg)$ being $S(\liez)\otimes Z(\lieg')$ and $\liez$
acting by $\psi$; for $z\in\liez$ the Harish-Chandra homomorphism of \cite[(9.4.7)]{hottatakeuchitanisaki} gives
$\lambda(z)-\rho(z)=\psi(z)$.

(ii) For $z\in\liez$, $\exp(tz)\cdot[g,u]=[g\exp(tz),u]=[g,\varpi(\exp tz)u]$ in the notation of
\cite[(9.11.1)]{hottatakeuchitanisaki}, so that $z$ acts on $\OO(\varpi)$ by $d\varpi(z)$; on $\lieg'$ the action is
that of \cite[(11.1.7), Remark 11.1.1]{hottatakeuchitanisaki}. We have
$\D_{(\nu'+\varpi',\psi+d\varpi|_\liez)}=\OO(\varpi)\otimes\D_{(\nu',\psi)}\otimes\OO(\varpi)^{-1}$, with
$\partial_\xi(v\otimes f)=\partial_\xi v\otimes f+v\otimes\xi f$, $\xi f$ the derivative of the action of $G_\CC$ on
$\OO(\varpi)$. The $H$-structure on $\OO(\varpi)$ is the restriction of the $G_\CC$-structure, so for a weakly
$H$-equivariant module the difference of the derivative of the action of $H$ and of $\partial$ is the same on
$T_\varpi\mathcal F$ as on $\mathcal F$. $\OO(\varpi)$ being invertible, $T_{-\varpi}$ is a quasi-inverse.

(iii) $d\chi$ vanishes on $\lieg'$, so $\xi\mapsto\partial_\xi+d\chi(\xi_\liez)$ is the structure map of
$\D_{(\nu',\psi+d\chi|_\liez)}$, and on $\Lie(H)$ the derivative of the action changes by $d\chi$, as $\partial$ does;
the difference of the two is unchanged. The remaining assertions are clear, $T_\chi$ changing neither the
underlying sheaves nor the maps.

(iv) By (i), $U_\theta=U(\lieg')/U(\lieg')\ker\chi_{\nu'}$, $\liez$ acting by $\psi$; so, without equivariance,
this is \cite[Corollary 11.2.6\,(ii)]{hottatakeuchitanisaki} for $\lieg'$. For a weak $(U_\theta,H)$-module $V$,
$\Delta(V)$ carries the diagonal action of $H$, $\D_{(\nu',\psi)}$ being $H$-equivariant, and $\Gamma$ the induced
one; the unit and the counit are $H$-equivariant. For $\xi\in\Lie(H)$ let $\omega(\xi)$ be the derivative of the
action of $H$ minus the action of $\partial_\xi$, resp.\ of $\xi$. Then $\omega_{\Delta(V)}(\xi)(T\otimes
v)=T\otimes\omega_V(\xi)v$ and $\omega_{\Gamma(\mathcal F)}(\xi)=\Gamma(\omega_{\mathcal F}(\xi))$, so that strongly
equivariant objects correspond.
\end{proof}

For the reductive Lie algebra $\lieg$, part (iv) replaces \cite[4.6]{milicicpandzic} and
\cite[Theorem 11.5.3]{hottatakeuchitanisaki}, which is stated for $\chi_{-\rho}$.

\begin{lemma}\label{ind:lem:centrecharacters}\leavevmode
\begin{itemize}
\item[(i)] Let $T\subseteq H$ be closed subgroups of $K$ and $z\in Z(\lieg)$. Then $z$ acts on every
$(\lieg,T)$-module $W$ by a $(\lieg,T)$-endomorphism $z_W$, natural in $W$, and $R^p\Gamma_{H,T}(z_W)=z_{R^p\Gamma_{H,T}(W)}$
for every $p$; likewise for $R^p\Gamma^\lieg_{L,1}$ and for the Bernstein functors $L_pP$. In particular, if
$Z(\lieg)$, resp.\ $\liez$, acts on $W$ by a character, it acts on $R^p\Gamma_{H,T}(W)$ by the same character.
\item[(ii)] $\liez$ acts on $X$, $\omega$ and $M_x$ by $\mu|_\liez$. So $\psi=\mu|_\liez$ for the twist $\lambda$ of this
subsection, and $\liez$ acts by $\mu|_\liez$ on $R^p\Gamma_{K,C}(M_x)$, $R^p\Gamma^\lieg_{L,1}(M_x)$, $V$,
$\Gamma(\mathcal X,\Mm)$ and $\Gamma(O_H,\Nn)$. $Z(\lieg)$ acts on $M_x$, $R^p\Gamma_{K,C}(M_x)$,
$R^p\Gamma^\lieg_{L,1}(M_x)$, $\Gamma(\mathcal X,\Mm)$ and $\Gamma(O_H,\Nn)$ by $\chi_\lambda$.
\end{itemize}
\end{lemma}

\begin{proof}
(i) $G_\CC$ is connected, so $\Ad(T)$ fixes $Z(\lieg)$, and $z_W$ is a $(\lieg,T)$-endomorphism. In degree zero
$\Gamma_{H,T}(z_W)=z_{\Gamma_{H,T}(W)}$: on $R(H,W)$ the action of $\xi\in\lieg$ is $F\mapsto(h\mapsto(\Ad(h)\xi)F(h))$
\cite[\S1]{milicicpandzic}, \cite[1.3]{pandzic2007}, and $\Ad(h)z=z$. $R^\bullet\Gamma_{H,T}(z_W)$ and
$z_{R^\bullet\Gamma_{H,T}(W)}$ are endomorphisms of the universal $\delta$-functor $R^\bullet\Gamma_{H,T}$ which agree in
degree zero, so they agree \cite[II.2.2.1]{grothendieck1957}; likewise in the other cases.

(ii) $\liez$ acts trivially on $\bigwedge^{\dim\lieu}\lieu$ and on $T_x(\Omega_{\mathcal X})$, $\ad\liez$ being zero; so it
acts on $X=\mu\otimes\bigwedge^{\dim\lieu}\lieu$ and on $\omega$ by $\mu|_\liez$, and, being central, on $M_x$ by the same
character. As $\liez\subseteq\lieb_x$ acts on the fibre of $I(\omega)$ at $x$ through (TD2), by $\psi$ (Lemma
\ref{ind:lem:centre}\,(i)), $\psi=\mu|_\liez$; this is consistent with $\Gamma(\mathcal X,I(\omega))=M_x$
\cite[5.2]{milicicpandzic}. By (i), $\liez$ acts on $R^p\Gamma_{K,C}(M_x)$ and $R^p\Gamma^\lieg_{L,1}(M_x)$ by
$\mu|_\liez$, and on $V=A_\lieq(\mu)$ by $\mu|_\liez$, (i) applied to the Bernstein functors. On the global sections of
$\D_\lambda$-modules, $\liez$ acts by $\psi$ and $Z(\lieg)$ by $\chi_\lambda$ (Lemma \ref{ind:lem:centre}\,(i)); this gives
the assertions on $\Gamma(\mathcal X,\Mm)$, $\Gamma(O_H,\Nn)$ and, with $\Gamma(\mathcal X,I(\omega))=M_x$ and (i), on
$M_x$ and its derived Zuckerman functors.
\end{proof}

\subsubsection{The open orbit}\label{ind:sec:openorbit}

\begin{proposition}\label{ind:prop:star}
$R^p\Gamma^\lieg_{L,1}(M_x)=0$ for $p\neq S_\lieq$, and there is an isomorphism of
$(\lieg,L)$-modules
$$
\Theta_*:\;\Gamma(O_H,\Nn)\;\to\;R^{S_\lieq}\Gamma^\lieg_{L,1}(M_x).\leqno(\ast)
$$
\end{proposition}

\begin{proof}
{\em (a) The model of Duflo and Vergne.} For a $\lieg$-module $W$, set $\OO(L_\CC,W):=\OO(L_\CC)\otimes W$.
We equip it with three actions: the action $\pi_L(\eta)$ of $\eta\in\liel$, which is the sum of the
derivative of left translation on $\OO(L_\CC)$ and the action of $\eta$ on $W$; the action
$\pi_{\rm Ad}(\xi)F(l):=(\Ad(l)\xi)\cdot F(l)$ of $\xi\in\lieg$; and the action $r(l')F(l):=F(ll')$ of
$l'\in L$. Then $\pi_{\rm Ad}$ and $r$ commute with $\pi_L$, and
$R^p\Gamma^\lieg_{L,1}(W)=H^p(\liel;\OO(L_\CC,W))$ as $(\lieg,L)$-modules, where cohomology is taken for
$\pi_L$ and the right hand side carries the actions induced by $\pi_{\rm Ad}$ and $r$
\cite[1.1, 1.6, 1.7]{milicicpandzic}. For the equivariance we note that the
isomorphism is induced by the maps of double complexes
$\Hom_\liel(P_\bullet,\OO(L_\CC,W))\to\Hom_\liel(P_\bullet,\OO(L_\CC,I^\bullet))\leftarrow
\Hom_\liel(\CC,\OO(L_\CC,I^\bullet))$, $P_\bullet=U(\liel)\otimes\bigwedge^\bullet\liel$ the
Koszul resolution of $\CC$ and $W\to I^\bullet$ an injective resolution, and that all these
maps commute with $\pi_{\rm Ad}$ and $r$.

{\em (b) The model on $L_\CC\times O_H$.} Let $q:L_\CC\times O_H\to O_H$, $q(l,y):=l^{-1}y$, and $\tau_0(l,y):=(l,l^{-1}y)$, an automorphism with
$p_2\circ\tau_0=q$; so $q$ is smooth and affine. Let $\mathcal V$ be the restriction to
$O_H$ of the $\D_\lambda$-module $I(\omega)$ supported at $x$ with fibre $\omega$;
as $x\in O_H$, $\Gamma(O_H,\mathcal V)=\Gamma(\mathcal X,I(\omega))=M_x$
\cite[5.2]{milicicpandzic}. Put $\mathcal
P:=\OO_{L_\CC}\boxtimes\mathcal V$, so that $\Gamma(L_\CC\times O_H,\mathcal
P)=\OO(L_\CC,M_x)$. On $\mathcal P$ let
$$
\Lambda_\eta:=R_\eta\boxtimes1+1\boxtimes\partial_\eta\ (\eta\in\liel),\qquad
N_\xi:=\sum_ic_i\boxtimes\partial_{\xi_i}\ (\xi\in\lieg),
$$
where $R_\eta$ is the derivative of left translation and $\Ad(l)\xi=\sum_ic_i(l)\xi_i$ for a
basis $(\xi_i)$ of $\lieg$, and let $r(l')$ be the pull-back along $(l,y)\mapsto(ll',y)$.
On global sections these are $\pi_L$, $\pi_{\rm Ad}$ and $r$ of (a). From (TD1) one finds:
$\eta\mapsto\Lambda_\eta$ and $\xi\mapsto N_\xi$ are homomorphisms of Lie algebras, and
$[\Lambda_\eta,N_\xi]=0$; the symbol of $\Lambda_\eta$ is the generator $v_\eta$ of the
diagonal action $l'\cdot(l,y)=(l'l,l'y)$, under which $q$ is invariant, so
$[\Lambda_\eta,q^*f]=0$; $[N_\xi,q^*f]=q^*(\xi_{\mathcal X}f)$; for a section
$\varphi=\sum_kf_k\otimes\xi_k$ of $\lieb^\circ$ the operator $\sum_kq^*f_k\cdot N_{\xi_k}$ is
the action of the section $(l,y)\mapsto\Ad(l)\varphi(l^{-1}y)$ of $\OO_{L_\CC}\boxtimes\lieb^\circ$,
which by (TD2) for $\mathcal V$ and the invariance of $\tilde\lambda$ acts by
$q^*\tilde\lambda(\varphi)$; and $r(l')N_\xi r(l')^{-1}=N_{\Ad(l')\xi}$, $r$ commutes
with $\Lambda$, $r(l')\circ q^*f=q^*(f(l'^{-1}\cdot))\circ r(l')$.

{\em (c) The complex.} The diagonal action is free with the fibres of $q$ as orbits, so the
$v_\eta$ frame the relative tangent sheaf $T_q$, and $\sum g_iv_{\eta_i}\mapsto\sum
g_i\Lambda_{\eta_i}$ is a flat relative connection along $q$ on $\mathcal P$. Its relative de
Rham complex is $\bigwedge^\bullet\liel^*\otimes\mathcal P$ with the differential of
Chevalley and Eilenberg for the action $\Lambda$. Put $\mathcal C^p:=q_*(\bigwedge^p
\liel^*\otimes\mathcal P)$, quasi-coherent on $O_H$. By (b) and (TD2), $f\mapsto q^*f$
and $\xi\mapsto N_\xi$ make $\mathcal C^\bullet$ a complex of $\D_\lambda|_{O_H}$-modules, and $r$ is a weakly $L$-equivariant structure on it. $\Gamma(O_H,\mathcal C^\bullet)$ is the complex of Chevalley and Eilenberg of $\liel$ with coefficients
in $\OO(L_\CC,M_x)$, with $\pi_{\rm Ad}$ and $r$ acting on the coefficients. As $O_H$ is affine,
(a) gives
\begin{equation}\label{ind:eq:starmodel}
R^p\Gamma^\lieg_{L,1}(M_x)\;=\;\Gamma(O_H,\mathcal H^p(\mathcal C^\bullet))
\end{equation}
as $(\lieg,L)$-modules.

{\em (d) The cohomology sheaves.} Let $\mathcal G:=\tau_{0*}\mathcal P$. In the coordinates
$(l,z)$, $z=l^{-1}y$, the symbol of $\Lambda_\eta$ is $(R_\eta,0)$ and that of $N_\xi$ is
$(0,\xi_{\mathcal X})$, so $\mathcal G$ is a module over $\D_{L_\CC}\boxtimes\D_\lambda$, and
$\tau_{0*}$ of the complex of (c) is the relative de Rham complex of $\mathcal G$ along $p_2$,
in degrees $0,\ldots,S_\lieq$. Hence $\mathcal H^p(\mathcal C^\bullet)=H^{p-S_\lieq}(\int_{p_2}\mathcal
G)$ \cite[Proposition 1.5.28(i)]{hottatakeuchitanisaki}, $p_2$ being affine. The support of
$\mathcal G$ is $\mathcal Y:=\tau_0(L_\CC\times\{x\})=\{(l,l^{-1}x)\}$, closed and smooth, and by
Kashiwara's equivalence \cite[Theorem 1.6.1]{hottatakeuchitanisaki} $\mathcal
G\cong\int_{i_{\mathcal Y}}\mathcal G_{\mathcal Y}$ with $\mathcal G_{\mathcal Y}$ locally free
of rank $\dim\omega$: its underlying $\OO_{\mathcal Y}$-module is, up to the twist by the
determinant of the normal bundle, the subsheaf of $\mathcal G$ annihilated by the ideal of
$\mathcal Y$, which is the image under $\tau_0$ of the subsheaf of $\mathcal P$ annihilated by
the ideal of $L_\CC\times\{x\}$. Now
$p_2\circ i_{\mathcal Y}=i'\circ g$, with $g:\mathcal Y\to Z$, $(l,l^{-1}x)\mapsto l^{-1}x$, an
isomorphism (Lemma \ref{ind:lem:op}), so by \cite[Propositions 1.5.21, 1.5.24(i)]
{hottatakeuchitanisaki} $\mathcal H^p(\mathcal C^\bullet)=0$ for $p\neq S_\lieq$, and $\mathcal
R:=\mathcal H^{S_\lieq}(\mathcal C^\bullet)\cong i'_+(g_*\mathcal G_{\mathcal Y})$. With
\eqref{ind:eq:starmodel} this proves the vanishing.

{\em (e) Identification with $\Nn$.} For $\eta\in\liel$ let $dr(\eta)$ be the derivative of
the weakly equivariant structure $r$ on $\mathcal R$, defined through its comodule structure; it
is a differential operator of first order. The operator $dr(\eta)-\partial_\eta$
on $\mathcal R$ commutes with functions and with every $\partial_\xi$, so it is a
$\D_\lambda$-endomorphism of the quasi-coherent module $\mathcal R$ on the affine variety
$O_H$, determined by its action on global sections. There it vanishes, $\Gamma(O_H,\mathcal R)$ being the $(\lieg,L)$-module $R^{S_\lieq}\Gamma^\lieg_{L,1}(M_x)$ by
\eqref{ind:eq:starmodel}, in which the derivative of the action of $L$ is the action of
$\liel\subseteq\lieg$ \cite[\S1, (HC3)(a)]{milicicpandzic}. So $\mathcal R$ is strongly $L$-equivariant, and so is $\Nn$, both of
the form $i'_+$ of a module of rank $\dim\omega=1$ on $Z$. Kashiwara's equivalence along $i'$ is
compatible with the actions of $L$, $Z$ being $L$-stable. $L_\CC$ acts simply transitively on
$Z$; a linear isomorphism of the fibres at $x$ extends uniquely to an $L$-equivariant
isomorphism of $\OO_Z$-modules, which intertwines the operators $\partial_\eta$, $\eta\in\liel$.
These and $\OO_Z$ generate the twisted differential operators on $Z$, the fields $\eta_Z$
framing $T_Z$. Hence $\mathcal R\cong\Nn$ as strongly $L$-equivariant $\D_\lambda|_{O_H}$-modules, and \eqref{ind:eq:starmodel} gives $(\ast)$.
\end{proof}

The proof uses only the exactness of $\Gamma$ on the affine variety $O_H$, not the
vanishing theorem of Beilinson and Bernstein on $\mathcal X$, and it does not use that $\omega$
is one-dimensional before step (e). It is the case of \cite[Lemma 5.1]{milicicpandzic} for a free orbit and antidominant regular $\lambda$.

\begin{lemma}\label{ind:lem:homline}
$\Hom_{(\lieg,L)}(\Gamma(\mathcal X,\Mm),\Gamma(O_H,\Nn))=\CC\cdot\rho_{\rm geo}$,
and $\End_{(\lieg,L)}(\Gamma(O_H,\Nn))=\CC$.
\end{lemma}

\begin{proof}
As $\nu'$ is integral, regular and antidominant (Lemma \ref{ind:lem:realizationantidominant}),
$\Gamma$ is an equivalence of the category of $L$-equivariant quasi-coherent $\D_\lambda$-modules with that of
$(U_\theta,L)$-modules (Lemma \ref{ind:lem:centre}\,(iv)), and the latter is a full subcategory of the category of $(\lieg,L)$-modules. As
$\Gamma(\mathcal X,j_*\Nn)=\Gamma(O_H,\Nn)$, the space in question is
$\Hom_{(\D_\lambda,L)}(\Mm,j_*\Nn)=\Hom_{(\D_\lambda|_{O_H},L)}(\Nn,\Nn)$, which by
Kashiwara's equivalence is $\End_{(\D_{Z,\lambda},L)}(\tau|_Z)=\End(\omega)=\CC$,
$\D_{Z,\lambda}$ the twisted sheaf of differential operators on $Z$ induced by $\D_\lambda$:
$L_\CC$ acts simply transitively on
$Z$, so an equivariant endomorphism is determined by its value at $x$, and $\omega$ is a line.
The element $1$ is the unit $\Mm\to j_*j^*\Mm$, which on global sections is $\rho_{\rm geo}$.
The second assertion is the same computation with $\Mm$ replaced by $j_*\Nn$.
\end{proof}

\subsubsection{Non-vanishing}\label{ind:sec:bcnonvanishing}

\begin{proposition}\label{ind:prop:rhononzero}
For every $\mu$ satisfying \textup{(T)}, $\delta\circ\alpha_1\neq0$; equivalently, $\rho\neq0$.
\end{proposition}

\begin{proof}
For $H\in\{K,C,L,1\}$ and $A\in\{U(\lieg),U_\theta\}$, $U_\theta=\Gamma(\mathcal X,\D_\lambda)$, the pair $(A,H)$ is
a Harish-Chandra pair in the sense of \cite[1.1]{pandzic2007}, with the map $\Lie(H)\to\lieg\to A$; for $A=U_\theta$
it is not injective at the complex places, which is not required there. Let $D(A,H)$ be the equivariant derived
category $D(A,H,N(\Lie(H)))$ of loc.\ cit., \S2.3. For $T\subseteq H$ in this list, $T$ being reductive, the
equivariant Zuckerman functor $\Gamma^{\rm eq}_{H,T}:D(A,T)\to D(A,H)$ is right adjoint to the forgetful functor
\cite[3.1.3, 3.1.5]{pandzic2007}. It is given by $V\mapsto\Hom^\bullet_{(\Lie(H),T,N(\Lie(T)))}(N(\Lie(H)),R(H,V))$, $A$
acting through $V$, and the units and counits of the adjunction are given by formulas which do not involve $A$
(proof of 3.1.3 there); so the forgetful functor from $U_\theta$ to $U(\lieg)$ commutes with $\Gamma^{\rm eq}$, with
the units and counits, and hence with mates. Let $\beta^{\rm equi}:\mathrm{For}^K_L\circ\Gamma^{\rm
eq}_{K,C}\to\Gamma^{\rm eq}_{L,1}\circ\mathrm{For}^C_1$ be the mate of the identity $\mathrm{For}^L_1\circ\mathrm
For^K_L=\mathrm{For}^C_1\circ\mathrm{For}^K_C$.

For $A=U(\lieg)$ and a $(\lieg,T)$-module $W$, regarded as an equivariant complex concentrated in degree zero,
the cohomology of $\Gamma^{\rm eq}_{H,T}(W)$ is the classical $R^\bullet\Gamma_{H,T}(W)$ \cite[3.3.1,
3.3.2]{pandzic2007}. So $W\mapsto H^\bullet(\beta^{\rm equi}(W))$ is a morphism of $\delta$-functors on
$(\lieg,C)$-modules, defined on a universal one (Lemma \ref{ind:lem:deltaalpha}(ii)), whose component in degree
zero is the base change map; by Lemma \ref{ind:lem:deltaalpha}(ii),(iii), $H^{S_\lieq}(\beta^{\rm equi}(M_x))=\beta$.
By Lemma \ref{ind:lem:deltaalpha}(i),(iii), source and target of $\beta^{\rm equi}(M_x)$ have their cohomology in
the single degree $S_\lieq$. The functor from $\mathcal M(A,H)$ to $D^b(A,H)$ which places a module in degree zero
is fully faithful, the truncations of an equivariant complex being equivariant complexes \cite[\S2.3]{pandzic2007}.
So an object with cohomology in the single degree $S_\lieq$ is isomorphic to its cohomology placed in that
degree, and a morphism between two such objects vanishes if and only if its cohomology in degree $S_\lieq$ does.
Hence, $M_x$ being a $U_\theta$-module, $\delta\circ\alpha_1\neq0$ if and only if $\beta\neq0$, if and only if
$\beta^{\rm equi}(M_x)\neq0$ in $D(U_\theta,L)$.

We write $\lambda_\mu$, $U_{\theta_\mu}$, $M_{x,\mu}$, $\omega_\mu$, $\beta^{\rm equi}_\mu$ for the data attached to
$\mu$, and let $\mu_0=0$; for $\mu_0$, (T) is not used. Let $\varpi$ be the algebraic character of the Borel subgroup $B_x$ of $G_\CC$ for which
$\lambda_\mu=\lambda_{\mu_0}+\varpi$, on $\liez$ included: $d\varpi|_\liez=\mu|_\liez$ (Lemma
\ref{ind:lem:centrecharacters}\,(ii)). By Lemma \ref{ind:lem:centre}\,(ii),(iv), the latter applying to
$\nu'_{\mu_0}$ and $\nu'_\mu$ by Lemma \ref{ind:lem:realizationantidominant}, applied to $\lambda=0$ for $\mu_0$,
$$
\Phi:=\Gamma\circ T_\varpi\circ\Delta:\;\mathcal M(U_{\theta_{\mu_0}},H)\;\to\;\mathcal M(U_{\theta_\mu},H)
$$
is an exact equivalence, on weak modules and on modules, with quasi-inverse $\Gamma\circ T_{-\varpi}\circ\Delta$,
and it commutes with the forgetful functors. It is defined on $U_{\theta_{\mu_0}}$-linear maps between weak modules,
and for such a map $f$ and $k\in H$ we have $\Phi(\nu(k)f\nu(k)^{-1})=\nu(k)\Phi(f)\nu(k)^{-1}$, $\nu$ denoting the
actions of $H$: on $\Delta(V)$ the action of $H$ is diagonal, so that $k(1\otimes f)k^{-1}=1\otimes kfk^{-1}$,
$T_\varpi$ tensors with the identity of $\OO(\varpi)$, and $\Gamma$ is compatible with the actions. Moreover
$\Phi(\omega_V(\xi))=\omega_{\Phi(V)}(\xi)$ for $\xi\in\Lie(H)$, by the proofs of Lemma \ref{ind:lem:centre}\,(ii),(iv).
Applied termwise to the modules, the differentials and the maps $i_\xi$, $\Phi$ therefore preserves the
conditions (EC1)--(EC4) of \cite[2.1]{pandzic2007}. It carries equivariant complexes to equivariant
complexes, homotopies to homotopies, and, being exact, quasi-isomorphisms to quasi-isomorphisms. Hence it
induces equivalences $D(U_{\theta_{\mu_0}},H)\to D(U_{\theta_\mu},H)$ commuting with the forgetful
functors, since the latter change neither the modules nor the maps. An equivalence commuting
with the forgetful functors commutes with their right adjoints and carries mates to mates; so $\Phi$ carries
$\beta^{\rm equi}_{\mu_0}$ to $\beta^{\rm equi}_\mu$.

Finally $\Phi(M_{x,\mu_0})\cong M_{x,\mu}$ as $(U_{\theta_\mu},C)$-modules, possibly up to the restriction to $C$ of a
character of $K_\CC/K^0_\CC$, which comes from the twist by a character of $\pi_0(G)$ in section~\ref{ind:sec:rslevi}. Indeed $\Delta(M_{x,\mu_0})\cong I(\omega_{\mu_0})$, as $\Gamma(\mathcal
X,I(\omega_{\mu_0}))=M_{x,\mu_0}$ \cite[5.2]{milicicpandzic}; $T_\varpi(I(\omega_{\mu_0}))=I(\omega_{\mu_0}\otimes\varpi|_C)$, the fibre of $\OO(\varpi)$ at $x$ being $\varpi$; the characters $X_\mu$ and
$X_{\mu_0}$ of $C$ differ by the restriction of $\varpi$ (restriction from $B_x$ to $C$ is not injective), possibly
times a character of $K_\CC/K^0_\CC$; and $\Gamma(\mathcal X,I(\omega_\mu))=M_{x,\mu}$. Twisting by a character of
$K_\CC/K^0_\CC$ is an equivalence of the categories $D(A,H)$, $H\subseteq K$, commuting with the forgetful functors,
and changes no underlying map. Hence $\beta^{\rm equi}_\mu(M_{x,\mu})$ and $\beta^{\rm
equi}_{\mu_0}(M_{x,\mu_0})$ vanish together, and so do $\delta\circ\alpha_1$ for $\mu$ and for $\mu_0$. The map $\rho$
does not depend on $\chi$. For $\mu_0$ and every quasi-character, $\eta_{\lieh,0}|_B=\eta_{\liel,0}\neq0$ by
Proposition \ref{ind:prop:Nzero} and Theorem \ref{ind:thm:NR}, so $\rho\neq0$ and $\delta\circ\alpha_1\neq0$ for $\mu_0$,
hence for $\mu$.
\end{proof}

The proof uses neither equivariant derived categories of $\D_\lambda$-modules nor \cite[\S\S2,
4]{milicicpandzic}; \S4 there is a sketch.

Proposition \ref{ind:prop:rhononzero} does not use Proposition \ref{ind:prop:star}. The argument is not
circular, since Theorem \ref{ind:thm:NR} is proved without the results of
sections~\ref{ind:sec:axiomsII}--\ref{ind:sec:geometriccomparison}, except for the elementary Lemma
\ref{ind:lem:mirabolic} and the paragraph following it, which enter through Lemma \ref{ind:lem:cl}.
That theorem rests on section~\ref{ind:sec:inducedfunctionals} (Theorem
\ref{ind:thm:nonvanishing} and Corollary \ref{ind:cor:expliciteta}) and on sections~\ref{ind:sec:rsdatum}
and \ref{ind:sec:rsfunctional}. The non-vanishing at $\mu_0$ is Proposition \ref{ind:prop:Nzero}, which
rests on Proposition \ref{ind:prop:ktypeweight} and (Br). Consequently, $c\neq0$ in Theorem
\ref{ind:thm:bc}, and with it $\kappa\neq0$ and $a\neq0$ in Corollary \ref{ind:cor:bc}, carry the status
of these results.

\subsubsection{The comparison}\label{ind:sec:bccomparison}

\begin{theorem}\label{ind:thm:bc}
At every archimedean place and for finitely many archimedean places, for every $n\geq1$ and every
$\mu$ satisfying \textup{(T)}, there are a $(\lieg,K)$-isomorphism $\Theta_K:\Gamma(\mathcal X,\Mm)\to
R^{S_\lieq}\Gamma_{K,C}(M_x)$, an $(\lieh,L)$-isomorphism $\Theta_L:I_{\rm geo}\to
R^{S_\lieq}\Gamma^\lieh_{L,1}(M_x|_\lieh)$, and $c\in\CC^\times$ with
$$
\delta\circ\alpha_1\circ\Theta_K\;=\;c\cdot\Theta_L\circ\rho_{\rm geo}.
$$
\end{theorem}

\begin{proof}
$\Gamma(\mathcal X,\Mm)\cong V\cong R^{S_\lieq}\Gamma_{K,C}(M_x)$ by Corollary \ref{ind:cor:R1R2}, Theorem
\ref{ind:thm:realization} and Theorem \ref{ind:thm:hardduality}; let $\Theta_K$ be such an
isomorphism. On the centre $\liez$, which Theorem \ref{ind:thm:realization} sees through $\Psi|_\liez$ only, the three
modules agree: $\liez$ acts on each of them by $\mu|_\liez$ (Lemma \ref{ind:lem:centrecharacters}\,(ii)). In the notation of section~\ref{ind:sec:geometricrealization},
$V\otimes\chi_V^{-1}\cong\pi=\Gamma(\mathcal X,i_+\Ll_\lambda)$, where $i_+\Ll_\lambda$ is the module of
(Re) (section~\ref{ind:sec:hodge}) and $\Psi|_\liez=\lambda'|_\liez$ for the weight $\lambda'$ of section~\ref{ind:sec:geometricrealization}. The functor $T_{\chi_V}$ of Lemma \ref{ind:lem:centre}\,(iii) carries the
$\D_{(\lambda_0,\Psi|_\liez)}$-module $i_+\Ll_\lambda$ to a
$\D_{(\lambda_0,\Psi|_\liez+d\chi_V|_\liez)}$-module with global sections $\pi\otimes\chi_V\cong V$. Hence
$\Psi|_\liez+d\chi_V|_\liez=\mu|_\liez$ is the restriction to $\liez$ of the twist of
section~\ref{ind:sec:centre}.
Let $\Theta_L$ be $\Theta_*$ of Proposition \ref{ind:prop:star} followed by the
base change isomorphism of Lemma \ref{ind:lem:deltaalpha}(iii). By Lemma
\ref{ind:lem:deltaalpha}(iii), $\Theta_*^{-1}\circ\beta\circ\Theta_K$ is a
$(\lieg,L)$-homomorphism $\Gamma(\mathcal X,\Mm)\to\Gamma(O_H,\Nn)$, hence equal to
$c\cdot\rho_{\rm geo}$ for some $c\in\CC$ by Lemma \ref{ind:lem:homline}. This is the identity
of the theorem. Another choice of $\Theta_K$ or $\Theta_*$ changes $c$ by a non-zero factor,
$\End(V)=\CC$ (Lemma \ref{ind:lem:realizationirreducible}) and $\End_{(\lieg,L)}(\Gamma(O_H,\Nn))=\CC$ (Lemma \ref{ind:lem:homline}). Finally $c\neq0$, as $\delta\circ\alpha_1\neq0$ by
Proposition \ref{ind:prop:rhononzero}. For finitely many places everything is an exterior
product.
\end{proof}

The identity up to the scalar $c$ uses neither the calculus of mates beyond Lemma \ref{ind:lem:deltaalpha}
nor \cite[Lemma 5.1]{milicicpandzic} nor Proposition \ref{ind:prop:Nzero}. The calculus of mates, the
twisting argument and Proposition \ref{ind:prop:Nzero} enter only through $c\neq0$. The proof applies the
localization theory of Beilinson and Bernstein to the reductive Lie algebra $\lieg$ through Lemmas
\ref{ind:lem:centre} and \ref{ind:lem:centrecharacters}. In place of the equivariant derived categories of
\cite[\S\S2, 4]{milicicpandzic}, it uses those of \cite{pandzic2007}, which admit reductive Lie algebras
and groups acting on them with non-injective differential.

\begin{corollary}\label{ind:cor:bc}
For every archimedean place and for finitely many archimedean places, every
$n\geq1$, every $\mu$ satisfying \textup{(T)} and every quasi-character $\chi$:
\begin{itemize}
\item[(i)] (BC$_{\rm mod}$) holds, with $\varphi=\mathcal D_{\lieg\cap\liel}^{-1}\circ\Theta_L$ and
$\iota=\Theta_K^{-1}\circ\mathcal D_\lieg$; hence (BC$_{\rm fun}$) and (BC$_{\rm weak}$), and $\ker\rho=0$;
\item[(ii)] $a=\kappa\,a'$ with $\kappa\in\CC^\times$, the zeros of $a$ lie in $E$, and
$a\neq0$; in particular $\eta_s\neq0$ for every $s\notin E$, also when
$\Hom_L(B,\varepsilon)=0$, where $\eta_s|_B=0$ for every $s$.
\end{itemize}
\end{corollary}

\begin{proof}
(i) Theorem \ref{ind:thm:bc} composed with the Hard Duality isomorphisms, and Lemma
\ref{ind:lem:BCforms}; $\iota$ is that of section~\ref{ind:sec:geometriccomparison} up to a
scalar, $\End(V)=\CC$. (ii) (BC$_{\rm fun}$) and Corollary \ref{ind:cor:geometricimage}(i); for the
last assertion Theorem \ref{ind:thm:NR}.
\end{proof}

\subsection{The order of the zeros of \texorpdfstring{$a'$}{a'}}\label{ind:sec:zeros}

We express the order of vanishing of the polynomial $a'$ of \eqref{ind:eq:aaprime} at a point $s_0$ as the
dimension of a space of jets of equivariant functionals on the cokernel of $\rho_{\rm geo}$ (Proposition
\ref{ind:prop:ordercriterion}). When at most one boundary orbit contributes at $s_0$, we compute this
dimension by localization along the boundary (Theorem \ref{ind:thm:simplezero}). The theorem takes the data of the boundary orbits as hypotheses; they are not determined here.

We work at one archimedean place, with the Rankin--Selberg data and under (T) of
section~\ref{ind:sec:rslevi}. We retain the notation $x$, $Q$, $Z=Q\cap O_H$,
$S=\mathcal X\smallsetminus O_H$, $\varepsilon'=\varepsilon\cdot\varepsilon_G|_L$, $\ell$,
$\operatorname{aug}^{\rm geo}_s$, $\eta^{\rm geo}_s$ and $a'$ of
section~\ref{ind:sec:geometriccomparison}. Again, $\Mm=i_+\Ll_Q$ denotes the module of (Re), with an
isomorphism $\iota:V\otimes\varepsilon_G\to\Gamma(\mathcal X,\Mm)$. Here $\varepsilon_G\in\{1,\sgn\circ\det\}$, so that
$d\varepsilon_G=0$. As in section~\ref{ind:sec:RSverification}, $d\psi_s=d\psi_0-s\,d\nu$ on $\lieh$. Let $\lieh'=\ker d\nu$, an
ideal of $\lieh$ containing $[\lieh,\lieh]$, and also $\liel$, as $\nu(L)\subseteq\{\pm1\}$. Let $Z_\nu$ be the central element of
$\lieh$ with $d\nu(Z_\nu)=1$ which is $n^{-1}{\bf 1}_n$ at a real place and $(n^{-1}{\bf 1}_n,0)$ at a complex place; so
$\lieh=\lieh'\oplus\CC Z_\nu$, and $\Ad(H_\CC)$ fixes $Z_\nu$ and preserves $\lieh'$. Put $z_0=d\psi_0(Z_\nu)$, so that
$d\psi_s(Z_\nu)=z_0-s$ and $d\psi_s|_{\lieh'}=d\psi_0|_{\lieh'}$ for every $s$.

For an $(\lieh,L)$-module $X$ let
$$
N_X\;=\;X\Big/\Big(\sum_{Y\in\lieh'}(Y-d\psi_0(Y))X+\sum_{l\in L}(l-\varepsilon'(l))X\Big).
$$
$Z_\nu$ being central in $\lieh$ and fixed by $\Ad(L)$, $N_X$ is a $\CC[Z_\nu]$-module, and $X\mapsto N_X$ is right exact. The
character $\psi_s\varepsilon_G$ of section~\ref{ind:sec:augnormalization} is $d\psi_s$ on $\lieh$ and $\varepsilon'$ on $L$; so
\begin{equation}\label{ind:eq:homNX}
\Hom_{\lieh,L}(X,\psi_s\varepsilon_G)\;=\;\Hom_{\CC[Z_\nu]}(N_X,\CC_{z_0-s}),
\end{equation}
$\CC_z$ denoting the line on which $Z_\nu$ acts by $z$. For $s_0\in\CC$ and $N\geq1$ let $J_N(s_0)=\CC[t]/(t^N)$, with the
structure of a right $U(\lieh)$-module given by $j\cdot Y=(d\psi_{s_0}(Y)-t\,d\nu(Y))j$; it is the expansion of $d\psi_{s_0+t}$ to
order $N-1$, and $J_1(s_0)=\CC_{\psi_{s_0}}$ in the notation of section~\ref{ind:sec:genericvanishingthm}. As $d\psi_{s_0}$ and
$d\nu$ are $\Ad(H_\CC)$-invariant, $L$ acts on
$$
T_N(s_0;X)\;:=\;J_N(s_0)\otimes_{U(\lieh)}X
$$
through $X$. We write $T_N(s_0;X)_{\varepsilon'}$ for its largest quotient on which $L$ acts by $\varepsilon'$. For $N=1$,
$T_1(s_0;X)=H_0(\lieh;X\otimes\psi_{s_0}^{-1})$.

\begin{lemma}\label{ind:lem:jets}\leavevmode
\begin{itemize}
\item[(i)] For every $(\lieh,L)$-module $X$, $T_N(s_0;X)_{\varepsilon'}\cong N_X/(Z_\nu-z_0+s_0)^NN_X$.
\item[(ii)] $N_{I_{\rm geo}}=\CC[Z_\nu]\cdot[w]$ for every $w\in F^H_0I_{\rm geo}$ with $\ell(w)\neq0$, and $m\mapsto(s\mapsto
\operatorname{aug}^{\rm geo}_s(m))$ induces an isomorphism $\Phi$ of $N_{I_{\rm geo}}$ onto $\CC[s]$, which is
$\CC[Z_\nu]$-linear for $Z_\nu$ acting on $\CC[s]$ by multiplication by $z_0-s$.
\end{itemize}
\end{lemma}

\begin{proof}
(i) $U(\lieh)=\CC[Z_\nu]\otimes U(\lieh')$, and $Y\in\lieh'$ acts on $J_N(s_0)$ by $d\psi_0(Y)$, $Z_\nu$ by $z_0-s_0-t$. So
$T_N(s_0;X)=J_N(s_0)\otimes_{\CC[Z_\nu]}\overline X$ with $\overline X=X/\sum_{Y\in\lieh'}(Y-d\psi_0(Y))X$, and $t\mapsto
z_0-s_0-Z_\nu$ identifies $J_N(s_0)$ with $\CC[Z_\nu]/(Z_\nu-z_0+s_0)^N$. Hence
$T_N(s_0;X)=\overline X/(Z_\nu-z_0+s_0)^N\overline X$, with $L$ acting through $\overline X$, and the two quotients may be taken
in either order, $L$ acting $\CC[Z_\nu]$-linearly.

(ii) By Lemma \ref{ind:lem:generation}, $I_{\rm geo}=U(\lieh)F^H_0I_{\rm geo}=\CC[Z_\nu]\,U(\lieh')F^H_0I_{\rm geo}$, so
$N_{I_{\rm geo}}$ is generated over $\CC[Z_\nu]$ by the image of $F^H_0I_{\rm geo}$. This image is a quotient of the largest
quotient of $F^H_0I_{\rm geo}$ on which $L$ acts by $\varepsilon'$, which is a line: $F^H_0I_{\rm geo}\cong\OO(L_\CC)\otimes
(\Ll_{\mu_K})_x$ with $L$ acting by left translation (proof of Lemma \ref{ind:lem:auggeo}), a locally finite completely
reducible $L$-module in which $\varepsilon'$ occurs once. The form $\ell$ factors through this line and $\ell(w)\neq0$; so the
line is spanned by the image of $w$, and $N_{I_{\rm geo}}=\CC[Z_\nu]\cdot[w]$. As $\operatorname{aug}^{\rm geo}_s\in
\Hom_{\lieh,L}(I_{\rm geo},\psi_s\varepsilon_G)$, it factors through $N_{I_{\rm geo}}$, with $\operatorname{aug}^{\rm
geo}_s(Z_\nu m)=(z_0-s)\operatorname{aug}^{\rm geo}_s(m)$, and $s\mapsto\operatorname{aug}^{\rm geo}_s(m)$ is a polynomial (the
paragraph following Lemma \ref{ind:lem:auggeo}). So $\Phi$ is a $\CC[Z_\nu]$-linear map $N_{I_{\rm geo}}\to\CC[s]$, and as
$\operatorname{aug}^{\rm geo}_s(w)=\ell(w)$ for every $s$, $\Phi(p(Z_\nu)[w])=p(z_0-s)\ell(w)$, which shows that $\Phi$ is bijective.
\end{proof}

\begin{proposition}\label{ind:prop:ordercriterion}
Let $C_{\rm geo}=I_{\rm geo}/\rho_{\rm geo}(\Gamma(\mathcal X,\Mm))$, an $(\lieh,L)$-module; $\rho_{\rm geo}$ is injective by Lemma
\ref{ind:lem:BCforms}.
\begin{itemize}
\item[(i)] $\Phi$ induces an isomorphism of $\CC[Z_\nu]$-modules $N_{C_{\rm geo}}\cong\CC[s]/(a')$.
\item[(ii)] For every $s_0\in\CC$ and every $N\geq1$,
$$
\dim T_N(s_0;C_{\rm geo})_{\varepsilon'}\;=\;\min(N,\operatorname{ord}_{s_0}a').
$$
In particular $a'(s_0)=0$ if and only if $\Hom_{\lieh,L}(C_{\rm geo},\psi_{s_0}\varepsilon_G)\neq0$, and
$\operatorname{ord}_{s_0}a'=1$ if and only if $\dim T_2(s_0;C_{\rm geo})_{\varepsilon'}=1$.
\end{itemize}
\end{proposition}

Here $\operatorname{ord}_{s_0}a'$ is finite, $a'\neq0$ by Corollary \ref{ind:cor:geometricimage}\,(i).

\begin{proof}
(i) By right exactness, $N_{V\otimes\varepsilon_G}\to N_{I_{\rm geo}}\to N_{C_{\rm geo}}\to0$ is exact, the first map being induced by
$\rho_{\rm geo}\circ\iota$. For $v\in V$, $\Phi([\rho_{\rm geo}\iota v])$ is $s\mapsto\eta^{\rm geo}_s(v)=a'(s)\Lambda_s(v)$
\eqref{ind:eq:aaprime}, and $s\mapsto\Lambda_s(v)$ is a polynomial (Lemma \ref{ind:lem:rsfunctional}\,(c); section
\ref{ind:sec:RSverification}). So the image of $N_{V\otimes\varepsilon_G}$ under $\Phi$ is a $\CC[Z_\nu]$-submodule, i.\,e.\ an
ideal, of $\CC[s]$ contained in $a'\CC[s]$; it contains $a'\Lambda_\bullet(x_1)=a'$, $x_1$ the vector of section
\ref{ind:sec:RSverification} with $\Lambda_s(x_1)=1$ for all $s$. So it is $a'\CC[s]$.

(ii) By Lemma \ref{ind:lem:jets}\,(i) and (i), $T_N(s_0;C_{\rm geo})_{\varepsilon'}\cong\CC[s]/(a',(s_0-s)^N)$, as $Z_\nu-z_0+s_0$
acts on $\CC[s]$ by $s_0-s$; its dimension is $\min(N,\operatorname{ord}_{s_0}a')$. For $N=1$, by \eqref{ind:eq:homNX},
$\Hom_{\lieh,L}(C_{\rm geo},\psi_{s_0}\varepsilon_G)$ is the dual space of $N_{C_{\rm geo}}/(Z_\nu-z_0+s_0)N_{C_{\rm geo}}$.
\end{proof}

\medskip\noindent{\em Point modules.} Let $\D_\lambda$ be the sheaf of twisted differential operators of (Re). In the notation of section~\ref{ind:sec:centre}, it is $\D_{(\lambda_0,\Psi|_\liez)}$ (proof of Theorem
\ref{ind:thm:bc}), where $\lambda_0$ is the weight of section~\ref{ind:sec:geometricrealization}. This
weight is integral and satisfies $\langle\lambda_0,\alpha^\vee\rangle\leq-1$ for every positive root
$\alpha$ (Lemma \ref{ind:lem:realizationantidominant}); at a complex place this holds factorwise. For $y\in\mathcal X$ let
$\lieb_y$ be its Borel subalgebra, $\lien_y$ the nilradical, $\liet_y\subseteq\lieb_y$ a Cartan subalgebra and $\rho_y$ the half sum of
the roots of $\liet_y$ in $\lien_y$; these roots are positive in the convention of \cite{hottatakeuchitanisaki} (section
\ref{ind:sec:centre}). Let $\mathfrak m_y\subseteq\OO_{\mathcal X}$ be the ideal of $y$,
$$
\delta_y\;=\;\D_\lambda/\D_\lambda\mathfrak m_y,\qquad\Delta_y\;=\;\Gamma(\mathcal X,\delta_y),
$$
and $\delta\in\Delta_y$ the class of $1$.

\begin{lemma}\label{ind:lem:pointmodule}
Let $y\in\mathcal X$.
\begin{itemize}
\item[(i)] $\lieb_y$ acts on the line $\CC\delta$ by a character $\gamma_y$, and $U(\lieg)\otimes_{U(\lieb_y)}\CC_{\gamma_y}\to\Delta_y$,
$u\otimes1\mapsto u\delta$, is an isomorphism of $\lieg$-modules.
\item[(ii)] $\Delta_y$ is a simple $\lieg$-module, on which $Z(\lieg)$ acts by the character by which it acts on
$\Gamma(\mathcal X,\Mm)\cong V\otimes\varepsilon_G$, i.\,e.\ by the infinitesimal character of $V$.
\item[(iii)] $A_y:=\gamma_y|_{\liet_y}+\rho_y$ is integral and regular, and $\langle A_y,\alpha^\vee\rangle\leq-1$ for every root $\alpha$ of
$\liet_y$ in $\lien_y$.
\end{itemize}
In particular, in a basis adapted to the flags of $y$, so that $\lieb_y$ is upper triangular and $\liet_y$ diagonal, the coordinates of
$A_y$ are the coordinates of the infinitesimal character of $V$ arranged in strictly increasing order on each block.
\end{lemma}

\begin{proof}
On $\lieg'$, $\D_\lambda$ is $\D_{\lambda_0}$ of \cite[(11.2.1)]{hottatakeuchitanisaki} for the simply connected group $G'_\CC$, and
$\liez$ acts on the global sections of every $\D_\lambda$-module by $\Psi|_\liez$ (Lemma \ref{ind:lem:centre}\,(i)). Let $N^-_y$ be the
unipotent subgroup of $G'_\CC$ whose Lie algebra $\lien^-_y$ is the nilradical opposite to $\lien_y$ with respect to $\liet_y$, and
$U=N^-_y\cdot y$. The orbit map $N^-_y\to U$ is an isomorphism onto an open affine subset, isomorphic to an affine space
\cite[proof of Lemma 12.3.1]{hottatakeuchitanisaki}, and $\Gamma(\mathcal X,\delta_y)=\Gamma(U,\delta_y)$. $\D_{\lambda_0}$ is the sheaf
of differential operators on a $G'_\CC$-equivariant line bundle \cite[(11.2.1)]{hottatakeuchitanisaki}; an $N^-_y$-invariant nowhere
vanishing section trivializes it on $U$, and in this trivialization $\partial_a$, $a\in\lien^-_y$, is the vector field $\xi_a$ of
the action \cite[(11.1.7), Remark 11.1.1]{hottatakeuchitanisaki}. The $\xi_a$, $a$ in a basis of $\lien^-_y$, form a basis of the
tangent sheaf of $U$, so the ordered monomials in them form a basis of $\D_U$ as a right $\OO_U$-module, and their images a basis of
$\Gamma(U,\delta_y)$; hence $U(\lien^-_y)\to\Delta_y$, $u\mapsto u\delta$, is bijective. In coordinates $x_1,\dots,x_d$ on $U$
vanishing at $y$, $\Delta_y$ has the basis $\partial^\beta\delta$, $\beta\in\NN^d$, and $x_i\partial^\beta\delta=-\beta_i\partial^{\beta-e_i}\delta$;
so the joint kernel of $\mathfrak m_y$ on $\Delta_y$ is $\CC\delta$. For $\xi\in\lieb_y$ the vector field of $\xi$ vanishes at $y$,
$\partial_\xi=v_\xi+f_\xi$ with $v_\xi$ a vector field vanishing at $y$ and $f_\xi\in\OO(U)$, and for $f\in\mathfrak m_y$,
$f\partial_\xi\delta=\partial_\xi f\delta-v_\xi(f)\delta=0$, as $v_\xi(f)\in\mathfrak m_y$. So $\partial_\xi\delta\in\CC\delta$, and
$\lieb_y$ acts on $\CC\delta$ by a character $\gamma_y$. The map of (i) is well defined and $\lieg$-linear, and composed with the
bijection $U(\lien^-_y)\to U(\lieg)\otimes_{U(\lieb_y)}\CC_{\gamma_y}$ \cite[Lemma 12.1.3\,(i)]{hottatakeuchitanisaki} it is the bijection
above. This is (i).

(ii) A non-zero sub-$\D_\lambda$-module $\mathcal F$ of $\delta_y$ is supported at $y$, so $\Gamma(U,\mathcal F)\neq0$; for
$0\neq m=\sum c_\beta\partial^\beta\delta$ in it and $\beta$ maximal with $c_\beta\neq0$, $x^\beta m$ is a non-zero multiple of
$\delta$, so that $\mathcal F=\delta_y$. By \cite[Corollary 11.2.6\,(ii)]{hottatakeuchitanisaki} (Lemma \ref{ind:lem:centre}\,(iv)),
$\Gamma(\mathcal X,-)$ is an equivalence of abelian categories, so $\Delta_y$ is simple. $Z(\lieg)$ acts on the global sections of
every $\D_\lambda$-module by one character (Lemma \ref{ind:lem:centre}\,(i)), and $d\varepsilon_G=0$.

(iii) Let $g\in G'_\CC$ carry the base point and its Cartan subalgebra to $y$ and $\liet_y$. Twisting by $\Ad(g)^{-1}$ turns $\Delta_y$ into
a highest weight module of highest weight $\gamma_y\circ\Ad(g)$, and $\Ad(g)$ fixes $Z(\lieg)$. By (ii) and \cite[Lemma
12.1.6]{hottatakeuchitanisaki}, $\chi_{A_y\circ\Ad(g)}=\chi_{\lambda_0}$ on $Z(\lieg')$, hence $A_y\circ\Ad(g)\in W\cdot\lambda_0$ \cite[Proposition
9.4.5\,(ii)]{hottatakeuchitanisaki}, and $A_y$ is integral and regular. Let $\alpha$ be a simple root of $\liet_y$ in $\lien_y$, $e\in\lieg_\alpha$,
$f\in\lieg_{-\alpha}$ with $[e,f]=\alpha^\vee$, and suppose $k:=\langle A_y,\alpha^\vee\rangle\geq1$. Then $\alpha^\vee\delta=(k-1)\delta$, and by
induction $ef^j\delta=j(k-j)f^{j-1}\delta$, so $ef^k\delta=0$; for a simple root $\beta\neq\alpha$, $[\lieg_\beta,f]=0$. So
$\lien_yf^k\delta=0$, $f^k\delta\neq0$ by (i), and $U(\lieg)f^k\delta=U(\lien^-_y)f^k\delta$ has its $\liet_y$-weights in
$\gamma_y-k\alpha-\NN\Delta(\lien_y)$, so does not contain $\delta$, contradicting (ii). Hence $\langle A_y,\alpha^\vee\rangle\leq-1$ for the simple
roots, and for all roots of $\lien_y$, their coroots being non-negative integral combinations of the simple coroots. On $\liez$,
$\gamma_y=\Psi|_\liez$ and $\rho_y=0$. In the adapted basis the simple roots are $e_i-e_{i+1}$ on each block, and
$\langle A_y,(e_i-e_{i+1})^\vee\rangle=A_{y,i}-A_{y,i+1}$; by (ii), $A_y$ represents the infinitesimal character of $V$.
\end{proof}

\medskip\noindent{\em Localization with coefficients in $J_N(s_0)$.} For a finite-dimensional right $U(\lieh)$-module $J$ whose structure is
$\Ad(H_\CC)$-invariant let $\Pp_J=J\otimes\bigwedge^\bullet\lieh\otimes\D_\lambda$ be the complex of section
\ref{ind:sec:genericvanishingthm} computing $J\otimes^L_{U(\lieh)}-$, in which the term $\psi(Y_i)m$ of the differential is replaced by $jY_i\otimes m$;
for $J=\CC_{\psi_s}$ it is the complex $\Pp_s$ of Step 2 of the proof of Theorem \ref{ind:thm:genericvanishing}. $H_\CC$ acts trivially on
$J$, and Steps 1--4 of that proof apply to $\Pp_J$ verbatim, except that in Steps 2 and 4 the relation $R_Y=c_Y-\Theta_Y$ is obtained
only for those $Y\in\lieh$ which act on $J$ by a scalar $c_Y$. For $J=J_N(s_0)$ these include $\liel$, with $c_Y=d\psi_0(Y)$. For a
boundary $H_\CC$-orbit $O$, closed in the $H_\CC$-stable open set $U_O=\mathcal X\smallsetminus(\overline O\smallsetminus O)$, let
$i_O^\Delta\Pp_J=J\otimes\bigwedge^\bullet\lieh\otimes\D_{U_O\leftarrow O}$ and $\Bb_q(J)$ its cohomology sheaves, $H_\CC$-equivariant
quasi-coherent right $\D_O$-modules; the complex depends only on a neighbourhood of $O$. We put
$$
E^{\rm sh}_O\;=\;\{s\in\CC\mid i_O^\Delta\Pp_s\ \text{is not acyclic}\},
$$
so that $E^{\rm sh}_O\subseteq E_y$ for $y\in O$ by Step 4, and say that $O$ is {\em active} at $s$ if $s\in E^{\rm sh}_O$.

\begin{lemma}\label{ind:lem:jetvanishing}
Let $J=J_N(s_0)$, and let $\Nn$ be a bounded complex of quasi-coherent $\D_\lambda$-modules whose cohomology sheaves are supported on a
closed subset $T'$ of $S$. If no $H_\CC$-orbit meeting $T'$ is active at $s_0$, then $\Pp_J\otimes^L_{\D_\lambda}\Nn=0$ and
$J\otimes^L_{U(\lieh)}R\Gamma(\mathcal X,\Nn)=0$.
\end{lemma}

\begin{proof}
The right $U(\lieh)$-submodules $t^kJ$, $0\leq k\leq N$, of $J$ have the subquotients $\CC_{\psi_{s_0}}$; so for every boundary orbit $O$,
$i_O^\Delta\Pp_J$ has a finite filtration by subcomplexes with graded pieces $i_O^\Delta\Pp_{s_0}$, and is acyclic if $O$ is not active at
$s_0$. Now Step 3 of the proof of Theorem \ref{ind:thm:genericvanishing} applies to $\Pp_J$: by induction, $R\Gamma_{S_{k-1}}\Nn$ has
cohomology supported on $S_{k-1}\cap T'$, and $u^*\Nn$ on $O_k\cap T'$, which is empty unless $O_k$ meets $T'$. Step 1 gives the second
assertion.
\end{proof}

In this subsection $\D_O$ denotes the sheaf of twisted differential operators induced on $O$ by $\D_\lambda$ (as in Step 3 of the proof of
Theorem \ref{ind:thm:genericvanishing}), and $\D^{\rm u}_O$ the sheaf of differential operators of the variety $O$, which is not twisted.

\begin{lemma}\label{ind:lem:fibre}
Let $O$ be a boundary $H_\CC$-orbit, $y\in O$, $\mathfrak m_{O,y}$ the ideal of $y$ in $\OO_O$, and $J=J_N(s_0)$. Then $\Bb_q(J)$ is
flat over $\OO_O$, and locally free of finite rank if its fibre is finite dimensional; its fibre $\Bb_q(J)/\Bb_q(J)\mathfrak m_{O,y}$ at $y$ is isomorphic to $\Tor_q^{U(\lieh)}(J,\Delta_y)$. In
particular $E^{\rm sh}_O=\{s\in\CC\mid H_\bullet(\lieh;\Delta_y\otimes\psi_s^{-1})\neq0\}$.
\end{lemma}

\begin{proof}
As an $H_\CC$-equivariant quasi-coherent $\OO_O$-module on $O\cong H_\CC/H_{\CC,y}$, $\Bb_q(J)$ corresponds to a locally finite rational
$H_{\CC,y}$-module (St5), so is a directed union of locally free $\OO_O$-modules of finite rank, hence flat. Let $\delta_{O,y}=\D_O/\D_O\mathfrak m_{O,y}=\D_O\otimes_{\OO_O}\OO_O/\mathfrak
m_{O,y}$; $\D_O$ is locally free as a right $\OO_O$-module, so $\Tor^{\D_O}_p(\Bb_q(J),\delta_{O,y})=\Tor_p^{\OO_O}(\Bb_q(J),\OO_O/\mathfrak
m_{O,y})$, which vanishes for $p>0$. The spectral sequence of the complex $i_O^\Delta\Pp_J\otimes^L_{\D_O}\delta_{O,y}$ therefore
degenerates, and its $q$-th cohomology sheaf, supported at $y$, is the fibre of $\Bb_q(J)$ at $y$. As $i_O^\Delta\Pp_J$ is a bounded complex
of locally free right $\D_O$-modules (St2), the derived tensor product is computed termwise, and is $J\otimes\bigwedge^\bullet\lieh\otimes
(\D_{U_O\leftarrow O}\otimes_{\D_O}\delta_{O,y})$ with the Chevalley--Eilenberg differential. By (St2), (St3), $\D_{U_O\leftarrow
O}\otimes_{\D_O}\delta_{O,y}$ is the direct image of $\delta_{O,y}$, which is $\delta_y|_{U_O}$ up to tensoring with a line, $\lieh$ acting
through $\D_\lambda$. Taking global sections of these sheaves supported at $y$ gives the first assertion. An $H_\CC$-equivariant quasi-coherent
module on $O$ vanishes if and only if its fibre at $y$ does (St5); this gives the second, with $N=1$.
\end{proof}

We use in addition the following standard fact. (St11) Let $\mathcal D$ be a sheaf of twisted differential operators on a smooth variety
$Y$, $\Bb$ a right and $\Nn$ a left $\mathcal D$-module. Then $\Bb\otimes_{\OO_Y}\Nn$ is a right $\D_Y$-module, a vector field $\xi$ acting by
$(b\otimes n)\xi=b\tilde\xi\otimes n-b\otimes\tilde\xi n$ for any local section $\tilde\xi$ of $\mathcal D$ of order at most one with symbol
$\xi$, and this does not depend on $\tilde\xi$, two choices differing by a function; if $\Bb$ is flat over $\OO_Y$, then $\Bb\otimes^L_{\mathcal
D}\Nn\cong(\Bb\otimes_{\OO_Y}\Nn)\otimes^L_{\D_Y}\OO_Y$. For $\mathcal D=\D_Y$ this is \cite[\S1.2]{hottatakeuchitanisaki}; the twisted case
reduces to it by local triviality (St2), the isomorphism not depending on the trivialization.

We call an equivariant quasi-coherent right module $\mathcal F$ over the sheaf of differential operators of a variety with an action of an
algebraic group $L'$ {\em strongly equivariant} if $m\xi_Y=-\Theta_Y m$ for $Y\in\Lie(L')$, $\xi_Y$ the vector field and $\Theta_Y$ the
derivative of the action of $L'$; for left modules, $\xi_Ym=\Theta_Ym$.

\begin{lemma}\label{ind:lem:trivialconnection}
Let $L'$ be an algebraic group, $Y'=L'\cdot y$ a homogeneous space whose stabilizer $L'_y$ is connected, and $\mathcal F$ a strongly
$L'$-equivariant quasi-coherent left $\D_{Y'}$-module, with fibre $F$ at $y$. Then $\mathcal F\cong(\OO_{Y'},d)\otimes F$ as
$\D_{Y'}$-modules. The same holds for right modules with $\omega_{Y'}$ in place of $\OO_{Y'}$.
\end{lemma}

\begin{proof}
As an equivariant $\OO$-module, $\mathcal F=L'\times^{L'_y}F$ (St5). For $Y\in\Lie(L'_y)$ the vector field $\xi_Y$ vanishes at $y$, so
$\xi_Y=\sum f_i\partial_i$ locally with $f_i\in\mathfrak m_y$ and $\xi_Y\mathcal F\subseteq\mathfrak m_y\mathcal F$; by strong equivariance
the derivative of the action of $L'_y$ on $F$ is zero, and $L'_y$, being connected, acts trivially on $F$. So $\mathcal F\cong\OO_{Y'}\otimes F$
with $L'$ acting on $\OO_{Y'}$ only, and $\Theta_Y=\xi_Y\otimes1$. Strong equivariance says that the connection is $d\otimes1$ along every
$\xi_Y$, and these span the tangent space at every point. For right modules apply this to $\mathcal F\otimes_{\OO}\omega_{Y'}^{-1}$
(St3), $\omega_{Y'}$ being strongly equivariant.
\end{proof}

\begin{theorem}\label{ind:thm:simplezero}
At one archimedean place, for every $n\geq1$, every $\mu$ satisfying \textup{(T)}, every quasi-character $\chi$ and both $\varepsilon$, let $s_0\in\CC$.
\begin{itemize}
\item[(i)] If no boundary $H_\CC$-orbit meeting $Q$ is active at $s_0$, then $a'(s_0)\neq0$.
\item[(ii)] Let $O$ be a boundary $H_\CC$-orbit and $y\in O\cap Q$, and assume:
\begin{itemize}
\item[(O1)] no boundary $H_\CC$-orbit $O'\neq O$ meeting $Q$ is active at $s_0$;
\item[(O2)] $Y_O:=O\cap Q$ has dimension $\dim Q-1$, $L_\CC$ acts transitively on $Y_O$, the stabilizer of $y$ in $L^0_\CC$ is a torus, and
the stabilizer in $L$ of the connected component $Y^0$ of $Y_O$ containing $y$ is $L^0$;
\item[(O3)] $H^d_{\rm dR}(Y^0)$ is one-dimensional, $d=\dim Y_O$;
\item[(O4)] $\dim J_2(s_0)\otimes_{U(\lieh)}\Delta_y=1$.
\end{itemize}
Then $\operatorname{ord}_{s_0}a'=1$.
\end{itemize}
\end{theorem}

The proof uses (St1)--(St5), (St7), (St9)--(St11). All identifications below are compatible with the actions of $L$, which acts on $\mathcal X$,
$\D_\lambda$, $\Mm$ and $\lieh$ compatibly, and trivially on $J_N(s_0)$.

\begin{proof}
{\em Step 1.} By (St4), the triangle $R\Gamma_S\Mm\to\Mm\to Rj_*j^*\Mm\to$ gives, with (Re), $j$ affine and $\rho_{\rm geo}$ injective,
that the cohomology of $R\Gamma(\mathcal X,R\Gamma_S\Mm)$ is $C_{\rm geo}$, in degree one. So for $J=J_N(s_0)$, by Step 1 of the proof of
Theorem \ref{ind:thm:genericvanishing},
\begin{equation}\label{ind:eq:jetlocal}
J\otimes^L_{U(\lieh)}C_{\rm geo}[-1]\;\cong\;R\Gamma\big(\mathcal X,\Pp_J\otimes^L_{\D_\lambda}R\Gamma_S\Mm\big),
\end{equation}
and the cohomology sheaves of $R\Gamma_S\Mm$ are supported on $Q\cap S$. Under the hypothesis of (i), Lemma \ref{ind:lem:jetvanishing} with
$T'=Q\cap S$ and $N=1$ gives $T_1(s_0;C_{\rm geo})=0$, and Proposition \ref{ind:prop:ordercriterion}\,(ii) gives $a'(s_0)\neq0$. This is (i).

{\em Step 2: geometry.} Assume (O1)--(O4). $Z=Q\cap O_H$ is open in $Q$ and meets every component of $Q$ (Lemma \ref{ind:lem:op}), so
every irreducible subset of $Q\cap S$ has dimension at most $d=\dim Q-1$. $L_\CC$ is the union of the cosets $lL^0_\CC$, $l\in L$; so $Y_O$ is the finite union of
the $L^0_\CC$-orbits $lY^0$, $l\in L$, all of dimension $d$, hence each open and closed in $Y_O$, and these are the components of $Y_O$.
Next, $Y_O$ is open in $Q\cap S$. Otherwise, by (Orb), some point $p$ of $Y_O$ lies in the closure of
$O'\cap Q$ for one of the finitely many orbits $O'\neq O$, and hence in the closure of some irreducible
component $C$ of $O'\cap Q$. Since $L^0_\CC$ is connected and $O'\cap Q$ is $L_\CC$-stable, the closure of
$C$ is $L^0_\CC$-stable and therefore contains the irreducible component $L^0_\CC\cdot p$ of $Y_O$, which
has dimension $d$. Since $\dim C\leq d$, both $C$ and $L^0_\CC\cdot p$ are open dense subsets of the same
irreducible closed set and must meet, contradicting $O\cap O'=\emptyset$. Let
$Z'=(Q\cap S)\smallsetminus Y_O$, which is closed, and put $T=Z'\cup(\overline O\smallsetminus O)$ and
$U=\mathcal X\smallsetminus T$; these sets are $L_\CC$-stable. Then $O\subseteq U$ is closed in $U$, and $Q\cap S\cap U=Y_O$, a smooth closed
subvariety of $U$ of codimension one in $Q\cap U$. By (O2) and (St7), $Y^0\cong L^0_\CC/L^0_{\CC,y}$ is affine; so is $Y_O$.

{\em Step 3: reduction to $U$.} Let $u:U\to\mathcal X$ be the inclusion. In the triangle $R\Gamma_TR\Gamma_S\Mm\to R\Gamma_S\Mm\to
Ru_*u^*R\Gamma_S\Mm\to$ (St4) the first term has cohomology supported on $T\cap Q\cap S=Z'$, and an $H_\CC$-orbit meeting $Z'$ is a boundary
orbit $O'\neq O$ meeting $Q$, as $O\cap Z'=\emptyset$. By (O1) and Lemma \ref{ind:lem:jetvanishing} its contribution to \eqref{ind:eq:jetlocal}
vanishes, and by (St3) the right side of \eqref{ind:eq:jetlocal} is $R\Gamma(U,u^*\Pp_J\otimes^Lu^*R\Gamma_S\Mm)$, with
$u^*R\Gamma_S\Mm=R\Gamma_{Y_O}(\Mm|_U)$.

{\em Step 4: the local cohomology along $Y_O$.} Near a point of $Y_O$ choose local coordinates $(x_1,\dots,x_c,f,z_1,\dots)$ on $U$ with
$Q=\{x=0\}$ and $Y_O=\{x=0,f=0\}$, and trivialize $\D_\lambda$ (St2). With $\Ll=\Ll_Q$, we have $\Mm=\bigoplus_\beta\partial_x^\beta\Ll$ (proof of Theorem \ref{ind:thm:hodge}).
Here $f$ acts injectively, since it commutes with the $\partial_{x_i}$ and $\Ll$ is a line bundle on $Q$.
Because $\Mm$ is supported on $Q$, the local cohomology $R\Gamma_{Y_O}\Mm=R\Gamma_{\{f=0\}}\Mm$ is
computed by $\Mm\to\Mm[f^{-1}]$ (St4), so its only cohomology sheaf is
$\Nn:=\mathcal H^1_{Y_O}(\Mm|_U)=\bigoplus_\beta\partial_x^\beta(\Ll[f^{-1}]/\Ll)$. Its
sections annihilated by the ideal of $Y_O$ are $f^{-1}\Ll/\Ll\cong\Ll|_{Y_O}$. By Kashiwara's equivalence (St2), $\Nn=i_{Y_O,+}\mathcal E$ with
$\mathcal E$ a module over the induced sheaf of twisted differential operators on $Y_O$ which is a line bundle, and $\Nn=i_{O,+}\Nn_O$ with
$\Nn_O=i_{Y_O\to O,+}\mathcal E$. As $\Mm$ is strongly $K_\CC$-equivariant ((Re)), $\Nn$ and $\Nn_O$ are strongly $L_\CC$-equivariant. With Step 3
of the proof of Theorem \ref{ind:thm:genericvanishing} and \eqref{ind:eq:jetlocal}, the shifts cancelling,
$$
J\otimes^L_{U(\lieh)}C_{\rm geo}\;\cong\;R\Gamma\big(O,\Bb^\bullet\otimes^L_{\D_O}\Nn_O\big),\qquad\Bb^\bullet=i_O^\Delta\Pp_J.
$$
Filtering $\Bb^\bullet$ by its canonical truncations gives a spectral sequence
$$
E_{p,q}=H^{-p}R\Gamma\big(O,\Bb_q(J)\otimes^L_{\D_O}\Nn_O\big)\;\Longrightarrow\;\Tor^{U(\lieh)}_{p+q}(J,C_{\rm geo}),\qquad
d_r:E_{p,q}\to E_{p-r,q+r-1}.
$$

{\em Step 5: the terms $E_{p,q}$.} By Lemma \ref{ind:lem:fibre} and (St11), $\Bb_q(J)\otimes^L_{\D_O}\Nn_O\cong\Rr_q\otimes^L_{\D^{\rm u}_O}\OO_O$ with
$\Rr_q=\Bb_q(J)\otimes_{\OO_O}\Nn_O$. For $Y\in\liel$ let $\tilde Y$ be the image of $Y$ in $\Gamma(O,\D_O)$, so that the derivative of the
action of $L_\CC$ on $\D_{U_O\leftarrow O}$ is $\Theta_YP=YP-P\tilde Y$ (Step 4 of the proof of Theorem \ref{ind:thm:genericvanishing}, and the proof of its
first assertion). On
$\Bb_q(J)$, right multiplication by $\tilde Y$ is $d\psi_0(Y)-\Theta_Y$. On $\Nn_O$, $\tilde Yn=\Theta_Yn$: strong equivariance of
$\Nn=\D_{U_O\leftarrow O}\otimes_{\D_O}\Nn_O$ gives $YP\otimes n=\Theta_YP\otimes n+P\otimes\Theta_Yn$, hence $P\otimes\tilde Yn=P\otimes\Theta_Yn$
for all $P$, and as $\Nn_O\to\Nn$, $n\mapsto P_0\otimes n$, is injective for an element $P_0$ of a local basis of $\D_{U_O\leftarrow O}$ over $\D_O$ (St2), $\tilde Yn=\Theta_Yn$. So $(b\otimes n)\xi_Y=b\tilde Y\otimes n-b\otimes\tilde Yn=
d\psi_0(Y)(b\otimes n)-\Theta_Y(b\otimes n)$. As $d\psi_0|_\liel=d\varepsilon$ and $\varepsilon$ extends to an algebraic character of $L^0_\CC$,
$\Rr_q$, with the action of $L^0_\CC$ multiplied by $\varepsilon^{-1}$, is a strongly $L^0_\CC$-equivariant right $\D_O$-module, supported on
$Y_O$. By Kashiwara's equivalence (St2), after side change (St3), $\Rr_q=i_{Y_O\to O,+}\Rr^Y_q$ with $\Rr^Y_q$ strongly $L^0_\CC$-equivariant,
and, $\Bb_q(J)$ being flat and $\mathcal E$ a line bundle, $\Rr_q^Y$ is flat over $\OO_{Y_O}$, with fibre at $y$ isomorphic to $\Tor^{U(\lieh)}_q(J,\Delta_y)$ up to tensoring with a line (Lemma \ref{ind:lem:fibre}). By Lemma \ref{ind:lem:trivialconnection},
applied on each component $lY^0$ with the connected stabilizer of (O2), $\Rr_q^Y|_{lY^0}\cong\omega_{lY^0}\otimes F_{q,l}$ with a vector space $F_{q,l}$, of dimension $\dim J\otimes_{U(\lieh)}\Delta_y$ for $q=0$. By
(St3), (St9), $\Rr_q\otimes^L_{\D^{\rm u}_O}\OO_O\cong i_*(\Rr^Y_q\otimes^L_{\D_{Y_O}}\OO_{Y_O})$ and $\omega\otimes^L_{\D}\OO$ is the de Rham complex shifted
by $d$. Hence
$$
E_{p,q}\;\cong\;\bigoplus_{l\in L/L^0}H^{d-p}_{\rm dR}(lY^0)\otimes F_{q,l}.
$$
As $Y_O$ is affine of dimension $d$, $E_{p,q}=0$ for $p<0$, and trivially for $q<0$.

{\em Step 6: conclusion.} No differential starts or ends at $(0,0)$, so $T_N(s_0;C_{\rm geo})=E_{0,0}\cong\bigoplus_lH^d_{\rm dR}(lY^0)\otimes
F_{0,l}$. Let $N=2$. By (O3) and (O4) each summand is a line, and by (O2) $L$ permutes the summands, the stabilizer of the summand of $Y^0$
being $L^0$. On $T_N(s_0;X)$, $Y\in\liel$ acts by $j\otimes Yx=jY\otimes x=d\psi_0(Y)(j\otimes x)$, $d\nu$ vanishing on $\liel$; $L$ acts locally
finitely on $C_{\rm geo}$ (St10), so $L^0$ acts on $T_2(s_0;C_{\rm geo})$ by $\varepsilon|_{L^0}=\varepsilon'|_{L^0}$. Hence
$T_2(s_0;C_{\rm geo})$ is induced from the character $\varepsilon'|_{L^0}$ of $L^0$, and by Frobenius reciprocity
$T_2(s_0;C_{\rm geo})_{\varepsilon'}$ is a line. Proposition \ref{ind:prop:ordercriterion}\,(ii) gives $\min(2,\operatorname{ord}_{s_0}a')=1$.
\end{proof}

Hypothesis (O4) concerns the module $\Delta_y$ of Lemma \ref{ind:lem:pointmodule} only. If the stabilizer of $y$ in $\lieh$ is abelian, it is a
question on weights.

\begin{lemma}\label{ind:lem:toral}
Let $y\in\mathcal X$, $\lieh_y=\lieh\cap\lieb_y$, and suppose that $\lieh_y$ is abelian, $d\nu|_{\lieh_y}\neq0$, and $\Delta_y\cong
U(\lieh)\otimes_{U(\lieh_y)}W$ as $\lieh$-modules for an $\lieh_y$-module $W$ which is the direct sum of its weight spaces $W_w$. Let
$m=\dim W_w$ for $w=d\psi_{s_0}|_{\lieh_y}$. Then $H_\bullet(\lieh;\Delta_y\otimes\psi_{s_0}^{-1})\cong\bigwedge^\bullet\lieh_y\otimes W_w$, and
if $m$ is finite, $\dim J_N(s_0)\otimes_{U(\lieh)}\Delta_y=m$ for every $N\geq1$. In particular $s_0\in E^{\rm sh}_O$, $O=H_\CC\cdot y$, if and
only if $m\geq1$, and (O4) holds if and only if $m=1$.
\end{lemma}

\begin{proof}
$U(\lieh)$ is free over $U(\lieh_y)$, so $J\otimes^L_{U(\lieh)}\Delta_y\cong J\otimes^L_{U(\lieh_y)}W=\bigoplus_{w'}J\otimes^L_{U(\lieh_y)}W_{w'}$
for every right $U(\lieh)$-module $J$. On $J\otimes W_{w'}$, $J=J_N(s_0)$, the relations of the tensor product over $U(\lieh_y)$ are given by the
operators $A_Y=(d\psi_{s_0}(Y)-w'(Y))-t\,d\nu(Y)$, $Y\in\lieh_y$, acting on $J$. If $w'\neq w$, some $A_Y$ is a non-zero scalar plus a nilpotent,
hence invertible, and the Koszul complex of the commuting operators $A_Y$ is acyclic; if $w'=w$, $A_Y=-t\,d\nu(Y)$, and for $Y$ with
$d\nu(Y)\neq0$ the quotient is $J/tJ\otimes W_w$. For $N=1$ all $A_Y$ vanish on the summand $w'=w$, and the Koszul complex gives
$\bigwedge^\bullet\lieh_y\otimes W_w$. The last assertions follow with Lemma \ref{ind:lem:fibre}.
\end{proof}

\begin{corollary}\label{ind:cor:degree}
At one archimedean place, for every $n\geq1$, every $\mu$ satisfying \textup{(T)}, every $\chi$ and both $\varepsilon$, let $E'$ be the union of the sets $E^{\rm sh}_O$,
$O$ running through the boundary $H_\CC$-orbits meeting $Q$. Assume that every $s_0\in E'$ lies in $E^{\rm sh}_O$ for exactly one such $O$, and
that (O2)--(O4) hold at $s_0$ for $O$ and some $y\in O\cap Q$. Then $E'$ is finite, and
$$
a'(s)\;=\;c'\prod_{s_0\in E'}(s-s_0),\qquad c'\in\CC^\times;
$$
so $\deg a'=|E'|$, the zeros of $a'$ are simple, and they are the points of $E'$. The same holds for $a$, $a=\kappa\,a'$ with $\kappa\in\CC^\times$
(Corollary \ref{ind:cor:bc}\,(ii)).
\end{corollary}

\begin{proof}
$a'\neq0$ (Corollary \ref{ind:cor:geometricimage}\,(i)). By Theorem \ref{ind:thm:simplezero}, $\operatorname{ord}_{s_0}a'=0$ for $s_0\notin E'$, and
$\operatorname{ord}_{s_0}a'=1$ for $s_0\in E'$. A non-zero polynomial has finitely many zeros, and is a constant times the product of the
$(s-s_0)^{\operatorname{ord}_{s_0}}$ over them.
\end{proof}

Neither an upper bound for $\deg a'$ nor a count of degrees enters. Where two or more boundary orbits are
active at $s_0$, the method gives only Proposition \ref{ind:prop:ordercriterion}, i.\,e.\ the order is the
dimension of $T_N(s_0;C_{\rm geo})_{\varepsilon'}$ for large $N$; this is a local problem along the
closures of the active orbits in $Q\cap S$.

\endgroup

\begingroup\emergencystretch=3em

\section{The archimedean hypotheses in the Rankin--Selberg case}\label{ind:sec:periodrelations}

In \cite{januszewskiperiodrelations} the period relations for the Rankin--Selberg $L$-functions of
$\GL_{n+1}\times\GL_n$ over a totally real or CM field $F$ are proved for $n\geq3$, and for
$n\geq2$ whenever $F$ admits a complex place, under a conjecture on the archimedean Rankin--Selberg
functional \cite[Conjecture 14.1]{januszewskiperiodrelations}. This conjecture is accompanied there
by a second one \cite[Conjecture 14.3]{januszewskiperiodrelations}; both were first formulated, in a
slightly different form, in \cite[Conjectures 4.3 and 4.6]{januszewskiperiodrelationsI}. The first
asserts the non-vanishing of the functional on the bottom layer for every quasi-character, and the
second asserts the existence of a rational test vector and the rationality of the functional at the
critical quasi-characters of invariant signature. For balanced weights, Theorem 14.9 of
\cite{januszewskiperiodrelations} reduces the first conjecture and the rational test vector of the
second, and for $F$ totally real the second conjecture, to two hypotheses on the cohomologically
induced functional $\eta_{\lieh,0}$: its continuity, Hypothesis (C)
\cite[Hypothesis 14.7]{januszewskiperiodrelations}, and its non-vanishing on the bottom layer,
Hypothesis (N) \cite[Hypothesis 14.8]{januszewskiperiodrelations}. We record what
the preceding sections give for these hypotheses and conjectures, and for the remaining hypotheses of loc.\ cit.
The statements of loc.\ cit.\ enter only as the statements to be verified. Nothing in this section is used
elsewhere in this paper, and no proof in sections~\ref{ind:sec:data}--\ref{ind:sec:genericvanishing} uses
loc.\ cit.

\subsection{The dictionary}\label{ind:sec:dictionary}

Let $F$ be totally real or a CM field, $n\geq1$, and take the data of the Rankin--Selberg case in
\cite{januszewskiperiodrelations}. These consist of the group $\res_{F/\QQ}(\GL_{n+1}\times\GL_n)$
with $H=\res_{F/\QQ}\GL_n$, an arithmetic highest weight $\mu=(\mu_\iota,\nu_\iota)_\iota$ of the
coefficient module $M(\mu)$ (where $\iota$ runs through the embeddings $F\to\CC$), a cuspidal
automorphic representation $\Pi$ cohomological with respect to $M(\mu)^\vee$, and the module
$A_\lieq(\mu)_\CC$ with its bottom layer $B_\lieq(\mu)_\CC$. They also include a quasi-character
$\chi$ of $H_{(1)}(\RR)$, the functional $\eta_{\lieh,0}:A_\lieq(\mu)_\CC\to\chi_{(1),\CC}^{-1}$,
and the functional $\lambda_{\chi,\CC}$ of loc.\ cit., i.\,e.\ the normalized archimedean
Rankin--Selberg integral $e_\infty(\chi,-)$ composed with a fixed isomorphism $\iota_\infty$ of
$A_\lieq(\mu)_\CC$ onto the $K$-finite vectors of the Whittaker model of $\Pi_\infty$. Of these
definitions we use only the following, at the finitely many archimedean places $v$ of $F$.
\begin{itemize}
\item[(D1)] The constructions of section~\ref{ind:sec:inducedfunctionals} are those of loc.\ cit.,
localized at the archimedean places and stated over $\CC$. By Proposition \ref{ind:prop:complexrealization},
$A_\lieq(\mu)_\CC$ and $\eta_{\lieh,0}$ are the module $A_\lieq(\mu)=\bigotimes_vA_\lieq(\mu)_v$ of section
\ref{ind:sec:rsdatum} and the functional $\eta_{\lieh,0}$ of section~\ref{ind:sec:etaconstruction} for the data
of section~\ref{ind:sec:inducedimagedata}, the seed being the complexification of the seed of loc.\ cit.; the
bottom layer is $B=\bigotimes_vB_v$. Hypothesis (T) of section~\ref{ind:sec:rslevi} holds at every
archimedean place: each factor of $A_\lieq(\mu)_v$ is, up to the twist by $\epsilon$ below, the module of $K_v$-finite
vectors of a factor of $\Pi_v$, and $\Pi_1$, $\Pi_2$ are cuspidal \cite[Lemme 4.9]{clozel1990}. The coefficient module
at $v$ is $M_{\mu_\iota}\otimes M_{\nu_\iota}$ if $v$ is real, $\iota$ the embedding defining $v$, and
$(M_{\mu_\iota}\boxtimes M_{\mu_{\bar\iota}})\otimes(M_{\nu_\iota}\boxtimes M_{\nu_{\bar\iota}})$ if $v$ is complex,
$\iota$, $\bar\iota$ the two embeddings defining $v$, as a module of $\lieg_v=(\liegl_{n+1}\times\liegl_{n+1})
\times(\liegl_n\times\liegl_n)$. If $\Pi_\infty^{(K)}$ is the twist of $A_\lieq(\mu)_\CC$ by a character
$\epsilon$ of $\pi_0(G(\RR))$, cf.\ section~\ref{ind:sec:rsdatum}, the statements below hold with
$\chi\cdot\epsilon|_{H(\RR)}$ in place of $\chi$, which is again a quasi-character.
\item[(D2)] At each place $v$ the quasi-character $\chi$ restricts to a quasi-character in the sense of
section~\ref{ind:sec:rsfunctional}, with one and the same $s$ at all places and arbitrary signs at the real
places, independent of each other; $\chi_{(1)}=\chi$, and
$\chi_{(1)}^{-1}$ is the module $Y=\psi$ of section~\ref{ind:sec:rsfunctional}. The connected component of
$\chi$ in loc.\ cit.\ is the family $(\chi_s)_{s\in\CC}$.
\item[(D3)] At the archimedean places $e_\infty(\chi,-)$ is the tensor product of the local
normalized Rankin--Selberg integrals. Hence $\lambda_{\chi,\CC}$ is a non-zero multiple of the
tensor product of the functionals $\Lambda_\psi$ of Lemma \ref{ind:lem:rsfunctional} attached to
$\chi$, composed with an isomorphism of $(\lieg,K)$-modules, with the same variable $s$ in both.
The multiple does not depend on $s$ if the archimedean components of the additive character of
loc.\ cit.\ are the standard ones; in general it is of the form $c\cdot b^s$ with $c\in\CC^\times$
and $b>0$, which is immaterial below.
\item[(D4)] $\mu$ is {\em balanced} in the sense of loc.\ cit.\ if and only
if there is $c\in\ZZ$ with $\Hom_{\GL_n(\CC)}(M_{\mu_\iota}\otimes M_{\nu_\iota},\det^c)\neq0$ for every $\iota$:
a $\QQ$-rational character of $\res_{F/\QQ}\GL_n$ is a power of the norm of the
determinant, which is $\det^c$ at every embedding.
\end{itemize}

\subsection{Balanced weights}\label{ind:sec:balancedbranching}

The non-vanishing results of section~\ref{ind:sec:nonvanishing} are stated in terms of compact branching. For
balanced weights the branching condition holds at every archimedean place.

\begin{lemma}\label{ind:lem:balancedbranching}
Let $\mu$ be balanced. Then at every archimedean place $v$ of $F$ and for every quasi-character $\chi$,
$$
\Hom_{L_v}\big(B_v,\chi_v^{-1}|_{L_v}\big)\;\neq\;0.
$$
More precisely, at a real place the highest weights $k$, $l$ of Corollary \ref{ind:cor:Ncases}\,(e) satisfy
$k_1>l_1>k_2>l_2>\cdots$ and the condition there, and at a complex place
$\mathrm{dist}(a,\lambda(b,0))=0$ in the notation of section~\ref{ind:sec:rsweights}.
\end{lemma}

\begin{proof}
Let $c$ be as in (D4). By Proposition \ref{ind:prop:ktypeweight}, the twists by $D_\liek^*$ being trivial on
$K^0$, the module $B_v^\circ|_{K^0}$ is irreducible of highest weight $\mu|_{\liec\cap\liek}+2\rho(\lieu\cap\lies)$
with respect to $\lieq\cap\liek$, where $\mu$ denotes the highest weight of the coefficient module of (D1) with
respect to $\lieq$.

Let $v$ be real, defined by $\iota$, and write $\mu=\mu_\iota$, $\nu=\nu_\iota$. In the coordinates of the proof of
Proposition \ref{ind:prop:Nzero} the coefficient of $e_j$ in $2\rho(\lieu\cap\lies)$ is $m+2-2j$ for $\GL_m(\RR)$, and
by the computation in the proof of Lemma \ref{ind:lem:rsrealinterlacing}, applied to $\lieq$ in place of $\lieb$ (which is defined by an element of $\liet$, proof of Proposition \ref{ind:prop:Nzero}),
the restriction of $\mu$ to $\liet$ has the coefficients $\mu_j-\mu_{n+2-j}$, resp.\ $\nu_j-\nu_{n+1-j}$. So, up to
the sign of the last coordinate,
$$
k_j\;=\;\mu_j-\mu_{n+2-j}+n+3-2j,\qquad l_j\;=\;\nu_j-\nu_{n+1-j}+n+2-2j,
$$
which are the formulae of the proof of Lemma \ref{ind:lem:rsrealinterlacing}. By (D4),
$\Hom_{\GL_n(\CC)}(M_\mu\otimes M_\nu,\det^c)\neq0$, which is $(\mathrm{Bal}_\RR)$ with $a=c$, and the second
paragraph of that proof, which uses of $(\mathrm{Bal}_\RR)$ only the inequalities it implies by (Br),
gives $k_j-l_j\geq1$ and $l_j-k_{j+1}\geq1$ whenever the terms are defined. Moreover
$k_j\geq n+3-2j\geq2$ and $l_j\geq n+2-2j\geq2$ for all $j$ in the range of definition. So the last inequality of
Corollary \ref{ind:cor:Ncases}\,(e) holds: $k_r>l_r>0$ for $n=2r$, and $l_{r-1}>k_r>0$ for $n=2r-1\geq3$, the condition of (e) involving the last coordinate only through its absolute value;
for $n=1$ the condition is empty. Corollary \ref{ind:cor:Ncases}\,(e) and its proof give the assertion at $v$.

Let $v$ be complex, defined by $\iota$, $\bar\iota$. The highest weights $a$, $b$ do not depend on the choice of $\lieb$, and we may take $\lieb$ upper triangular, in the coordinates of the proof of Proposition
\ref{ind:prop:Nzero} after conjugation by an element of $K$; then $\lieq=\lieb\times\lieb^t$ on each factor $\GL_m(\CC)$, $\liec\cap\liek$ consists of the
$(H,-H)$ with $H$ diagonal, and the roots of $\liec\cap\liek$ in $\lieu\cap\liek$ are the positive roots of
$\U(m)$. The highest weight of $M_{\mu_\iota}\boxtimes M_{\mu_{\bar\iota}}$ with respect to $\lieb\times\lieb^t$ is
$(\mu_\iota,w_0\mu_{\bar\iota})$, whose restriction to $\liec\cap\liek$ is $\mu_\iota+\mu_{\bar\iota}^\vee$, where
$\mu^\vee=-w_0\mu$. With the value of $2\rho(\lieu\cap\lies)$ found there,
$$
a\;=\;X+(n,n-2,\dots,-n),\qquad b\;=\;\nu_\iota+\nu_{\bar\iota}^\vee+(n-1,n-3,\dots,1-n),\qquad
X\;=\;\mu_\iota+\mu_{\bar\iota}^\vee,
$$
and $\lambda(b,0)=-w_0b=Y+(n-1,n-3,\dots,1-n)$ with $Y=\nu_\iota^\vee+\nu_{\bar\iota}$. By (D4) and (Br) for
$\GL_{n+1}\supseteq\GL_n$, the weight $\nu_\iota^\vee+(c,\dots,c)$ interlaces $\mu_\iota$, and
$\nu_{\bar\iota}^\vee+(c,\dots,c)$ interlaces $\mu_{\bar\iota}$, hence $\nu_{\bar\iota}-(c,\dots,c)$ interlaces
$\mu_{\bar\iota}^\vee$. Interlacing is preserved under sums, so that $Y$ interlaces $X$, $c$ cancelling:
$X_i\geq Y_i\geq X_{i+1}$. Hence
$$
a_i-\lambda(b,0)_i\;=\;X_i-Y_i+1\;\geq\;1,\qquad \lambda(b,0)_i-a_{i+1}\;=\;Y_i-X_{i+1}+1\;\geq\;1,
$$
and $\mathrm{dist}(a,\lambda(b,0))=0$. A quasi-character is trivial on $\U(n)$, and Corollary
\ref{ind:cor:Ncases}\,(d) gives the assertion at $v$.
\end{proof}

The interchange of $\iota$ and $\bar\iota$ replaces $(X,Y)$ by $(-w_0X,-w_0Y)$, and $Y$ interlaces $X$ if and only
if $-w_0Y$ interlaces $-w_0X$; so the lemma does not depend on which factor of $\lieg_v$ is attached to which
embedding.

\subsection{Hypotheses (C) and (N)}\label{ind:sec:paper2CN}

\begin{corollary}\label{ind:cor:paper2C}
Let $F$ be totally real or a CM field, $n\geq1$, $\mu$ an arithmetic weight, balanced or not, and $\chi$ a
quasi-character of $H_{(1)}(\RR)$, algebraic or not. Then $\eta_{\lieh,0}$ extends to a continuous
$H(\RR)$-equivariant functional on $\Pi_\infty$, i.\,e.\ Hypothesis \textup{(C)} of
\cite[Hypothesis 14.7]{januszewskiperiodrelations} holds. More precisely, with $\eta_s$ the functional attached to $\chi_s$,
$$
\eta_s\;=\;a(s)\cdot\Lambda_s|_{A_\lieq(\mu)_\CC}\qquad(s\in\CC),
$$
with $a$ a non-zero polynomial whose zeros lie in a finite union $E$ of cosets of $\ZZ$, and
$\dim\Hom_{\lieh,L}(A_\lieq(\mu)_\CC,\chi_{s,(1),\CC}^{-1})=1$ for $s\notin E$.
\end{corollary}

\begin{proof}
By (D1)--(D3) this is Corollary \ref{ind:cor:C} for the archimedean places of $F$, with Corollary
\ref{ind:cor:bc}\,(ii) for $a\neq0$.
\end{proof}

The proof of continuity uses neither (N), nor the multiplicity one theorem of Sun and Zhu \cite{sunzhu2012}, nor the localization along orbits or Theorem A of \cite{multone}. The assertion $a\neq0$ uses (N) for $\mu=0$ only (Proposition \ref{ind:prop:Nzero}), and rests on Theorem
\ref{ind:thm:bc}. For
balanced $\mu$, $a$ is a non-zero constant (Corollary \ref{ind:cor:paper2conj} below). If $\mu$ is not balanced,
$\eta_{\lieh,0}$ may vanish on the bottom layer for every $\chi$ (Corollary \ref{ind:cor:paper2N}); it is then still
non-zero for $s\notin E$.

\begin{corollary}\label{ind:cor:paper2N}
Let $F$, $n$ and $\mu$ be as in Corollary \ref{ind:cor:paper2C}, and fix any non-zero seed. The following are
equivalent:
\begin{itemize}
\item[(i)] Hypothesis \textup{(N)} of \cite[Hypothesis 14.8]{januszewskiperiodrelations} holds for one quasi-character $\chi$;
\item[(ii)] it holds for every quasi-character $\chi$;
\item[(iii)] at every real place the highest weights $k$, $l$ of Corollary \ref{ind:cor:Ncases}\,(e) satisfy the
condition there, and at every complex place $\mathrm{dist}(a,\lambda(b,0))=0$.
\end{itemize}
They hold if $\mu$ is balanced.
\end{corollary}

\begin{proof}
By (D1), (D2) and Theorem \ref{ind:thm:NR} for the archimedean places of $F$, (N) holds for $\chi$ if and only if
$\Hom_L(B,\chi^{-1}|_L)=\bigotimes_v\Hom_{L_v}(B_v,\chi_v^{-1}|_{L_v})$ is non-zero. At a real place this space
is, by the proof of Corollary \ref{ind:cor:Ncases}\,(e), isomorphic to $\Hom_{\SO(n)}(B_v^\circ,\CC)$, which does not
depend on $\chi$ and is non-zero if and only if the condition of (e) holds; for $n=1$ it is always non-zero (case
(c)). At a complex place $\chi_v$ is trivial on $L_v=\U(n)$, and the space is non-zero if and only if
$\mathrm{dist}(a,\lambda(b,0))=0$ (case (d)). This proves the equivalence. The last assertion is Lemma
\ref{ind:lem:balancedbranching}.
\end{proof}

The corollary holds for every non-zero seed; it does not use an equivariance
of the seed under a component group (Remark \ref{ind:rmk:seed}).

\subsection{The two conjectures}\label{ind:sec:paper2conjectures}

\begin{corollary}\label{ind:cor:paper2conj}
Let $F$ be totally real or a CM field, $n\geq1$, and $\mu$ an arithmetic weight.
\begin{itemize}
\item[(i)] For a quasi-character $\chi$, the functional $\lambda_{\chi,\CC}$ is non-zero on the bottom layer
$B_\lieq(\mu)_\CC$ if and only if the conditions of Corollary \ref{ind:cor:paper2N} hold. In particular, if $\mu$ is
balanced, the first of the two conjectures, \cite[Conjecture 14.1]{januszewskiperiodrelations}, holds for $F$, $n$ and $\mu$.
\item[(ii)] If these conditions hold, then for every quasi-character $\chi$
$$
\eta_{\lieh,0}\;\in\;\CC^\times\cdot\lambda_{\chi,\CC},
$$
and the function $a$ of Corollary \ref{ind:cor:paper2C} is a non-zero constant on every connected component.
\item[(iii)] If $\mu$ is balanced, Hypotheses \textup{(C)} and \textup{(N)} of loc.\ cit.\ hold for
$F$, $n$ and $\mu$.
\end{itemize}
\end{corollary}

\begin{proof}
(i), (ii): If the conditions hold, $\Hom_L(B,\varepsilon)\neq0$ (proof of Corollary \ref{ind:cor:paper2N}), and
Corollary \ref{ind:cor:Cbottom} for the archimedean places of $F$ gives $\Lambda_s|_B\neq0$ and
$\Lambda_s|_V\in\CC^\times\cdot\eta_s$ for every $s$, with $a$ constant; by (D3) this is the assertion on
$\lambda_{\chi,\CC}$. If they fail, $\Hom_L(B,\chi^{-1}|_L)=0$, and every $L$-equivariant functional, among them
$\lambda_{\chi,\CC}$, vanishes on $B$. The case of balanced $\mu$ is Corollary \ref{ind:cor:paper2N}. (iii) is
Corollaries \ref{ind:cor:paper2C} and \ref{ind:cor:paper2N}.
\end{proof}

The first conjecture is proved in loc.\ cit.\ (Theorem 14.5) for $n=1$ with $F$ totally real or CM,
and for $n=2$ with $F$ totally real. These cases are contained in (i); the proof for $n=2$ in
loc.\ cit.\ rests on Theorem 4.4 of \cite{kastenschmidt2008}, which is not used here. By
\cite[Theorem 12.4\,(ii)]{januszewskiperiodrelations}, (i) gives the rational test vector of the
second conjecture. The second half of that conjecture, that $\lambda_{\chi,\CC}$ is defined over
$\QQ_K(\mu)$ for critical $\chi$ of invariant signature, is a statement on fields of definition, and
this paper contains no such statements on the functionals. By (ii) it is equivalent to the same
statement for $\eta_{\lieh,0}$. For $F$ totally real this is the content of an argument in
loc.\ cit.\ (Theorem 14.9) that we do not repeat; for a CM field $F$ it is open there.

\subsection{The remaining hypotheses}\label{ind:sec:paper2other}

\begin{remark}\label{ind:rmk:paper2other}
The other hypotheses of \cite{januszewskiperiodrelations} are not treated in this paper.
\begin{itemize}
\item[(a)] Hypothesis ($\Psi$) of loc.\ cit.\ (Hypothesis 24.1), carried in its integral period relations, asks
that the $\chi$-twisted isomorphism preserve an integral model. It is a statement on integral structures and
not on archimedean functionals.
\item[(b)] Hypothesis (PV) of loc.\ cit.\ (Hypothesis 17.3) concerns the rational structure of the cohomology of
$\Pi$ in the interior of the cohomological range over a CM field, and is global; the local results of this paper
do not bear on it.
\item[(c)] The statements (S$_\CC$) and (S$_\CC^-$) of loc.\ cit.\ (Propositions 11.4 and 17.4)
concern the Shalika case at the complex places for balanced $\mu$. Both are proved there;
(S$_\CC$) is deduced from \cite[Theorem 3.9]{jiangetal2019} (a preprint) together with
\cite[Theorem 1.2]{lintian2020}, and (S$_\CC^-$) from \cite[Theorem 1.2]{lintian2020}. The latter
also follows from (S$_\CC$), and hence from \cite[Theorem 3.9]{jiangetal2019}. They are neither used nor reproved here; \cite[section~\xnum{mult:sec:caseFJ}{8.5}]{multone} treats the
linear periods at the real places, and states the complex case without proof.
\end{itemize}
\end{remark}

We summarize. The references in the first column are to \cite{januszewskiperiodrelations}; \lq{}balanced\rq{}
refers to (D4), and $F$ is totally real or CM throughout.

\medskip
\begin{center}
\begin{tabular}{lll}
\hline
statement & here & range\\
\hline
Hypothesis (C) & Corollary \ref{ind:cor:paper2C} & every $n$, $\mu$, $\chi$\\
Hypothesis (N) & Corollary \ref{ind:cor:paper2N} & every $n$, $\chi$; $\mu$ as in (iii) there,\\
&& e.\,g.\ balanced\\
first conjecture & Corollary \ref{ind:cor:paper2conj}\,(i) & every $n$, $\mu$ balanced\\
second conjecture, test vector & with loc.\ cit. & every $n$, $\mu$ balanced\\
second conjecture, rationality & not treated & ---\\
hypotheses of the reduction & Corollary \ref{ind:cor:paper2conj}\,(iii) & every $n$, $\mu$ balanced\\
($\Psi$), (PV), (S$_\CC$), (S$_\CC^-$) & not treated & ---\\
\hline
\end{tabular}
\end{center}
\medskip
\endgroup

\section*{Formalization}

Parts of this paper are formalized in the proof assistant Lean~4 with the library Mathlib. The formalization covers algebraic and
combinatorial steps of the proofs of Theorems \ref{ind:thm:N}, \ref{ind:thm:rigidity}\,(i)--(iv) and \ref{ind:thm:bc}, of Proposition \ref{ind:prop:Nzero} at one real place,
and of Corollaries \ref{ind:cor:C} and \ref{ind:cor:bc}\,(ii).
Cohomological induction, the results on $\mathcal D$-modules, the archimedean Rankin--Selberg integrals and the results quoted from the literature enter as hypotheses of the formal statements. These are
therefore conditional, and some of them cover only a part of the printed statement; the differences are listed in the repository. No proof in this paper depends on the formalization. The Lean code was
written with the artificial intelligence models named below. It is available at
\begin{center}
\url{https://github.com/drjanosch42/invariant-functionals-harish-chandra-modules},\\
commit \nolinkurl{3523674b4dbeff7a63c34f9157da4662e23ddcb0}, and archived under \url{https://doi.org/10.5281/zenodo.25803156}.
\end{center}

\section*{Acknowledgements}

Artificial intelligence models were used in the preparation of this paper, both for the exploration of proofs
and for drafting the manuscript. The following models were used: Anthropic's Claude models Claude Opus 5.5, Claude Opus 5.6, Claude Fable 5.2, Claude
Sonnet 5.5, Claude Sonnet 5.6 and Claude Haiku 5.5, Google's Gemini 4 Neon, and Mistral AI's Mistral Large 4. The author bears sole responsibility for the content of this paper.

\end{document}